\documentclass[11pt,english]{article}
\usepackage{lmodern}
\usepackage[T1]{fontenc}
\usepackage[utf8]{inputenc}
\usepackage{color}
\usepackage{babel}
\usepackage{mathtools}
\usepackage{tcolorbox}
\usepackage{amsmath}
\usepackage{amsthm}
\usepackage{amssymb}
\usepackage{graphicx}
\usepackage[a4paper]{geometry}
\usepackage{microtype}
\usepackage[bookmarks=true,bookmarksnumbered=false,bookmarksopen=false,
 breaklinks=false,pdfborder={0 0 1},backref=false,colorlinks=true]
 {hyperref}
\hypersetup{pdftitle={Geometric Microlocal Analysis},
 pdfauthor={Frédéric Faure},
 linkcolor=inkblue,citecolor=deepteal,urlcolor=inkblue}

\makeatletter
\numberwithin{equation}{section}

\definecolor{inkblue}{HTML}{16465C}
\definecolor{deepteal}{HTML}{186F70}
\tcbuselibrary{breakable,skins}
\allowdisplaybreaks[2]

\makeatother

\providecommand\theoremname{Theorem}
\theoremstyle{plain}
\newtheorem{thm}{\protect\theoremname}[section]
\providecommand\definitionname{Definition}
\theoremstyle{definition}
\newtheorem{defn}[thm]{\protect\definitionname}
\providecommand\propositionname{Proposition}
\theoremstyle{plain}
\newtheorem{prop}[thm]{\protect\propositionname}
\providecommand\remarkname{Remark}
\theoremstyle{remark}
\newtheorem{rem}[thm]{\protect\remarkname}
\providecommand\corollaryname{Corollary}
\theoremstyle{plain}
\newtheorem{cor}[thm]{\protect\corollaryname}
\providecommand\lemmaname{Lemma}
\newtheorem{lem}[thm]{\protect\lemmaname}
\providecommand\examplename{Example}
\theoremstyle{definition}
\newtheorem{example}[thm]{\protect\examplename}
\begin{document}
\selectlanguage{english}
\global\long\def\eq#1{\underset{(#1)}{=}}%
\global\long\def\ineq#1{\underset{(#1)}{\leq}}%
\global\long\def\ineqs#1{\underset{(#1)}{\geq}}%

\title{\textbf{Geometric Microlocal Analysis}\\
{\large Wave Packets and Symbolic Calculus from the Magnetic Laplacian}}
\author{\href{https://www-fourier.univ-grenoble-alpes.fr/~faure/}{Frédéric Faure}{\small}\\
{\small Institut Fourier, UMR 5582, Laboratoire de Mathématiques}\\
{\small Université Grenoble Alpes, CS 40700, 38058 Grenoble cedex 9,
France}\\
{\small\href{mailto:frederic.faure@univ-grenoble-alpes.fr}{frederic.faure@univ-grenoble-alpes.fr}}}
\date{{\small 2 December 2026}}
\maketitle
\newtcolorbox{cBoxA}[1][]{ enhanced, breakable, frame style=purple!80, interior style=red!0, #1 }

\newtcolorbox{cBoxB}[2][]{ enhanced, breakable, frame style=teal!80, interior style=cyan!0, #1, #2 }

\begin{abstract}
The aim of this paper is to provide a fully geometric framework for
microlocal analysis and symbolic calculus on a closed manifold $M$.
The construction relies on a compatible metric $g$ on $T^{*}M$ satisfying
suitable geometric conditions. The spectral projector $P_{0}$ onto
the first spectral band of the magnetic Laplacian $\Delta_{g}:=D^{\dagger_{g}}D$
on $T^{*}M$ defines the wave packet transform 
\[
\mathcal{T}:=P_{0}f_{0}\pi^{\circ}\quad:\mathcal{S}(M)\rightarrow\mathcal{S}(T^{*}M),
\]
where $\pi^{\circ}$ is the pullback by the canonical projection $\pi:T^{*}M\rightarrow M$
and $f_{0}$ is a normalization function. This transform extends to
an isomorphism onto the spectral subspace associated with the first
band. With the Hilbert structure induced by $\mathcal{T}$ on functions
on $M$, it yields an exact resolution of the identity $\mathcal{T}^{\dagger}\mathcal{T}=\mathrm{Id}$.

For a function (or, more generally, a distribution) $a$ on $T^{*}M$,
called a symbol, we define its quantization as an operator acting
on functions on $M$ by 
\[
\mathrm{Op}(a):=\mathcal{T}^{\dagger}a\mathcal{T},
\]
and establish various properties of the resulting symbolic calculus.
The geometric nature of the construction allows us to treat both the
semiclassical and the high-frequency regimes within a unified framework.
The originality of this approach and its relation to existing approaches
to microlocal analysis are discussed in the introduction.
\end{abstract}
\tableofcontents{}

\section{Introduction}

\subsection{Aim and spirit of microlocal analysis}

Microlocal analysis is a set of techniques developed over several
decades, whose purpose is to study differential operators, more general
classes of operators, and distributions on a manifold $M$.

A central idea is to represent distributions on $M$ as smooth functions
on the cotangent bundle $T^{*}M$, possibly with growth at infinity.
This can be viewed as a generalization of the Fourier transform, in
the sense that it amounts to performing a localized Fourier transform
at each point of the manifold. We thus introduce an operator 
\[
\mathcal{T}:C^{\infty}(M)\longrightarrow C^{\infty}(T^{*}M),
\]
called the wave packet transform.

In this way, suitable spaces of functions or distributions on $M$
can be identified with particular subspaces of functions on $T^{*}M$.
An essential property of the functions in the range of $\mathcal{T}$
is related to the uncertainty principle: information cannot be localized
arbitrarily sharply in both position and frequency. The natural scale
of resolution on $T^{*}M$ is given by cells of volume of order one
with respect to the canonical volume measure, called Planck cells.
While their volume is prescribed by the uncertainty principle, their
shape may vary throughout phase space, depending on the geometry chosen
for the analysis.

The study of distributions and differential operators on $M$ often
becomes simpler when they are represented on $T^{*}M$. A fundamental
property is that, in a suitable asymptotic regime, the action of a
differential operator in this representation is nearly diagonal at
the scale of the Planck cells. To leading order, its action is described
by multiplication by a function $a$ on $T^{*}M$, called the principal
symbol of the operator.

More generally, given a function (or, more generally, a suitable distribution)
$a$ on $T^{*}M$, one defines the operator 
\[
\mathrm{Op}(a):=\mathcal{T}^{\dagger}a\mathcal{T},
\]
called the quantization of the symbol $a$ (the adjoint is the adjoint
$\mathcal{T}^{\dagger_{\mathcal{H}}}$ for the Hilbert structure induced
by $\mathcal{T}$ on the base, defined below). Under suitable assumptions
on the symbols, the composition of such operators is described, to
leading order, by the commutative algebra of symbols with pointwise
multiplication.

This symbolic calculus allows one to manipulate operators and study
their properties, for instance their spectral properties, by studying
and manipulating their symbols. It thus transforms problems of analysis
into problems of geometry and dynamical systems.

\subsection{Development of microlocal analysis}

Since its origins in the 1950s and 1960s \cite{CalderonZygmund1957,KohnNirenberg1965,Hormander1965},
microlocal analysis has been developed in many different directions
by numerous authors. It remains a very active field of research and
is widely used in many areas of mathematics and mathematical physics.
We do not attempt to review this extensive literature, but rather
mention a few developments that are directly related to the approach
of the present paper.

\textbf{Traditional presentations of microlocal analysis} and pseudodifferential
calculus on manifolds are generally based on local coordinates on
$M$ and on explicit quantization formulas, such as the standard or
Weyl quantization, rather than on a wave packet transform $\mathcal{T}$
as introduced above. We refer, for instance, to \cite{hormander_3,GrigisSjostrand1994,Zworski2012}.

Since the 1970s, many works have developed the geometric aspects of
microlocal and semiclassical analysis, in particular through the theory
of Fourier integral operators and the use of symplectic geometry \cite{DuistermaatHormander1972,Melrose1995}.

The \textbf{Weyl--Hörmander calculus} introduces a metric on phase
space which describes the local scales of variation of symbols and
governs the symbolic calculus \cite{hormander1979weyl,NicolaRodino2010,Lerner2010}.
This calculus is traditionally formulated on $\mathbb{R}^{2n}$ and
can be used in local coordinates on $T^{*}M$. Intrinsic formulations
of pseudodifferential calculus on manifolds, based in particular on
linear connections, have also been developed \cite{Widom1980,Safarov1997}. 

Another approach to microlocal analysis is based on \textbf{wave packet
transforms} and, more generally, on \textbf{Fourier--Bros--Iagolnitzer
(FBI) transforms}. We refer, among others, to the works of Córdoba
and Fefferman \cite{CordobaFefferman1978}, Sjöstrand \cite{Sjostrand1982},
and Wunsch and Zworski \cite{wunsh-zworski_01}, the latter developing
a geometric theory of the FBI transform on compact smooth manifolds.
Another related direction is the theory of \textbf{wavelet transforms},
which provides a multiscale representation of functions and distributions
and is particularly well suited to the analysis of singularities \cite{Holschneider1995,MallatHwang1992}.

A related line of research originates in \textbf{geometric quantization}
and the theory of \textbf{Toeplitz operators} \cite{Berezin1975,BoutetGuillemin1981}.
Since the 1990s, numerous works have developed Berezin--Toeplitz
quantization on compact symplectic manifolds, first in the Kähler
setting \cite{BordemannMeinrenkenSchlichenmaier1994} and then in
the almost Kähler setting \cite{BorthwickUribe1996,MaMarinescu2008}.
These techniques have also been extended to noncompact symplectic
manifolds of bounded geometry \cite{kordyukov_ma_marinescu2019bounded,kordyukov2021toeplitz_bounded}.
In this approach, the quantum space is constructed directly on the
symplectic manifold, typically as the range of a spectral projector.
In the case of a cotangent bundle $T^{*}M$, a further question is
how to identify this spectral subspace with a space of functions on
the base manifold $M$.

In previous works with M. Tsujii \cite{faure-tsujii_prequantum_maps_12,faure_tsujii_Ruelle_resonances_density_2016},
we developed microlocal techniques based on wave packet transforms
and metrics adapted to the dynamics, with the aim of studying the
Ruelle spectrum of Anosov dynamical systems. We also refer to the
related work of Y. Guedes Bonthonneau and M. Jézéquel \cite{bonthonneau2020fbi}.

The aim of the present paper is to provide an intrinsic geometric
framework for these constructions and, more generally, to develop
microlocal analysis on a closed manifold $M$ from a compatible metric
$g$ on its cotangent bundle $T^{*}M$. The main idea is to define
the wave packet transform $\mathcal{T}$ by a spectral construction
on $T^{*}M$, and to derive the symbolic calculus from this construction.
The geometry of the metric allows us to treat both the semiclassical
limit and the high-frequency limit at a fixed semiclassical parameter
within the same framework.

\subsection{Main results}

\subsubsection{A metric for phase-space localization}

Let $M$ be a smooth closed manifold of dimension $n\geq1$, $\pi:T^{*}M\to M$
the bundle projection and $V:=\ker d\pi$ the vertical distribution.
The Liouville form $\mathcal{A}$, the symplectic form $\Omega$ and
the Liouville measure $\mu$ on $T^{*}M$ are, for $\rho\in T^{*}M$
and $U\in T_{\rho}(T^{*}M)$, 
\[
\mathcal{A}_{\rho}(U):=\rho(d_{\rho}\pi\,U),\qquad\Omega:=d\mathcal{A},\qquad\mu:=\frac{|\Omega^{n}|}{n!}.
\]

Let $\nabla$ be a torsion-free connection on the tangent bundle $TM$
of $M$ and $H\subset T(T^{*}M)$ the horizontal distribution of the
dual connection on $T^{*}M$. Then $H$ is a Lagrangian complement
of $V$, invariant under the fiber dilations 
\[
F_{s}:T^{*}M\to T^{*}M,\qquad F_{s}(\rho):=s\rho,\qquad s>0,
\]
and every smooth Lagrangian complement of $V$ invariant under the
dilations is obtained in this way. For $\rho\in T^{*}M$ and $y=\pi(\rho)$,
the splitting 
\begin{equation}
T_{\rho}(T^{*}M)=H_{\rho}\oplus V_{\rho}\simeq T_{y}M\oplus T^{*}_{y}M\label{eq:splitting}
\end{equation}
gives components $U=(u,k)$ with $U\in T_{\rho}(T^{*}M)$, $u\in T_{y}M$,
$k\in T^{*}_{y}M$, in which $\Omega(U,U')=k(u')-k'(u)$.

\begin{cBoxA}{}

\begin{defn}
\textbf{(Compatible metric).} A Riemannian metric $g$ on $T^{*}M$
is compatible with $\Omega$ if the endomorphism $J$ of $T(T^{*}M)$
defined by $g(JU,U')=\Omega(U,U')$ satisfies $J^{2}=-\mathrm{Id}$. 
\end{defn}

\end{cBoxA}

The Riemannian density of a compatible metric is $\mu$. Its unit
ellipsoid at $\rho$ gives the shape of a ``Planck cell'' at $\rho$.

\begin{cBoxA}{}

\begin{defn}
\textbf{\label{def:metrics_g_h}(The metrics $g_{h}$).} Let $G$
be a Riemannian metric on $M$ and let $\tfrac{1}{2}\leq b<1$, $0\leq a\leq b$
and $0<h\leq1$ be real parameters. Set $\langle\rho\rangle:=(1+|\rho|^{2}_{G^{*}})^{1/2}$
for $\rho\in T^{*}M$. In the splitting \eqref{eq:splitting}, define
\begin{equation}
g_{h,\rho}(U,U):=G_{H,\rho}(u,u)+G^{-1}_{H,\rho}(k,k),\qquad U=(u,k)\in T_{y}M\oplus T^{*}_{y}M,\label{eq:def_g_h_rho}
\end{equation}
where $G_{H,\rho}$ is the metric on $T_{y}M$ given below and $G^{-1}_{H,\rho}$
is its dual metric on $T^{*}_{y}M$.

\textbf{Isotropic case, $a=b$.} 
\[
G_{H,\rho}:=h^{-1}\langle h\rho\rangle^{2b}G_{y}.
\]

\textbf{Anisotropic case, $a<b$.} Let $X$ be a smooth $G$-unit
vector field on $M$ and assume $\nabla X=0$. For $u=u_{\perp}+u_{\parallel}$
in the $G$-orthogonal splitting $T_{y}M=X^{\perp}_{y}\oplus\mathbb{R}X_{y}$,
\[
G_{H,\rho}(u,u):=h^{-1}\left(\langle h\rho\rangle^{2b}|u_{\perp}|^{2}_{G}+\langle h\rho\rangle^{2a}|u_{\parallel}|^{2}_{G}\right).
\]
\end{defn}

\end{cBoxA}

These metrics are compatible (Lemma \ref{lem:metric_ab_compatible}).
In the anisotropic case, the condition $\nabla X=0$ is equivalent
to $H\subset\ker d\boldsymbol{\omega}$, with $\boldsymbol{\omega}(\rho):=\rho(X_{\pi(\rho)})$,
and such connections exist (Lemma \ref{lem:adapted_horizontal}).

We write $g:=g_{1}$, also denoted $g_{a,b}$. Since $dF_{h}$ maps
$H_{\rho}$ onto $H_{h\rho}$ without changing $u$ and multiplies
$k$ by $h$, we have 
\[
g_{h}=h^{-1}F^{*}_{h}g.
\]
Thus $h$ plays the role of a semiclassical parameter, with $h^{-1}$
as the characteristic frequency scale. We denote by $J_{h}$ the almost
complex structure associated with $g_{h}$ and $\Omega$.

The particular choice of the weights in $G_{H,\rho}$ is not imposed
by symplectic compatibility. More general positive functions could
be considered, provided they satisfy suitable growth and regularity
conditions. The present choice provides a simple model in which the
geometry and its asymptotic properties can be described explicitly.

\begin{figure}[htbp]
\centering{} \includegraphics[width=0.83\textwidth]{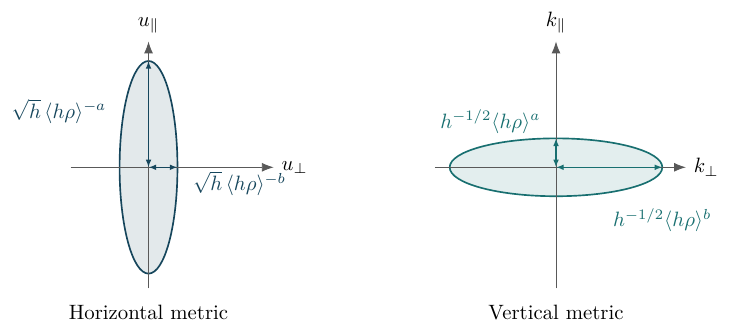}
\caption{At $\rho\in T^{*}M$, a tangent vector $U\in T_{\rho}T^{*}M$ is decomposed
as $U\protect\eq{\eqref{eq:splitting}}u+k$ with $u\in T_{y}M$ in
the horizontal direction and $k\in T^{*}_{y}M$ in the vertical direction.
These ellipsoids represent a \textquotedblleft\textbf{Planck cell}\textquotedblright{}
in $T_{\rho}T^{*}M$ i.e. a unit ellipsoid for the metric $g_{h,\rho}$
in \eqref{eq:def_g_h_rho}. Notice that we are interested in the limits
$h\ll1$, $\left|\rho\right|_{G^{*}}\gg1$.}
\label{fig:intro-ellipsoids} 
\end{figure}

Measured with respect to $G$, the position semiaxes in the anisotropic
case are $\sqrt{h}\,\langle h\rho\rangle^{-b}$ transverse to $X$
and $\sqrt{h}\,\langle h\rho\rangle^{-a}$ along $X$. The dual frequency
semiaxes, measured with respect to $G^{*}$, are their reciprocals
(Figure \ref{fig:intro-ellipsoids}). For $a=b$ there is a single
position scale. For $a=0$ the longitudinal width stays equal to $\sqrt{h}$
as the frequency grows.

\begin{cBoxB}{}

\begin{prop}
\textbf{(Geometry at the scale of a Planck cell).} Set 
\begin{equation}
\kappa:=\min(a,1-b),\qquad\varepsilon_{\rho}:=\sqrt{h}\,\langle h\rho\rangle^{-\kappa}.\label{eq:def_epsilon}
\end{equation}
Denote by $\nabla^{g_{h}}$ the Levi-Civita connection on $(T^{*}M,g_{h})$,
by $\mathrm{Rm}_{g_{h}}$ its Riemann curvature tensor and by $\operatorname{inj}_{g_{h}}(\rho)$
its injectivity radius at $\rho$. Then $g_{h}$ is complete, and
\[
\exists c>0,\quad\forall j\in\mathbb{N}_{0},\quad\exists C_{j}>0,\quad\forall h\in(0,1],\quad\forall\rho\in T^{*}M,
\]
\[
\begin{aligned}\operatorname{inj}_{g_{h}}(\rho) & \geq c\,\varepsilon^{-1}_{\rho},\\
|(\nabla^{g_{h}})^{j}\mathrm{Rm}_{g_{h}}|_{g_{h}}(\rho) & \leq C_{j}\varepsilon^{j+2}_{\rho},\\
|(\nabla^{g_{h}})^{j+1}\Omega|_{g_{h}}(\rho) & \leq C_{j}\varepsilon^{j+1}_{\rho}.
\end{aligned}
\]
In particular, $g_{h}$ has bounded geometry uniformly in $h$. 
\end{prop}

\end{cBoxB}

\begin{rem}
The parameter $\varepsilon_{\rho}$ measures the local variation of
the geometry at the scale of a Planck cell. It tends to zero in two
distinct asymptotic regimes: 
\begin{itemize}
\item the semiclassical regime: $h\to0$, uniformly in $\rho$; 
\item the high-frequency regime: $|\rho|_{G^{*}}\to\infty$, at fixed $h$,
provided $a>0$. 
\end{itemize}
In both regimes, the geometry becomes locally Euclidean at the scale
of a Planck cell. The same parameter $\varepsilon_{\rho}$ will control
the accuracy of the tangent models used throughout the paper. See
Proposition \ref{prop:metric_g_bounded_geometry}, Lemma \ref{lem:dilated_metric}
and Lemma \ref{lem:normalized_frames}. 
\end{rem}

\subsubsection{The magnetic Laplacian and its spectral bands}

\begin{cBoxA}{}

\begin{defn}
\textbf{(Magnetic Laplacian).} Let $D:=d-i\mathcal{A}$, acting on
$u\in C^{\infty}(T^{*}M)$ by $Du=du-iu\mathcal{A}$. It is a unitary
connection on the trivial complex line bundle over $T^{*}M$, with
curvature $-i\Omega$. The magnetic Laplacian $\Delta_{g_{h}}$ is
the Friedrichs extension of 
\[
\Delta_{g_{h}}:=D^{\dagger}D\quad\text{on }C^{\infty}_{c}(T^{*}M),
\]
where the adjoint is taken for the measure $\mu$ and the metric $g^{*}_{h}$
on one-forms. Equivalently, $\Delta_{g_{h}}$ is the nonnegative self-adjoint
operator associated with the closure of the quadratic form 
\[
u\mapsto\int_{T^{*}M}|Du|^{2}_{g^{*}_{h}}\,d\mu.
\]
\end{defn}

\end{cBoxA}

At each point $\rho\in T^{*}M$, the tangent space $T_{\rho}(T^{*}M)$
is a symplectic vector space equipped with the compatible Euclidean
metric $g_{h,\rho}$. On this vector space, we define a magnetic Laplacian
with constant metric $g_{h,\rho}$ and constant magnetic field $\Omega_{\rho}$,
called the tangent model at $\rho$.

The compatibility between the metric and the symplectic form implies
that all these tangent models are unitarily equivalent. In suitable
symplectic linear coordinates, a partial Fourier transform reduces
the model to $n$ independent harmonic oscillators, each with energies
$1,3,5,\dots$. Its spectrum therefore consists of the Landau levels
\[
\lambda_{k}:=n+2k,\qquad k\in\mathbb{N}_{0},
\]
each of infinite multiplicity (Proposition \ref{prop:tangent_model}).

These Euclidean Landau models are classical. They play a central role
in the spectral analysis of Bochner Laplacians and in geometric quantization
\cite{ma_marinescu_2008_generalized,kordyukov2022spectral_bounded,charles2025resolvents}.

The first Landau level is also an exact lower bound for the magnetic
Laplacian of every compatible metric, with no integrability assumption
on $J$.

\begin{cBoxB}{}
\begin{prop}
\textbf{(Lower bound)} Let $g$ be a metric on $T^{*}M$ compatible
with $\Omega$, and $D''u:=\frac{1}{2}\big(Du+i\,(Du)\circ J\big)$.
For $u\in C^{\infty}_{c}(T^{*}M)$,
\[
\left\Vert Du\right\Vert ^{2}=2\left\Vert D''u\right\Vert ^{2}+n\left\Vert u\right\Vert ^{2}.
\]
Hence $\Delta_{g}\geq n$. See Lemma \ref{lem:Bochner_Kodaira}.
\end{prop}

\end{cBoxB}

The proof uses only the compatibility of $g$ with $\Omega$ and the
closedness of $\Omega$, through $d^{\dagger}\Omega=0$; it does not
use the completeness of $g$. This identity is classical \cite[Proposition 16 and formula (17)]{donaldson_90};
we include a short self-contained proof, based on $\star\Omega=\Omega^{n-1}/(n-1)!$.

Since the geometry of $g_{h}$ varies slowly at the scale of a Planck
cell, one expects the spectrum of the magnetic Laplacian to concentrate
near these Landau levels. The following theorem makes this statement
precise.

\begin{cBoxB}{}

\begin{thm}
\textbf{(Spectral bands).} Let $g_{h}$ be a metric as defined above,
including the case $a=0$. For every $E>0$, there exist $C>0$ and
$h_{0}>0$ such that, for every real $h\in(0,h_{0}]$, 
\[
\sigma(\Delta_{g_{h}})\cap[0,E]\subset\bigcup_{k\in\mathbb{N}_{0}}\left[\lambda_{k}-Ch,\lambda_{k}+Ch\right].
\]
See Theorems \ref{thm:band_structure} and \ref{thm:band_widths}. 
\end{thm}

\end{cBoxB}

Thus each fixed spectral band has width $O(h)$, and by the lower
bound above the first band lies in $[n,n+Ch]$. The constant in this
estimate may depend on the band index $k$.
\begin{rem}
Spectral concentration near Landau levels has been studied extensively
in geometric quantization, starting with the works of Guillemin and
Uribe in the compact setting \cite{guillemin_1988_laplace}. With
Masato Tsujii, we obtained spectral bands of width $O(h^{\alpha})$
for any $0<\alpha<1/2$ in the compact setting and studied their role
in geometric quantization \cite[Theorem 10.2.2 and Chapters 10--11]{faure-tsujii_prequantum_maps_12}.
For compatible metrics of bounded geometry, Kordyukov, Ma and Marinescu
obtain a width $O(h)$ for the first band \cite[Theorem 1.1]{kordyukov_ma_marinescu2019bounded},
while Kordyukov obtains a width $O(h^{1/4})$ for the higher bands
\cite[arXiv v1, Theorem 1.4]{kordyukov2022spectral_bounded} (he notes
that the compact almost Kähler case of this theorem is the result
with Masato Tsujii recalled above), with $h=1/p$, $p\in\mathbb{N}^{*}$.

For the particular class of metrics considered here, our result improves
the latter estimate to $O(h)$ for every fixed band. Moreover, our
proof is independent of these earlier results and applies to every
sufficiently small real $h>0$. The local refinement of this estimate
given below is particularly relevant to the high-frequency regime. 
\end{rem}

\begin{cBoxB}{}

\begin{thm}
\textbf{(Essential spectrum).} For the metrics $g_{h}$ above with
$a>0$ and every real $h\in(0,1]$, 
\[
\sigma_{\mathrm{ess}}(\Delta_{g_{h}})=\{\lambda_{k}:k\in\mathbb{N}_{0}\}.
\]
See Theorem \ref{thm:essential_spectrum}. 
\end{thm}

\end{cBoxB}

\begin{figure}[htbp]
\centering{} \includegraphics[width=0.92\textwidth]{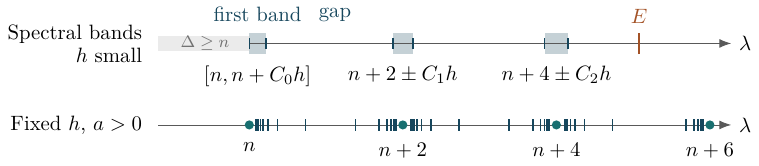}
\caption{Above, for $h$ small, the spectrum below a fixed energy $E$ lies
in bands of width $O(h)$ around the Landau levels $\lambda_{k}=n+2k$.
Below, at fixed $h$ with $a>0$, the essential spectrum consists
of the Landau levels and the other spectral points are isolated eigenvalues
of finite multiplicity, which can accumulate only at the Landau levels.
In both cases the spectrum lies in $[n,+\infty)$ (Lemma \ref{lem:Bochner_Kodaira}),
so, for small $h$, the first spectral band is contained in $[n,n+C_{0}h]$.}
\label{fig:intro-spectrum} 
\end{figure}

At fixed $h$ and for $a>0$, the spectral points outside the Landau
levels are isolated eigenvalues of finite multiplicity, all above
$n$, which can accumulate only at the Landau levels. The essential
spectrum comes from the tangent models at fiber infinity, where the
geometry of $g_{h}$ becomes asymptotically flat. Thus the two asymptotic
regimes introduced above manifest themselves directly in the spectral
properties of the magnetic Laplacian (Figure \ref{fig:intro-spectrum}).
\begin{rem}
The description of the essential spectrum of a differential operator
in terms of its limit operators at infinity is a classical principle.
For magnetic Schrödinger operators on Euclidean spaces, we refer in
particular to \cite{helffer_mohamed_1988,last_simon_2006}. See also
\cite{kordyukov2022spectral_bounded,kordyukov2025spectral_gaps} for
spectral results on symplectic manifolds of bounded geometry.

The specificity of the present result is that the limit operators
arise from the geometry at fiber infinity of a cotangent bundle. Their
unitary equivalence gives an exact description of the essential spectrum
for each fixed $h$, without taking a semiclassical limit. In particular,
this result applies to the isotropic metrics on the cotangent bundle
of any closed manifold. 
\end{rem}

For every fixed $k\in\mathbb{N}_{0}$ and $h>0$ small enough, we
define the spectral projector onto the $k$-th band by 
\[
P_{k}:=\mathbf{1}_{[\lambda_{k}-1,\lambda_{k}+1]}(\Delta_{g_{h}}).
\]
In particular, for the first band, 
\[
P_{0}:=\mathbf{1}_{[0,n+1]}(\Delta_{g_{h}}).
\]

We use on $T^{*}M$ the measure $\nu:=(2\pi)^{-n}\mu$, and write
$L^{2}(T^{*}M)$ and $\langle\cdot|\cdot\rangle$ for the corresponding
space and scalar product, antilinear in the first argument. For $\rho\in T^{*}M$,
$\delta_{\rho}$ is the Dirac distribution at $\rho$, defined by
$\langle\delta_{\rho}|u\rangle=u(\rho)$. We write the Schwartz kernel
of an operator $P$ with respect to $\nu$ as the matrix element $\langle\delta_{\rho'}|P\delta_{\rho}\rangle$,
so that 
\[
(Pu)(\rho')=\int_{T^{*}M}\langle\delta_{\rho'}|P\delta_{\rho}\rangle\,u(\rho)\,\frac{d\mu(\rho)}{(2\pi)^{n}}.
\]

The following result gives a more precise description of the spectral
bands and may be of independent interest. Let $d_{g_{h}}$ be the
Riemannian distance of $g_{h}$. Recall the parameter $\varepsilon_{\rho}$
introduced in \eqref{eq:def_epsilon}.

\begin{cBoxB}{}

\begin{thm}
\textbf{(Local width of the spectral bands).} For every fixed $k\in\mathbb{N}_{0}$,
set 
\[
T_{k}:=(\Delta_{g_{h}}-\lambda_{k})P_{k}.
\]
There exist $h_{0},c,C>0$ such that, for every real $h\in(0,h_{0}]$
and all $\rho,\rho'\in T^{*}M$, 
\[
\left|\langle\delta_{\rho'}|T_{k}\delta_{\rho}\rangle\right|\leq C\,\varepsilon^{2}_{\rho}e^{-c\,d_{g_{h}}(\rho',\rho)}.
\]
Moreover, for every nonempty measurable set $A\subset T^{*}M$, 
\[
\|T_{k}\mathbf{1}_{A}\|=\|\mathbf{1}_{A}T_{k}\|\leq C\sup_{\rho\in A}\varepsilon^{2}_{\rho}.
\]
In particular, $\|T_{k}\|\leq Ch$. If $a>0$, the operator $T_{k}$
is compact.

See Theorem \ref{thm:band_widths}. 
\end{thm}

\end{cBoxB}

\begin{rem}
Compared with the global spectral band estimates discussed above,
this theorem gives additional information on the distribution in phase
space of the deviation from a Landau level. This deviation is locally
controlled by 
\[
\varepsilon^{2}_{\rho}=h\,\langle h\rho\rangle^{-2\kappa}.
\]
It is small uniformly in phase space in the semiclassical regime,
and decreases at high frequency for fixed $h$ when $a>0$.

The proof relies on a cancellation of the first-order variation of
the tangent magnetic Laplacian after compression to a Landau level
(Lemma \ref{lem:tangent_models}). Related cancellation properties
occur in the analysis of generalized Bergman kernels by Ma and Marinescu
\cite[Theorem 1.16]{ma_marinescu_2008_generalized}. Here we obtain
a common cancellation principle valid for every Landau level, leading
to estimates in terms of the local geometric parameter $\varepsilon_{\rho}$. 
\end{rem}

\begin{cBoxB}{}

\begin{thm}
\textbf{(Localization of the spectral projectors).} For every fixed
$k\in\mathbb{N}_{0}$, there exist $h_{0}>0$ and $\gamma_{k}>0$
such that, for every $j,\ell\in\mathbb{N}_{0}$, there exists $C_{j,\ell}>0$
such that, for every real $h\in(0,h_{0}]$ and all $\rho,\rho'\in T^{*}M$,
the kernel of $P_{k}$ is smooth and satisfies 
\[
\left|\nabla^{j}_{\rho'}\nabla^{\ell}_{\rho}\langle\delta_{\rho'}|P_{k}\delta_{\rho}\rangle\right|_{g_{h}}\leq C_{j,\ell}\,e^{-\gamma_{k}d_{g_{h}}(\rho',\rho)}.
\]
For the first band, any decay rate 
\[
0<\gamma_{0}<\sqrt{n+3}-\sqrt{n+2}
\]
can be chosen, provided $h_{0}$ is small enough.

The derivatives use $D$ in $\rho'$, its conjugate in $\rho$, and
the Levi-Civita connection of $g_{h}$ on tensor indices. See Corollaries
\ref{cor:P0_h_decay} and \ref{cor:Pk_decay}. 
\end{thm}

\end{cBoxB}

\begin{rem}
Exponential off-diagonal estimates for generalized Bergman kernels
and spectral projectors on symplectic manifolds of bounded geometry
have been obtained in \cite{kordyukov_ma_marinescu2019bounded,kordyukov2022spectral_bounded}.

Our proof is based on the method of Combes and Thomas \cite{combes_thomas_73}.
Section \ref{sec:resol_CT} develops a direct argument at the level
of quadratic forms, which derives the exponential localization from
the existence of a spectral gap and provides an explicit sufficient
decay rate in terms of the endpoints of the gap.

This argument applies more generally to operators of the form $D^{\dagger}D$
on Riemannian manifolds, not necessarily complete, under the hypotheses
specified in that section. 
\end{rem}

The tangent models also provide a local description of the spectral
projectors themselves, including the first-order correction with a
remainder of order $O(\varepsilon^{2}_{\rho})$. In particular, the
first-order correction vanishes on the diagonal of their Schwartz
kernels.

\begin{cBoxB}{}

\begin{thm}
\textbf{(Diagonal of the spectral projectors).} For every fixed $k\in\mathbb{N}_{0}$
and $h>0$ small enough, uniformly with respect to $\rho\in T^{*}M$,
\[
\langle\delta_{\rho}|P_{k}\delta_{\rho}\rangle=\binom{n+k-1}{k}+O(\varepsilon^{2}_{\rho}).
\]
In particular, for the first band, 
\[
\langle\delta_{\rho}|P_{0}\delta_{\rho}\rangle=1+O(\varepsilon^{2}_{\rho}).
\]
See Theorem \ref{thm:projector_second}. 
\end{thm}

\end{cBoxB}

\begin{rem}
Complete semiclassical expansions of the kernels of spectral projectors
have been obtained in the theory of generalized Bergman kernels and
its extensions \cite{ma_marinescu_2008_generalized,kordyukov_ma_marinescu2019bounded,kordyukov2022spectral_bounded}.
See also the work of Charles on the calculus associated with Bochner
Laplacians \cite{charles2025resolvents}.

In particular, the parity properties of the coefficients of these
expansions are well known \cite[Theorem 1.18]{ma_marinescu_2008_generalized}.

Our approach gives a direct explanation of the vanishing of the first-order
correction on the diagonal, as part of the common cancellation principle
of the tangent models (Lemma \ref{lem:tangent_models}). The specific
feature of our estimates is that their remainders are controlled by
the local geometric parameter $\varepsilon_{\rho}$ rather than by
the semiclassical parameter alone.

For the first band, Theorem \ref{thm:P0_infinity} describes $P_{0}\delta_{\rho}$
in the normalized frame at $\rho$, after removal of its central oscillation.
The leading term is the first projector of the frozen magnetic Laplacian
(the Bargmann projector), with an error of order $O(\varepsilon_{\rho})$
decreasing exponentially away from the center.

These estimates give a comparison with the tangent models both in
the semiclassical limit and in the high-frequency limit at fixed $h$. 
\end{rem}

\subsubsection{Wave packets from the spectral projector}

A function $u$ on $M$ can first be lifted to phase space by $\pi^{\circ}u=u\circ\pi$.
This lift is constant along each fiber. We then multiply it by a normalizing
function $f_{0}$ and project it onto the first spectral band of the
magnetic Laplacian.

\begin{cBoxA}{}

\begin{defn}
\textbf{(Wave packet transform).} Use the metrics of Definition \ref{def:metrics_g_h}
and $h>0$ small enough to isolate the first band. We define the wave
packet transform by 
\[
\mathcal{T}:=P_{0}f_{0}\pi^{\circ},
\]
where the normalizing function is 
\[
f_{0}(\rho):=\pi^{n/4}(\det\nolimits_{G}G_{H,\rho})^{-1/4}=\pi^{n/4}h^{n/4}\langle h\rho\rangle^{-q/2},\qquad q=(n-1)b+a.
\]
\end{defn}

\end{cBoxA}

Up to a universal constant, $f_{0}(\rho)$ is the square root of the
volume, measured with respect to $G$, of the projection onto $T_{\pi(\rho)}M$
of the Planck cell at $\rho$. This choice makes the wave packet transform
an exact isometry in each tangent Euclidean model.

More explicitly, 
\[
(\mathcal{T}u)(\rho')=\int_{T^{*}M}\langle\delta_{\rho'}|P_{0}\delta_{\rho}\rangle f_{0}(\rho)u(\pi(\rho))\,\frac{d\mu(\rho)}{(2\pi)^{n}}.
\]
The weighted lift $f_{0}\pi^{\circ}u$ is never in $L^{2}(T^{*}M)$
for $u\neq0$: on each fiber, $f^{2}_{0}\asymp h^{n/2}\langle h\rho\rangle^{-q}$
with $q=(n-1)b+a<n$ is not integrable. The integral nevertheless
converges absolutely for smooth $u$, by the exponential decay of
the kernel of $P_{0}$ (Corollary \ref{cor:P0_h_decay}) and the volume
bound \eqref{eq:volume_growth}.

\begin{cBoxB}{}

\begin{thm}
\textbf{(Almost unitarity and the Hilbert space $\mathcal{H}$).}
\label{thm:intro_H} Let $g_{h}$ be as above, including $a=0$, and
let $h>0$ be small enough.

The wave packet transform $\mathcal{T}$ extends to an isomorphism
from $L^{2}(M,G)$ onto $\operatorname{Ran}P_{0}$. Denoting by $\mathcal{T}^{\dagger_{G}}$
its adjoint with respect to the scalar product of $L^{2}(M,G)$, we
have 
\[
\|\mathcal{T}^{\dagger_{G}}\mathcal{T}-\mathrm{Id}\|\leq Ch.
\]
More precisely, this defect is local in phase space. The operator
$\mathcal{Q}:=\mathcal{T}\mathcal{T}^{\dagger_{G}}-P_{0}$, which
has the same norm, satisfies, for every $m\in\mathbb{N}_{0}$ and
$\rho\in T^{*}M$, 
\[
\int_{T^{*}M}\left|\langle\delta_{\rho}|\mathcal{Q}\delta_{\rho'}\rangle\right|\left(1+d_{g_{h}}(\rho,\rho')\right)^{m}d\nu(\rho')\leq C_{m}\,\varepsilon^{2}_{\rho}
\]
and, for every measurable set $A\subset T^{*}M$, 
\[
\|\mathcal{Q}\mathbf{1}_{A}\|=\|\mathbf{1}_{A}\mathcal{Q}\|\leq C\sup_{\rho\in A}\varepsilon^{2}_{\rho}
\]
(Proposition \ref{prop:TT_star}). Moreover, if $a>0$, the operator
$\mathcal{T}^{\dagger_{G}}\mathcal{T}-\mathrm{Id}$ is compact for
fixed $h$.

For $u,v\in C^{\infty}(M)$, define 
\[
\langle u,v\rangle_{\mathcal{H}}:=\langle\mathcal{T}u|\mathcal{T}v\rangle.
\]
This is a scalar product whose norm is equivalent to the $L^{2}(M,G)$
norm, uniformly in $h$. Let $\mathcal{H}$ be the completion of $C^{\infty}(M)$
for this scalar product. Then $\mathcal{T}$ extends to a unitary
operator from $\mathcal{H}$ onto $\operatorname{Ran}P_{0}$. Its
adjoint $\mathcal{T}^{\dagger_{\mathcal{H}}}:L^{2}(T^{*}M)\to\mathcal{H}$
satisfies 
\[
\mathcal{T}^{\dagger_{\mathcal{H}}}\mathcal{T}=\mathrm{Id}_{\mathcal{H}},\qquad\mathcal{T}\mathcal{T}^{\dagger_{\mathcal{H}}}=P_{0}.
\]
See Theorem \ref{thm:resolution_identity}. 
\end{thm}

\end{cBoxB}

\begin{rem}
Global FBI transforms and anisotropic wave packet transforms on manifolds
have been constructed in earlier works \cite{wunsh-zworski_01,faure_tsujii_Ruelle_resonances_density_2016,bonthonneau2020fbi}.
In these constructions, the transform is generally defined from local
oscillatory kernels, and its range is then studied.

The specificity of the present construction is that the range is prescribed
independently by the geometry, as the spectral subspace $\operatorname{Ran}P_{0}$.
The main result is the identification of this entire spectral subspace
with the space of functions on $M$, together with the explicit normalizing
function $f_{0}$ and the estimates on the defect of unitarity. 
\end{rem}

\begin{cBoxA}{}

\begin{defn}
\textbf{(Wave packets).} For $\rho\in T^{*}M$, the wave packet at
$\rho$ is 
\[
\varphi_{\rho}:=\mathcal{T}^{\dagger_{\mathcal{H}}}P_{0}\delta_{\rho}\in\mathcal{H}.
\]
\end{defn}

\end{cBoxA}

Since $P_{0}\delta_{\rho}\in L^{2}(T^{*}M)$, the wave packet is well
defined. Since $\mathcal{T}u\in\operatorname{Ran}P_{0}$, we have
\[
(\mathcal{T}u)(\rho)=\langle P_{0}\delta_{\rho}|\mathcal{T}u\rangle=\langle\varphi_{\rho},u\rangle_{\mathcal{H}},\qquad u\in\mathcal{H}.
\]
In this sense, $\mathcal{T}$ is indeed a wave packet transform.

\begin{cBoxB}{}

\begin{cor}
\textbf{(Resolution of the identity).} The wave packets satisfy 
\[
\mathcal{T}\varphi_{\rho}=P_{0}\delta_{\rho},
\]
and 
\[
\langle\varphi_{\rho'},\varphi_{\rho}\rangle_{\mathcal{H}}=\langle\delta_{\rho'}|P_{0}\delta_{\rho}\rangle.
\]
For every $u\in\mathcal{H}$, 
\[
u=\int_{T^{*}M}\varphi_{\rho}\langle\varphi_{\rho},u\rangle_{\mathcal{H}}\,\frac{d\mu(\rho)}{(2\pi)^{n}}.
\]
The integral converges weakly and also in the norm of $\mathcal{H}$
when restricted to compact sets increasing to $T^{*}M$. 
\end{cor}

\end{cBoxB}

\begin{rem}
Exact resolutions of the identity are classical in the theory of coherent
states and wave packet transforms. See, for instance, \cite{faure_tsujii_Ruelle_resonances_density_2016}.
Here the additional geometric information is that the scalar product
between two wave packets is exactly the Schwartz kernel of the spectral
projector of a differential operator on phase space.

In particular, the results of the preceding section give 
\[
\|\varphi_{\rho}\|^{2}_{\mathcal{H}}=1+O(\varepsilon^{2}_{\rho})
\]
and the exponential decay of the scalar product $\langle\varphi_{\rho'},\varphi_{\rho}\rangle_{\mathcal{H}}$
with respect to the distance $d_{g_{h}}(\rho',\rho)$. 
\end{rem}

In the usual FBI construction, one begins with a local oscillatory
kernel and forms the transform from it \cite{wunsh-zworski_01,bonthonneau2020fbi}.
Here the metric determines the magnetic Laplacian, the first spectral
projector determines the wave packet transform, and the Gaussian wave
packets appear only in the tangent approximation. 

To understand the shape of the wave packet at $\rho$, we consider
the compatible linear structure $(\Omega_{\rho},g_{h,\rho})$ on the
tangent space $T_{\rho}(T^{*}M)$. The $+i$ eigenspace 
\[
\Lambda_{\rho}:=\ker(J_{h,\rho}-i)\subset T_{\rho}(T^{*}M)\otimes\mathbb{C}
\]
is a positive complex Lagrangian subspace, that is, $\Omega(W,\overline{W})/i>0$
for every nonzero $W\in\Lambda_{\rho}$.

In canonical coordinates on $T^{*}U$, its expression is 
\[
\Lambda_{\rho}=\left\{ (\delta y,(\Gamma_{\rho}+iS_{\rho})\delta y):\delta y\in\mathbb{C}^{n}\right\} ,
\]
where $\Gamma_{\rho}$ and $S_{\rho}$ are real symmetric matrices
and $S_{\rho}>0$. The corresponding affine complex Lagrangian space
$\rho+\Lambda_{\rho}$ determines a Gaussian wave packet, up to normalization
and a constant phase factor.

\begin{cBoxA}{}

\begin{defn}
\textbf{(Gaussian packet).} Let $U\subset M$ be a coordinate chart,
in which $d\mathrm{vol}_{G}=J_{G}(y)\,dy$, and $\rho=(y_{\rho},\eta_{\rho})\in T^{*}U$.
The Gaussian packet at $\rho$ is 
\[
\begin{aligned}\psi_{\rho}(y):={} & \chi(y_{\rho},y)\,J_{G}(y)^{-1/2}\,\pi^{-n/4}(\det S_{\rho})^{1/4}\\
 & \times\exp\left(i\eta_{\rho}\cdot(y-y_{\rho})+\frac{i}{2}(y-y_{\rho})\cdot(\Gamma_{\rho}+iS_{\rho})(y-y_{\rho})\right),
\end{aligned}
\]
where $\chi(y_{\rho},\cdot)$ is a smooth cutoff supported in $U$
and equal to $1$ near $y_{\rho}$. See Definition \ref{def:gaussian_packet_gh}. 
\end{defn}

\end{cBoxA}

The imaginary part $S_{\rho}$ determines the localization of $\psi_{\rho}$
in position. The packet is concentrated in the ellipsoid 
\[
\left\{ y:(y-y_{\rho})\cdot S_{\rho}(y-y_{\rho})\leq1\right\} ,
\]
which is the projection onto position space of the unit ellipsoid
of $g_{h}$ at $\rho$.

The real part $\Gamma_{\rho}$ determines the quadratic phase of the
packet. The differential of its real phase is 
\[
\eta_{\rho}+\Gamma_{\rho}(y-y_{\rho}),
\]
whose graph is the affine real Lagrangian space $\rho+H_{\rho}$ in
the chosen coordinates. Thus the metric determines not only the localization
scales of the Gaussian packet but also its orientation in phase space.

\begin{cBoxB}{}

\begin{thm}
\textbf{(Gaussian approximation).} For the charts and centers of Theorem
\ref{thm:local_models}, there exist $C>0$ and $h_{0}>0$ such that,
for every $h\in(0,h_{0}]$ and every such center $\rho$, 
\[
\|\varphi_{\rho}-\psi_{\rho}\|_{\mathcal{H}}\leq C\varepsilon_{\rho}=C\sqrt{h}\,\langle h\rho\rangle^{-\kappa}.
\]
This follows from Corollary \ref{cor:packets_infinity} and Theorem
\ref{thm:resolution_identity}. 
\end{thm}

\end{cBoxB}

\begin{rem}
Gaussian wave packets and their relation to positive complex Lagrangian
subspaces are classical in microlocal analysis. In the present construction,
however, the wave packets $\varphi_{\rho}$ are defined globally by
a spectral projector, without any choice of local coordinates or local
oscillatory kernel.

The theorem shows that these intrinsically defined packets are asymptotically
Gaussian, both in the semiclassical regime $h\to0$, uniformly in
$\rho$, and in the high-frequency regime at fixed $h$ when $a>0$.

The error estimate retains the local geometric parameter $\varepsilon_{\rho}$
and therefore describes both regimes within the same framework. 
\end{rem}

\subsubsection{Quantization and symbolic calculus}

\begin{cBoxA}{}

\begin{defn}
\textbf{(Quantization).} Assume the hypotheses of Theorem \ref{thm:intro_H}
and use the induced scalar product on $\mathcal{H}$. For a bounded
symbol $a\in L^{\infty}(T^{*}M)$, we define its quantization by 
\[
\operatorname{Op}(a):=\mathcal{T}^{\dagger_{\mathcal{H}}}a\mathcal{T},
\]
where we identify the function $a$ with the operator of multiplication
by $a$ on $L^{2}(T^{*}M)$.

Equivalently, using the wave packets $\varphi_{\rho}$, 
\[
\operatorname{Op}(a)=\int_{T^{*}M}a(\rho)|\varphi_{\rho}\rangle\langle\varphi_{\rho}|\,d\nu(\rho),
\]
in the weak operator sense, that is, for $u,v\in\mathcal{H}$, 
\[
\langle v,\operatorname{Op}(a)u\rangle_{\mathcal{H}}=\int_{T^{*}M}a(\rho)\overline{\langle\varphi_{\rho},v\rangle_{\mathcal{H}}}\langle\varphi_{\rho},u\rangle_{\mathcal{H}}\,d\nu(\rho),
\]
where $d\nu=(2\pi)^{-n}d\mu$. 
\end{defn}

\end{cBoxA}

This quantization can be viewed either as the compression of a multiplication
operator to the first spectral band, or as a weighted superposition
of rank-one operators associated with the wave packets. The diagonal
$\langle\delta_{\rho}|P_{0}\delta_{\rho}\rangle$ gives the local
density of states entering the trace formula.

\begin{cBoxB}{}

\begin{prop}
\textbf{(Positivity, norm and trace).} The quantization is linear
and unital, 
\[
\operatorname{Op}(1)=\mathrm{Id}_{\mathcal{H}},\qquad\operatorname{Op}(a)^{\dagger_{\mathcal{H}}}=\operatorname{Op}(\bar{a}),
\]
and $a\geq0$ implies $\operatorname{Op}(a)\geq0$.

For a bounded symbol, 
\[
\|\operatorname{Op}(a)\|\leq\|a\|_{\infty}.
\]
If $a$ is also $C^{1}$ with bounded differential for $g^{*}_{h}$,
then 
\[
\|a\|_{\infty}-C\|da\|_{L^{\infty}(g^{*}_{h})}\leq\|\operatorname{Op}(a)\|\leq\|a\|_{\infty}.
\]

A bounded symbol that tends to zero at infinity in essential supremum
has compact quantization.

For $a\in L^{1}(T^{*}M,d\nu)$, the quantization extends by trace-norm
integration and 
\[
\operatorname{Tr}\operatorname{Op}(a)=\int_{T^{*}M}a(\rho)\langle\delta_{\rho}|P_{0}\delta_{\rho}\rangle\,d\nu(\rho).
\]
In particular, 
\[
\left|\operatorname{Tr}\operatorname{Op}(a)-\int_{T^{*}M}a\,d\nu\right|\leq C\int_{T^{*}M}|a(\rho)|\varepsilon^{2}_{\rho}\,d\nu(\rho).
\]
The constants are independent of the symbol $a$ and of $h$ for $h$
small enough. See Propositions \ref{prop:geom_basic_bounds} and \ref{prop:geom_norm_lower},
together with Theorem \ref{thm:projector_second}. 
\end{prop}

\end{cBoxB}

\begin{rem}
Positivity, norm bounds and trace identities are classical properties
of Berezin--Toeplitz quantization and localization operators \cite{Berezin1975,BoutetGuillemin1981,cordero_groechenig_2003_localization,kordyukov2021toeplitz_bounded}.

In the present construction, the trace density is determined by the
magnetic spectral projector. Its approximation by the constant density
$1$ is controlled by the local geometric parameter $\varepsilon^{2}_{\rho}$.
Consequently, the trace estimate is asymptotic both in the semiclassical
regime and at high frequency for fixed $h$ when $a>0$ in the definition
of the metric. 
\end{rem}

\begin{rem}
Proposition \ref{prop:geom_berezin_second} improves the norm lower
bound by averaging the symbol against a normalized wave packet and
estimating the error of its linear approximation.

Proposition \ref{prop:geom_exact_composition} gives the exact two-point
kernel formula for the product of two bounded quantizations. If one
symbol is in $L^{1}$ and the other in $L^{\infty}$, or if both are
in $L^{2}$, its trace is 
\[
\operatorname{Tr}\big(\operatorname{Op}(a)\operatorname{Op}(b)\big)=\int_{(T^{*}M)^{2}}a(\rho')b(\rho)|\langle\delta_{\rho'}|P_{0}\delta_{\rho}\rangle|^{2}\,d\nu(\rho')\,d\nu(\rho).
\]

Proposition \ref{prop:geom_separated} gives exponential smallness
of the product when the supports of bounded symbols are separated
by a large $g_{h}$ distance.

Proposition \ref{prop:geom_compact_distribution} also defines a trace-class
quantization for compactly supported distributions on $T^{*}M$. We
refer to \cite{cordero_groechenig_2003_localization,cordero_groechenig_2006_symbolic}
for related results on distributional symbols and localization operators
in the Euclidean setting. 
\end{rem}

\paragraph{Symbolic calculus.}

In the spectral representation given by $\mathcal{T}$, the quantization
$\operatorname{Op}(a)$ is represented by the compressed multiplication
operator $P_{0}aP_{0}$ on $\operatorname{Ran}P_{0}$. Thus the composition
defect is represented exactly by 
\[
P_{0}aP_{0}bP_{0}-P_{0}abP_{0}=-P_{0}a(1-P_{0})bP_{0}.
\]
This identity explains why the composition defect is small when the
symbols vary slowly at the scale of a Planck cell.

To describe the first correction, we introduce the Poisson bracket
\[
\{a,b\}:=\Omega^{-1}(da,db),
\]
where the inverse symplectic form is defined by 
\[
\Omega^{-1}(\alpha,\beta):=\alpha(\check{\Omega}^{-1}\beta),\qquad\check{\Omega}(V):=\Omega(V,\cdot).
\]
In canonical coordinates $(y,\eta)$, with $\Omega=\sum_{j}d\eta_{j}\wedge dy_{j}$,
this gives 
\[
\{a,b\}=\sum^{n}_{j=1}\left(\partial_{\eta_{j}}a\,\partial_{y_{j}}b-\partial_{y_{j}}a\,\partial_{\eta_{j}}b\right).
\]
In particular, $\{\eta_{j},y_{k}\}=\delta_{jk}$.

\begin{cBoxB}{}

\begin{thm}
\textbf{(First product correction and commutator).} Under the hypotheses
of Theorem \ref{thm:intro_H}, let $a,b$ be bounded $C^{1}$ symbols
satisfying the differential and quadratic Taylor bounds of Section
\ref{sec:geom_symbol_classes}.

More precisely, for each symbol $a$, we consider nonnegative functions
$m_{1,a}$ and $m_{2,a}$ such that 
\[
|da_{\rho}|_{g^{*}_{h}}\leq m_{1,a}(\rho),
\]
and, for $|V|_{g_{h}}\leq r_{0}$, 
\[
|a(\exp_{\rho}V)-a(\rho)-da_{\rho}(V)|\leq m_{2,a}(\rho)|V|^{2}_{g_{h}},
\]
where $\exp_{\rho}$ is the Riemannian exponential map of $g_{h}$
and $r_{0}>0$ is fixed.

Assume that the four weights are moderate with a sufficiently small
common exponent, as in Theorem \ref{thm:geom_first_product}. This
means that each weight $m$ satisfies 
\[
m(\rho')\leq Cm(\rho)e^{\beta d_{g_{h}}(\rho',\rho)}.
\]
Assume that $m_{1,a}m_{1,b}$ and $m_{2,a}m_{1,b}+m_{1,a}m_{2,b}$
are bounded.

Define 
\[
C_{a,b}:=-\frac{1}{2}\left(g^{-1}_{h}+i\Omega^{-1}\right)(da,db).
\]
For complex-valued symbols, both pairings are extended by complex
bilinearity.

For $h>0$ sufficiently small, 
\[
\begin{aligned}\operatorname{Op}(a)\operatorname{Op}(b) & =\operatorname{Op}(ab)+\operatorname{Op}(C_{a,b})+\mathcal{R}_{a,b},\\{}
[\operatorname{Op}(a),\operatorname{Op}(b)] & =\frac{1}{i}\operatorname{Op}(\{a,b\})+\mathcal{R}_{a,b}-\mathcal{R}_{b,a}.
\end{aligned}
\]
Setting 
\[
r_{a,b}:=\varepsilon_{\rho}m_{1,a}m_{1,b}+m_{2,a}m_{1,b}+m_{1,a}m_{2,b},
\]
one has 
\[
\|\mathcal{R}_{a,b}\|\leq C\|r_{a,b}\|_{\infty}.
\]
More precisely, the kernel of the remainder in the spectral representation,
extended by zero on the orthogonal complement of $\operatorname{Ran}P_{0}$,
is bounded by 
\[
Cr_{a,b}(\rho')e^{-c\,d_{g_{h}}(\rho',\rho)}.
\]
See Theorem \ref{thm:geom_first_product}. 
\end{thm}

\end{cBoxB}

The first correction 
\[
C_{a,b}=-\frac{1}{2}g^{-1}_{h}(da,db)+\frac{1}{2i}\{a,b\}
\]
involves the two geometric structures on $T^{*}M$: the metric $g_{h}$
and the symplectic form $\Omega$. The metric determines its symmetric
part, whereas the symplectic form determines its antisymmetric part,
hence the leading term of the commutator.
\begin{rem}
Product expansions of this type are classical in Berezin--Toeplitz
quantization \cite{BordemannMeinrenkenSchlichenmaier1994,MaMarinescu2008}.
In the noncompact setting, Kordyukov obtains a full semiclassical
expansion for smooth symbols with bounded derivatives of all orders
\cite[Theorem 3]{kordyukov2021toeplitz_bounded}.

Here, we only require estimates on the first derivative and the quadratic
Taylor remainder of the symbols. The estimate of $\mathcal{R}_{a,b}$
distinguishes the local variations of the symbols, measured by $m_{1,a},m_{2,a},m_{1,b},m_{2,b}$,
from those of the geometry, measured by $\varepsilon_{\rho}$. This
distinction is useful in order to study the high-frequency regime
at fixed $h$. 
\end{rem}

\begin{rem}
(An application to geometric symbol classes). In the next section,
we introduce geometric symbol classes $S^{0}(g_{h,\gamma})$, with
$0\leq\gamma\leq\kappa$. For symbols $a,b$ in these classes, one
can take 
\[
m_{1,a}(\rho),m_{1,b}(\rho)=C\sqrt{h}\langle h\rho\rangle^{-\gamma},
\]
\[
m_{2,a}(\rho),m_{2,b}(\rho)=Ch\langle h\rho\rangle^{-2\gamma}.
\]
Since $\varepsilon_{\rho}=\sqrt{h}\langle h\rho\rangle^{-\kappa}$,
the first product correction satisfies 
\[
|C_{a,b}(\rho)|\leq Ch\langle h\rho\rangle^{-2\gamma},
\]
and the remainder is controlled by the local weight 
\[
r_{a,b}(\rho)\leq Ch^{3/2}\langle h\rho\rangle^{-3\gamma}.
\]
In particular, in operator norm, 
\[
\|\mathrm{Op}(C_{a,b})\|\leq Ch,\qquad\|R_{a,b}\|\leq Ch^{3/2}.
\]
Moreover, for $\gamma>0$ and fixed $h$, both operators are compact.
See Corollary~\ref{cor:geom_class_calculus}.
\end{rem}

\subsubsection{Geometric symbol classes}

The metric $g_{h}$ describes the shape and size of the wave packets
in phase space. In order to develop a symbolic calculus, we introduce
a second metric describing the scales of variation of the symbols.
Following \cite[Appendix C, p. 418]{faure_tsujii_Ruelle_resonances_density_2016},
we choose a metric $g_{h,\gamma}$ conformal to $g_{h}$.

\begin{cBoxA}{}

\begin{defn}
\textbf{(Metric for symbol classes).} For $\gamma\geq0$, we set a
function $h_{\gamma}:T^{*}M\rightarrow\mathbb{R}^{+}$ and a metric
$g_{h,\gamma}$ conformal to $g_{h}$:
\[
h_{\gamma}(\rho):=\sqrt{h}\,\langle h\rho\rangle^{-\gamma},\qquad g_{h,\gamma}:=h^{2}_{\gamma}g_{h}.
\]
\end{defn}

\end{cBoxA}

At each point $\rho\in T^{*}M$, the unit ball of $g_{h,\gamma}$
is obtained by dilating the unit ball of $g_{h}$ by a factor $h_{\gamma}(\rho)^{-1}$.
Thus, when $h_{\gamma}(\rho)\ll1$, the scales of variation of the
symbols are large compared with the size of the wave packets.

Notice that the dilation relation $g_{h}=h^{-1}F^{*}_{h}g$ implies
\[
g_{h,\gamma}=F^{*}_{h}g_{1,\gamma}.
\]

The function $h_{\gamma}(\rho)$ measures the ratio between the size
of the wave packets and the scales of variation of the symbols. As
we will see below, its square 
\[
h^{2}_{\gamma}(\rho)=h\langle h\rho\rangle^{-2\gamma}
\]
is the local small parameter of the symbolic calculus.

\begin{cBoxA}{}

\begin{defn}
\textbf{(Geometric symbol classes).} Let $w:T^{*}M\to\mathbb{R}^{*}_{+}$
be a positive weight function. We denote by $\nabla^{g_{h,\gamma}}$
the Levi-Civita connection of the metric $g_{h,\gamma}$.

We define the class of symbols $S(w,g_{h,\gamma})$ as the set of
functions $c\in C^{\infty}(T^{*}M)$ such that 
\[
\forall j\in\mathbb{N}_{0},\quad\exists C_{j}>0,\quad\forall\rho\in T^{*}M,
\]
\[
|(\nabla^{g_{h,\gamma}})^{j}c|_{g_{h,\gamma}}(\rho)\leq C_{j}w(\rho).
\]

In particular, for $m\in\mathbb{R}$, we define the class of symbols
of order $m$ by 
\[
S^{m}(g_{h,\gamma}):=S(\langle h\rho\rangle^{m},g_{h,\gamma}).
\]
\end{defn}

\end{cBoxA}

For families of symbols depending on $h$, the constants $C_{j}$
are understood to be uniform in $h$.

This definition is intrinsic. The metric $g_{h,\gamma}$ determines
both the connection used to differentiate the symbols and the norms
used to estimate these derivatives.

For $0\leq\gamma\leq\kappa$, the geometric symbol classes can equivalently
be characterized by 
\[
|(\nabla^{g_{h}})^{j}c|_{g_{h}}(\rho)\leq C_{j}w(\rho)h_{\gamma}(\rho)^{j},\qquad j\in\mathbb{N}_{0}.
\]
Thus, each derivative measured at the scale of a Planck cell gives
a factor $h_{\gamma}(\rho)$. This explains the role of this function
as a local small parameter. See Proposition \ref{prop:geom_class_characterization}.

\begin{cBoxB}{}

\begin{prop}
\textbf{(Relation with Hörmander symbol classes).} Consider the isotropic
metric $g=g_{1}$ with $a=b$, and assume that $0\leq\gamma\leq1-b$.
Recall that $\frac{1}{2}\leq b<1$; the lower bound is the condition
$\widetilde{\rho}+\widetilde{\delta}\geq1$ under which $S^{m}_{\widetilde{\rho},\widetilde{\delta}}$
is invariant under changes of coordinates, as a class of functions
on $T^{*}M$; for the corresponding classes of operators, the calculus
of Hörmander requires moreover $\widetilde{\delta}<\widetilde{\rho}$,
that is $\gamma>0$ \cite[Section 18.1]{hormander_3}. Set 
\[
\widetilde{\delta}:=b-\gamma,\qquad\widetilde{\rho}:=b+\gamma.
\]
Then, with equivalence of seminorms, 
\[
S^{m}(g_{1,\gamma})=S^{m}_{\widetilde{\rho},\widetilde{\delta}}.
\]
Here the usual symbol class $S^{m}_{\widetilde{\rho},\widetilde{\delta}}$
is defined in local canonical coordinates by 
\[
|\partial^{\alpha}_{y}\partial^{\beta}_{\eta}c(y,\eta)|\leq C_{\alpha,\beta}\langle\eta\rangle^{m+\widetilde{\delta}|\alpha|-\widetilde{\rho}|\beta|}.
\]
See Proposition \ref{prop:geom_hormander_classes}.
\end{prop}

\end{cBoxB}

Indeed, in local canonical coordinates, 
\[
g_{1,\gamma}\asymp\langle\eta\rangle^{2\widetilde{\delta}}|dy|^{2}+\langle\eta\rangle^{-2\widetilde{\rho}}|d\eta|^{2}.
\]

The correspondence between the parameters is 
\[
b=\frac{\widetilde{\rho}+\widetilde{\delta}}{2},\qquad\gamma=\frac{\widetilde{\rho}-\widetilde{\delta}}{2}.
\]
In particular, the usual symbol class $S^{m}_{1,0}$ is obtained with
$b=\gamma=1/2$.
\begin{rem}
This relation between a symplectic metric describing the wave packets
and a conformal metric describing the symbols is discussed in \cite[Appendix C]{faure_tsujii_Ruelle_resonances_density_2016}.
See also \cite{hormander1979weyl,hormander_3,Lerner2010,NicolaRodino2010}
for the geometric approach to symbol classes in the Weyl--Hörmander
calculus.

The present definition uses the Levi-Civita connection to give an
intrinsic description of these classes. It also provides anisotropic
symbol classes when $a<b$, which are particularly relevant to dynamical
systems. 
\end{rem}

\paragraph{The two asymptotic regimes.}

For symbols in the class $S(1,g_{h,\gamma})$, with $0\leq\gamma\leq\kappa$,
the local small parameter of the symbolic calculus is 
\[
h^{2}_{\gamma}(\rho)=h\langle h\rho\rangle^{-2\gamma}.
\]

We observe two asymptotic regimes:
\begin{itemize}
\item \textbf{Semiclassical regime:} for $\gamma=0$, the small parameter
is $h$.
\item \textbf{High-frequency regime:} for fixed $h$ and $\gamma>0$, the
small parameter $h^{2}_{\gamma}(\rho)$ tends to zero as $|\rho|\to\infty$. 
\end{itemize}
In particular, for $\gamma=\kappa$, we have $h_{\gamma}(\rho)=\varepsilon_{\rho}$.
For the isotropic metric with $a=b=1/2$, the choice $\gamma=1/2$
corresponds to the usual symbol class $S^{0}_{1,0}$ after dilation,
and the small parameter is 
\[
h^{2}_{\gamma}(\rho)=\frac{h}{\langle h\rho\rangle}\underset{|\rho|\to\infty}{\sim}\frac{1}{|\rho|}.
\]
Thus we recover the usual gain of one order at high frequency. See
Corollary \ref{cor:geom_class_calculus}.

\subsubsection{Quantization of subsets of phase space.}

The construction also applies to discontinuous symbols, in particular
to characteristic functions of measurable subsets of phase space.

\begin{cBoxB}{}

\begin{prop}
\textbf{(Quantization of sets and boundary law).} For a measurable
set $A\subset T^{*}M$ of finite $\mu$-measure, set 
\[
Q_{A}:=\operatorname{Op}(\mathbf{1}_{A}).
\]
Then $Q_{A}$ is a positive contraction, and its defect from being
an orthogonal projector satisfies 
\[
\operatorname{Tr}(Q_{A}-Q^{2}_{A})=\int_{A\times A^{c}}|\langle\delta_{\rho'}|P_{0}\delta_{\rho}\rangle|^{2}\,d\nu(\rho')\,d\nu(\rho).
\]

Assume moreover that $\partial A$ is a $C^{2}$ boundary of finite
Riemannian area, and that its signed distance function $f$ is $C^{2}$
on a two-sided tube of radius $R\geq1$, with 
\[
|\operatorname{Hess}_{g_{h}}f|_{g_{h}}\leq R^{-1}.
\]
Then 
\[
\begin{aligned}\Big|\operatorname{Tr}(Q_{A}-Q^{2}_{A}) & -(2\pi)^{-n-1/2}\operatorname{Area}_{g_{h}}(\partial A)\Big|\\
 & \leq C\int_{\partial A}(R^{-1}+\varepsilon_{\rho})\,d\operatorname{Area}_{g_{h}}(\rho).
\end{aligned}
\]
See Propositions \ref{prop:geom_set_defect} and \ref{prop:geom_boundary_law}. 
\end{prop}

\end{cBoxB}

The trace defect measures the coupling by the spectral projector between
the two sides of the boundary of $A$. The leading term is proportional
to the Riemannian area of this boundary in phase space.

The number of eigenvalues of $Q_{A}$ away from $0$ and $1$ is controlled
by the trace defect. The latter also controls, together with the volume
error in the trace formula, the eigenvalue counting function. For
$0<\tau<1$, the number $N_{A}(\tau)$ of eigenvalues of $Q_{A}$
greater than $\tau$, counted with multiplicity, satisfies 
\[
\left|N_{A}(\tau)-\nu(A)\right|\leq\max\left(\tau^{-1},(1-\tau)^{-1}\right)\operatorname{Tr}(Q_{A}-Q^{2}_{A})+C\int_{A}\varepsilon^{2}_{\rho}\,d\nu(\rho),
\]
and, for $0<\tau\leq\frac{1}{2}$, at most $\operatorname{Tr}(Q_{A}-Q^{2}_{A})/(\tau(1-\tau))$
eigenvalues lie in $[\tau,1-\tau]$. The first term is the boundary
term, of order $\operatorname{Area}_{g_{h}}(\partial A)$ under the
assumptions of the boundary law. The second one is the volume error
of the trace formula. See Proposition \ref{prop:geom_set_defect}
and Corollary \ref{cor:geom_counting}.
\begin{rem}
Localization operators associated with subsets of phase space were
introduced by Daubechies \cite{daubechies_1988_localization}. For
Euclidean domains under dilation, Oldfield obtains a two-term trace
formula whose boundary coefficient depends on the window of the transform
\cite[Theorem 2.4]{oldfield_2015_antiwick}.

The Gaussian coefficient appearing in our formula is a particular
case of this Euclidean boundary coefficient. Our result extends this
particular boundary law to a magnetic spectral projector on a cotangent
bundle with variable geometry. The error is controlled explicitly
by the local variation of the geometry and the curvature of the boundary. 
\end{rem}

\subsection{Technical contributions}

For the family of metrics considered here, we give direct proofs of
the spectral and symbolic results, including several known results
on magnetic Laplacians, without relying on the existing semiclassical
spectral expansions.

We mention a few technical aspects of the proofs that may be of independent
interest.

The affine symplectic frames of Lemma~\ref{lem:normalized_frames}
preserve the fibers of the cotangent bundle and describe the geometry
on balls of increasing radius $O(\varepsilon^{-1}_{\rho})$.

The cancellation principle of Lemma~\ref{lem:tangent_models} combines
magnetic translations, Schur's lemma and parity to explain the absence
of first-order corrections in the widths of the spectral bands, the
diagonal of the spectral projectors, and the Gram kernel of the wave
packet transform.

The quadratic form approach to the Combes--Thomas method in Section~\ref{sec:resol_CT}
gives an explicit exponential decay rate from the spectral gap, without
requiring a symplectic structure or a semiclassical parameter.

Proposition~\ref{prop:resolvent_second} gives a local resolvent
expansion using a single cutoff and exponentially localized resolvents.
The resulting kernel estimates retain the local geometric parameter
$\varepsilon_{\rho}$.

The analysis of the Gram kernel uses estimates on all its moments
(Proposition \ref{prop:TT_star}), while the injectivity of the wave
packet transform is established independently by freezing the position
variable and using Fourier analysis (Proposition~\ref{prop:lower_bound}).

Finally, the boundary law of Proposition~\ref{prop:geom_boundary_law}
and the symbolic calculus of Theorem~\ref{thm:geom_first_product}
provide quantitative estimates that distinguish the local variations
of the geometry from those of the boundary or of the symbols.

\subsection{Discussion}

The motivation of this work is to develop microlocal analysis from
a geometric point of view. If the purpose of microlocal analysis is
to transform problems of analysis on a manifold into problems of geometry
on its cotangent bundle, it seems natural to ask whether the construction
of microlocal analysis itself can be formulated directly in terms
of this geometry. In particular, we would like the choice of the local
scales of resolution in phase space to be part of the geometric data,
rather than a consequence of a particular quantization procedure.

Our starting point is the combination of two geometric structures
on phase space: the canonical symplectic structure, which is related
to the uncertainty principle, and a compatible Riemannian metric,
which describes the shape of the Planck cells. The magnetic Laplacian
associated with these structures provides a natural spectral construction
of a space of functions on phase space satisfying the uncertainty
principle. The wave packet transform is then constructed from the
spectral projector onto the first Landau band and identifies functions
on the base manifold with this spectral subspace. The metric thus
determines both the wave packets and the quantization procedure. Remarkably,
the two geometric structures reappear explicitly in the first correction
of the symbolic calculus, through the tensor $g^{-1}_{h}+i\Omega^{-1}$.

An important aspect of our approach is the role of tangent models.
In suitable symplectic frames, the geometry becomes locally close
to a constant geometry, and the magnetic Laplacian is approximated
by a Euclidean Landau model. The exact identities and symmetries of
these models provide a common explanation for the cancellation of
first-order terms in three different problems: the widths of the spectral
bands, the diagonal of the spectral projectors, and the defect of
unitarity of the wave packet transform. These cancellations lead to
estimates of order $O(\varepsilon^{2}_{\rho})$, where $\varepsilon_{\rho}$
measures the local variation of the geometry at the scale of a Planck
cell. This parameter describes both the semiclassical limit and, for
suitable metrics, the high-frequency limit at fixed semiclassical
parameter. These two regimes are thus treated within the same geometric
framework.

This approach lies at the intersection of several developments of
microlocal analysis and geometric quantization. As in the Weyl--Hörmander
calculus, a metric on phase space determines the local scales of the
analysis. As in the theory of FBI transforms, functions on the base
manifold are represented by functions on phase space. Finally, the
spectral construction of the range of the transform is closely related
to the theory of Bergman projectors and Berezin--Toeplitz quantization.
The specificity of the present approach is to combine these ideas
in a single intrinsic construction on a cotangent bundle, with a geometry
that may vary considerably along the fibers. A more detailed comparison
with earlier works is given in Section \ref{sec:geom_related}.

Beyond providing an alternative construction, this geometric point
of view may also shed new light on traditional microlocal analysis,
by revealing the geometric meaning of some of its fundamental structures
and properties. A natural question is to establish more precisely
the relation between the symbolic calculus developed here and the
usual classes of pseudodifferential operators. 

The long-term motivation of the author comes from the study of dynamical
systems, and in particular of the spectral properties of Anosov flows
and their Ruelle resonances. In such problems, the geometry of phase
space is naturally determined by the dynamics and may be strongly
anisotropic. The possibility of constructing a microlocal analysis
directly from a metric adapted to the dynamics is therefore particularly
appealing. The present paper is intended to provide a geometric and
analytical foundation for these further developments.

\section{Comparison with earlier results}

\label{sec:geom_related}

This section compares the results and the methods of the paper with
earlier work, beyond the short remarks that follow the main results
of the introduction. We distinguish the known results that are proved
again here (Section \ref{subsec:related_known}), the improvements
of known estimates (Section \ref{subsec:related_improvements}), the
results which, to our knowledge, are new (Section \ref{subsec:related_new}),
and some features of the proofs (Section \ref{subsec:related_methods}).

\subsection{Known results proved again}\label{subsec:related_known}

\paragraph{Lower bound.}

The identity of Lemma \ref{lem:Bochner_Kodaira} is the Bochner--Kodaira
formula for functions. Donaldson extends the Kähler identities to
almost Kähler manifolds, for forms with values in a Hermitian bundle
with a connection \cite[Proposition 16 and formula (17)]{donaldson_90};
in degree zero, the terms involving the Nijenhuis tensor vanish, and
Lemma \ref{lem:Bochner_Kodaira} is a consequence of this identity.
In the Kähler case, the Bochner Laplacian of a positive line bundle
is twice the Kodaira Laplacian on functions, up to the constant curvature
term \cite{ma_book_2007}. For almost Kähler manifolds and general
metrics, the lower bound is stated with a bounded remainder: $\sigma(\Delta_{p}-p\tau)\subset[-C_{L},C_{L}]\cup[2p\mu_{0}-C_{L},+\infty)$
\cite{guillemin_1988_laplace,ma_marinescu_2002_spinc,ma_book_2007},
\cite[Theorem 1.1]{kordyukov_ma_marinescu2019bounded}. For a metric
compatible with $\Omega$, the function $\tau$ is the constant $n$
and $\Omega$ is coclosed, and the remainder in the lower bound vanishes:
the bound $\Delta_{g}\geq n$ is exact for every compatible metric,
without integrability of $J$ and without completeness. This is a
simple observation, which we record because it makes the first Landau
level an exact spectral threshold.

\paragraph{Spectral bands.}

The concentration of the spectrum of the Bochner Laplacian near the
Landau levels was studied by Guillemin and Uribe on compact manifolds
\cite{guillemin_1988_laplace}. In the compact almost Kähler case,
the band structure of all the Landau levels, with widths $O(N^{-\epsilon})$
for every $\epsilon<\frac{1}{2}$, is \cite[Theorem 10.2.2]{faure-tsujii_prequantum_maps_12}.
On symplectic manifolds of bounded geometry and for an integer parameter
$p=1/h$, Kordyukov, Ma and Marinescu prove the gap above the first
band and its width $O(1/p)$ \cite[Theorem 1.1]{kordyukov_ma_marinescu2019bounded},
and Kordyukov extends the band structure of all the Landau levels,
with widths $O(p^{-1/4})$ \cite[arXiv v1, Theorem 1.4]{kordyukov2022spectral_bounded};
he notes that the almost Kähler case of this theorem was proved in
\cite{faure-tsujii_prequantum_maps_12}. Theorems \ref{thm:band_structure}
and \ref{thm:band_widths} prove these results again for the metrics
$g_{a_{g},b_{g}}$, from the tangent models alone, without using them.

\paragraph{Localization of the spectral projectors.}

The exponential decay $|P_{p}(x,x')|_{C^{k}}\leq C_{k}p^{n+k/2}e^{-c\sqrt{p}\,d(x,x')}$
of the kernel of the first band projector is \cite[Theorem 1.2]{kordyukov_ma_marinescu2019bounded};
Kordyukov proves off-diagonal exponential estimates with derivatives
for the projectors on all the bands \cite[arXiv v1, Theorem 1.6]{kordyukov2022spectral_bounded},
and complete expansions near the diagonal \cite[arXiv v1, Theorem 1.7]{kordyukov2022spectral_bounded}.
The method goes back to Combes and Thomas \cite{combes_thomas_73}.
Section \ref{sec:resol_CT} proves the decay again, for every band
and every real $h$ small enough, with the differences of method described
in Section \ref{subsec:related_methods}.

\paragraph{Tangent models and first-order cancellations.}

The use of the Euclidean magnetic Laplacian as a tangent model for
the spectral analysis of the magnetic Laplacian on a symplectic manifold
was central to our previous work with Masato Tsujii \cite[Sections 11.2 and 11.3]{faure-tsujii_prequantum_maps_12}.
Such tangent models also play a central role in the subsequent development
of the symbolic calculus for Bochner Laplacians by Laurent Charles
\cite{charles2025resolvents}. Ma and Marinescu prove that the first-order
term of the rescaled operator is annihilated by the compression to
the Bergman projector of the model, and that the coefficients of their
expansions have a definite parity \cite[Theorems 1.16 and 1.18]{ma_marinescu_2008_generalized}.
Lemma \ref{lem:tangent_models} gives a single argument for the three
first-order cancellations used here: in the diagonal of the band projectors,
in the widths of the bands, and in the Gram kernel of the wave packet
transform. It combines the identities of the tangent models, valid
for all compatible metrics, the magnetic translations, Schur's lemma
for the Heisenberg group and a parity, and it applies to the variable
metric read in normalized frames, with the local parameter $\varepsilon_{\rho}$.
The relation with these results is conceptual: our proofs do not use
them, and we do not claim that the statements coincide. 

\paragraph{Essential spectrum.}

The use of limit operators to identify the essential spectrum is classical.
Helffer and Mohamed \cite[Theorem 1.5]{helffer_mohamed_1988} and
Last and Simon \cite[Theorem 8.2]{last_simon_2006} give such results
for magnetic operators in Euclidean space. Kordyukov studies the eigenvalues
in the gaps of the essential spectrum on manifolds of bounded geometry,
in a large-tensor-power regime \cite{kordyukov2025spectral_gaps}.

\paragraph{Toeplitz operators.}

Positivity, norm bounds, trace identities and the Berezin--Lieb inequalities
are classical for Toeplitz and localization operators \cite{BoutetGuillemin1981,cordero_groechenig_2003_localization}.
In the flat model, our quantization is the Gaussian anti-Wick quantization
\cite{Lerner2010}. Cordero and Gröchenig treat distributional symbols
and a symbolic calculus through modulation spaces in the Euclidean
setting \cite{cordero_groechenig_2003_localization,cordero_groechenig_2006_symbolic}.
On symplectic manifolds of bounded geometry, for symbols that are
smooth with bounded derivatives and an integer parameter $p$, Kordyukov
proves a complete asymptotic expansion $T_{f,p}T_{g,p}=\sum_{r}p^{-r}T_{C_{r}(f,g),p}$
of the product of Toeplitz operators \cite[Theorem 3]{kordyukov2021toeplitz_bounded}.

\paragraph{Localization of sets and counting.}

Daubechies introduced time-frequency localization operators associated
with subsets of phase space \cite{daubechies_1988_localization}.
The counting of their eigenvalues, with a plunge region controlled
by the boundary, goes back to Landau and Widom \cite{landau_75,landau_widom_80}.
For Daubechies operators with a Schwartz window on a domain $\Omega$
of finite perimeter, Abreu, Gröchenig and Romero prove $\left|\#\{k:\lambda_{k}>1-\delta\}-|\Omega|\right|\leq\max(\delta^{-1},(1-\delta)^{-1})\Vert g\Vert^{2}_{M^{*}}|\partial\Omega|$
\cite[Proposition 3.4]{abreu_groechenig_romero_16}, by the argument
of their Lemma 3.3, and the convergence of the accumulated spectrogram.
The estimates (\ref{eq:geom_eigenvalues}) and Corollary \ref{cor:geom_counting}
follow the same argument, with the trace defect $D(A)$. For Euclidean
dilated domains, Oldfield proves a two-term trace formula whose boundary
coefficient depends on the profile of the window \cite[Theorem 2.4]{oldfield_2015_antiwick};
the Gaussian coefficient of $\operatorname{Tr}Q_{A}(1-Q_{A})$ is
a special case. Ioos, Lu, Ma and Marinescu obtain a leading Szegő
law for compactly supported symbols in a noncompact holomorphic setting
under a Kodaira spectral gap \cite[Theorem 4.2]{ioos_lu_ma_marinescu_2026}.

\subsection{Improvements}\label{subsec:related_improvements}

For the metrics $g_{a_{g},b_{g}}$, the following estimates improve
the known ones. They are proved for this class of metrics, and not
for general compatible metrics of bounded geometry.
\begin{itemize}
\item The parameter $h$ is real, and every fixed band has width $O(h)$
(Theorem \ref{thm:band_widths}), instead of $O(p^{-1/4})$ for the
higher bands \cite{kordyukov2022spectral_bounded}.
\item The errors are indexed by the local parameter $\varepsilon_{\rho}=h^{1/2}\langle h\rho\rangle^{-\kappa}$
instead of a global $h^{1/2}$: the diagonal of the band projectors
is $\binom{n+k-1}{k}+O(\varepsilon^{2}_{\rho})$ (Theorem \ref{thm:projector_second}),
the local band widths are $O(\varepsilon^{2}_{\rho})$ (Theorem \ref{thm:band_widths}),
and the Gram defect of the transform is $O(\varepsilon^{2}_{\rho})$
(Proposition \ref{prop:TT_star}). For $a_{g}>0$ and fixed $h$,
these errors tend to zero at fiber infinity, which gives compactness
statements at fixed $h$.
\item The decay rate of Section \ref{sec:resol_CT} is explicit, $\gamma_{0}<\sqrt{n+3}-\sqrt{n+2}$
for the first band, and the abstract statement uses neither a symplectic
structure nor a semiclassical parameter.
\item The first-order product formula (Theorem \ref{thm:geom_first_product})
only uses a local quadratic Taylor bound on the symbols, with independent
weights, instead of smooth symbols with bounded derivatives; it does
not give the complete expansion of \cite[Theorem 3]{kordyukov2021toeplitz_bounded}.
\item The counting estimates of Corollary \ref{cor:geom_counting} hold
for a varying magnetic projector, with the perimeter and the local
parameter $\varepsilon_{\rho}$, and the Gaussian boundary coefficient
is transferred to this setting (Proposition \ref{prop:geom_boundary_law}).
\end{itemize}

\subsection{New results}\label{subsec:related_new}

To our knowledge, the following results are new.

\paragraph{Essential spectrum at fixed semiclassical parameter.}

For the metrics $g_{a_{g},b_{g}}$ with $a_{g}>0$ and every $0<h\leq1$,
$\sigma_{\mathrm{ess}}(\Delta_{g_{h}})=\{n+2k\}$ (Theorem \ref{thm:essential_spectrum}).
The limit operators are the tangent models along the fibers of $T^{*}M$,
read in growing symplectic frames. This applies in particular to the
isotropic metrics on the cotangent bundle of every closed manifold.

\paragraph{Range of the wave packet transform.}

Global FBI transforms and anisotropic wave packet transforms \cite{wunsh-zworski_01,bonthonneau2020fbi,faure_tsujii_Ruelle_resonances_density_2016}
provide other exact reconstruction formulas; the transform of Guedes
Bonthonneau and Jézéquel is constructed on compact real-analytic or
Gevrey manifolds. In the chart-based construction of Faure and Tsujii,
a vector-valued transform combines local transforms \cite[Definition 4.23]{faure_tsujii_Ruelle_resonances_density_2016},
with an exact resolution of the identity \cite[Proposition 4.24]{faure_tsujii_Ruelle_resonances_density_2016}.
For the scalar transform considered here, the target space is prescribed
independently as the range of one magnetic spectral projector. Identifying
the range with the entire first band, with the explicit fiberwise
normalization $f_{0}$, is the content of Theorem~\ref{thm:resolution_identity}.
Proposition \ref{prop:TT_star} shows moreover that the row integrals
of the kernel of the Gram defect of $\mathcal{T}$ are $O(\varepsilon^{2}_{\rho})$,
so that $\mathcal{T}$ is unitary up to $O(h)$, and up to a compact
operator at fixed $h$ when $a_{g}>0$. The construction includes
$a_{g}=0$, where the longitudinal packet width is independent of
frequency at fixed $h$.

\paragraph{Geometric symbol classes.}

The Weyl--Hörmander calculus uses a metric on phase space to define
the symbol classes, the quantization being the Weyl quantization in
coordinates \cite{beals_fefferman_74,hormander1979weyl,bony_lerner_89,Lerner2010}.
Intrinsic calculi on manifolds use a connection on the base to define
a full symbol \cite{Widom1980,Safarov1997,pflaum_98,mckeag_safarov_11}.
Here, the metric $g_{h}$ on $T^{*}M$ defines the quantization itself,
and the classes $S(w,g_{h,\gamma})$ are defined by the Levi-Civita
connection of the conformal metric $g_{h,\gamma}$ (Section \ref{subsec:geom_classes}).
They coincide with the Hörmander classes $S^{m}_{b+\gamma,b-\gamma}$
in the isotropic case (Proposition \ref{prop:geom_hormander_classes});
they continue our construction with Masato Tsujii \cite{faure_tsujii_Ruelle_resonances_density_2016},
where a metric on $T^{*}M$ adapted to the dynamics defines the wave
packet transform, and where the relation between such metrics and
the Hörmander symbol classes is discussed \cite[Appendix C]{faure_tsujii_Ruelle_resonances_density_2016}.

\paragraph{Measurable sets for a magnetic projector.}

The principle of the quantization of subsets of phase space by localization
operators is classical (Section \ref{subsec:related_known}). Our
contribution is its treatment for a magnetic spectral projector on
a variable geometry: the operators $Q_{A}$ are defined for every
measurable set $A$, and the trace defect $D(A)$ satisfies local
quantitative estimates, the perimeter bound (Proposition \ref{prop:geom_perimeter})
and the boundary law (Proposition \ref{prop:geom_boundary_law}),
with errors in terms of the local parameter $\varepsilon_{\rho}$.

\subsection{Features of the proofs}\label{subsec:related_methods}
\begin{itemize}
\item \textbf{One principle for the first-order cancellations.} The identities
of the tangent models, the magnetic translations, Schur's lemma for
the Heisenberg group and a parity give, in one argument, the cancellations
in the diagonal of the projectors, in the band widths and in the Gram
kernel (Lemma \ref{lem:tangent_models}).
\item \textbf{Combes--Thomas by quadratic forms.} The decay of the projectors
follows from the gap by a conjugation of the quadratic form, without
completeness (Section \ref{sec:resol_CT}).
\item \textbf{Resolvent to second order with a single cutoff.} The comparison
with the tangent model uses one cutoff at the scale $r_{\rho}$ and
exponentially localized resolvents (Proposition \ref{prop:resolvent_second});
the frozen kernels are explicit (\ref{eq:frozen_kernel_explicit}).
\item \textbf{Cells of phase space.} The tails are controlled by a decomposition
into cells and Schur's test, which also covers $a_{g}=0$ (Lemma \ref{lem:cell_orthogonality}).
\item \textbf{Injectivity by freezing the position.} The lower bound of
the transform is proved independently of its surjectivity, by Fourier
analysis at frozen position (Proposition \ref{prop:lower_bound}).
\item \textbf{Exact lower bound.} The first Landau level is an exact threshold
for every compatible metric (Lemma \ref{lem:Bochner_Kodaira}).
\end{itemize}

\section[Compatible metrics and dilation]{Compatible metrics on $T^{*}M$ and dilation in the fibers}

In the body of the paper, we write $P^{(h)}_{k}$ and $\mathcal{T}_{h,f_{0}}$
for $P_{k}$ and $\mathcal{T}$ when the dependence on $h$ or on
the normalizing symbol matters.

\label{sec:resol_geometry}

This section fixes the geometric data. A metric on $T^{*}M$ compatible
with the symplectic form prescribes the shape of the Planck cells,
whose volume is prescribed by $\Omega$. The metrics $g_{a_{g},b_{g}}$
of Definition \ref{def:metric_ab} are built from a torsion-free connection
on $M$ and from two powers of the frequency, across and along a vector
field $X$ in the anisotropic case. Their geometry is bounded, and
it becomes flat at fiber infinity when $a_{g}>0$ (Proposition \ref{prop:metric_g_bounded_geometry}).
The dilation in the fibers introduces the semiclassical parameter
$h$: the metric $g_{h}=h^{-1}F^{\circ}_{h}g$ is uniformly almost
Euclidean as $h\to0$ (Lemma \ref{lem:dilated_metric}).

\subsection{Compatible metrics}\label{subsec:resol_compatible}

Let $Y=T^{*}M$ and let $\pi:Y\to M$ be the bundle projection. In
canonical coordinates $(y,\eta)$, the Liouville one-form is $\mathcal{A}=\sum_{j}\eta_{j}dy_{j}$
and the symplectic form is 
\begin{equation}
\Omega=d\mathcal{A}=\sum_{j}d\eta_{j}\wedge dy_{j}.\label{eq:def_Omega}
\end{equation}
For a metric $g$ on $Y$, define $J$ by $g(Ju,v)=\Omega(u,v)$.
The metric is \emph{compatible} if $J^{2}=-\mathrm{Id}$. Then $J$
is a $g$-orthogonal map, and a $g$-orthonormal basis made of pairs
$e_{j},-Je_{j}$ is symplectic for the convention in \eqref{eq:def_Omega}.
In this basis the Riemannian density of $g$ is the Liouville density
$\mu=|\Omega^{n}|/n!$.

\begin{cBoxA}{}
\begin{defn}
\label{def:bounded_geometry}Let $g$ be a metric on $Y$ compatible
with $\Omega$. We say that $(Y,g)$ has \textbf{bounded geometry}
if $g$ is complete, its injectivity radius is bounded from below
by a positive constant, and for every $k\in\mathbb{N}_{0}$ there
is $C_{k}$ such that $\left\Vert (\nabla^{g})^{k}\mathrm{Rm}_{g}\right\Vert _{g}\leq C_{k}$
and $\left\Vert (\nabla^{g})^{k}\Omega\right\Vert _{g}\leq C_{k}$
on $Y$. 
\end{defn}

\end{cBoxA}

This is the usual notion of bounded geometry for $(Y,g)$ \cite{kordyukov_91_Lp_bounded_geometry},
together with bounds on $\Omega$, as in \cite[Section 1]{kordyukov_ma_marinescu2019bounded}.

\subsection{The compatible metrics $g_{a_{g},b_{g}}$}\label{subsec:resol_metric_ab}

From now on, the exponents $a$ and $b$ of the introduction are denoted
$a_{g}$ and $b_{g}$, to distinguish them from the symbols $a,b$
of Sections \ref{sec:geometric_quantization}--\ref{sec:geom_first_correction}.

Let $G$ be a Riemannian metric on $M$, $V_{\rho}:=\ker d_{\rho}\pi$
the vertical space, canonically identified with $T^{*}_{\pi(\rho)}M$,
and 
\begin{equation}
F_{s}(\rho):=s\rho,\qquad s>0,\label{eq:def_F_s}
\end{equation}
the dilations in the fibers. The metrics are built from a torsion-free
connection $\nabla$ on $TM$, for instance the Levi-Civita connection
of $G$. Let $H\subset TY$ be the horizontal distribution of the
dual connection on $T^{*}M$: $H_{\rho}$ is the set of the velocities
$\dot{\rho}(0)$ of the curves $\rho(t)$ in $Y$, with $\rho(0)=\rho$,
which are parallel along their projection $\pi(\rho(t))$.

\begin{cBoxB}{}
\begin{lem}
\label{lem:adapted_horizontal}\textbf{(Horizontal distribution of
a torsion-free connection)} (1) For every $\rho\in Y$ and $s>0$:
(i) $T_{\rho}Y=H_{\rho}\oplus V_{\rho}$; (ii) $dF_{s}(H_{\rho})=H_{F_{s}(\rho)}$;
(iii) $H_{\rho}$ is Lagrangian for $\Omega_{\rho}$. In the canonical
coordinates $(y,\eta)$ of a chart, 
\begin{equation}
H_{\rho}=\left\{ (\delta y,\Gamma_{\rho}\delta y):\ \delta y\in\mathbb{R}^{n}\right\} ,\qquad(\Gamma_{\rho})_{jk}=\sum_{l}\eta_{l}\Gamma^{l}_{jk}(y),\label{eq:H_chart}
\end{equation}
where $\Gamma^{l}_{jk}=\Gamma^{l}_{kj}$ are the Christoffel symbols
of $\nabla$. Conversely, every smooth distribution on $Y$ which
satisfies (i)--(iii) is the horizontal distribution of a unique torsion-free
connection.

(2) Let $X$ be a vector field on $M$ and $\boldsymbol{\omega}(\rho):=\rho(X_{\pi(\rho)})$.
Then $H\subset\ker d\boldsymbol{\omega}$ if and only if $\nabla X=0$.
In flow box coordinates $(x,z)\in\mathbb{R}^{n-1}\times\mathbb{R}$,
such that $X=\partial_{z}$, with $\eta=(\xi,\omega)$, this means
that 
\begin{equation}
H_{\rho}=\left\{ (\delta x,\delta z,\Gamma_{\rho}\delta x,0):\ \delta x\in\mathbb{R}^{n-1},\ \delta z\in\mathbb{R}\right\} ,\qquad\Gamma_{\rho}=\sum^{n}_{l=1}\eta_{l}\Gamma^{l}(x,z),\label{eq:H_flow_box}
\end{equation}
where the $\Gamma^{l}$ are smooth functions with values in the symmetric
$(n-1)\times(n-1)$ matrices. If $X$ does not vanish, torsion-free
connections with $\nabla X=0$ exist. 
\end{lem}

\end{cBoxB}

\begin{proof}
(1) In a chart, a curve $\rho(t)=(y(t),\eta(t))$ is parallel for
the dual connection if and only if $\dot{\eta}_{k}=\sum_{j,l}\Gamma^{l}_{jk}(y)\eta_{l}\dot{y}^{j}$.
This gives (\ref{eq:H_chart}), hence (i). Since $dF_{s}(\delta y,\delta\eta)=(\delta y,s\delta\eta)$
and $\Gamma_{\rho}$ is linear in $\eta$, (ii) holds. By (\ref{eq:def_Omega}),
the graph of a matrix is Lagrangian if and only if this matrix is
symmetric, and $\Gamma_{\rho}$ is symmetric for every $\eta$ if
and only if $\Gamma^{l}_{jk}=\Gamma^{l}_{kj}$, that is, if $\nabla$
is torsion-free: this gives (iii). Conversely, by (i), a smooth distribution
$H$ is the graph $\{(\delta y,S_{\rho}\delta y)\}$ of a matrix $S_{\rho}$
depending smoothly on $\rho$. Condition (ii) means $S_{F_{s}(\rho)}=sS_{\rho}$,
hence, by smoothness up to $\eta=0$, that $S_{\rho}=\sum_{l}\eta_{l}\Gamma^{l}(y)$
is linear in $\eta$, and (iii) means that it is symmetric. Since
$H$ does not depend on the chart, the coefficients $\Gamma^{l}_{jk}$
transform as Christoffel symbols: they define a torsion-free connection,
whose horizontal distribution is $H$.

(2) Along a parallel curve $\rho(t)$, $\frac{d}{dt}\boldsymbol{\omega}(\rho(t))=\rho(t)(\nabla_{\dot{y}}X)$.
Hence $d\boldsymbol{\omega}$ vanishes on $H$ if and only if $\nabla X=0$.
In flow box coordinates, $\boldsymbol{\omega}=\omega$, so that this
condition means that the last component of $\Gamma_{\rho}\delta y$
vanishes, i.e., by symmetry, that $\Gamma_{\rho}$ is block diagonal,
with blocks of sizes $n-1$ and $1$, the second one being $0$: this
is (\ref{eq:H_flow_box}). In a flow box, the flat connection of the
coordinates is torsion-free and satisfies $\nabla X=0$. These two
properties are preserved by the combinations $\sum_{j}\chi_{j}\nabla^{(j)}$
of connections whose coefficients $\chi_{j}\geq0$ only depend on
the base point and satisfy $\sum_{j}\chi_{j}=1$. A finite cover of
$M$ by flow boxes and a subordinate partition of unity give a torsion-free
connection on $M$ with $\nabla X=0$. 
\end{proof}

By (i), $d_{\rho}\pi$ identifies $H_{\rho}$ with $T_{\pi(\rho)}M$.
For $U\in T_{\rho}Y$, we write $u:=d_{\rho}\pi(U)\in T_{\pi(\rho)}M$,
and $k\in T^{*}_{\pi(\rho)}M$ for the vertical component of $U$,
i.e. $U-k\in H_{\rho}$.

\begin{cBoxA}{}
\begin{defn}
\label{def:metric_ab}\textbf{(The metrics $g_{a_{g},b_{g}}$)} Let
$\frac{1}{2}\leq b_{g}<1$, $0\leq a_{g}\leq b_{g}$, and $R(\rho):=\langle\rho\rangle=(1+\left\Vert \rho\right\Vert ^{2}_{G^{*}})^{1/2}$.
Let $\nabla$ be a torsion-free connection on $TM$ and $H$ its horizontal
distribution.

\emph{Isotropic case, $a_{g}=b_{g}$.} No other datum is used, and
the metric $g=g_{b_{g},b_{g}}$ on $Y$ is defined, for $U\in T_{\rho}Y$,
by 
\begin{equation}
g_{\rho}(U,U):=R^{2b_{g}}\left\Vert u\right\Vert ^{2}_{G}+R^{-2b_{g}}\left\Vert k\right\Vert ^{2}_{G^{*}}.\label{eq:def_metric_bb}
\end{equation}

\emph{Anisotropic case, $a_{g}<b_{g}$.} We are given a vector field
$X$ on $M$ of unit length for $G$, with $\nabla X=0$. With $\alpha:=G(X,\cdot)$,
$E^{\perp}:=\ker\alpha$ and $E^{\parallel}:=\mathbb{R}X$, we write
$u=u_{\perp}+u_{\parallel}$ in the $G$-orthogonal decomposition
$TM=E^{\perp}\oplus E^{\parallel}$, with $u_{\parallel}=\alpha(u)X$,
and $k=k_{\perp}+k_{\parallel}$ in the dual decomposition $T^{*}M=(E^{\parallel})^{0}\oplus(E^{\perp})^{0}$,
with $k_{\parallel}=k(X)\alpha$. The metric $g=g_{a_{g},b_{g}}$
is defined by 
\begin{equation}
g_{\rho}(U,U):=R^{2b_{g}}\left\Vert u_{\perp}\right\Vert ^{2}_{G}+R^{2a_{g}}\left\Vert u_{\parallel}\right\Vert ^{2}_{G}+R^{-2b_{g}}\left\Vert k_{\perp}\right\Vert ^{2}_{G^{*}}+R^{-2a_{g}}\left\Vert k_{\parallel}\right\Vert ^{2}_{G^{*}}.\label{eq:def_metric_ab}
\end{equation}
\end{defn}

\end{cBoxA}

\begin{rem}
\label{rem:isotropic_anisotropic}\textbf{(The two cases)} For $a_{g}=b_{g}$,
(\ref{eq:def_metric_ab}) reduces to (\ref{eq:def_metric_bb}) for
every unit vector field $X$: the vector field only serves to define
two different scales. In the isotropic case, $M$ is an arbitrary
closed manifold, with an arbitrary torsion-free connection. By the
Poincaré--Hopf theorem, a closed connected manifold carries a nonvanishing
vector field if and only if its Euler characteristic vanishes. The
anisotropic case is therefore excluded, for instance, on the sphere
$S^{2}$ and on the surfaces of genus different from $1$, which the
isotropic case covers. In the anisotropic case, $\nabla X=0$ means
that the frequency $\boldsymbol{\omega}=\rho(X)$ is constant along
$H$ (Lemma \ref{lem:adapted_horizontal}(2)). Without this condition,
the shear of $H$ in the direction of $\omega$ would produce coefficients
of order $R^{1-a_{g}-b_{g}}$ and $R^{1-2a_{g}}$ in the normalized
coordinates of the proof of Proposition \ref{prop:metric_g_bounded_geometry};
the first one is unbounded if $a_{g}+b_{g}<1$, and the second one
if $a_{g}<\frac{1}{2}$. The condition $\nabla X=0$ is a simple sufficient
hypothesis which removes these terms. The vector field $X$ is used
nowhere else: the following sections only use the conclusions of Proposition
\ref{prop:metric_g_bounded_geometry} and of Lemma \ref{lem:normalized_frames}
(Remark \ref{rem:frame_hypotheses}). 
\end{rem}

\emph{Adapted charts.} In the anisotropic case, an adapted chart is
a flow box, with coordinates $y=(x,z)\in\mathbb{R}^{n-1}\times\mathbb{R}$
such that $X=\partial_{z}$ and canonical coordinates $(x,z,\xi,\omega)$;
we write $\alpha=dz+\beta\cdot dx$, and $H$ is given by (\ref{eq:H_flow_box}).
In the isotropic case, an adapted chart is an arbitrary chart, with
coordinates $y=x\in\mathbb{R}^{n}$ and canonical coordinates $(x,\xi)$;
we use the convention that the variables $z$ and $\omega$ are absent
and $\beta=0$, so that (\ref{eq:H_flow_box}) is (\ref{eq:H_chart}),
with a full symmetric $n\times n$ matrix $\Gamma_{\rho}$. With this
convention, the computations below and in Section \ref{subsec:resol_frames}
are written once for both cases.

\begin{cBoxB}{}
\begin{lem}
\label{lem:metric_ab_compatible}The metric $g_{a_{g},b_{g}}$ is
compatible with $\Omega$. 
\end{lem}

\end{cBoxB}

\begin{proof}
The map $U\mapsto(u,k)$ identifies $T_{\rho}Y$ with $T_{x}M\oplus T^{*}_{x}M$,
$x=\pi(\rho)$, and maps $H_{\rho}$ and $V_{\rho}$ onto $T_{x}M$
and $T^{*}_{x}M$. Since these spaces are Lagrangian (Lemma \ref{lem:adapted_horizontal}(1))
and $\Omega(k,U')=\langle k|d\pi(U')\rangle$ for $k\in V_{\rho}$,
$\Omega$ becomes the canonical form (\ref{eq:def_Omega}). Let $G_{H}(u):=R^{2b_{g}}\left\Vert u_{\perp}\right\Vert ^{2}_{G}+R^{2a_{g}}\left\Vert u_{\parallel}\right\Vert ^{2}_{G}$
on $T_{x}M$, that is, $G_{H}(u)=R^{2b_{g}}\left\Vert u\right\Vert ^{2}_{G}$
in the isotropic case. Its dual metric is $R^{-2b_{g}}\left\Vert k\right\Vert ^{2}_{G^{*}}$
in the isotropic case and, as $E^{\perp}\perp_{G}E^{\parallel}$,
$R^{-2b_{g}}\left\Vert k_{\perp}\right\Vert ^{2}_{G^{*}}+R^{-2a_{g}}\left\Vert k_{\parallel}\right\Vert ^{2}_{G^{*}}$
in the anisotropic case, so that $g_{\rho}=G_{H}\oplus G^{-1}_{H}$
in both cases. Then $J(u,k)=(G^{-1}_{H}k,-G_{H}u)$ and $J^{2}=-\mathrm{Id}$. 
\end{proof}

\begin{cBoxB}{}
\begin{prop}
\label{prop:metric_g_bounded_geometry}\textbf{(Geometry of} $g_{a_{g},b_{g}}$\textbf{)}
Let $g=g_{a_{g},b_{g}}$ and $\kappa:=\min(a_{g},1-b_{g})$; in the
isotropic case, $\kappa=1-b_{g}>0$. There are $c>0$ and, for $j\in\mathbb{N}_{0}$,
$C_{j}>0$ such that, for every $\rho\in Y$, with $R=\langle\rho\rangle$,
\begin{equation}
\begin{aligned}\left\Vert (\nabla^{g})^{j}\mathrm{Rm}_{g}\right\Vert _{g}(\rho) & \leq C_{j}R^{-(2+j)\kappa}, & \left\Vert (\nabla^{g})^{j+1}\Omega\right\Vert _{g}(\rho) & \leq C_{j}R^{-(j+1)\kappa},\\
\mathrm{inj}_{g}(\rho) & \geq cR^{\kappa},
\end{aligned}
\label{eq:geometry_ab}
\end{equation}
and $g$ is complete. In particular, $(Y,g)$ has bounded geometry,
and if $a_{g}>0$, for instance in the isotropic case, its geometry
becomes flat at infinity in the fibers. 
\end{prop}

\end{cBoxB}

\begin{proof}
The idea is to read $g$ in coordinates adapted to the Planck cell
of a point $\rho_{0}$, at the scale $R_{0}=\langle\rho_{0}\rangle$.
In these coordinates, $g$ is uniformly equivalent to the Euclidean
metric and its derivatives of order $k$ are $O(R^{-k\kappa}_{0})$,
by (\ref{eq:slow_variation_ab}) below; the bounds on the curvature
and on the injectivity radius, and the completeness, follow.

Let $(U_{j})$ be finitely many adapted charts and $K'_{j}\subset U_{j}$
compact sets whose interiors cover $M$. In the coordinates of $U_{j}$,
for $U=(\delta x,\delta z,\delta\xi,\delta\omega)$, we get $u_{\parallel}=(\delta z+\beta\cdot\delta x)X$,
$u_{\perp}=(\delta x,-\beta\cdot\delta x)$, $k_{\parallel}=\delta\omega\,\alpha$
and $k_{\perp}=(\delta\xi-\Gamma_{\rho}\delta x-\delta\omega\,\beta,0)$,
hence 
\[
g_{\rho}(U,U)\eq{\ref{eq:def_metric_ab}}R^{2b_{g}}Q(\delta x)+R^{2a_{g}}(\delta z+\beta\cdot\delta x)^{2}+R^{-2b_{g}}Q^{*}(\delta\xi-\Gamma_{\rho}\delta x-\delta\omega\,\beta)+R^{-2a_{g}}\delta\omega^{2},
\]
where $Q,Q^{*}$ are positive quadratic forms depending smoothly on
$y$. In the isotropic case, with our convention, $u=\delta x$, $k=\delta\xi-\Gamma_{\rho}\delta x$,
$Q$ is the quadratic form of $G$ and $Q^{*}$ that of $G^{*}$,
and only the first and third terms remain. Let $\rho_{0}\in T^{*}K'_{j}$,
$R_{0}:=\langle\rho_{0}\rangle$, and the normalized coordinates 
\[
\hat{\varrho}=(\hat{x},\hat{z},\hat{\xi},\hat{\omega}):=\left(R^{b_{g}}_{0}(x-x_{0}),\,R^{a_{g}}_{0}(z-z_{0}),\,R^{-b_{g}}_{0}(\xi-\xi_{0}),\,R^{-a_{g}}_{0}(\omega-\omega_{0})\right),
\]
i.e. $\delta x\sim R^{-b_{g}}_{0}$, $\delta z\sim R^{-a_{g}}_{0}$,
$\delta\xi\sim R^{b_{g}}_{0}$, $\delta\omega\sim R^{a_{g}}_{0}$.
This change of coordinates is symplectic, so $\Omega$ has constant
coefficients, and with $r:=R/R_{0}$, 
\[
g=r^{2b_{g}}Q(\delta\hat{x})+r^{2a_{g}}(\delta\hat{z}+R^{a_{g}-b_{g}}_{0}\beta\cdot\delta\hat{x})^{2}+r^{-2b_{g}}Q^{*}(\delta\hat{\xi}-R^{-2b_{g}}_{0}\Gamma_{\rho}\delta\hat{x}-R^{a_{g}-b_{g}}_{0}\delta\hat{\omega}\,\beta)+r^{-2a_{g}}\delta\hat{\omega}^{2}.
\]

On the set $|\hat{\varrho}|\leq cR^{\kappa}_{0}$, with $c$ small,
we have $|x-x_{0}|,|z-z_{0}|\leq c$ and $|\eta-\eta_{0}|\leq c(R^{b_{g}+\kappa}_{0}+R^{a_{g}+\kappa}_{0})\leq2cR_{0}$,
since $\kappa\leq1-b_{g}\leq1-a_{g}$. Hence $(x,z)$ stays in $U_{j}$
and $\frac{1}{2}\leq r\leq2$. The shear coefficient $R^{-2b_{g}}_{0}\Gamma_{\rho}=O(R^{1-2b_{g}}_{0})$
is bounded since $b_{g}\geq\frac{1}{2}$, and $R^{a_{g}-b_{g}}_{0}\beta$
is bounded since $a_{g}\leq b_{g}$. The matrix $\hat{G}$ of $g$
is thus obtained from a block diagonal matrix with entries in $[C^{-1},C]$
by a triangular change of variables with bounded coefficients, and
$C^{-1}\mathrm{Id}\leq\hat{G}\leq C\,\mathrm{Id}$. For the derivatives,
$\partial_{\hat{x}}=R^{-b_{g}}_{0}\partial_{x}$, $\partial_{\hat{z}}=R^{-a_{g}}_{0}\partial_{z}$,
$\partial_{\hat{\xi}}=R^{b_{g}}_{0}\partial_{\xi}$, $\partial_{\hat{\omega}}=R^{a_{g}}_{0}\partial_{\omega}$,
and $R$ is a symbol of order one: $|\partial^{\gamma}_{x,z}\partial^{\delta}_{\eta}R|\leq C_{\gamma,\delta}R^{1-|\delta|}$.
Each derivative of $r^{\pm2a_{g}},r^{\pm2b_{g}}$, $Q$, $Q^{*}$
and $R^{a_{g}-b_{g}}_{0}\beta$ therefore gives a factor at most $R^{-a_{g}}_{0}$
(base directions) or $R^{b_{g}-1}_{0}$ (fiber directions). The shear
coefficient is linear in $\eta$: a base derivative gives a factor
$R^{-a_{g}}_{0}$, a first fiber derivative gives $O(R^{b_{g}-2b_{g}}_{0})=O(R^{-b_{g}}_{0})$,
and the second fiber derivatives vanish. As $\max(R^{-a_{g}}_{0},R^{b_{g}-1}_{0},R^{-b_{g}}_{0})=R^{-\kappa}_{0}$,
we obtain 
\begin{equation}
\left|\partial^{k}\hat{G}(\hat{\varrho})\right|\leq C_{k}R^{-k\kappa}_{0},\qquad|\hat{\varrho}|\leq cR^{\kappa}_{0}.\label{eq:slow_variation_ab}
\end{equation}

The Christoffel symbols of $g$ in these coordinates satisfy $|\partial^{l}\hat{\Gamma}|\leq C_{l}R^{-(l+1)\kappa}_{0}$,
which gives the curvature bound. Since $\Omega$ has constant coefficients,
the components of $(\nabla^{g})^{j+1}\Omega$ are sums of products
of derivatives $\partial^{l_{1}}\hat{\Gamma},\dots,\partial^{l_{i}}\hat{\Gamma}$,
$i\geq1$, with $\sum(l_{\nu}+1)=j+1$, which gives the bound on $\Omega$.
In the coordinates $y:=R^{-\kappa}_{0}\hat{\varrho}$, $|y|\leq c$,
the metric $\tilde{g}:=R^{-2\kappa}_{0}g$ has coefficients bounded
in every $C^{m}$ norm and uniformly equivalent to the Euclidean metric,
by (\ref{eq:slow_variation_ab}); in particular, its Christoffel symbols
are bounded with all their derivatives. By the conservation of the
speed and this equivalence, the geodesics of $\tilde{g}$ starting
at $y=0$ with initial velocity $v$ have Euclidean speed at most
$C|v|$; for $|v|\leq2c_{1}$, with $c_{1}$ small, they stay in $\{|y|\leq c/2\}$
for $t\in[0,1]$. By the variational equation, the differential of
the exponential map $\exp_{0}$ of $\tilde{g}$ at $0$ then satisfies
$|d\exp_{0}(v)-\mathrm{Id}|\leq C|v|\leq\frac{1}{2}$ on $B(0,2c_{1})$,
decreasing $c_{1}$ if necessary. Hence $\exp_{0}-\mathrm{Id}$ is
$\frac{1}{2}$-Lipschitz on this ball, so that $\exp_{0}$ is injective
there; being also a local diffeomorphism, it is a diffeomorphism from
$B(0,2c_{1})$ onto its image. With the uniform equivalence of $\tilde{g}$
with the Euclidean metric, this gives $\mathrm{inj}_{g}(\rho_{0})\geq c'_{1}R^{\kappa}_{0}$.
Finally, let $K_{0}$ be the set $\{|y|\leq c/2\}$, which is compact.
By the same equivalence, a path starting at $\rho_{0}$ and leaving
$K_{0}$ has $g$-length at least $c_{2}R^{\kappa}_{0}\geq c_{2}$,
with $c_{2}>0$ independent of $\rho_{0}$. Hence the closed ball
$\bar{B}_{g}(\rho_{0},c_{2}/2)$ is a closed subset of $K_{0}$, hence
is compact. This holds for every $\rho_{0}\in Y$, with the same $c_{2}$,
since the sets $T^{*}K'_{j}$ cover $Y$; a Cauchy sequence for $d_{g}$
eventually lies in such a ball, hence converges, and $g$ is complete. 
\end{proof}

\subsection{Dilation in the fibers}\label{subsec:resol_dilation}

For $h>0$, the dilation $F_{h}$ of (\ref{eq:def_F_s}) satisfies,
since $\mathcal{A}$ is homogeneous of degree one in the fibers, 
\begin{equation}
F^{\circ}_{h}\mathcal{A}=h\mathcal{A},\qquad F^{\circ}_{h}\Omega=h\Omega,\qquad F^{\circ}_{h}\mu=h^{n}\mu.\label{eq:dilation_A}
\end{equation}

\begin{cBoxA}{}
\begin{defn}
\label{def:dilated_metric}For a metric $g$ on $Y$ compatible with
$\Omega$ and $0<h\leq1$, the \textbf{dilated metric} is $g_{h}:=h^{-1}F^{\circ}_{h}g$. 
\end{defn}

\end{cBoxA}

\begin{cBoxB}{}
\begin{lem}
\label{lem:dilated_metric}Let $g$ be a metric on $Y$ compatible
with $\Omega$ and $0<h\leq1$. The metric $g_{h}$ is compatible
with $\Omega$, with almost complex structure $J_{h}=(dF_{h})^{-1}J\,dF_{h}$,
and its Riemannian measure is $\mu$. For $\rho,\rho'\in Y$ and $k\in\mathbb{N}_{0}$,
\begin{equation}
\begin{aligned}\left\Vert (\nabla^{g_{h}})^{k}\mathrm{Rm}_{g_{h}}\right\Vert _{g_{h}}(\rho) & =h^{1+\frac{k}{2}}\left\Vert (\nabla^{g})^{k}\mathrm{Rm}_{g}\right\Vert _{g}(F_{h}\rho),\\
\left\Vert (\nabla^{g_{h}})^{k}\Omega\right\Vert _{g_{h}}(\rho) & =h^{\frac{k}{2}}\left\Vert (\nabla^{g})^{k}\Omega\right\Vert _{g}(F_{h}\rho),\\
\mathrm{inj}_{g_{h}}(\rho) & =h^{-\frac{1}{2}}\mathrm{inj}_{g}(F_{h}\rho),\\
d_{g_{h}}(\rho,\rho') & =h^{-\frac{1}{2}}d_{g}(F_{h}\rho,F_{h}\rho').
\end{aligned}
\label{eq:dilation_scaling}
\end{equation}
In particular, if $(Y,g)$ has bounded geometry, so has $(Y,g_{h})$,
with constants independent of $h\in(0,1]$, and $\left\Vert \mathrm{Rm}_{g_{h}}\right\Vert _{g_{h}}\leq C_{0}h$,
$\left\Vert \nabla^{g_{h}}\Omega\right\Vert _{g_{h}}\leq C_{1}h^{1/2}$.
The geometry of $(Y,g_{h})$ is thus uniformly almost Euclidean as
$h\to0$, also near the zero section. 
\end{lem}

\end{cBoxB}

\begin{proof}
By (\ref{eq:dilation_A}) and the compatibility of $g$, 
\[
\Omega(u,v)\eq{\ref{eq:dilation_A}}h^{-1}\Omega(dF_{h}u,dF_{h}v)=h^{-1}g(J\,dF_{h}u,dF_{h}v)=g_{h}(J_{h}u,v),
\]
so $g_{h}$ is compatible with $\Omega$, and its Riemannian measure
is $\mu$. The map $F_{h}$ is an isometry from $(Y,F^{\circ}_{h}g)$
onto $(Y,g)$. Multiplying a metric by the constant $h^{-1}$ does
not change its Levi-Civita connection, multiplies lengths by $h^{-1/2}$
and multiplies the norm of a tensor of type $(0,m)$ by $h^{m/2}$.
Since $\mathrm{Rm}_{g_{h}}=h^{-1}F^{\circ}_{h}\mathrm{Rm}_{g}$ as
tensors of type $(0,4)$ and $\Omega=h^{-1}F^{\circ}_{h}\Omega$,
this gives (\ref{eq:dilation_scaling}). The last assertions follow
from $h\leq1$. 
\end{proof}

\begin{figure}[htbp]
\centering{}\includegraphics{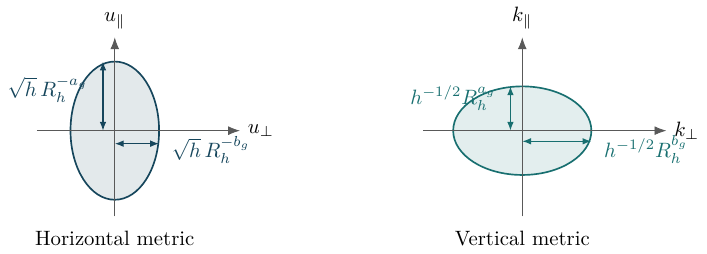} \caption{Schematic slices in one transverse direction and the direction of
$X$, drawn separately in the horizontal and vertical spaces when
$n\protect\geq2$ and $a_{g}<b_{g}$. The semiaxes refer to the unit
balls of the two metrics at the same $\rho$. Each pair of dual semiaxes
has product one.}
\label{fig:ellipsoids} 
\end{figure}

\begin{rem}
\label{rem:dilated_ab}Since $d\pi\circ dF_{h}=d\pi$, property (ii)
of Lemma \ref{lem:adapted_horizontal}(1) shows that $dF_{h}$ maps
$H_{\rho}$ onto $H_{h\rho}$ and multiplies vertical components by
$h$. Hence $(g_{a_{g},b_{g}})_{h}$ is given by (\ref{eq:def_metric_bb})
or (\ref{eq:def_metric_ab}) with the weights $R^{2b_{g}},R^{2a_{g}}$
replaced by $h^{-1}\langle h\rho\rangle^{2b_{g}},h^{-1}\langle h\rho\rangle^{2a_{g}}$,
and $R^{-2b_{g}},R^{-2a_{g}}$ by their inverses. For $b_{g}=\frac{1}{2}$,
$h^{-1}\langle h\rho\rangle=(h^{-2}+\left\Vert \rho\right\Vert ^{2}_{G^{*}})^{1/2}$
is the semiclassical bracket: the frequencies are measured from the
scale $h^{-1}$. Figure~\ref{fig:ellipsoids} shows the horizontal
and vertical unit ellipsoids at the corresponding scales. 
\end{rem}

\section{The magnetic Laplacian and the tangent Euclidean model}\label{sec:resol_magnetic}

The magnetic Laplacian of a compatible metric is the Bochner Laplacian
of the connection $D=d-i\mathcal{A}$, whose curvature is given by
the symplectic form. When the metric and the symplectic form are frozen
at a point, it becomes the magnetic Laplacian of a constant magnetic
field on a Euclidean space. Its spectrum is explicit: the Landau levels
$n+2k$, with infinite multiplicities, and its first eigenspace is
the range of the Bargmann transform (Proposition \ref{prop:tangent_model}).
The whole construction compares $\Delta_{g_{h}}$ with these tangent
models.

\begin{cBoxA}{}
\begin{defn}
\label{def:magnetic_Laplacian}Let $g$ be a metric on $Y$ compatible
with $\Omega$. Let 
\[
D:=d-i\mathcal{A}\;:C^{\infty}_{c}(Y)\to C^{\infty}_{c}(Y;T^{*}Y),
\]
a unitary connection on the trivial line bundle $Y\times\mathbb{C}$,
with curvature $-i\Omega$. The \textbf{magnetic Laplacian} $\Delta_{g}$
is the Friedrichs extension of $D^{\dagger}D$, the adjoint being
taken in $L^{2}(Y,\mu)$ with the metric $g$ on one-forms. 
\end{defn}

\end{cBoxA}

\begin{cBoxB}{}
\begin{lem}
\textbf{(Lower bound)} \label{lem:Bochner_Kodaira} Let $g$ be a
metric on $Y$ compatible with $\Omega$, with almost complex structure
$J$. For $u\in C^{\infty}_{c}(Y)$, let $D''u:=\frac{1}{2}\big(Du+i\,(Du)\circ J\big)$;
thus $D''u=0$ exactly when $Du$ vanishes on $\ker(J+i)\subset TY\otimes\mathbb{C}$.
Then
\begin{equation}
\left\Vert Du\right\Vert ^{2}=2\left\Vert D''u\right\Vert ^{2}+n\left\Vert u\right\Vert ^{2},\label{eq:Bochner_Kodaira}
\end{equation}
the norms being those of $L^{2}(Y,\mu)$ and of $g$. Consequently
$\Delta_{g}\geq n$, that is, $\sigma(\Delta_{g})\subset[n,+\infty)$.
Neither the integrability of $J$ nor the completeness of $g$ is
assumed.
\end{lem}

\end{cBoxB}

\begin{proof}
The operator $D''$ is the part of $D$ in one of the two eigenspaces
of $J$ acting on one-forms. The difference of the squared norms of
the two parts is the pairing of $Du\otimes\overline{Du}$ with $\Omega$;
an integration by parts turns it into the curvature of $D$, which
is $-i\Omega$, and this gives the constant $n$. The only property
of $\Omega$ used besides compatibility is $d\Omega=0$, through $d^{\dagger}\Omega=0$.

\emph{Pointwise algebra.} For a complex covector $\xi$ at $\rho$,
let $J^{T}\xi:=\xi\circ J$ and $\langle\xi,\xi'\rangle:=g^{-1}(\overline{\xi},\xi')$.
Since $J$ is $g$-orthogonal and $J^{2}=-\mathrm{Id}$, $J^{T}$
is antisymmetric for this hermitian product and $(J^{T})^{2}=-\mathrm{Id}$,
so $\Pi_{\pm}:=\frac{1}{2}(\mathrm{Id}\mp iJ^{T})$ are complementary
orthogonal projectors, and $\Pi_{-}Du=D''u$. In indices, with $\Omega_{cd}=g_{ed}J^{e}{}_{c}$
and $\Omega^{ab}:=g^{ac}g^{bd}\Omega_{cd}$, we have $\langle\xi,J^{T}\xi\rangle=\Omega^{ab}\overline{\xi_{a}}\xi_{b}$.
Hence
\[
\begin{aligned}\left|Du\right|^{2} & \eq{\Pi_{+}+\Pi_{-}=\mathrm{Id}}\left|\Pi_{+}Du\right|^{2}+\left|\Pi_{-}Du\right|^{2}\\
 & \eq{\Pi_{-}Du=D''u}2\left|D''u\right|^{2}+\langle Du,-iJ^{T}Du\rangle\eq{\langle\xi,J^{T}\xi\rangle=\Omega^{ab}\overline{\xi_{a}}\xi_{b}}2\left|D''u\right|^{2}-i\,\Omega^{ab}\overline{D_{a}u}\,D_{b}u.
\end{aligned}
\]

\emph{The form $\Omega$ is coclosed.} Orient $Y$ by $\Omega^{n}/n!$,
which is the Riemannian volume form of $g$. In a $g$-orthonormal
basis $e_{j},Je_{j}$, $\Omega=\sum_{j}\sigma_{j}$ with $\sigma_{j}$
the area form of the $j$-th plane, oriented by $(e_{j},Je_{j})$,
and $\star\sigma_{j}=\prod_{k\neq j}\sigma_{k}$. Hence $\star\Omega=\Omega^{n-1}/(n-1)!$,
a pointwise identity that only uses compatibility. Therefore $d\star\Omega=\Omega^{n-2}\wedge d\Omega/(n-2)!=0$
(and $\star\Omega=1$ if $n=1$), so $d^{\dagger}\Omega=\pm\star d\star\Omega=0$.
With the Levi-Civita connection $\nabla$ of $g$, this reads $\nabla_{a}\Omega^{ab}=0$.

\emph{Integration by parts.} The vector field $V^{a}:=\overline{u}\,\Omega^{ab}D_{b}u$
has compact support, so $\int_{Y}\nabla_{a}V^{a}\,d\mu=0$; no completeness
is needed. Since $d(\overline{u}\,w)=\overline{Du}\,w+\overline{u}\,Dw$
for the section $w=\Omega^{ab}D_{b}u$,
\[
\nabla_{a}V^{a}=\Omega^{ab}\,\overline{D_{a}u}\,D_{b}u+\overline{u}\,(\nabla_{a}\Omega^{ab})D_{b}u+\overline{u}\,\Omega^{ab}\nabla_{a}D_{b}u.
\]
The second term vanishes. Since $\Omega^{ab}$ is antisymmetric, $\nabla$
is torsion free and the curvature of $D$ is $-i\Omega$,
\[
\begin{aligned}\Omega^{ab}\nabla_{a}D_{b}u & \eq{\Omega^{ab}=-\Omega^{ba}}\frac{1}{2}\Omega^{ab}(\nabla_{a}D_{b}-\nabla_{b}D_{a})u\\
 & \eq{(\nabla_{a}D_{b}-\nabla_{b}D_{a})u=-i\Omega_{ab}u}-\frac{i}{2}\Omega^{ab}\Omega_{ab}\,u\eq{\Omega^{ab}\Omega_{ab}=\mathrm{tr}(J^{*}J)=2n}-in\,u.
\end{aligned}
\]
Hence $\int_{Y}\Omega^{ab}\overline{D_{a}u}\,D_{b}u\,d\mu=in\left\Vert u\right\Vert ^{2}$,
and the integral of the pointwise identity gives \eqref{eq:Bochner_Kodaira}.

\emph{Lower bound.} The form domain of the Friedrichs extension is
the closure of $C^{\infty}_{c}(Y)$ for the norm $(\left\Vert Du\right\Vert ^{2}+\left\Vert u\right\Vert ^{2})^{1/2}$,
and $\left\Vert Du\right\Vert ^{2}\geq n\left\Vert u\right\Vert ^{2}$
on $C^{\infty}_{c}(Y)$ by \eqref{eq:Bochner_Kodaira}. This inequality
passes to the closure, so $\langle u,\Delta_{g}u\rangle\geq n\left\Vert u\right\Vert ^{2}$
on the domain of $\Delta_{g}$.
\end{proof}

\begin{rem}
Equality in \eqref{eq:Bochner_Kodaira} holds exactly when $D''u=0$.
For the tangent models of Section \ref{sec:resol_magnetic}, the ground
states of Proposition \ref{prop:tangent_model} are the solutions
of $D''u=0$, so the bound $n$ is attained. For a general compatible
metric, $J$ need not be integrable and the system $D''u=0$ is overdetermined;
the first band is then described by the tangent models, up to the
errors of Section \ref{sec:resol_second_order}. The identity is the
Bochner--Kodaira formula for functions \cite{ma_book_2007}, and
its almost Kähler version is \cite[Proposition 16 and formula (17)]{donaldson_90}.
In the almost Kähler case, the lower bound is usually stated with
a bounded remainder \cite{guillemin_1988_laplace,ma_marinescu_2002_spinc},
\cite[Theorem 1.1]{kordyukov_ma_marinescu2019bounded} (Section \ref{subsec:related_known}).
For a compatible metric, the curvature term is the constant $n$ and
the remainder in the lower bound vanishes, for every $g_{h}$, $h>0$.
\end{rem}

\begin{cBoxB}{}
\begin{prop}
\label{prop:dilation_unitary}Let $g$ be a metric on $Y$ compatible
with $\Omega$. For $p>0$, let $D_{p}:=d-ip\mathcal{A}$ and let
$\Delta_{g,p}$ be the Friedrichs extension of $D^{\dagger}_{p}D_{p}$,
so that $\Delta_{g,1}=\Delta_{g}$. For $0<h\leq1$, the operator
$U_{h}:=h^{n/2}F^{\circ}_{h}$ is unitary on $L^{2}(Y,\mu)$ and 
\begin{equation}
U^{-1}_{h}\Delta_{g_{h}}U_{h}=h\,\Delta_{g,1/h}.\label{eq:dilation_unitary}
\end{equation}
The operators $\Delta_{g,p}$ only serve to compare with the literature,
where $p\to\infty$ is an integer (Remark \ref{rem:band_structure_literature}). 
\end{prop}

\end{cBoxB}

\begin{proof}
Since $F^{\circ}_{h}\mu=h^{n}\mu$, $U_{h}$ is unitary. For $u\in C^{\infty}_{c}(Y)$,
\[
D(F^{\circ}_{h}u)=F^{\circ}_{h}(du)-i\mathcal{A}\,F^{\circ}_{h}u\eq{\ref{eq:dilation_A}}F^{\circ}_{h}\left(du-ih^{-1}\mathcal{A}u\right)=F^{\circ}_{h}(D_{1/h}u).
\]
The metric induced by $g_{h}$ on one-forms is $h$ times the one
induced by $F^{\circ}_{h}g$, so $\left\Vert F^{\circ}_{h}\alpha\right\Vert ^{2}_{g_{h}}=h\left\Vert \alpha\right\Vert ^{2}_{g}\circ F_{h}$
for a one-form $\alpha$. With $F^{\circ}_{h}\mu=h^{n}\mu$, this
gives $\left\Vert DU_{h}u\right\Vert ^{2}=h\left\Vert D_{1/h}u\right\Vert ^{2}$.
As $U_{h}$ preserves $C^{\infty}_{c}(Y)$, the quadratic forms of
$\Delta_{g_{h}}$ and $h\Delta_{g,1/h}$ correspond under $U_{h}$,
hence also their Friedrichs extensions. 
\end{proof}

For $\rho\in Y$, $(T_{\rho}Y,\Omega_{\rho},g_{\rho})$ is a symplectic
vector space with a compatible Euclidean metric. On $T_{\rho}Y$,
let $A_{\rho}$ be the one-form $A_{\rho}(v):=\frac{1}{2}\Omega_{\rho}(v,\cdot)$,
so that $dA_{\rho}=\Omega_{\rho}$, and let $dv$ be the density of
$g_{\rho}$.

\begin{cBoxA}{}
\begin{defn}
\label{def:tangent_model}The \textbf{tangent Euclidean model} at
$\rho$ is the Friedrichs extension $\Delta^{(E)}_{\rho}$ of $(d-iA_{\rho})^{\dagger}(d-iA_{\rho})$
in $L^{2}(T_{\rho}Y,dv)$, the adjoint being taken with the metric
$g_{\rho}$. 
\end{defn}

\end{cBoxA}

\begin{cBoxB}{}
\begin{prop}
\label{prop:tangent_model}The spectrum of $\Delta^{(E)}_{\rho}$
is $\{n+2k:\ k\in\mathbb{N}_{0}\}$, and each eigenvalue has infinite
multiplicity. The spectral projector $\mathbf{1}_{\{n\}}(\Delta^{(E)}_{\rho})$
is the Bargmann projector $\mathcal{P}_{T_{\rho}Y}$ \cite{bargmann_61,folland-88}.
Its Schwartz kernel with respect to $\frac{dv}{(2\pi)^{n}}$ is 
\begin{equation}
\langle\delta_{v'}|\mathcal{P}_{T_{\rho}Y}\delta_{v}\rangle=\exp\left(-\frac{i}{2}\Omega_{\rho}(v',v)-\frac{1}{4}\left\Vert v'-v\right\Vert ^{2}_{g_{\rho}}\right).\label{eq:tangent_Bergman_kernel}
\end{equation}
\end{prop}

\end{cBoxB}

\begin{proof}
Use a symplectic orthonormal basis and write $(y,\eta)\in\mathbb{R}^{n}\times\mathbb{R}^{n}$.
The radial potential is $\tfrac{1}{2}(\eta\cdot dy-y\cdot d\eta)$.
Multiplication by $e^{iy\cdot\eta/2}$ carries this gauge to the vertical
gauge with potential $\eta\cdot dy$. In the latter gauge the Laplacian
is 
\[
\sum^{n}_{j=1}\big((-i\partial_{y_{j}}-\eta_{j})^{2}-\partial^{2}_{\eta_{j}}\big).
\]
Fourier transform in $y$, with dual variable $t$, gives the oscillator
in $\eta-t$. Translating the oscillator variable yields $\mathrm{Id}_{L^{2}(\mathbb{R}^{n}_{t})}\otimes(-\sum_{j}\partial^{2}_{\eta_{j}}+|\eta|^{2})$.
The oscillator eigenvalues are $n+2k$ for $k\in\mathbb{N}_{0}$,
each with infinite multiplicity for the full operator.

For $Z=(y,\eta)$ let 
\begin{equation}
\psi_{Z}(x)=\pi^{-n/4}\exp\big(i\eta\cdot(x-y)-|x-y|^{2}/2\big),\qquad(\mathcal{B}_{(\mathrm{V})}u)(Z)=\langle\psi_{Z},u\rangle.\label{eq:Gaussian_wave_packet}
\end{equation}
Plancherel in $\eta$ followed by integration in $y$ shows that $\mathcal{B}_{(\mathrm{V})}$
is isometric for phase-space measure $(2\pi)^{-n}dy\,d\eta$. Its
Fourier transform in $y$ is a constant times $e^{-|t-\eta|^{2}/2}\hat{u}(t)$,
so the range is precisely the ground eigenspace. The projector is
$\mathcal{B}_{(\mathrm{V})}\mathcal{B}^{\dagger}_{(\mathrm{V})}$.
Integration in $x$ in the scalar product $\langle\psi_{Z},\psi_{Z'}\rangle$
gives its vertical-gauge kernel 
\begin{equation}
\mathcal{P}_{(\mathrm{V})}(Z,Z')=\exp\big(i(\eta+\eta')\cdot(y-y')/2-|Z-Z'|^{2}/4\big).\label{eq:flat_vertical_kernel}
\end{equation}
Undoing the gauge gives \eqref{eq:tangent_Bergman_kernel}. 
\end{proof}

\section{Normalized frames and tangent models}\label{sec:resol_infinity}

From now on, except in Section \ref{sec:resol_CT}, where $(Y,g)$
is an arbitrary Riemannian manifold, $g=g_{a_{g},b_{g}}$ is a metric
of Definition \ref{def:metric_ab} with $0\leq a_{g}\leq b_{g}$,
so that $\kappa=\min(a_{g},1-b_{g})\geq0$, and $h\in(0,1]$ is real:
no integrality is required. We write $\nu:=\frac{\mu}{(2\pi)^{n}}$,
so that $L^{2}(Y)=L^{2}(Y,\nu)$, and $d:=d_{g_{h}}$. As in the introduction,
the Schwartz kernel of an operator $A$ on $Y$ is taken with respect
to $\nu$ and written $\langle\delta_{\rho}|A\delta_{\sigma}\rangle$:
$(Au)(\rho)=\int_{Y}\langle\delta_{\rho}|A\delta_{\sigma}\rangle u(\sigma)\,d\nu(\sigma)$.
The kernel with respect to $\mu$ is $(2\pi)^{-n}\langle\delta_{\rho}|A\delta_{\sigma}\rangle$.

We read the magnetic Laplacian $\Delta_{g_{h}}$ in normalized frames,
which zoom on a point $\rho$ at the scale of the wave packets (Section
\ref{subsec:resol_frames}). In the normalized frame of $\rho$, the
metric $g_{h}$ is the frozen compatible metric at $\rho$, up to
$O(\varepsilon_{\rho}|W|)$, and the connection $D$ is exactly that
of the vertical gauge (Proposition \ref{prop:frame_operator}). The
only small parameter is the geometric parameter $\varepsilon_{\rho}=h^{1/2}R_{h}(\rho)^{-\kappa}$
defined in (\ref{eq:def_eps_rho}) below, which governs simultaneously
the two asymptotic regimes: $h\to0$ and, for $a_{g}>0$, high frequency
$R_{h}(\rho)\to\infty$ at fixed $h$. The frozen operators are the
tangent models of Section \ref{sec:resol_magnetic}. Their exact identities
do not depend on the compatible metric: the Landau levels are always
$n+2k$, and the frozen wave packet transforms are isometries. Section
\ref{subsec:resol_tangent_lemma} shows that, as a consequence of
the magnetic translations and of a parity, the first-order variation
of the metric in a frame produces no first-order error in the diagonal
of the band projectors, in the widths of the bands, and in the Gram
kernel of the wave packet transform (Lemma \ref{lem:tangent_models}).
This algebraic principle, and the resolvent estimates of Section \ref{sec:resol_CT},
are the two tools of Sections \ref{sec:resol_bands}, \ref{sec:resol_second_order}
and \ref{sec:resol_local_models}.

\subsection{The horizontal metric and the normalizing symbol}\label{subsec:resol_hilbert}

Write $R_{h}(\rho)=\langle h\rho\rangle$. Let $G_{H}(\rho)$ be the
metric induced by $g_{h}$ on $H_{\rho}\simeq T_{\pi(\rho)}M$. Its
volume relative to $G$ is 
\begin{equation}
\sqrt{\det\nolimits_{G}G_{H}(\rho)}=h^{-n/2}R_{h}(\rho)^{q},\qquad q=(n-1)b_{g}+a_{g}.\label{eq:det_G_H}
\end{equation}
The \textbf{normalizing symbol} is 
\begin{equation}
f_{0}(\rho):=\pi^{\frac{n}{4}}\big(\det\nolimits_{G}G_{H}(\rho)\big)^{-\frac{1}{4}}=\pi^{n/4}h^{n/4}R_{h}(\rho)^{-q/2}.\label{eq:normalizing_symbol}
\end{equation}
It defines the wave packet transform of Section \ref{sec:resol_program}.
Its geometric meaning is explained after Definition \ref{def:normalized_frame}:
up to a universal factor, $f_{0}(\rho)$ is the square root of the
$G$-volume of the unit ellipsoid of $G_{H}(\rho)$, and this choice
makes the frozen transforms exact isometries (Proposition \ref{prop:frozen_identities}
and Lemma \ref{lem:frame_data}).

\subsection{Normalized frames and Gaussian packets}\label{subsec:resol_frames}

We fix finitely many adapted charts $U_{j}\subset M$ (Section \ref{subsec:resol_metric_ab}),
each relatively compact in a larger adapted chart, with coordinates
$y=(x,z)\in\mathbb{R}^{n-1}\times\mathbb{R}$ such that $X=\partial_{z}$
in the anisotropic case, and $y=x\in\mathbb{R}^{n}$ in the isotropic
case, compact sets $K_{j}\subset U_{j}$ which cover $M$, and $\delta>0$
such that $B_{G}(y,3\delta)\subset U_{j}$ for $y\in K_{j}$; let
$K^{\delta}_{j}:=\{y\in M:\ d_{G}(y,K_{j})\leq2\delta\}$. Over $U_{j}$
we use the canonical coordinates $(y,\eta)$, $\eta=(\xi,\omega)$
($\eta=\xi$ in the isotropic case), in which $\mu=dy\,d\eta$ and
$d\mathrm{vol}_{G}=J_{G}(y)\,dy$, and we write $\rho=(y_{\rho},\eta_{\rho})$.
Use $R_{h}$ and $q$ from \eqref{eq:det_G_H}.

\begin{cBoxA}{}
\begin{defn}
\label{def:normalized_frame}For $\rho\in T^{*}K^{\delta}_{j}$, let
$L_{\rho}:=h^{1/2}\mathrm{diag}\left(R_{h}(\rho)^{-b_{g}}I_{n-1},R_{h}(\rho)^{-a_{g}}\right)$,
that is, $L_{\rho}=h^{1/2}R_{h}(\rho)^{-b_{g}}I_{n}$ in the isotropic
case, $D_{\rho}:=\det L_{\rho}=h^{n/2}R_{h}(\rho)^{-q}$, and let
the \textbf{normalized frame} at $\rho$ be the affine map 
\begin{equation}
\Phi_{\rho}(w,\zeta):=\left(y_{\rho}+L_{\rho}w,\ \eta_{\rho}+L^{-1}_{\rho}\zeta\right),\qquad W=(w,\zeta)\in\mathbb{R}^{n}\times\mathbb{R}^{n}.\label{eq:def_frame}
\end{equation}
We write $|W|$ for the Euclidean norm and $|W|_{\rho}:=\left\Vert d\Phi_{\rho}(0)W\right\Vert _{g_{h}}$. 
\end{defn}

\end{cBoxA}

Since $L_{\rho}$ is symmetric, $\Phi^{*}_{\rho}\mathcal{A}=(\eta_{\rho}+L^{-1}_{\rho}\zeta)\cdot L_{\rho}dw=\eta_{\rho}\cdot L_{\rho}dw+\zeta\cdot dw$,
hence $\Phi^{*}_{\rho}\Omega=\sum_{k}d\zeta_{k}\wedge dw_{k}$: the
frame is symplectic, and $\Phi^{*}_{\rho}\mu=dW$. It also preserves
the fibers of $\pi$, since the fiber over $y_{\rho}+L_{\rho}w$ is
the image of $\{w\}\times\mathbb{R}^{n}$. The frame zooms on $\rho$
at the scale of the wave packets: positions are measured in units
$h^{1/2}R_{h}(\rho)^{-b_{g}}$ across the flow and $h^{1/2}R_{h}(\rho)^{-a_{g}}$
along the flow, with a single unit $h^{1/2}R_{h}(\rho)^{-b_{g}}$
in the isotropic case, and frequencies in the inverse units, so that
each pair of conjugate variables has a cell of area one. Equivalently,
$\Phi^{-1}_{\rho}=h^{-1/2}\hat{\varrho}\circ F_{h}$, where $\hat{\varrho}$
are the normalized coordinates centered at $F_{h}(\rho)$ in the proof
of Proposition \ref{prop:metric_g_bounded_geometry}.

The number $D_{\rho}$ has an intrinsic meaning. Let $E_{\rho}:=\{u\in T_{y_{\rho}}M:\ G_{H}(\rho)(u,u)\leq1\}$
be the unit ellipsoid of the horizontal metric $G_{H}(\rho)$ of Section
\ref{subsec:resol_hilbert}, carried to $T_{y_{\rho}}M$ by $d\pi$.
By (\ref{eq:det_G_H}), $D^{-1}_{\rho}=\sqrt{\det\nolimits_{G}G_{H}(\rho)}$,
so that $\mathrm{vol}_{G}(E_{\rho})=\omega_{n}D_{\rho}$, where $\omega_{n}$
is the volume of the unit ball of $\mathbb{R}^{n}$. Up to this universal
constant, $D_{\rho}$ is therefore the volume of $E_{\rho}$, and,
in a chart, a wave packet at $\rho$ is concentrated near $y_{\rho}+E_{\rho}$.
This explains the choice of the normalizing symbol: up to the factor
$\pi^{n/4}$, it is the square root of this volume, 
\begin{equation}
f_{0}(\rho)\eq{\ref{eq:normalizing_symbol}}\pi^{\frac{n}{4}}h^{\frac{n}{4}}R_{h}(\rho)^{-\frac{q}{2}}=\pi^{\frac{n}{4}}D^{1/2}_{\rho}.\label{eq:f0_frame}
\end{equation}
Indeed, the wave packet of $\mathcal{T}_{h,f_{0}}$ at $\rho$ is
the integral over the fiber of $f_{0}$ times the kernel of $P^{(h)}_{0}$,
on a region of volume of order $D^{-1}_{\rho}$. Its amplitude is
thus of order $f_{0}(\rho)D^{-1}_{\rho}$ on a region of volume of
order $D_{\rho}$, and its $L^{2}$ norm is of order $f_{0}(\rho)D^{-1/2}_{\rho}$,
i.e. of order one. In the tangent Bargmann model at $\rho$, where
$g_{h}$ and $f_{0}$ are frozen at $\rho$, the factor $\pi^{n/4}$
makes the normalization exact: the wave packets are unit vectors and
the transform is an isometry, as in Proposition \ref{prop:flat_transform};
this follows from an explicit Gaussian computation below. For the
true wave packets, the normalization only holds asymptotically, up
to $O(\varepsilon^{2}_{\rho})$ (Theorem \ref{thm:resolution_identity}),
and an exact normalization requires a correction of the transform.

At the scale of the wave packets, the variation of $g_{h}$ is measured
by the geometric parameter 
\begin{equation}
\varepsilon_{\rho}:=h^{1/2}R_{h}(\rho)^{-\kappa}\leq h^{1/2},\label{eq:def_eps_rho}
\end{equation}
which tends to zero as $h\to0$ and, if $\kappa>0$, as $R_{h}(\rho)\to\infty$.

\begin{cBoxB}{}
\begin{lem}
\label{lem:normalized_frames}\textbf{(Geometry in normalized frames)}
There are $c_{1}>0$, $C\geq1$ and, for $k\in\mathbb{N}_{0}$, $C_{k}>0$,
independent of $h\in(0,1]$, of $j$ and of $\rho\in T^{*}K^{\delta}_{j}$,
such that the following holds, with $r_{\rho}:=c_{1}/\varepsilon_{\rho}=c_{1}h^{-1/2}R_{h}(\rho)^{\kappa}$.

(1) (Flatness) $\Phi_{\rho}$ maps the ball $B(0,r_{\rho})$ into
$T^{*}U_{j}$, with $\frac{1}{2}R_{h}(\rho)\leq R_{h}\circ\Phi_{\rho}\leq2R_{h}(\rho)$
there, and the matrix $\hat{G}_{\rho}(W)$ of $\Phi^{*}_{\rho}g_{h}$
satisfies, for $|W|\leq r_{\rho}$, 
\begin{equation}
\begin{aligned} & C^{-1}\mathrm{Id}\leq\hat{G}_{\rho}(W)\leq C\,\mathrm{Id},\qquad\left|\partial^{k}\hat{G}_{\rho}(W)\right|\leq C_{k}\varepsilon^{k}_{\rho},\\
 & \left|\hat{G}_{\rho}(W)-\hat{G}_{\rho}(0)\right|\leq C_{1}\varepsilon_{\rho}|W|.
\end{aligned}
\label{eq:frame_geometry}
\end{equation}
Thus $g_{h}$ is uniformly equivalent to the frozen metric $|\cdot|_{\rho}$
on the large ball of radius $r_{\rho}=c_{1}/\varepsilon_{\rho}$,
and converges to it on the balls of fixed radius $L$, with an error
at most $C_{1}L\varepsilon_{\rho}$.

(2) (Distance) $C^{-1}|W|\leq d(\rho,\Phi_{\rho}(W))\leq C|W|$ for
$|W|\leq r_{\rho}$, and $d(\rho,\rho')\geq C^{-1}r_{\rho}$ for $\rho'\notin\Phi_{\rho}(B(0,r_{\rho}))$.

Moreover, $C^{-1}|W-W'|\leq d(\Phi_{\rho}(W),\Phi_{\rho}(W'))\leq C|W-W'|$
for $W,W'\in B(0,r_{\rho}/4)$.

(3) (The metric at $\rho$) Let $S_{\rho}$ be the matrix of $G_{H}(\rho)$
in the coordinates $y$ and, with a slight abuse of notation, $\Gamma_{\rho}$
the symmetric $n\times n$ matrix $\Gamma_{\rho}$ of (\ref{eq:H_flow_box}),
equal to $\Gamma_{\rho}\oplus0$ in the anisotropic case, so that
$H_{\rho}=\{(\delta y,\Gamma_{\rho}\delta y)\}$. Then $\hat{S}_{\rho}:=L_{\rho}S_{\rho}L_{\rho}$
and $\hat{\Gamma}_{\rho}:=L_{\rho}\Gamma_{\rho}L_{\rho}$ lie in a
compact set, $\hat{S}_{\rho}\geq C^{-1}$, $\det\hat{S}_{\rho}=J_{G}(y_{\rho})^{2}$,
and 
\begin{equation}
|W|^{2}_{\rho}=w\cdot\hat{S}_{\rho}w+(\zeta-\hat{\Gamma}_{\rho}w)\cdot\hat{S}^{-1}_{\rho}(\zeta-\hat{\Gamma}_{\rho}w).\label{eq:frame_norm}
\end{equation}

(4) (Slow variation) Let $\rho'=\Phi_{\rho}(W)$ with $|W|\leq r_{\rho}$.
Here $\Phi_{\rho'}$ is given by (\ref{eq:def_frame}) in the coordinates
of $U_{j}$, also if $y_{\rho'}\notin K^{\delta}_{j}$. The change
of frame is the affine symplectic map $\Phi^{-1}_{\rho}\circ\Phi_{\rho'}(W')=W+\Lambda W'$,
with $\Lambda:=\mathrm{diag}(\lambda,\lambda^{-1})$ and $\lambda:=L^{-1}_{\rho}L_{\rho'}$,
and 
\begin{equation}
\begin{aligned}|\lambda-\mathrm{Id}|+|\hat{S}_{\rho'}-\hat{S}_{\rho}|+|\hat{\Gamma}_{\rho'}-\hat{\Gamma}_{\rho}| & \leq C\varepsilon_{\rho}|W|,\\
|L_{\rho}(S_{\rho'}-S_{\rho})L_{\rho}|+|L_{\rho}(\Gamma_{\rho'}-\Gamma_{\rho})L_{\rho}| & \leq C\varepsilon_{\rho}|W|.
\end{aligned}
\label{eq:frame_variation}
\end{equation}
For $\rho'=(y',\eta_{\rho})$ with $y'\in K^{\delta}_{j}$, $|L_{\rho}(S_{\rho'}-S_{\rho})L_{\rho}|+|L_{\rho}(\Gamma_{\rho'}-\Gamma_{\rho})L_{\rho}|\leq C|y'-y_{\rho}|$.

(5) (Frequency scale) $\left|d(R^{\kappa}_{h})\right|_{g^{*}_{h}}\leq Ch^{1/2}$
on $Y$; hence $R_{h}(\rho')^{\kappa}\leq R_{h}(\rho)^{\kappa}+Ch^{1/2}d(\rho,\rho')$
for $\rho,\rho'\in Y$. Moreover $|d\log R_{h}|_{g^{*}_{h}}\leq Ch^{1/2}$,
so that $\log R_{h}$ is $Ch^{1/2}$-Lipschitz for $d$.
\end{lem}

\end{cBoxB}

\begin{proof}
(1) Let $\rho_{0}:=F_{h}(\rho)=(y_{\rho},h\eta_{\rho})$, so that
$R_{0}:=\langle\rho_{0}\rangle=R_{h}(\rho)$, and let $\hat{\varrho}$
be the normalized coordinates centered at $\rho_{0}$ of the proof
of Proposition \ref{prop:metric_g_bounded_geometry}. Since $\Phi^{-1}_{\rho}=h^{-1/2}\hat{\varrho}\circ F_{h}$
and $g_{h}=h^{-1}F^{\circ}_{h}g$, $\hat{G}_{\rho}(W)$ is the matrix
$\hat{G}$ of $g$ in the coordinates $\hat{\varrho}$, taken at $\hat{\varrho}=h^{1/2}W$.
Each derivative in $W$ thus brings a factor $h^{1/2}$, and (\ref{eq:slow_variation_ab})
gives the first two bounds of (\ref{eq:frame_geometry}) for $|W|\leq ch^{-1/2}R^{\kappa}_{0}$;
the third one follows from the second one with $k=1$. The beginning
of that proof gives the other assertions of (1), for $c_{1}$ small
enough. 

(2) The segment from $0$ to $W$ gives the upper bound. A path starting
at $\rho$ and leaving $\Phi_{\rho}(B(0,r))$, $r\leq r_{\rho}$,
meets $\Phi_{\rho}(\partial B(0,r))$, so its length is at least $C^{-1/2}r$
by (\ref{eq:frame_geometry}); this gives both lower bounds. For $W,W'\in B(0,r_{\rho}/4)$,
the segment gives the upper bound. A path from $\Phi_{\rho}(W)$ to
$\Phi_{\rho}(W')$ which stays in $\Phi_{\rho}(B(0,r_{\rho}))$ has
length at least $C^{-1/2}|W-W'|$; otherwise it contains a path from
$\Phi_{\rho}(W)$ to $\Phi_{\rho}(\partial B(0,r_{\rho}))$ inside
this set, of length at least $\frac{3}{4}C^{-1/2}r_{\rho}\geq C^{-1/2}|W-W'|$,
since $|W-W'|\leq r_{\rho}/2$. As $C\geq1$, $C^{-1/2}\geq C^{-1}$.

(3) By the proof of Proposition \ref{prop:metric_g_bounded_geometry}
and Remark \ref{rem:dilated_ab}, with the conventions of adapted
charts, $G_{H}(\rho)(\delta y)=h^{-1}R^{2b_{g}}_{0}Q(\delta x)+h^{-1}R^{2a_{g}}_{0}(\delta z+\beta\cdot\delta x)^{2}$,
with $Q$ and $\beta$ taken at $y_{\rho}$. Hence $w\cdot\hat{S}_{\rho}w=Q(w_{\perp})+(w_{\parallel}+R^{a_{g}-b_{g}}_{0}\beta\cdot w_{\perp})^{2}$
for $w=(w_{\perp},w_{\parallel})$, and $\det\hat{S}_{\rho}=\det Q=J_{G}(y_{\rho})^{2}$,
since $G(\delta y)=Q(\delta x)+(\delta z+\beta\cdot\delta x)^{2}$.
As $\Gamma_{\rho}$ is linear in $\eta_{\rho}$ and only acts on $\delta x$,
$\hat{\Gamma}_{\rho}=O(R^{1-2b_{g}}_{0})=O(1)$, because $b_{g}\geq\frac{1}{2}$.
The decomposition $g_{h}=G_{H}\oplus G^{-1}_{H}$ of the proof of
Lemma \ref{lem:metric_ab_compatible} gives $(g_{h})_{\rho}(\delta y,\delta\eta)=\delta y\cdot S_{\rho}\delta y+(\delta\eta-\Gamma_{\rho}\delta y)\cdot S^{-1}_{\rho}(\delta\eta-\Gamma_{\rho}\delta y)$,
hence (\ref{eq:frame_norm}).

(4) Since $L_{\rho}$ and $L_{\rho'}$ are diagonal, $\Phi^{-1}_{\rho}\circ\Phi_{\rho'}(w',\zeta')=(L^{-1}_{\rho}(y_{\rho'}-y_{\rho})+\lambda w',\,L_{\rho}(\eta_{\rho'}-\eta_{\rho})+\lambda^{-1}\zeta')=W+\Lambda W'$.
The entries of $\lambda$ are $(R_{h}(\rho)/R_{h}(\rho'))^{b_{g}}$
and $(R_{h}(\rho)/R_{h}(\rho'))^{a_{g}}$. The derivatives of $\log\langle\cdot\rangle$
in the coordinates $\hat{\varrho}$ are $O(R^{-a_{g}}_{0}+R^{b_{g}-1}_{0})=O(R^{-\kappa}_{0})$,
so the derivatives of $\log(R_{h}\circ\Phi_{\rho})$ in $W$ are $O(\varepsilon_{\rho})$,
and $|\lambda-\mathrm{Id}|\leq C\varepsilon_{\rho}|W|$. Next, $d\Phi_{\rho}$
is constant, so the formula of (3) at $\rho'$, read in the frame
of $\rho$, shows that $\hat{G}_{\rho}(W)$ is a smooth invertible
function of the pair $(L_{\rho}S_{\rho'}L_{\rho},L_{\rho}\Gamma_{\rho'}L_{\rho})$,
which is $(\hat{S}_{\rho},\hat{\Gamma}_{\rho})$ for $W=0$. By (\ref{eq:frame_geometry}),
this pair differs from $(\hat{S}_{\rho},\hat{\Gamma}_{\rho})$ by
$O(\varepsilon_{\rho}|W|)$. Finally $L_{\rho'}=L_{\rho}\lambda$,
so that $\hat{S}_{\rho'}=\lambda L_{\rho}S_{\rho'}L_{\rho}\lambda$
and $\hat{\Gamma}_{\rho'}=\lambda L_{\rho}\Gamma_{\rho'}L_{\rho}\lambda$,
which gives (\ref{eq:frame_variation}). The bound for $\rho'=(y',\eta_{\rho})$
follows from the explicit formulas of (3), since $Q$, $\beta$, the
matrices $\Gamma^{l}$ of (\ref{eq:H_flow_box}) and $\log R_{h}$
have bounded derivatives in $y$.

(5) In the coordinates $\hat{\varrho}$, the derivatives of $\langle\cdot\rangle^{\kappa}$
are $O(R^{\kappa-a_{g}}_{0}+R^{\kappa+b_{g}-1}_{0})=O(1)$, so $|d\langle\cdot\rangle^{\kappa}|_{g^{*}}\leq C$.
Since $g_{h}=h^{-1}F^{\circ}_{h}g$, $|d(R^{\kappa}_{h})|_{g^{*}_{h}}=h^{1/2}|d\langle\cdot\rangle^{\kappa}|_{g^{*}}\circ F_{h}$.
Similarly, the derivatives of $\log\langle\cdot\rangle$ in these
coordinates are $O(R^{-a_{g}}_{0}+R^{b_{g}-1}_{0})=O(1)$, which gives
the bound on $d\log R_{h}$. 
\end{proof}

By Lemma \ref{lem:dilated_metric}, $g_{h}$ is complete, with $\left\Vert \mathrm{Rm}_{g_{h}}\right\Vert \leq C_{0}h$,
so that $\mathrm{Ric}_{g_{h}}\geq-(2n-1)C_{0}h\,g_{h}$. The Bishop--Gromov
inequality \cite{petersen_06}, which compares with the hyperbolic
space of dimension $2n$ and curvature $-C_{0}h$, gives the volume
bound 
\begin{equation}
\nu(B(\rho,t))\leq C(t+1)^{2n}e^{Ch^{1/2}t},\qquad\rho\in Y,\quad t\geq0.\label{eq:volume_growth}
\end{equation}

\begin{rem}
\label{rem:frame_hypotheses}\textbf{(What is used of the metric)}
The proofs of Sections \ref{sec:resol_infinity}--\ref{sec:resol_local_models}
use the metric $g_{a_{g},b_{g}}$ only through the following properties.
The local core is the existence of normalized frames $\Phi_{\rho}$,
affine, symplectic and preserving the fibers, in which (\ref{eq:frame_geometry})
holds on balls of radius $r_{\rho}=c_{1}/\varepsilon_{\rho}$, with
$\varepsilon_{\rho}\leq h^{1/2}$. The global properties are the completeness
and the bounded geometry of $g_{h}$, uniformly in $h$ (Lemma \ref{lem:dilated_metric}),
which give the local elliptic estimates of Section \ref{sec:resol_CT};
the volume bound (\ref{eq:volume_growth}); a finite covering of $M$
by charts; the comparison of the frames of nearby points and the slow
variation of the scales (Lemma \ref{lem:normalized_frames}(2),(4),(5));
and, for the transforms, the normalizing symbol $f_{0}$ of the horizontal
metric (\ref{eq:normalizing_symbol}). The vector field $X$ of the
anisotropic case only enters through these properties. Other compatible
metrics with these properties could be treated in the same way; we
do not pursue this here. 
\end{rem}

\begin{cBoxB}{}
\begin{lem}
\label{lem:gaussian_packets}\textbf{(Gaussian packets of a positive
Lagrangian subspace)} Let $S,\Gamma$ be real symmetric $n\times n$
matrices with $S>0$, and $g_{S,\Gamma}$ the metric on $T^{*}\mathbb{R}^{n}=\mathbb{R}^{n}\times\mathbb{R}^{n}$
given by $|(v,\zeta)|^{2}_{S,\Gamma}:=v\cdot Sv+(\zeta-\Gamma v)\cdot S^{-1}(\zeta-\Gamma v)$,
extended as a Hermitian norm to $\mathbb{C}^{2n}$. It is compatible
with $\Omega=\sum_{k}d\zeta_{k}\wedge dv_{k}$, and the $+i$ eigenspace
of its almost complex structure $J$ is $\Lambda=\{(v,(\Gamma+iS)v):\ v\in\mathbb{C}^{n}\}$,
a positive Lagrangian subspace: $\frac{1}{i}\Omega(V,\overline{V})=|V|^{2}_{S,\Gamma}>0$
for $V\in\Lambda\setminus\{0\}$. Conversely, every metric on $T^{*}\mathbb{R}^{n}$
compatible with $\Omega$ is of this form, $\Gamma+iS$ running over
the complex symmetric matrices with positive definite imaginary part.
For $\rho=(y_{\rho},\eta_{\rho})\in\mathbb{R}^{2n}$, the \textbf{Gaussian
packet} of $\Lambda$ at $\rho$ is 
\begin{equation}
\psi^{S,\Gamma}_{\rho}(y):=\pi^{-\frac{n}{4}}(\det S)^{\frac{1}{4}}\exp\left(i\eta_{\rho}\cdot(y-y_{\rho})+\frac{i}{2}(y-y_{\rho})\cdot(\Gamma+iS)(y-y_{\rho})\right):\label{eq:def_gaussian}
\end{equation}
the graph of the differential of its phase is the affine complex Lagrangian
space $\rho+\Lambda$. Then $\left\Vert \psi^{S,\Gamma}_{\rho}\right\Vert _{L^{2}(\mathbb{R}^{n})}=1$,
and:

In (1) and (2), $\Delta_{g_{S,\Gamma}}$ is the magnetic Laplacian
of $g_{S,\Gamma}$ for the connection $d-i\eta\cdot dy$ of the vertical
gauge.

(1) (Overlaps) For $\rho,\rho'\in\mathbb{R}^{2n}$, 
\begin{equation}
\langle\psi^{S,\Gamma}_{\rho},\psi^{S,\Gamma}_{\rho'}\rangle=\exp\left(-\frac{i}{2}(\eta_{\rho}+\eta_{\rho'})\cdot(y_{\rho'}-y_{\rho})-\frac{1}{4}|\rho'-\rho|^{2}_{S,\Gamma}\right),\label{eq:gaussian_overlap}
\end{equation}
which is the kernel $\langle\delta_{\rho}|\mathbf{1}_{\{n\}}(\Delta_{g_{S,\Gamma}})\delta_{\rho'}\rangle$
with respect to $\frac{dyd\eta}{(2\pi)^{n}}$, by (\ref{eq:tangent_Bergman_kernel})
and the change of gauge in the proof of Proposition \ref{prop:tangent_model}.

(2) (Flat model) The transform $u\mapsto(\rho\mapsto\langle\psi^{S,\Gamma}_{\rho},u\rangle)$
is an isometry from $L^{2}(\mathbb{R}^{n})$ onto the range of $\mathbf{1}_{\{n\}}(\Delta_{g_{S,\Gamma}})$
in $L^{2}(\mathbb{R}^{2n},\frac{dyd\eta}{(2\pi)^{n}})$. For $S=\mathrm{Id}$
and $\Gamma=0$, this is Proposition \ref{prop:flat_transform}.

(3) (Fiber integral) The integral along the fiber of the column of
this kernel at $0$ is a Gaussian packet: for $v\in\mathbb{R}^{n}$,
\begin{equation}
\int_{\mathbb{R}^{n}}\langle\delta_{(v,\zeta)}|\mathbf{1}_{\{n\}}(\Delta_{g_{S,\Gamma}})\delta_{0}\rangle\frac{d\zeta}{(2\pi)^{n}}=\int_{\mathbb{R}^{n}}e^{\frac{i}{2}\zeta\cdot v-\frac{1}{4}|(v,\zeta)|^{2}_{S,\Gamma}}\frac{d\zeta}{(2\pi)^{n}}=\pi^{-\frac{n}{4}}(\det S)^{\frac{1}{4}}\psi^{S,\Gamma}_{0}(v).\label{eq:gaussian_fiber}
\end{equation}

(4) (Fourier transform) With $\hat{\psi}(\zeta):=\int e^{-iy\cdot\zeta}\psi(y)\,dy$,
the function $(2\pi)^{-n}|\hat{\psi}^{S,\Gamma}_{\rho}|^{2}$ is the
Gaussian probability density centered at $\eta_{\rho}$ with covariance
$\frac{1}{2}(S+\Gamma S^{-1}\Gamma)$: 
\begin{equation}
\frac{|\hat{\psi}^{S,\Gamma}_{\rho}(\zeta)|^{2}}{(2\pi)^{n}}=\frac{\exp\left(-(\zeta-\eta_{\rho})\cdot(S+\Gamma S^{-1}\Gamma)^{-1}(\zeta-\eta_{\rho})\right)}{\pi^{n/2}\det(S+\Gamma S^{-1}\Gamma)^{1/2}},\label{eq:gaussian_fourier}
\end{equation}
where $(S+\Gamma S^{-1}\Gamma)^{-1}=\mathrm{Re}[(S-i\Gamma)^{-1}]$
is the matrix of the quadratic form in the exponent. 
\end{lem}

\end{cBoxB}

\begin{proof}
In the coordinates $u=v$, $k=\zeta-\Gamma v$, the metric is $S\oplus S^{-1}$
and $\Omega$ keeps the same expression, so $J(u,k)=(S^{-1}k,-Su)$
as in the proof of Lemma \ref{lem:metric_ab_compatible}, and $JV=iV$
means $k=iSu$, i.e. $V\in\Lambda$. For $V=(v,(\Gamma+iS)v)$, $\Omega(V,\overline{V})=(\Gamma+iS)v\cdot\overline{v}-(\Gamma-iS)\overline{v}\cdot v=2i\,\overline{v}\cdot Sv=i|V|^{2}_{S,\Gamma}$.
Conversely, the $+i$ eigenspace of a compatible complex structure
is a positive Lagrangian subspace, hence it meets the real Lagrangian
subspace $\{v=0\}$ only at $0$: it is the graph of a complex symmetric
matrix $\Gamma+iS$, and positivity means $S>0$. The formulas follow
from $\int e^{-\frac{1}{2}y\cdot By+p\cdot y}dy=(2\pi)^{\frac{n}{2}}(\det B)^{-\frac{1}{2}}e^{\frac{1}{2}p\cdot B^{-1}p}$,
valid for a complex symmetric matrix $B$ with $\mathrm{Re}\,B>0$
and $p\in\mathbb{C}^{n}$. For (\ref{eq:gaussian_overlap}), let $v:=y_{\rho'}-y_{\rho}$
and $\vartheta:=\eta_{\rho'}-\eta_{\rho}$; the change of variables
$y=\frac{1}{2}(y_{\rho}+y_{\rho'})+t$ gives the exponent $-\frac{i}{2}(\eta_{\rho}+\eta_{\rho'})\cdot v+i(\vartheta-\Gamma v)\cdot t-t\cdot St-\frac{1}{4}v\cdot Sv$.
For (\ref{eq:gaussian_fiber}), use $\zeta=\Gamma v+\sigma$. For
(\ref{eq:gaussian_fourier}), the Gaussian integral gives the exponent
$-(\zeta-\eta_{\rho})\cdot\mathrm{Re}[(S-i\Gamma)^{-1}](\zeta-\eta_{\rho})$
and the factor $(2\pi)^{n}\pi^{-n/2}(\det S)^{1/2}|\det(S-i\Gamma)|^{-1}$.
With $A:=S^{-1/2}\Gamma S^{-1/2}$, we have $S-i\Gamma=S^{1/2}(\mathrm{Id}-iA)S^{1/2}$
and $(\mathrm{Id}-iA)^{-1}=(\mathrm{Id}+iA)(\mathrm{Id}+A^{2})^{-1}$,
so that $\mathrm{Re}[(S-i\Gamma)^{-1}]=S^{-1/2}(\mathrm{Id}+A^{2})^{-1}S^{-1/2}=(S+\Gamma S^{-1}\Gamma)^{-1}$
and $|\det(S-i\Gamma)|=\det S\,\det(\mathrm{Id}+A^{2})^{1/2}=(\det S)^{1/2}\det(S+\Gamma S^{-1}\Gamma)^{1/2}$.

For (2), $\psi^{S,\Gamma}_{(y_{\rho},\eta_{\rho})}(y)=\psi^{S,\Gamma}_{(0,\eta_{\rho})}(y-y_{\rho})$
and $\hat{\psi}^{S,\Gamma}_{(0,\eta_{\rho})}(\zeta)=\hat{\psi}^{S,\Gamma}_{0}(\zeta-\eta_{\rho})$.
Plancherel's formula in $y_{\rho}$ gives $\int|\langle\psi^{S,\Gamma}_{\rho},u\rangle|^{2}dy_{\rho}=\int|\hat{\psi}^{S,\Gamma}_{0}(\zeta-\eta_{\rho})|^{2}|\hat{u}(\zeta)|^{2}\frac{d\zeta}{(2\pi)^{n}}$,
and integrating in $\eta_{\rho}$ with $\frac{d\eta_{\rho}}{(2\pi)^{n}}$
gives $\left\Vert \psi^{S,\Gamma}_{0}\right\Vert ^{2}\left\Vert u\right\Vert ^{2}=\left\Vert u\right\Vert ^{2}$.
The transform $B$ is thus an isometry, and $BB^{\dagger}$ is the
orthogonal projector onto its range; by (1), its kernel is that of
$\mathbf{1}_{\{n\}}(\Delta_{g_{S,\Gamma}})$, so the two projectors
are equal. 
\end{proof}

\begin{rem}
\label{rem:gaussian_dictionary}\textbf{Geometric dictionary.} Lemma
\ref{lem:gaussian_packets} identifies five equivalent data on the
symplectic vector space $(T^{*}\mathbb{R}^{n},\Omega)$: a compatible
metric $g_{S,\Gamma}$; its almost complex structure $J$; the positive
Lagrangian subspace $\Lambda=\ker(J-i)$; the Siegel matrix $\Gamma+iS$,
complex symmetric with positive definite imaginary part, whose graph
is $\Lambda$; and, at each point $\rho$, the normalized Gaussian
packet $\psi^{S,\Gamma}_{\rho}$, which is determined by the affine
space $\rho+\Lambda$ up to a constant phase factor. The imaginary
part $S$ gives the width of the packet in position: $|\psi^{S,\Gamma}_{\rho}(y)|^{2}=\pi^{-n/2}(\det S)^{1/2}e^{-(y-y_{\rho})\cdot S(y-y_{\rho})}$.
The real part $\Gamma$ gives its quadratic phase: the gradient of
the phase $\eta_{\rho}\cdot(y-y_{\rho})+\frac{1}{2}(y-y_{\rho})\cdot\Gamma(y-y_{\rho})$
is $\eta_{\rho}+\Gamma(y-y_{\rho})$, whose graph is the affine real
Lagrangian subspace $\rho+H$, where $H:=\{(v,\Gamma v)\}=J(V)$ is
the $g_{S,\Gamma}$-orthogonal of the vertical subspace $V$. In phase
space, the packet is concentrated near $\rho$ at the scale of $g_{S,\Gamma}$,
along $\rho+H$ and transversally to it: by (1), $|\langle\psi^{S,\Gamma}_{\rho},\psi^{S,\Gamma}_{\rho'}\rangle|=e^{-\frac{1}{4}|\rho'-\rho|^{2}_{S,\Gamma}}$,
and by (4) its frequencies have covariance $\frac{1}{2}(S+\Gamma S^{-1}\Gamma)$.
These localizations are Gaussian, and not properties of exact support:
$\psi^{S,\Gamma}_{\rho}$ and its Fourier transform vanish nowhere. 
\end{rem}

For $\rho\in T^{*}K^{\delta}_{j}$, the proof of Lemma \ref{lem:normalized_frames}(3)
shows that, in canonical coordinates, $(g_{h})_{\rho}=g_{S_{\rho},\Gamma_{\rho}}$.
By Lemma \ref{lem:gaussian_packets} and Remark \ref{rem:gaussian_dictionary},
the compatible structure $(\Omega_{\rho},(g_{h})_{\rho})$ therefore
corresponds to the Siegel matrix $\Gamma_{\rho}+iS_{\rho}$, to the
positive Lagrangian subspace $\Lambda_{\rho}:=\ker(J_{h,\rho}-i)=\{(v,(\Gamma_{\rho}+iS_{\rho})v)\}$
of $T_{\rho}Y\otimes\mathbb{C}$, where $J_{h}$ is the almost complex
structure of $g_{h}$, and to the real Lagrangian subspace $H_{\rho}=J_{h,\rho}(V_{\rho})$.
In particular, the adapted horizontal distribution is the $g_{h}$-orthogonal
of the vertical one, and is determined by $g_{h}$. The complex polarization
$\rho\mapsto\Lambda_{\rho}$ is pointwise: $\Lambda_{\rho}$ only
depends on the linear structure $(\Omega_{\rho},(g_{h})_{\rho})$
of $T_{\rho}Y$, and no integrability of $J_{h}$ is needed or used.
The subspace $\Lambda_{\rho}$ is intrinsic, whereas the affine Lagrangian
space $\rho+\Lambda_{\rho}$, and the Gaussian packet below, are realizations
of $\Lambda_{\rho}$ in a chart: they use the affine structure of
$T^{*}U_{j}$ given by the canonical coordinates. Let $\chi\in C^{\infty}(M\times M)$
with $0\leq\chi\leq1$, $\chi(y,y')=1$ if $d_{G}(y,y')\leq\delta/2$
and $\chi(y,y')=0$ if $d_{G}(y,y')\geq\delta$.

\begin{cBoxA}{}
\begin{defn}
\label{def:gaussian_packet_gh}For $\rho\in T^{*}K^{\delta}_{j}$,
the \textbf{Gaussian packet} of $g_{h}$ at $\rho$, in the chart
$U_{j}$, is 
\begin{equation}
\psi^{(j)}_{\rho}(y):=\chi(y_{\rho},y)\,J_{G}(y)^{-\frac{1}{2}}\,\psi^{S_{\rho},\Gamma_{\rho}}_{\rho}(y),\qquad y\in M.\label{eq:def_psi_j}
\end{equation}
\end{defn}

\end{cBoxA}

The factor $J^{-1/2}_{G}$ makes $u\mapsto J^{1/2}_{G}u$ a unitary
map from $L^{2}(U_{j},G)$ onto $L^{2}$ of the coordinate domain,
and $S_{\rho}\geq ch^{-1}$ by Lemma \ref{lem:normalized_frames}(3),
so that $\left\Vert \psi^{(j)}_{\rho}\right\Vert _{L^{2}(M,G)}=1-O(e^{-c/h})$.
In the frame $\Phi_{\rho}$, since $(\det S_{\rho})^{1/4}=D^{-1/2}_{\rho}(\det\hat{S}_{\rho})^{1/4}$,
we have, for $y=y_{\rho}+L_{\rho}w$, 
\[
\psi^{(j)}_{\rho}(y)=\chi(y_{\rho},y)\,J_{G}(y)^{-\frac{1}{2}}\,D^{-\frac{1}{2}}_{\rho}e^{i\eta_{\rho}\cdot L_{\rho}w}\,\pi^{-\frac{n}{4}}(\det\hat{S}_{\rho})^{\frac{1}{4}}e^{\frac{i}{2}w\cdot(\hat{\Gamma}_{\rho}+i\hat{S}_{\rho})w}.
\]
Up to the volume factor $D^{-1/2}_{\rho}$ and the central frequency
$\eta_{\rho}$, the shape of the packet is thus the Gaussian of the
normalized Siegel matrix $\hat{\Gamma}_{\rho}+i\hat{S}_{\rho}$, which
lies in a fixed compact set. The packet $\psi^{(j)}_{\rho}$ depends
on the chart; this dependence is of order $\varepsilon_{\rho}\leq h^{1/2}$
in $L^{2}$ (Theorem \ref{thm:resolution_identity}).

\subsection{The magnetic Laplacian in a normalized frame}\label{subsec:resol_frame_operator}

For $\rho\in T^{*}K^{\delta}_{j}$, let $U_{\rho}v(W):=e^{-i\eta_{\rho}\cdot L_{\rho}w}v(\Phi_{\rho}(W))$;
it is unitary from $L^{2}(\Phi_{\rho}(B(0,r_{\rho})),\mu)$ onto $L^{2}(B(0,r_{\rho}),dW)$,
since $\Phi^{*}_{\rho}\mu=dW$. We write $\nabla:=d-i\zeta\cdot dw$,
a notation local to the normalized frames, not to be confused with
the connection on $TM$ of Section \ref{subsec:resol_metric_ab},
with components $\nabla_{\alpha}$, $1\leq\alpha\leq2n$, and $\hat{G}^{\alpha\beta}_{\rho}(W)$
for the entries of $\hat{G}_{\rho}(W)^{-1}$. Let $\Delta^{0}_{\rho}:=\Delta_{g_{\hat{S}_{\rho},\hat{\Gamma}_{\rho}}}$
be the magnetic Laplacian of the frozen metric on $L^{2}(\mathbb{R}^{2n},dW)$,
with the connection $\nabla$, and $\mathcal{P}^{0}_{\rho}:=\mathbf{1}_{\{n\}}(\Delta^{0}_{\rho})$.

\begin{cBoxB}{}
\begin{prop}
\label{prop:frame_operator}\textbf{(The magnetic Laplacian in a normalized
frame)} There are $C>0$ and, for $k\geq1$, $C_{k}>0$, independent
of $h\in(0,1]$, $j$ and $\rho\in T^{*}K^{\delta}_{j}$, such that
the following holds.

(1) For $v\in C^{\infty}_{c}(\Phi_{\rho}(B(0,r_{\rho})))$, 
\begin{equation}
U_{\rho}\Delta_{g_{h}}v=(\Delta^{0}_{\rho}+\mathcal{E}_{\rho})U_{\rho}v,\qquad\Delta^{0}_{\rho}=-\sum_{\alpha,\beta}\nabla_{\alpha}\hat{G}^{\alpha\beta}_{\rho}(0)\nabla_{\beta},\qquad\mathcal{E}_{\rho}:=-\sum_{\alpha,\beta}\nabla_{\alpha}\hat{B}^{\alpha\beta}_{\rho}\nabla_{\beta},\label{eq:frame_operator}
\end{equation}
where $\hat{B}_{\rho}(W):=\hat{G}_{\rho}(W)^{-1}-\hat{G}_{\rho}(0)^{-1}$
satisfies, for $|W|\leq r_{\rho}$, 
\begin{equation}
|\hat{B}_{\rho}(W)|\leq C\varepsilon_{\rho}|W|,\qquad|\partial^{k}\hat{B}_{\rho}(W)|\leq C_{k}\varepsilon_{\rho}\quad(k\geq1).\label{eq:frame_perturbation}
\end{equation}

(2) $\Delta^{0}_{\rho}$ is the tangent model at $\rho$, read in
the frame and in the vertical gauge: its spectrum is $\{n+2k:\ k\in\mathbb{N}_{0}\}$,
with infinite multiplicities, and the column at $0$ of the kernel
of $\mathcal{P}^{0}_{\rho}$ with respect to $\frac{dW}{(2\pi)^{n}}$
is $e^{\frac{i}{2}\zeta\cdot w-\frac{1}{4}|W|^{2}_{\rho}}$.

(3) For $v\in\mathrm{Dom}(\Delta^{0}_{\rho})$, $\sum_{\alpha,\beta}\left\Vert \nabla_{\alpha}\nabla_{\beta}v\right\Vert +\sum_{\alpha}\left\Vert \nabla_{\alpha}v\right\Vert \leq C(\left\Vert \Delta^{0}_{\rho}v\right\Vert +\left\Vert v\right\Vert )$.
Consequently, for $1\leq s\leq r_{\rho}$ and $v\in C^{\infty}_{c}(B(0,s))$,
\begin{equation}
\left\Vert \mathcal{E}_{\rho}v\right\Vert \leq C\varepsilon_{\rho}s\left(\left\Vert \Delta^{0}_{\rho}v\right\Vert +\left\Vert v\right\Vert \right).\label{eq:relative_bound}
\end{equation}
\end{prop}

\end{cBoxB}

\begin{proof}
(1) By the formula for $\Phi^{*}_{\rho}\mathcal{A}$ after Definition
\ref{def:normalized_frame}, $d(U_{\rho}v)=e^{-i\eta_{\rho}\cdot L_{\rho}w}\big(\Phi^{*}_{\rho}dv-i(\eta_{\rho}\cdot L_{\rho}dw)\,v\circ\Phi_{\rho}\big)$,
hence $U_{\rho}Dv=\nabla U_{\rho}v$, where $U_{\rho}$ acts on one-forms
by $e^{-i\eta_{\rho}\cdot L_{\rho}w}\Phi^{*}_{\rho}$: in the frame
and after demodulation, $D$ is the connection of the vertical gauge,
with no error. The adjoint $D^{\dagger}$ is taken in $L^{2}(Y,\mu)$
with the metric $g_{h}$ on one-forms. The Riemannian measure of a
compatible metric is the Liouville measure, so $\det\hat{G}_{\rho}=1$
and no density appears: since $\Phi^{*}_{\rho}\mu=dW$ and the formal
adjoint of $\nabla_{\alpha}$ in $L^{2}(dW)$ is $-\nabla_{\alpha}$,
$U_{\rho}D^{\dagger}DU^{-1}_{\rho}=-\sum\nabla_{\alpha}\hat{G}^{\alpha\beta}_{\rho}(W)\nabla_{\beta}$,
which is (\ref{eq:frame_operator}). As $\hat{G}_{\rho}$ and $\hat{G}^{-1}_{\rho}$
are bounded on $B(0,r_{\rho})$, (\ref{eq:frame_geometry}) gives
(\ref{eq:frame_perturbation}), since $\varepsilon^{k}_{\rho}\leq\varepsilon_{\rho}$.

(2) By (\ref{eq:frame_norm}), $\hat{G}_{\rho}(0)$ is the matrix
of $g_{\hat{S}_{\rho},\hat{\Gamma}_{\rho}}$, which is compatible
with $\sum_{k}d\zeta_{k}\wedge dw_{k}$; Proposition \ref{prop:tangent_model}
and Lemma \ref{lem:gaussian_packets}(1) give the spectrum and the
kernel.

(3) In the coordinates of the proof of Proposition \ref{prop:tangent_model},
obtained by a linear symplectic map, which lies in a compact set by
Lemma \ref{lem:normalized_frames}(3), followed by changes of gauge
and a partial Fourier transform, the components of $\nabla$ become
linear combinations, with bounded coefficients, of the operators $\eta_{j}$
and $\partial_{\eta_{j}}$, and $\Delta^{0}_{\rho}$ becomes $\mathrm{Id}\otimes H$,
with $H=\sum_{j}(-\partial^{2}_{\eta_{j}}+\eta^{2}_{j})$. The first
assertion follows from the bound $\left\Vert \eta_{j}\eta_{k}f\right\Vert +\left\Vert \eta_{j}\partial_{k}f\right\Vert +\left\Vert \partial_{j}\partial_{k}f\right\Vert +\left\Vert \eta_{j}f\right\Vert +\left\Vert \partial_{j}f\right\Vert \leq C\left\Vert (H+1)f\right\Vert $
for the harmonic oscillator. For $v$ supported in $B(0,s)$, $\mathcal{E}_{\rho}v=-\sum\hat{B}^{\alpha\beta}_{\rho}\nabla_{\alpha}\nabla_{\beta}v-\sum(\partial_{\alpha}\hat{B}^{\alpha\beta}_{\rho})\nabla_{\beta}v$,
and (\ref{eq:frame_perturbation}) gives $\left\Vert \mathcal{E}_{\rho}v\right\Vert \leq C\varepsilon_{\rho}(s\left\Vert \nabla^{2}v\right\Vert +\left\Vert \nabla v\right\Vert )$,
hence (\ref{eq:relative_bound}). 
\end{proof}

\subsection{Tangent models and first-order cancellations}\label{subsec:resol_tangent_lemma}

The frozen metric $\hat{G}_{\rho}(0)$ of Proposition \ref{prop:frame_operator}
is one point of the family of all the metrics on $\mathbb{R}^{2n}$
compatible with $\sum_{k}d\zeta_{k}\wedge dw_{k}$. By Lemma \ref{lem:gaussian_packets},
this family is parametrized by the Siegel upper half-space $\mathbb{H}_{n}$
of the complex symmetric matrices $Z=\Gamma+iS$ with $S>0$. For
$Z\in\mathbb{H}_{n}$, we write $g_{Z}:=g_{S,\Gamma}$, $K(Z)$ for
the matrix of the dual metric $g^{-1}_{Z}$, $\Delta_{Z}:=\nabla^{*}K(Z)\nabla$
for the magnetic Laplacian of $g_{Z}$ on $L^{2}(\mathbb{R}^{2n},dW)$,
with the connection $\nabla=d-i\zeta\cdot dw$ of Section \ref{subsec:resol_frame_operator},
where $\nabla^{*}q:=-\sum_{\alpha}\nabla_{\alpha}q_{\alpha}$ is the
formal adjoint of $\nabla$ in $L^{2}(dW)$, and, with $\lambda_{k}:=n+2k$,
\[
\mathcal{P}_{k}(Z):=\mathbf{1}_{\{\lambda_{k}\}}(\Delta_{Z}),\qquad f(Z):=\pi^{\frac{n}{4}}(\det S)^{-\frac{1}{4}},\qquad\mathcal{T}_{Z}:=\mathcal{P}_{0}(Z)\,f(Z)\,\pi^{\circ},
\]
where $\pi^{\circ}$ is the pull-back by $(w,\zeta)\mapsto w$. The
weight $f(Z)$ is that of the horizontal block $S$ of $g_{Z}$, the
restriction of $g_{Z}$ to $H=\{(v,\Gamma v)\}$ read on the base,
and not that of the $ww$-block $S+\Gamma S^{-1}\Gamma$ of $g_{Z}$.
In this section, $\mathcal{T}_{Z}$ acts from $L^{2}(\mathbb{R}^{n},dw)$
to $L^{2}(\mathbb{R}^{2n},\nu_{0})$, with $\nu_{0}:=\frac{dW}{(2\pi)^{n}}$,
and the adjoints and the Schwartz kernels are taken relative to these
measures; the differential operators and the norms of their resolvents
may be read indifferently with $dW$. We write $\pi_{*}:=(\pi^{\circ})^{\dagger}$,
the integration along the fibers against $\frac{d\zeta}{(2\pi)^{n}}$.

\begin{cBoxB}{}
\begin{prop}
\label{prop:frozen_identities}\textbf{(Exact identities of the tangent
models)} For every $Z\in\mathbb{H}_{n}$ and $k\in\mathbb{N}_{0}$,
\begin{equation}
(\Delta_{Z}-\lambda_{k})\mathcal{P}_{k}(Z)=0,\qquad\mathcal{T}^{\dagger}_{Z}\mathcal{T}_{Z}=\mathrm{Id},\qquad\mathcal{T}_{Z}\mathcal{T}^{\dagger}_{Z}=\mathcal{P}_{0}(Z),\label{eq:frozen_identities}
\end{equation}
and the kernel of $\mathcal{P}_{k}(Z)$ is equal to $\binom{n+k-1}{k}$
on the diagonal. 
\end{prop}

\end{cBoxB}

\begin{proof}
The first identity is Proposition \ref{prop:tangent_model}, since
$g_{Z}$ is compatible. Let $\psi_{V}:=\psi^{S,\Gamma}_{V}$. By Lemma
\ref{lem:gaussian_packets}(1), the kernel of $\mathcal{P}_{0}(Z)$
is $\langle\psi_{W},\psi_{V}\rangle$, and the identity $\int\psi_{(w,\zeta)}(y)\,\frac{d\zeta}{(2\pi)^{n}}=\pi^{-n/4}(\det S)^{1/4}\delta_{w}(y)$
gives $f(Z)\int\langle\psi_{(w,\zeta)},\psi_{V}\rangle\frac{d\zeta}{(2\pi)^{n}}=\psi_{V}(w)$,
which extends (\ref{eq:gaussian_fiber}) to every $V$. Hence $(\mathcal{T}_{Z}u)(V)=\langle\psi_{V},u\rangle$,
and Lemma \ref{lem:gaussian_packets}(2) shows that $\mathcal{T}_{Z}$
is an isometry onto $\mathrm{Ran}\,\mathcal{P}_{0}(Z)$: this gives
the second and third identities. For the last assertion, a linear
symplectic change of variables, of determinant one, and a change of
gauge, equal to one on the diagonal, reduce the computation to $Z=i\mathrm{Id}$.
As in the proof of Proposition \ref{prop:tangent_model}, the Fourier
transform in $w$, with dual variable $t$, and the translation $r=\zeta-t$
give $\Delta_{i\mathrm{Id}}=\mathrm{Id}_{L^{2}(\mathbb{R}^{n}_{t})}\otimes H$,
with $H=\sum_{j}(-\partial^{2}_{r_{j}}+r^{2}_{j})$, and $\mathcal{P}_{k}(i\mathrm{Id})=\mathrm{Id}\otimes p_{k}$,
where $p_{k}=\sum_{|\alpha|=k}|h_{\alpha}\rangle\langle h_{\alpha}|$
and the $h_{\alpha}$ are the normalized Hermite functions. Its kernel
with respect to $dW$ at $(W,W)$ is $(2\pi)^{-n}\int p_{k}(\zeta-t,\zeta-t)\,dt=(2\pi)^{-n}\sum_{|\alpha|=k}\|h_{\alpha}\|^{2}$,
that is, $\binom{n+k-1}{k}$ with respect to $\nu_{0}$. 
\end{proof}

The following lemma explains why these identities, which hold for
every $Z$, imply cancellations when the metric varies. A \textbf{linear
field of tangent data} at $Z_{0}\in\mathbb{H}_{n}$ is a linear map
$\dot{Z}:\mathbb{R}^{2n}\to\mathrm{Sym}_{n}(\mathbb{C})=T_{Z_{0}}\mathbb{H}_{n}$.
It is not a field of metrics: $Z_{0}+\dot{Z}(W)$ leaves $\mathbb{H}_{n}$
for large $W$, and we only use its formal first jets. Let $\Delta^{0}:=\Delta_{Z_{0}}$,
$R^{0}(z):=(z-\Delta^{0})^{-1}$, $\mathcal{P}^{0}_{k}:=\mathcal{P}_{k}(Z_{0})$,
$f^{0}:=f(Z_{0})$ and $\Gamma_{k}:=\{z\in\mathbb{C}:\ |z-\lambda_{k}|=1\}$.
We use three constructions, defined for $Z\in\mathbb{H}_{n}$: 
\[
\begin{aligned} & \text{(C1)}\ \ \mathcal{P}_{k}(Z)=\frac{1}{2\pi i}\oint_{\Gamma_{k}}(z-\Delta_{Z})^{-1}dz,\qquad\text{(C2)}\ \ (\Delta_{Z}-\lambda_{k})\mathcal{P}_{k}(Z),\\
 & \text{(C3)}\ \ \mathcal{P}_{0}(Z)f(Z)\pi^{\circ}\pi_{*}f(Z)\mathcal{P}_{0}(Z)-\mathcal{P}_{0}(Z).
\end{aligned}
\]
Their \textbf{first jets} along $\dot{Z}$ are defined by Leibniz'
rule from those of the factors, 
\begin{equation}
\Delta_{1}:=\nabla^{*}\big(dK(Z_{0})\cdot\dot{Z}\big)\nabla,\qquad\mathcal{P}_{k,1}:=\frac{1}{2\pi i}\oint_{\Gamma_{k}}R^{0}(z)\Delta_{1}R^{0}(z)\,dz,\qquad f_{1}:=df(Z_{0})\cdot\dot{Z},\label{eq:first_jets}
\end{equation}
where $dK(Z_{0})\cdot\dot{Z}$ and $f_{1}$ are functions of $W$,
linear in $W$. These operators are continuous from $\mathcal{S}(\mathbb{R}^{2n})$
to $\mathcal{S}'(\mathbb{R}^{2n})$, and the compositions which appear
in the jets of (C1)--(C3) are defined: after the changes of variables
of the proof of Proposition \ref{prop:frozen_identities}, $\Delta^{0}$
becomes an harmonic oscillator in $r$, so that $R^{0}(z)$ preserves
$\mathcal{S}(\mathbb{R}^{2n})$; the kernels of $\mathcal{P}^{0}_{k}$
and $\mathcal{P}_{k,1}$ are polynomials times Gaussians in $W-V$,
up to the magnetic phase; $\pi_{*}f^{0}\mathcal{P}^{0}_{0}$ maps
$\mathcal{S}(\mathbb{R}^{2n})$ into $\mathcal{S}(\mathbb{R}^{n})$,
and $\mathcal{P}^{0}_{0}f^{0}\pi^{\circ}$ is defined on $\mathcal{S}(\mathbb{R}^{n})$
by its kernel. We do not use any other formal product. If $\dot{Z}=\delta$
is constant, the first jet of a construction $F$ is the derivative
$\frac{d}{dt}F(Z_{0}+t\delta)|_{t=0}$, by the resolvent identity.
The residue theorem gives 
\begin{equation}
\mathcal{P}_{k,1}=\sum_{j\neq k}\frac{\mathcal{P}^{0}_{j}\Delta_{1}\mathcal{P}^{0}_{k}+\mathcal{P}^{0}_{k}\Delta_{1}\mathcal{P}^{0}_{j}}{\lambda_{k}-\lambda_{j}},\label{eq:P_k1}
\end{equation}
a finite sum, since $\Delta_{1}$ is polynomial of degree at most
$3$ in the variables and operators of the guiding center $t$ and
of the cyclotron motion $r$, and only connects finitely many cyclotron
levels to a fixed one. In particular $\mathcal{P}_{k,1}=\mathcal{P}^{0}_{k}\mathcal{P}_{k,1}+\mathcal{P}_{k,1}\mathcal{P}^{0}_{k}$,
the first jet of $\mathcal{P}^{2}_{k}=\mathcal{P}_{k}$.

Two symmetries of the tangent models are used. For $\tau=(u,\alpha)\in\mathbb{R}^{2n}$,
the \textbf{magnetic translation} $(T_{\tau}F)(W):=e^{i\alpha\cdot w}F(W-\tau)$
is unitary and commutes with $\nabla$, hence with every $\Delta_{Z}$;
for a multiplication operator, $T_{\tau}m_{a}T^{-1}_{\tau}=m_{a(\cdot-\tau)}$;
and $T_{\tau}\pi^{\circ}=\pi^{\circ}t_{\tau}$, $\pi_{*}T_{\tau}=t_{\tau}\pi_{*}$,
with $(t_{\tau}\varphi)(w):=e^{i\alpha\cdot w}\varphi(w-u)$. The
\textbf{reflection} $(\mathsf{R}F)(W):=F(-W)$ satisfies $\mathsf{R}\nabla\mathsf{R}=-\nabla$,
commutes with every $\Delta_{Z}$, and $\mathsf{R}\pi^{\circ}\pi_{*}\mathsf{R}=\pi^{\circ}\pi_{*}$.

\begin{cBoxB}{}
\begin{lem}
\label{lem:tangent_models}\textbf{(Tangent models)} Let $\dot{Z}$
be a linear field of tangent data at $Z_{0}\in\mathbb{H}_{n}$ and
$k\in\mathbb{N}_{0}$.

(1) (Parity) The first jets $F_{1}$ of (C1)--(C3) satisfy $\mathsf{R}F_{1}\mathsf{R}=-F_{1}$.
In particular, the kernel of $\mathcal{P}_{k,1}$ vanishes at $(0,0)$.

(2) (Translations and Schur's lemma) The first jets of (C2) and (C3)
vanish. Equivalently, 
\[
\mathcal{P}^{0}_{k}\Delta_{1}\mathcal{P}^{0}_{k}=0,\qquad(\Delta^{0}-\lambda_{k})\mathcal{P}_{k,1}=-\Delta_{1}\mathcal{P}^{0}_{k},
\]
and the first jet of the Gram defect $\mathcal{T}_{Z}\mathcal{T}^{\dagger}_{Z}-\mathcal{P}_{0}(Z)$
vanishes. 
\end{lem}

\end{cBoxB}

\begin{proof}
Since $T_{\tau}$ and $\mathsf{R}$ commute with the frozen operators
$\Delta^{0}$, $R^{0}(z)$, $\mathcal{P}^{0}_{k}$, $f^{0}$ and $\pi^{\circ}\pi_{*}$,
and conjugate the multiplication by a function $a$ to the multiplication
by $a(\cdot-\tau)$ and $a(-\cdot)$, Leibniz' rule gives $T_{\tau}F_{1}[\dot{Z}]T^{-1}_{\tau}=F_{1}[\dot{Z}(\cdot-\tau)]$
and $\mathsf{R}F_{1}[\dot{Z}]\mathsf{R}=F_{1}[\dot{Z}(-\cdot)]$.
As $\dot{Z}$ is linear, $\dot{Z}(-\cdot)=-\dot{Z}$ and $\dot{Z}(\cdot-\tau)=\dot{Z}-\dot{Z}(\tau)$.

(1) Hence $\mathsf{R}F_{1}\mathsf{R}=F_{1}[-\dot{Z}]=-F_{1}$. The
kernel of $\mathcal{P}_{k,1}$ is smooth, and odd under $(W,V)\mapsto(-W,-V)$.

(2) \emph{Commutation.} Let $F$ be (C2), or (C3); in the latter case,
$k=0$. By Proposition \ref{prop:frozen_identities}, $F$ vanishes
on $\mathbb{H}_{n}$, so that its jet $F_{1}[\dot{Z}(\tau)]$ along
the constant field $\dot{Z}(\tau)$, which is its derivative along
the curve $t\mapsto Z_{0}+t\dot{Z}(\tau)$, vanishes. Hence $T_{\tau}F_{1}T^{-1}_{\tau}=F_{1}$
for every $\tau$, and $\mathcal{P}^{0}_{k}F_{1}\mathcal{P}^{0}_{k}$
commutes with all the magnetic translations.

\emph{Schur's lemma.} In the variables $(t,r)$ of the proof of Proposition
\ref{prop:frozen_identities}, $\mathrm{Ran}\,\mathcal{P}^{0}_{k}=L^{2}(\mathbb{R}^{n}_{t})\otimes E_{k}$,
where $E_{k}$ is spanned by the Hermite functions $h_{\alpha}(r)$,
$|\alpha|=k$, and the magnetic translations act by $\varpi(\tau)\otimes\mathrm{Id}_{E_{k}}$,
where $\varpi(\tau)$ is a translation composed with a modulation
of $L^{2}(\mathbb{R}^{n}_{t})$, up to a constant phase: this is the
Schrödinger representation of the Heisenberg group, which is irreducible.
Let $\kappa\in\mathcal{S}'(\mathbb{R}^{2n}_{t,t'})\otimes\mathrm{End}(E_{k})$
be the kernel of $\mathcal{P}^{0}_{k}F_{1}\mathcal{P}^{0}_{k}$. The
invariance under the modulations gives $(t_{i}-t'_{i})\kappa=0$ for
every $i$, so that $\kappa$ is supported by the diagonal and has
no transverse derivatives of $\delta$: $\kappa=m(t)\delta(t-t')$.
The invariance under the translations makes $m$ constant. Hence $\mathcal{P}^{0}_{k}F_{1}\mathcal{P}^{0}_{k}=\mathrm{Id}\otimes M$,
with $M\in\mathrm{End}(E_{k})$.

\emph{Parity.} The reflection $\mathsf{R}$ commutes with the changes
of variables, and $h_{\alpha}(-r)=(-1)^{|\alpha|}h_{\alpha}(r)$,
so that $\mathsf{R}$ acts on $\mathrm{Ran}\,\mathcal{P}^{0}_{k}$
by $(t\mapsto-t)\otimes(-1)^{k}$, which commutes with $\mathrm{Id}\otimes M$.
By (1), $\mathsf{R}$ also anticommutes with $\mathcal{P}^{0}_{k}F_{1}\mathcal{P}^{0}_{k}$;
hence $M=0$.

\emph{Compression.} For (C2), $F=\mathcal{P}_{k}G\mathcal{P}_{k}$
with $G=\Delta_{Z}-\lambda_{k}$, and for (C3), $F=\mathcal{P}_{0}G\mathcal{P}_{0}$
with $G=f\pi^{\circ}\pi_{*}f-1$. Let $G_{0}$ and $G_{1}$ be the
value and the first jet of $G$ at $Z_{0}$. Since $\mathcal{P}^{0}_{k}G_{0}\mathcal{P}^{0}_{k}=F(Z_{0})=0$
and $\mathcal{P}_{k,1}=\mathcal{P}^{0}_{k}\mathcal{P}_{k,1}+\mathcal{P}_{k,1}\mathcal{P}^{0}_{k}$,
we get $\mathcal{P}_{k,1}G_{0}\mathcal{P}^{0}_{k}=\mathcal{P}^{0}_{k}\mathcal{P}_{k,1}G_{0}\mathcal{P}^{0}_{k}$
and $\mathcal{P}^{0}_{k}G_{0}\mathcal{P}_{k,1}=\mathcal{P}^{0}_{k}G_{0}\mathcal{P}_{k,1}\mathcal{P}^{0}_{k}$,
so that Leibniz' rule gives $F_{1}=\mathcal{P}^{0}_{k}F_{1}\mathcal{P}^{0}_{k}=0$.
For (C2), $F_{1}=(\Delta^{0}-\lambda_{k})\mathcal{P}_{k,1}+\Delta_{1}\mathcal{P}^{0}_{k}$
and $\mathcal{P}^{0}_{k}F_{1}\mathcal{P}^{0}_{k}=\mathcal{P}^{0}_{k}\Delta_{1}\mathcal{P}^{0}_{k}$,
which gives the two displayed identities. 
\end{proof}

Thus the first-order variation of the metric only moves the frozen
model along $\mathbb{H}_{n}$, on which the identities (\ref{eq:frozen_identities})
hold. The invariance under the magnetic translations and the compression
by $\mathcal{P}^{0}_{k}$ cancel the whole first jet of (C2) and (C3);
the parity alone only cancels the value of the first jet of (C1) on
the diagonal. The kernels of the frozen operators are best read in
a gauge centered at the second variable: the polynomial weights then
do not grow with the number of derivatives.

\begin{cBoxB}{}
\begin{lem}
\label{lem:frozen_kernels}\textbf{(Frozen kernels in centered gauges)}
Let $Z_{0}$ lie in a compact subset of $\mathbb{H}_{n}$, $k\in\mathbb{N}_{0}$,
and $\dot{Z}$ a linear field of tangent data at $Z_{0}$ with $|\dot{Z}(W)|\leq\varepsilon|W|$,
$\varepsilon\leq1$. Let $\mathcal{K}^{0}_{k}$ and $\mathcal{K}^{1}_{k}$
be the kernels of $\mathcal{P}^{0}_{k}$ and $\mathcal{P}_{k,1}$.
There is $c>0$ and, for every multi-index $\beta$ in the variables
$W=(w,\zeta)$, $C_{\beta}>0$ such that, for $W,V=(v,\zeta_{V})\in\mathbb{R}^{2n}$,
\begin{equation}
\begin{aligned}\left|\partial^{\beta}_{W}\left(e^{-i\zeta_{V}\cdot(w-v)}\mathcal{K}^{0}_{k}(W,V)\right)\right| & \leq C_{\beta}e^{-c|W-V|^{2}},\\
\left|\partial^{\beta}_{W}\left(e^{-i\zeta_{V}\cdot(w-v)}\mathcal{K}^{1}_{k}(W,V)\right)\right| & \leq C_{\beta}\,\varepsilon\langle V\rangle e^{-c|W-V|^{2}}.
\end{aligned}
\label{eq:frozen_kernels}
\end{equation}
\end{lem}

\end{cBoxB}

\begin{proof}
For an operator $X$ with kernel $X(W,V)$, the kernel $X_{V}$ of
$T^{-1}_{V}XT_{V}$ satisfies 
\[
X_{V}(W-V,0)=e^{-i\zeta_{V}\cdot(w-v)}X(W,V).
\]
For $X=\mathcal{P}^{0}_{k}$, $T^{-1}_{V}XT_{V}=\mathcal{P}^{0}_{k}$,
whose kernel at $(U,0)$ is a polynomial in $U$ times a Gaussian,
with coefficients bounded for $Z_{0}$ in a compact set. For $X=\mathcal{P}_{k,1}$,
the covariance of the proof of Lemma \ref{lem:tangent_models} gives
\[
T^{-1}_{V}XT_{V}\eq{\text{covariance}}\mathcal{P}_{k,1}[\dot{Z}(\cdot+V)]\eq{\dot{Z}\text{ linear}}\mathcal{P}_{k,1}[\dot{Z}]+\mathcal{P}_{k,1}[\dot{Z}(V)].
\]
By (\ref{eq:P_k1}), the first term is a fixed finite sum of operators
$\mathcal{P}^{0}_{j}\Delta_{1}\mathcal{P}^{0}_{k}$ and $\mathcal{P}^{0}_{k}\Delta_{1}\mathcal{P}^{0}_{j}$,
whose kernels at $(U,0)$ are $O(\varepsilon)$ times polynomials
in $U$ times Gaussians, since the coefficient of $\Delta_{1}$ is
linear. The second one is the derivative of $\mathcal{P}_{k}(Z)$
along the constant variation $\dot{Z}(V)$, of size $O(\varepsilon|V|)$;
its kernel at $(U,0)$ is again a polynomial times a Gaussian. These
kernels are polynomial--Gaussian in all the variables $U=(u,\zeta)$,
so that each derivative costs a polynomial in $W-V$, and never a
power of $V$; the polynomials are absorbed by decreasing $c$. 

\emph{Explicit kernels.} The polynomial--Gaussian structure is explicit.
For $Z=\Gamma+iS\in\mathbb{H}_{n}$, the linear map $A_{Z}(w,\zeta):=(S^{1/2}w,S^{-1/2}(\zeta-\Gamma w))$
is symplectic, $A^{*}_{Z}g_{i\mathrm{Id}}=g_{Z}$, and $A^{*}_{Z}(\zeta\cdot dw)=\zeta\cdot dw-d\phi_{Z}$,
with $\phi_{Z}(W):=\frac{1}{2}w\cdot\Gamma w$. Hence $\Delta_{Z}=e^{i\phi_{Z}}A^{\circ}_{Z}\Delta_{i\mathrm{Id}}(A^{\circ}_{Z})^{-1}e^{-i\phi_{Z}}$
and, since $\det A_{Z}=1$, $\mathcal{K}_{k}(Z)(W,V)=e^{i\phi_{Z}(W)-i\phi_{Z}(V)}\mathcal{K}_{k}(i\mathrm{Id})(A_{Z}W,A_{Z}V)$,
where $\mathcal{K}_{k}(Z)$ is the kernel of $\mathcal{P}_{k}(Z)$.
By covariance under the magnetic translations, $\mathcal{K}_{k}(i\mathrm{Id})(W,V)=e^{\frac{i}{2}(\zeta+\zeta_{V})\cdot(w-v)}\mathfrak{k}_{k}(W-V)$,
where $\mathfrak{k}_{k}$ is a polynomial times $e^{-|U|^{2}/4}$,
and $\mathfrak{k}_{0}(U)=e^{-|U|^{2}/4}$ by \eqref{eq:flat_vertical_kernel}.
For $(w',\zeta')=A_{Z}W$ and $(v',\zeta'_{V})=A_{Z}V$, $(\zeta'+\zeta'_{V})\cdot(w'-v')=(\zeta+\zeta_{V})\cdot(w-v)-2\phi_{Z}(W)+2\phi_{Z}(V)$,
so that the phases cancel:
\begin{equation}
e^{-i\zeta_{V}\cdot(w-v)}\mathcal{K}_{k}(Z)(W,V)=e^{\frac{i}{2}(\zeta-\zeta_{V})\cdot(w-v)}\,\mathfrak{k}_{k}\big(A_{Z}(W-V)\big).\label{eq:frozen_kernel_explicit}
\end{equation}
The right-hand side only depends on $W-V$, and smoothly on $Z$.
Its derivative along the constant variation $\dot{Z}(V)$ is the same
phase times $\nabla\mathfrak{k}_{k}(A_{Z_{0}}(W-V))\cdot\big((dA_{Z_{0}}\cdot\dot{Z}(V))(W-V)\big)$,
a polynomial in $W-V$ times a Gaussian, of size $O(\varepsilon|V|)$:
this is the bound used above.
\end{proof}

Finally, the data of a normalized frame are tangent data, and the
normalizing symbol read in the frame is exactly the weight of the
frozen metric at every point.

\begin{cBoxB}{}
\begin{lem}
\label{lem:frame_data}\textbf{(The data of a normalized frame)} Let
$\rho\in T^{*}K^{\delta}_{j}$, $|W|\leq r_{\rho}$, $\sigma:=\Phi_{\rho}(W)$
and $y:=y_{\rho}+L_{\rho}w$. Let $S_{\sigma},\Gamma_{\sigma}$ be
the matrices of Lemma \ref{lem:normalized_frames}(3) at $\sigma$,
in the coordinates of $U_{j}$, and $Z_{\rho}(W):=L_{\rho}(\Gamma_{\sigma}+iS_{\sigma})L_{\rho}$.

(1) $\hat{G}_{\rho}(W)$ is the matrix of $g_{Z_{\rho}(W)}$. The
matrices $Z_{\rho}(W)$ lie in a compact subset of $\mathbb{H}_{n}$,
independent of $h$, $j$ and $\rho$, and $|\partial^{k}Z_{\rho}(W)|\leq C_{k}\varepsilon^{k}_{\rho}$
for $k\geq1$.

(2) The normalizing symbol read in the frame, 
\begin{equation}
\hat{f}_{\rho}(W):=f_{0}(\sigma)\big(J_{G}(y)D_{\rho}\big)^{-1/2},\label{eq:frame_weight}
\end{equation}
is the weight of $Z_{\rho}(W)$: $\hat{f}_{\rho}(W)=f(Z_{\rho}(W))$.

(3) Let $\dot{Z}_{\rho}(W):=dZ_{\rho}(0)\cdot W$, a linear field
of tangent data at $Z_{\rho}(0)$ with $|\dot{Z}_{\rho}(W)|\leq C\varepsilon_{\rho}|W|$.
Then 
\[
\hat{G}_{\rho}(W)^{-1}=\hat{G}_{\rho}(0)^{-1}+B^{1}_{\rho}(W)+B^{2}_{\rho}(W),\qquad\hat{f}_{\rho}(W)=\hat{f}_{\rho}(0)+f_{1,\rho}(W)+f'_{\rho}(W),
\]
with $B^{1}_{\rho}:=dK(Z_{\rho}(0))\cdot\dot{Z}_{\rho}$, so that
$\hat{B}_{\rho}=B^{1}_{\rho}+B^{2}_{\rho}$ in (\ref{eq:frame_operator}),
and $f_{1,\rho}:=df(Z_{\rho}(0))\cdot\dot{Z}_{\rho}$, and, for every
multi-index $\gamma$, $|\partial^{\gamma}B^{2}_{\rho}(W)|+|\partial^{\gamma}f'_{\rho}(W)|\leq C_{\gamma}\varepsilon^{2}_{\rho}\langle W\rangle^{2}$. 
\end{lem}

\end{cBoxB}

\begin{proof}
(1) By the proof of Lemma \ref{lem:normalized_frames}(3) at $\sigma$,
$(g_{h})_{\sigma}(\delta y,\delta\eta)=\delta y\cdot S_{\sigma}\delta y+(\delta\eta-\Gamma_{\sigma}\delta y)\cdot S^{-1}_{\sigma}(\delta\eta-\Gamma_{\sigma}\delta y)$.
With $\delta y=L_{\rho}\delta w$ and $\delta\eta=L^{-1}_{\rho}\delta\zeta$,
this is $|\delta W|^{2}_{S,\Gamma}$ with $S=L_{\rho}S_{\sigma}L_{\rho}$
and $\Gamma=L_{\rho}\Gamma_{\sigma}L_{\rho}$. By Lemma \ref{lem:normalized_frames}(3)
and (\ref{eq:frame_variation}), $Z_{\rho}(0)=\hat{\Gamma}_{\rho}+i\hat{S}_{\rho}$
lies in a compact set, with $\hat{S}_{\rho}\geq C^{-1}$, and $|Z_{\rho}(W)-Z_{\rho}(0)|\leq C\varepsilon_{\rho}|W|\leq Cc_{1}$;
decreasing $c_{1}$ if necessary, $Z_{\rho}(W)$ lies in a compact
subset of $\mathbb{H}_{n}$. On such a set, the map $Z\mapsto g_{Z}$
is a diffeomorphism onto its image, so that (\ref{eq:frame_geometry})
gives the bounds on the derivatives.

(2) The matrix of $G_{H}(\sigma)$ in the coordinates $y$ is $S_{\sigma}$,
so that $\det_{G}G_{H}(\sigma)=\det S_{\sigma}/J_{G}(y)^{2}$ and,
by (\ref{eq:normalizing_symbol}), $f_{0}(\sigma)=\pi^{n/4}(\det S_{\sigma})^{-1/4}J_{G}(y)^{1/2}$.
Since $D_{\rho}=\det L_{\rho}$, $\hat{f}_{\rho}(W)=\pi^{n/4}(D^{2}_{\rho}\det S_{\sigma})^{-1/4}=\pi^{n/4}\det(L_{\rho}S_{\sigma}L_{\rho})^{-1/4}=f(Z_{\rho}(W))$.

(3) By (1) and (2), $\hat{G}_{\rho}(W)^{-1}=K(Z_{\rho}(W))$ and $\hat{f}_{\rho}(W)=f(Z_{\rho}(W))$,
where $K$ and $f$ are smooth on $\mathbb{H}_{n}$. The derivatives
of order $k$ of these compositions are $O(\varepsilon^{k}_{\rho})$
by (1), and $B^{1}_{\rho}$, $f_{1,\rho}$ are their first-order Taylor
terms at $0$. Taylor's formula gives $|\partial^{\gamma}B^{2}_{\rho}(W)|\leq C\varepsilon^{2}_{\rho}|W|^{2-|\gamma|}$
for $|\gamma|\leq1$, and $\partial^{\gamma}B^{2}_{\rho}=\partial^{\gamma}(K\circ Z_{\rho})=O(\varepsilon^{|\gamma|}_{\rho})=O(\varepsilon^{2}_{\rho})$
for $|\gamma|\geq2$; similarly for $f'_{\rho}$. 
\end{proof}

\section{Band structure of the spectrum}\label{sec:resol_bands}

The tangent models have the Landau levels $\lambda_{k}=n+2k$ as spectrum,
for every compatible metric (Proposition \ref{prop:tangent_model}).
We show that the spectrum of $\Delta:=\Delta_{g_{h}}$ below any fixed
energy lies in small neighborhoods of these levels, for every real
$h$ small enough and every $0\leq a_{g}\leq b_{g}$ (Theorem \ref{thm:band_structure}).
The proof only uses the normalized frames of Section \ref{sec:resol_infinity}
and a partition of unity at a fixed scale $s$ in these frames (Lemma
\ref{lem:landau_lower_bound}). The same estimate gives the essential
spectrum when $a_{g}>0$, for every $h\in(0,1]$ (Theorem \ref{thm:essential_spectrum}).
The widths of the bands, of order $h$ for every band, are proved
in Section \ref{sec:resol_second_order}, after the Combes--Thomas
estimates of Section \ref{sec:resol_CT}. These results hold for every
fixed band; only Sections \ref{sec:resol_program} and \ref{sec:resol_local_models}
are specific to the first band.

\begin{cBoxB}{}
\begin{lem}
\label{lem:landau_lower_bound}\textbf{(Lower bound away from the
Landau levels)} Let $\lambda\in\mathbb{R}$ with $d_{0}:=\mathrm{dist}(\lambda,\{\lambda_{k}:\ k\in\mathbb{N}_{0}\})>0$.
There are $s\geq1$ and $\delta_{0},C_{0}>0$, which only depend on
$d_{0}$, $|\lambda|$ and the constants of Lemma \ref{lem:normalized_frames},
such that, for every $h\in(0,1]$ and every $u\in C^{\infty}_{c}(Y)$
supported in the open set $Y_{s,\delta_{0}}:=\{\rho\in Y:\ \varepsilon_{\rho}<\delta_{0}/s\}$,
\begin{equation}
\frac{d^{2}_{0}}{8}\left\Vert u\right\Vert ^{2}\leq(2+C_{0})\left\Vert (\Delta-\lambda)u\right\Vert ^{2}.\label{eq:landau_lower_bound}
\end{equation}
The constants can be chosen uniformly for $|\lambda|\leq L$ and $d_{0}\geq d$,
for given $L,d>0$. 
\end{lem}

\end{cBoxB}

\begin{proof}
The idea is to glue the invertibility of the tangent models. In the
frame of a point $\rho_{c}$, $\Delta-\lambda$ is a perturbation
of relative size $O(\varepsilon_{\rho_{c}}s)$ of $\Delta^{0}_{\rho_{c}}-\lambda$,
whose inverse has norm at most $d^{-1}_{0}$, by (\ref{eq:relative_bound}).
A partition of unity at a large fixed scale $s$ glues these local
bounds, at the cost of commutators of order $s^{-1}$.

Let $C\geq1$ be the constant of Lemma \ref{lem:normalized_frames}(2),
$s\geq1$ and $0<\delta_{0}\leq c_{1}/(8C^{3})$ to be chosen. Let
$(\rho_{c})$ be a maximal $s$-separated family in $Y_{s,\delta_{0}}$
for $d$; since $\varepsilon_{\rho_{c}}s<\delta_{0}$, we have $8C^{3}s<r_{\rho_{c}}$.
Let $\psi\in C^{\infty}_{c}([0,2C))$ be equal to $1$ on $[0,C]$,
and $\phi_{c}:=\psi(|\Phi^{-1}_{\rho_{c}}(\cdot)|/s)$: it is supported
in $\Phi_{\rho_{c}}(B(0,2Cs))$ and equal to $1$ on $B_{d}(\rho_{c},s)$,
by Lemma \ref{lem:normalized_frames}(2), so that $\sum_{c}\phi^{2}_{c}\geq1$
on $Y_{s,\delta_{0}}$. At the scale $s$, let $\theta_{c}:=\phi_{c}F(\sum_{c'}\phi^{2}_{c'})$,
with $F$ smooth, $F(t)=t^{-1/2}$ for $t\geq1$ and $tF(t)^{2}\leq1$;
then $\sum_{c}\theta^{2}_{c}=1$ on $Y_{s,\delta_{0}}$ and $\sum_{c}\theta^{2}_{c}\leq1$.
Each $\phi_{c}$ satisfies $|d\phi_{c}|_{g_{h}}\leq C/s$ and $|\Delta_{\mathrm{LB}}\phi_{c}|\leq C/s^{2}+C\varepsilon_{\rho_{c}}/s\leq C/s^{2}$,
where $\Delta_{\mathrm{LB}}=d^{\dagger}d=-\sum\partial_{\alpha}\hat{G}^{\alpha\beta}_{\rho_{c}}\partial_{\beta}$
on functions, computed in the frame of $\rho_{c}$ itself, by (\ref{eq:frame_geometry}).
These bounds are intrinsic: $|d\phi_{c'}|_{g_{h}}$ and $\Delta_{\mathrm{LB}}\phi_{c'}$
may be computed in the frame of $\rho_{c'}$ itself, so that they
hold for every $c'$, whatever the charts of the frames, which gives
the bounds on $\theta_{c}$ below. The multiplicity of the supports
is bounded by volume comparison: if the supports of $\phi_{c}$ and
$\phi_{c'}$ meet, then $d(\rho_{c},\rho_{c'})\leq4C^{2}s$; the balls
$B_{d}(\rho_{c'},s/2)$ are disjoint and contained in $B_{d}(\rho_{c},(4C^{2}+1)s)$,
and $\mu(B_{d}(\sigma,t))$ is comparable to $t^{2n}$ for $0<t\leq r_{\sigma}/C$,
by Lemma \ref{lem:normalized_frames}(1),(2) and $\Phi^{*}_{\sigma}\mu=dW$.
Hence the multiplicity is at most $N$, and $|d\theta_{c}|_{g_{h}}\leq C/s$,
$|\Delta_{\mathrm{LB}}\theta_{c}|\leq C/s^{2}$, with $N$ and $C$
independent of $s$, $\delta_{0}$ and $c$.

Let $v:=\theta_{c}u$, supported in $\Phi_{\rho_{c}}(B(0,2Cs))$.
Since $\Delta^{0}_{\rho_{c}}$ is self-adjoint with spectrum $\{\lambda_{k}\}$,
$\left\Vert (\Delta^{0}_{\rho_{c}}-\lambda)U_{\rho_{c}}v\right\Vert \geq d_{0}\left\Vert v\right\Vert $.
By (\ref{eq:frame_operator}) and (\ref{eq:relative_bound}) with
the radius $2Cs$, and with $\tau:=C'\varepsilon_{\rho_{c}}s\leq C'\delta_{0}$,
\[
\left\Vert (\Delta-\lambda)v\right\Vert \ineqs{\ref{eq:frame_operator},\ref{eq:relative_bound}}(1-\tau)\left\Vert (\Delta^{0}_{\rho_{c}}-\lambda)U_{\rho_{c}}v\right\Vert -\tau(1+|\lambda|)\left\Vert v\right\Vert \ineqs{\tau\leq C'\delta_{0}}\frac{d_{0}}{2}\left\Vert v\right\Vert ,
\]
if $\delta_{0}$ is small enough, depending only on $d_{0}$ and $|\lambda|$.
Next, $(\Delta-\lambda)\theta_{c}u=\theta_{c}(\Delta-\lambda)u+[\Delta,\theta_{c}]u$,
with $|[\Delta,\theta_{c}]u|\leq2|d\theta_{c}||Du|+|\Delta_{\mathrm{LB}}\theta_{c}||u|$.
Summing over $c$, 
\[
\frac{d^{2}_{0}}{4}\left\Vert u\right\Vert ^{2}\ineq{\sum_{c}\theta^{2}_{c}=1}\sum_{c}\left\Vert (\Delta-\lambda)\theta_{c}u\right\Vert ^{2}\ineq{\text{commutators}}2\left\Vert (\Delta-\lambda)u\right\Vert ^{2}+\frac{C_{0}}{s^{2}}\left(\left\Vert Du\right\Vert ^{2}+\left\Vert u\right\Vert ^{2}\right),
\]
with $C_{0}$ independent of $s$ and $\delta_{0}$, and $\left\Vert Du\right\Vert ^{2}=\langle\Delta u,u\rangle\leq\left\Vert (\Delta-\lambda)u\right\Vert ^{2}+(|\lambda|+1)\left\Vert u\right\Vert ^{2}$.
We first choose $s$ such that $C_{0}(|\lambda|+2)/s^{2}\leq d^{2}_{0}/8$,
then $\delta_{0}$; this gives (\ref{eq:landau_lower_bound}). These
choices only depend on upper bounds for $|\lambda|$ and $d^{-1}_{0}$. 
\end{proof}

\begin{cBoxB}{}
\begin{thm}
\label{thm:band_structure}\textbf{(Isolation of the bands)} Let $0\leq a_{g}\leq b_{g}$,
$L>0$ and $d_{0}\in(0,1]$. There is $h_{1}>0$ such that, for every
real $h\in(0,h_{1}]$, 
\begin{equation}
\sigma(\Delta_{g_{h}})\cap[0,L]\subset\bigcup_{k\in\mathbb{N}_{0}}\left[\lambda_{k}-d_{0},\,\lambda_{k}+d_{0}\right].\label{eq:band_isolation}
\end{equation}
\end{thm}

\end{cBoxB}

\begin{proof}
Let $s,\delta_{0},C_{0}$ be the constants of Lemma \ref{lem:landau_lower_bound},
chosen uniformly for $|\lambda|\leq L$ and $\mathrm{dist}(\lambda,\{\lambda_{k}\})\geq d_{0}$.
Let $h_{1}:=(\delta_{0}/(2s))^{2}$. For $h\leq h_{1}$ and every
$\rho\in Y$, we have $\varepsilon_{\rho}\leq h^{1/2}<\delta_{0}/s$,
so that $Y_{s,\delta_{0}}=Y$ and (\ref{eq:landau_lower_bound}) holds
for every $u\in C^{\infty}_{c}(Y)$. Since $g_{h}$ is complete and
the magnetic Laplacian is nonnegative, $\Delta$ is essentially self-adjoint
on $C^{\infty}_{c}(Y)$ \cite{shubin_01_essential}, so that (\ref{eq:landau_lower_bound})
extends to $\mathrm{Dom}(\Delta)$, and the self-adjoint operator
$\Delta-\lambda$ is invertible. Hence $\lambda\notin\sigma(\Delta)$
for $\lambda\in[0,L]$ at distance larger than $d_{0}$ from the Landau
levels. Only the bound $\varepsilon_{\rho}\leq h^{1/2}$ is used,
so that the case $a_{g}=0$ is included. 
\end{proof}

\begin{cBoxB}{}
\begin{cor}
\label{cor:gap_dilated}\textbf{(Band projectors)} Let $0\leq a_{g}\leq b_{g}$
and $k\in\mathbb{N}_{0}$. For every real $h\in(0,h_{1}]$, with $h_{1}$
given by Theorem \ref{thm:band_structure} for $L=\lambda_{k}+2$
and $d_{0}=\frac{1}{2}$, the circle $\Gamma_{k}=\{|z-\lambda_{k}|=1\}$
lies at distance at least $\frac{1}{2}$ from $\sigma(\Delta_{g_{h}})$,
and we denote by 
\begin{equation}
P^{(h)}_{k}:=\mathbf{1}_{[\lambda_{k}-1,\lambda_{k}+1]}(\Delta_{g_{h}})=\frac{1}{2\pi i}\oint_{\Gamma_{k}}(z-\Delta_{g_{h}})^{-1}dz,\qquad P^{(h)}_{0}=\mathbf{1}_{[0,n+1]}(\Delta_{g_{h}}),\label{eq:def_P0_h}
\end{equation}
the spectral projector on the band $k$. Moreover, for $d_{0}\in(0,1)$
and $h\leq h_{1}$ given by Theorem \ref{thm:band_structure} for
$L=n+3$, $\Delta_{g_{h}}$ has the spectral gap $(n+d_{0},n+2-d_{0})$,
in the sense of Definition \ref{def:Friedrichs_spectral_gap} below,
with $P_{0}=P^{(h)}_{0}$. 
\end{cor}

\end{cBoxB}

We write $K^{(k)}_{\nu}(\rho,\rho'):=\langle\delta_{\rho}|P^{(h)}_{k}\delta_{\rho'}\rangle$
for the kernel of $P^{(h)}_{k}$ with respect to $\nu$, and $K_{\nu}:=K^{(0)}_{\nu}$.
\begin{rem}
\label{rem:band_structure_literature}\textbf{(General compatible
metrics)} For a general metric $g$ on $Y$ compatible with $\Omega$
such that $(Y,g)$ has bounded geometry, the spectral analysis of
$\Delta_{g,p}$ as $p\to\infty$, $p$ integer, is due to Kordyukov,
Ma and Marinescu \cite{kordyukov_ma_marinescu2019bounded} and Kordyukov
\cite{kordyukov2022spectral_bounded}, after Guillemin and Uribe \cite{guillemin_1988_laplace}
in the compact case. By Proposition \ref{prop:dilation_unitary},
it applies to the dilated metrics $g_{h}$ with $h=1/p$: there is
$C>0$ such that $\sigma(\Delta_{g_{h}})\subset[n-Ch,n+Ch]\cup[n+2-Ch,+\infty)$
for every integer $p\geq1$, and, for every $E>0$, $\sigma(\Delta_{g_{h}})\cap[0,E]\subset\bigcup_{k}[\lambda_{k}-C_{E}h^{1/4},\lambda_{k}+C_{E}h^{1/4}]$.
Indeed, $\Delta_{g_{h}}$ is unitarily equivalent to $H_{p}:=\frac{1}{p}\Delta_{g,p}$.
This is the operator $\frac{1}{p}\Delta^{L^{p}}$ of \cite{kordyukov_ma_marinescu2019bounded,kordyukov2022spectral_bounded}
for the line bundle $L=Y\times\mathbb{C}$ with the connection $d-i\mathcal{A}$,
whose $p$-th power is $Y\times\mathbb{C}$ with $D_{p}$, and with
a trivial auxiliary bundle. Their assumptions hold, since $(Y,g)$
has bounded geometry and the curvature $R^{L}=-i\Omega$ has bounded
covariant derivatives. With the normalization $\frac{i}{2\pi}R^{L}=\omega$
of \cite{kordyukov_ma_marinescu2019bounded}, we have $\omega=\frac{1}{2\pi}\Omega$,
hence $J_{0}=\frac{1}{2\pi}J$, the almost complex structure $J_{0}(-J^{2}_{0})^{-1/2}$
is $J$, $\tau=-\pi\,\mathrm{Tr}(J_{0}J)=n$ and $\mu_{0}=\inf_{u\neq0}\Omega(u,Ju)/\left\Vert u\right\Vert ^{2}_{g}=1$.
Thus \cite[Theorem 1.1]{kordyukov_ma_marinescu2019bounded} gives
$\sigma(\Delta_{g,p}-pn)\subset[-C,C]\cup[2p-C,+\infty)$ for every
$p\in\mathbb{Z}_{>0}$, which gives the first assertion after division
by $p$. In \cite{kordyukov2022spectral_bounded}, the magnetic field
is $B=iR^{L}=\Omega$. Since $\Omega(u,v)=g(Ju,v)$, the eigenvalues
of $B$ relative to $g$ are $\pm i$, and the union of the spectra
of the model operators is $\{\lambda_{k}\}$, by Proposition \ref{prop:tangent_model}.
The second assertion is then \cite[arXiv v1, Theorem 1.4]{kordyukov2022spectral_bounded}.
In the compact case, the band structure of all the Landau levels,
with an error $O(N^{-\epsilon})$ for every $\epsilon<\frac{1}{2}$,
is proved in \cite[Theorem 10.2.2]{faure-tsujii_prequantum_maps_12}
by a comparison with the harmonic oscillator in local charts; see
also \cite{charles2024landau} for the higher Landau levels. For the
metrics $g_{a_{g},b_{g}}$, Theorems \ref{thm:band_structure} and
\ref{thm:band_widths} give these results for every real $h$ small
enough, with the width $O(h)$ for every band and a local width $O(\varepsilon^{2}_{\rho})$.
For a general compatible metric of bounded geometry and $h=1/p$,
the first assertion gives the spectral gap $(n+Ch,n+2-Ch)$, and the
results of Section \ref{sec:resol_CT} apply, in particular Corollary
\ref{cor:P0_h_decay}. 
\end{rem}

\subsection{The essential spectrum}\label{subsec:resol_essential}

\begin{cBoxB}{}
\begin{thm}
\label{thm:essential_spectrum}\textbf{(Essential spectrum)} Let $a_{g}>0$
and $h\in(0,1]$; no integrality is required, and $h=1$ gives $\Delta_{g}$.
Then 
\[
\sigma_{\mathrm{ess}}(\Delta_{g_{h}})=\{n+2k:\ k\in\mathbb{N}_{0}\}.
\]
In particular, $\sigma(\Delta_{g_{h}})\subset[n,+\infty)$ by Lemma
\ref{lem:Bochner_Kodaira}, and for every $k\in\mathbb{N}_{0}$, $\sigma(\Delta_{g_{h}})\cap(n+2k,n+2k+2)$
consists of isolated eigenvalues of finite multiplicity, which can
only accumulate at the Landau levels. 
\end{thm}

\end{cBoxB}

In the isotropic case, $a_{g}=b_{g}\geq\frac{1}{2}>0$: Theorem \ref{thm:essential_spectrum}
holds on every closed manifold $M$, for every Riemannian metric $G$,
every torsion-free connection and every $h\in(0,1]$.
\begin{proof}
At fiber infinity, $\Delta$ is locally close to the tangent models,
whose spectrum is $\{n+2k\}$. Weyl sequences built from the eigenfunctions
of the tangent models at points which escape to infinity give the
Landau levels, and Lemma \ref{lem:landau_lower_bound} excludes Weyl
sequences at the other points.

We write $\Delta:=\Delta_{g_{h}}$ and $d:=d_{g_{h}}$. Since $a_{g}>0$,
$\kappa>0$, so that $\varepsilon_{\rho}=h^{1/2}R_{h}(\rho)^{-\kappa}\to0$
as $R_{h}(\rho)\to\infty$, and the sets $\{\varepsilon_{\rho}\geq t\}$,
$t>0$, are compact. The metric $g_{h}$ is complete and the magnetic
Laplacian is nonnegative, so $\Delta$ is essentially self-adjoint
on $C^{\infty}_{c}(Y)$ \cite{shubin_01_essential}. For $\chi\in C^{\infty}_{c}(Y)$,
the operators $\chi(\Delta+1)^{-1}$ and $[\Delta,\chi](\Delta+1)^{-1}$
are compact, by interior elliptic regularity and Rellich's theorem,
since $[\Delta,\chi]$ is a first order operator with compactly supported
coefficients.

Inclusion $\supset$. Let $\lambda=n+2k$, let $\rho_{m}$ be points
with $R_{h}(\rho_{m})\to\infty$, $\varepsilon_{m}:=\varepsilon_{\rho_{m}}$
and $s_{m}:=r_{\rho_{m}}=c_{1}/\varepsilon_{m}$. Let $\psi_{m}$
be a normalized eigenfunction of $\Delta^{0}_{\rho_{m}}$ for $\lambda$
with Gaussian decay, uniformly in $m$: $|\nabla^{l}\psi_{m}(W)|\leq Ce^{-c|W|^{2}}$
for $l\leq2$. In the transformed coordinates of Proposition \ref{prop:tangent_model},
take a Gaussian in $t$ times a Hermite function of degree $k$ in
the oscillator variable. Reversing the translation and Fourier transform
gives a Gaussian times a polynomial up to a quadratic phase. The symplectic
changes of coordinates have uniformly bounded matrices and inverses,
by Lemma~\ref{lem:normalized_frames}(3). Let $\chi\in C^{\infty}_{c}(B(0,1))$
be equal to $1$ on $B(0,\frac{1}{2})$, $\chi_{m}:=\chi(\cdot/s_{m})$
and $u_{m}:=U^{-1}_{\rho_{m}}(\chi_{m}\psi_{m})$. By (\ref{eq:frame_operator}),
\[
U_{\rho_{m}}(\Delta-\lambda)u_{m}\eq{\ref{eq:frame_operator}}\mathcal{E}_{\rho_{m}}(\chi_{m}\psi_{m})+[\Delta^{0}_{\rho_{m}},\chi_{m}]\psi_{m}.
\]
By (\ref{eq:frame_perturbation}), the first term is $O(\varepsilon_{m})$,
since the coefficients of $\mathcal{E}_{\rho_{m}}$ are $O(\varepsilon_{m}\langle W\rangle)$
and $\psi_{m}$ has Gaussian decay; the second one is $O(e^{-cs^{2}_{m}})$,
since it is supported in $\{|W|\geq s_{m}/2\}$. Hence $\left\Vert (\Delta-\lambda)u_{m}\right\Vert \to0$
and $\left\Vert u_{m}\right\Vert \to1$. Let $K\subset Y$ be compact.
By Lemma \ref{lem:normalized_frames}(5), $R_{h}(\rho_{m})^{\kappa}\leq\max_{K}R^{\kappa}_{h}+Ch^{1/2}d(\rho_{m},K)$,
so $d(\rho_{m},K)\to\infty$; by Lemma \ref{lem:normalized_frames}(2),
$\Phi_{\rho_{m}}(W)\in K$ implies $|W|\geq d(\rho_{m},K)/C$, so
that $\left\Vert \mathbf{1}_{K}u_{m}\right\Vert \leq Ce^{-c\,d(\rho_{m},K)^{2}}\to0$.
Thus $u_{m}\rightharpoonup0$, and $\lambda\in\sigma_{\mathrm{ess}}(\Delta)$
by Weyl's criterion.

Inclusion $\subset$. Let $\lambda\notin\{n+2k\}$.

Step 1: there are a compact set $K\subset Y$ and $c>0$ such that
$\left\Vert (\Delta-\lambda)u\right\Vert \geq c\left\Vert u\right\Vert $
for every $u\in\mathrm{Dom}(\Delta)$ supported in $Y\setminus K$.
Let $s,\delta_{0}$ be given by Lemma \ref{lem:landau_lower_bound},
and $K:=Y\setminus Y_{s,\delta_{0}}=\{\rho:\ \varepsilon_{\rho}\geq\delta_{0}/s\}$,
which is compact. By Lemma \ref{lem:landau_lower_bound}, the bound
holds for $u\in C^{\infty}_{c}(Y\setminus K)$, and it extends by
density. Indeed, let $u\in\mathrm{Dom}(\Delta)$ be supported in $Y\setminus K$,
and $u_{m}\in C^{\infty}_{c}(Y)$ with $u_{m}\to u$ in the graph
norm. Since $\mathrm{supp}\,u$ is closed and $K$ is compact, there
is $\chi'\in C^{\infty}_{c}(Y)$ equal to $1$ near $K$ and vanishing
near $\mathrm{supp}\,u$. Then $(1-\chi')u_{m}\in C^{\infty}_{c}(Y\setminus K)$,
$(1-\chi')u=u$, and $\Delta((1-\chi')u_{m})=(1-\chi')\Delta u_{m}-[\Delta,\chi']u_{m}$,
where $[\Delta,\chi'](\Delta+1)^{-1}$ is bounded; hence $(1-\chi')u_{m}\to u$
in the graph norm.

Step 2: conclusion. Assume that $\lambda\in\sigma_{\mathrm{ess}}(\Delta)$,
and let $(u_{m})$ be a Weyl sequence: $\left\Vert u_{m}\right\Vert =1$,
$u_{m}\rightharpoonup0$ and $\left\Vert (\Delta-\lambda)u_{m}\right\Vert \to0$.
Let $\chi_{K}\in C^{\infty}_{c}(Y)$ be equal to $1$ near $K$. Since
$(\Delta+1)u_{m}\rightharpoonup0$, the compactness of $\chi_{K}(\Delta+1)^{-1}$
and of $[\Delta,\chi_{K}](\Delta+1)^{-1}$ gives $\chi_{K}u_{m}\to0$
and $[\Delta,\chi_{K}]u_{m}\to0$. Hence $v_{m}:=(1-\chi_{K})u_{m}$,
which is supported in $Y\setminus K$, satisfies $\left\Vert v_{m}\right\Vert \to1$
and $\left\Vert (\Delta-\lambda)v_{m}\right\Vert \leq\left\Vert (\Delta-\lambda)u_{m}\right\Vert +\left\Vert [\Delta,\chi_{K}]u_{m}\right\Vert \to0$,
which contradicts Step 1. 
\end{proof}

\section{Exponential localization of spectral projectors}\label{sec:resol_CT}

We show that a spectral gap implies the exponential decay of the kernel
of the spectral projector, with an explicit rate. The proof only uses
the conjugation of the quadratic form by an exponential weight, as
in the method of Combes and Thomas \cite{combes_thomas_73}. It needs
neither a large parameter nor the symplectic structure.

In this section only, $(Y,g)$ denotes an arbitrary Riemannian manifold,
not necessarily complete, with Riemannian measure $\mu_{g}$ and geodesic
distance $d_{g}$. Norms, scalar products and Schwartz kernels are
those of $L^{2}(Y,\mu_{g})$: in this section, $\langle\delta_{x}|A\delta_{y}\rangle$
denotes the kernel of an operator $A$ with respect to $\mu_{g}$.
Let $E,F\to Y$ be Hermitian vector bundles and $D:C^{\infty}_{c}(Y;E)\to C^{\infty}_{c}(Y;F)$
a first-order differential operator such that, for $\varphi\in C^{\infty}(Y;\mathbb{R})$
and $\xi\in T^{*}Y$, 
\begin{equation}
[D,\varphi]=\sigma_{D}(d\varphi),\qquad|\sigma_{D}(\xi)|\leq|\xi|_{g^{*}},\label{eq:symbol_bound}
\end{equation}
where $\sigma_{D}(\xi):E_{x}\to F_{x}$ is the principal symbol, without
the factor $i$, and $|\cdot|$ is the operator norm. The main example
is a unitary connection $D=\nabla$ on $E$, with $F=T^{*}Y\otimes E$
and $\sigma_{D}(\xi)u=\xi\otimes u$. For the cotangent construction,
$Y=T^{*}M$, $E=Y\times\mathbb{C}$ and $D=d-i\mathcal{A}$, a unitary
connection with curvature $-i\Omega$; then $\Delta$ is the magnetic
Laplacian $\Delta_{g}$ of Definition \ref{def:magnetic_Laplacian}.

\begin{cBoxA}{}
\begin{defn}
\label{def:Friedrichs_spectral_gap}The quadratic form $u\mapsto\|Du\|^{2}$
on $C^{\infty}_{c}(Y;E)$ is closable. Let $Q$ be the domain of its
closure, on which $D$ extends by continuity, and let $\mathfrak{q}(v,u):=\langle Dv,Du\rangle$
for $u,v\in Q$. Let $\Delta\geq0$ be the self-adjoint operator associated
with $\mathfrak{q}$, i.e. the Friedrichs extension of $D^{\dagger}D$;
thus $Q=\mathrm{Dom}(\Delta^{1/2})$ and $\|\Delta^{1/2}u\|=\|Du\|$
for $u\in Q$. We say that $\Delta$ has a \textbf{spectral gap} $(\lambda_{1},\lambda_{2})$,
with $0\leq\lambda_{1}<\lambda_{2}$, if $\sigma(\Delta)\cap(\lambda_{1},\lambda_{2})=\emptyset$.
We then set $P_{0}:=\mathbf{1}_{[0,\lambda_{1}]}(\Delta)$ and 
\begin{equation}
\delta:=\frac{\lambda_{2}-\lambda_{1}}{2},\qquad\bar{\lambda}:=\frac{\lambda_{1}+\lambda_{2}}{2},\qquad\varepsilon_{*}:=\sqrt{\lambda_{2}+\delta}-\sqrt{\lambda_{2}}.\label{eq:def_eps_star}
\end{equation}
Note that $\varepsilon^{2}_{*}+2\varepsilon_{*}\sqrt{\lambda_{2}}=\delta$. 
\end{defn}

\end{cBoxA}

\begin{cBoxB}{}
\begin{lem}
\label{lem:combes_thomas_form}\textbf{(Combes--Thomas estimate)}
Let $\varphi:Y\to\mathbb{R}$ be bounded and $1$-Lipschitz for $d_{g}$,
let $\varepsilon>0$ and $W:=e^{\varepsilon\varphi}$. Let $z\in\mathbb{C}\setminus\sigma(\Delta)$
and 
\begin{equation}
\eta:=\mathrm{dist}(z,\sigma(\Delta)),\qquad b:=\sup_{\lambda\in\sigma(\Delta)}\frac{\lambda}{|\lambda-z|},\qquad q:=2\varepsilon\sqrt{\frac{b}{\eta}}+\frac{\varepsilon^{2}}{\eta}.\label{eq:CT_constants}
\end{equation}
If $q<1$, then 
\begin{equation}
\left\Vert W(\Delta-z)^{-1}W^{-1}\right\Vert \leq\frac{1}{(1-q)\,\eta}.\label{eq:CT_resolvent}
\end{equation}
\end{lem}

\end{cBoxB}

\begin{proof}
The conjugation by the weight $W$ replaces $D$ by $D\pm\varepsilon\sigma_{D}(d\varphi)$.
We show that this changes the quadratic form of $\Delta-z$ by a perturbation
of relative size $q$, measured with $|\Delta-z|^{1/2}$.

By Rademacher's theorem, $\varphi$ is differentiable almost everywhere,
with $|d\varphi|_{g^{*}}\leq1$. Hence $\sigma:=\sigma_{D}(d\varphi)$
is defined almost everywhere, and $|\sigma|\leq1$ by (\ref{eq:symbol_bound}).
For $u\in C^{\infty}_{c}(Y;E)$, the section $W^{\pm1}u$ is Lipschitz
with compact support; regularizing $\varphi$ in charts near $\mathrm{supp}\,u$
shows that $W^{\pm1}u\in Q$ and $D(W^{\pm1}u)=W^{\pm1}(Du\pm\varepsilon\sigma u)$.
By density, multiplication by $W^{\pm1}$ preserves $Q$, and 
\begin{equation}
D(W^{\pm1}u)=W^{\pm1}\left(Du\pm\varepsilon\sigma u\right),\qquad u\in Q.\label{eq:D_W}
\end{equation}

Let $f\in L^{2}(Y;E)$, $w:=(\Delta-z)^{-1}W^{-1}f\in\mathrm{Dom}(\Delta)$
and $u:=Ww\in Q$. For $v\in Q$, we have $Wv\in Q$ and, since $W$
is real, 
\begin{equation}
\langle v,f\rangle\eq{W\text{ real}}\langle Wv,W^{-1}f\rangle\eq{w=(\Delta-z)^{-1}W^{-1}f}\mathfrak{q}(Wv,w)-z\langle Wv,w\rangle\eq{\ref{eq:D_W}}\mathfrak{q}_{\varepsilon}(v,u)-z\langle v,u\rangle,\label{eq:conjugated_equation}
\end{equation}
where $\mathfrak{q}_{\varepsilon}(v,u):=\langle Dv+\varepsilon\sigma v,\,Du-\varepsilon\sigma u\rangle$.
Since $|\sigma|\leq1$, 
\begin{equation}
\left|\mathfrak{q}_{\varepsilon}(v,u)-\mathfrak{q}(v,u)\right|\ineq{|\sigma|\leq1}\varepsilon\left(\|v\|\|Du\|+\|Dv\|\|u\|\right)+\varepsilon^{2}\|v\|\|u\|.\label{eq:h_eps_perturbation}
\end{equation}

Let $T:=|\Delta-z|^{1/2}$ and $U:=(\Delta-z)|\Delta-z|^{-1}$, defined
by the functional calculus. Since $|\lambda-z|\geq\eta$ and $c_{z}(\lambda+1)\leq|\lambda-z|\leq C_{z}(\lambda+1)$
on $\sigma(\Delta)$, $T$ is a bijection from $Q$ onto $L^{2}$,
$\|T^{-1}\|^{2}=1/\eta$, and $U$ is unitary. By the spectral theorem,
for $u,v\in Q$, 
\[
\begin{gathered}\mathfrak{q}(v,u)-z\langle v,u\rangle\eq{\text{spectral theorem}}\langle Tv,UTu\rangle,\\
\|u\|\leq\eta^{-1/2}\|Tu\|,\qquad\|Du\|=\|\Delta^{1/2}u\|\leq b^{1/2}\|Tu\|.
\end{gathered}
\]
Hence (\ref{eq:h_eps_perturbation}) gives $|\mathfrak{q}_{\varepsilon}(v,u)-\mathfrak{q}(v,u)|\leq q\|Tv\|\|Tu\|$,
so there is a bounded operator $K$ on $L^{2}$ with $\|K\|\leq q$
and $\mathfrak{q}_{\varepsilon}(v,u)-\mathfrak{q}(v,u)=\langle Tv,KTu\rangle$.
Since $Tv$ runs over $L^{2}$ when $v$ runs over $Q$, (\ref{eq:conjugated_equation})
gives $(U+K)Tu=T^{-1}f$. As $U$ is unitary and $\|K\|\leq q<1$,
the operator $U+K$ is invertible with $\|(U+K)^{-1}\|\leq(1-q)^{-1}$.
Therefore $W(\Delta-z)^{-1}W^{-1}f=u=T^{-1}(U+K)^{-1}T^{-1}f$, which
gives (\ref{eq:CT_resolvent}). 
\end{proof}

\begin{cBoxB}{}
\begin{thm}
\label{thm:P0_localization}\textbf{(Localization of} $P_{0}$\textbf{)}
Assume that $\Delta$ has a spectral gap $(\lambda_{1},\lambda_{2})$,
and let $0<\varepsilon<\varepsilon_{*}$. Let 
\begin{equation}
q(\varepsilon):=\frac{2\varepsilon\sqrt{\lambda_{2}}+\varepsilon^{2}}{\delta},\qquad C_{j}(\varepsilon):=\frac{\bar{\lambda}^{j+1}}{(1-q(\varepsilon))\,\delta},\qquad j\in\mathbb{N}_{0},\label{eq:def_q_Cj}
\end{equation}
so that $q(\varepsilon)<1$ by (\ref{eq:def_eps_star}). For every
$j\in\mathbb{N}_{0}$ and all measurable sets $A,B\subset Y$, 
\begin{equation}
\left\Vert \mathbf{1}_{A}\Delta^{j}P_{0}\mathbf{1}_{B}\right\Vert \leq C_{j}(\varepsilon)\,e^{-\varepsilon d_{g}(A,B)}.\label{eq:P0_localization}
\end{equation}
For $y\in Y$ and $R>0$, the truncated weight $W_{y,R}=e^{\varepsilon\min(d_{g}(\cdot,y),R)}$
satisfies 
\[
\|W_{y,R}\Delta^{j}P_{0}W^{-1}_{y,R}\|\le C_{j}(\varepsilon)
\]
uniformly in $y$ and $R$. For $\varepsilon=\varepsilon_{*}/2$,
one has $q(\varepsilon)\leq\frac{1}{2}$ and $C_{j}(\varepsilon)\leq2\bar{\lambda}^{j+1}/\delta$. 
\end{thm}

\end{cBoxB}

\begin{proof}
Let $\Gamma:=\{z\in\mathbb{C},\ |z|=\bar{\lambda}\}$, oriented counterclockwise.
It encloses $\sigma(\Delta)\cap[0,\lambda_{1}]$ but not $\sigma(\Delta)\cap[\lambda_{2},+\infty)$,
so the spectral theorem gives $\Delta^{j}P_{0}=\frac{1}{2\pi i}\oint_{\Gamma}z^{j}(z-\Delta)^{-1}dz$.
For $z\in\Gamma$ and $\lambda\in\sigma(\Delta)\subset[0,+\infty)$,
we have $|\lambda-z|\geq|\lambda-\bar{\lambda}|\geq\delta$, so $\eta\geq\delta$
in (\ref{eq:CT_constants}). Moreover $\frac{\lambda}{|\lambda-z|}\leq\frac{\lambda}{\bar{\lambda}-\lambda}\leq\frac{\lambda_{1}}{\delta}$
if $\lambda\leq\lambda_{1}$, and $\frac{\lambda}{|\lambda-z|}\leq\frac{\lambda}{\lambda-\bar{\lambda}}\leq\frac{\lambda_{2}}{\delta}$
if $\lambda\geq\lambda_{2}$. Hence $b\leq\lambda_{2}/\delta$ and
$q\leq q(\varepsilon)$ on $\Gamma$. Let $\varphi$ be bounded and
$1$-Lipschitz, and $W:=e^{\varepsilon\varphi}$. Since $\Gamma$
has length $2\pi\bar{\lambda}$ and $|z|=\bar{\lambda}$ on $\Gamma$,
Lemma \ref{lem:combes_thomas_form} gives 
\[
\left\Vert W\Delta^{j}P_{0}W^{-1}\right\Vert \ineq{\ref{eq:CT_resolvent}}\frac{2\pi\bar{\lambda}}{2\pi}\,\bar{\lambda}^{j}\,\frac{1}{(1-q(\varepsilon))\,\delta}\eq{\ref{eq:def_q_Cj}}C_{j}(\varepsilon).
\]
With $\varphi=\min(d_{g}(\cdot,y),R)$, this is the bound for $W_{y,R}$.
For (\ref{eq:P0_localization}), let $0<R\leq d_{g}(A,B)$ and $\varphi:=\min(d_{g}(\cdot,B),R)$,
which is bounded, $1$-Lipschitz, zero on $B$ and equal to $R$ on
$A$. Then $\|\mathbf{1}_{A}W^{-1}\|\leq e^{-\varepsilon R}$, $\|W\mathbf{1}_{B}\|\leq1$
and 
\[
\mathbf{1}_{A}\Delta^{j}P_{0}\mathbf{1}_{B}=(\mathbf{1}_{A}W^{-1})(W\Delta^{j}P_{0}W^{-1})(W\mathbf{1}_{B}).
\]
We conclude by letting $R\to d_{g}(A,B)$. Finally, $q$ is convex
in $\varepsilon$, with $q(0)=0$ and $q(\varepsilon_{*})=1$, so
$q(\varepsilon_{*}/2)\leq\frac{1}{2}$. 
\end{proof}

\begin{cBoxB}{}
\begin{thm}
\label{thm:P0_kernel_decay}\textbf{(Exponential decay of the kernel
of} $P_{0}$\textbf{)} Assume that $D=\nabla$ is a unitary connection
on $E$ and that $\Delta$ has a spectral gap $(\lambda_{1},\lambda_{2})$.
Let $k,\ell\in\mathbb{N}_{0}$, and assume that there are $r>0$ and,
for $p\in\{0,k,\ell\}$, constants $m_{p}\in\mathbb{N}_{0}$ and $C^{\mathrm{ell}}_{p}>0$
such that 
\begin{equation}
|\nabla^{p}u(x)|\leq C^{\mathrm{ell}}_{p}\sum^{m_{p}}_{i=0}\left\Vert \Delta^{i}u\right\Vert _{L^{2}(B(x,r))},\qquad x\in Y,\quad u\in\mathrm{Ran}\,P_{0}.\label{eq:local_elliptic_estimate}
\end{equation}
Then the Schwartz kernel $\langle\delta_{x}|P_{0}\delta_{y}\rangle$
of $P_{0}$ satisfies, for $0<\varepsilon<\varepsilon_{*}$ and $x,y\in Y$,
\begin{equation}
\left|\nabla^{k}_{x}\nabla^{\ell}_{y}\langle\delta_{x}|P_{0}\delta_{y}\rangle\right|\leq C^{\mathrm{ell}}_{k}C^{\mathrm{ell}}_{\ell}e^{2\varepsilon r}\Big(\sum_{i\leq m_{k},\,j\leq m_{\ell}}C_{i+j}(\varepsilon)\Big)e^{-\varepsilon d_{g}(x,y)}.\label{eq:P0_kernel_decay}
\end{equation}
The derivatives in $y$ act on the second variable of the kernel,
a section of $E\boxtimes E^{*}$, through the dual connection on $E^{*}$,
which is the conjugate connection when $E$ is a line bundle.
\end{thm}

\end{cBoxB}

\begin{proof}
The elements of $\mathrm{Ran}\,P_{0}$ belong to $\mathrm{Dom}(\Delta^{i})$
for every $i$, hence are smooth by local elliptic regularity, and
$\|\Delta^{i}P_{0}\|\leq\lambda^{i}_{1}$. For $x\in Y$ and $p\in\{0,k,\ell\}$,
let $S^{p}_{x}:L^{2}(Y;E)\to(T^{*}Y^{\otimes p}\otimes E)_{x}$, $S^{p}_{x}f:=\nabla^{p}(P_{0}f)(x)$,
which is bounded by (\ref{eq:local_elliptic_estimate}). For $v\in\mathrm{Ran}\,P_{0}$
we have $S^{p}_{x}v=\nabla^{p}v(x)$, and $(S^{p}_{x})^{\dagger}=P_{0}(S^{p}_{x})^{\dagger}$
takes values in $\mathrm{Ran}\,P_{0}$. Hence, for $f\in L^{2}$ with
compact support, $\int(S^{0}_{y})^{\dagger}f(y)\,d\mu_{g}(y)=P_{0}f$
(take the scalar product with $v\in L^{2}$), so that $\langle\delta_{x}|P_{0}\delta_{y}\rangle=S^{0}_{x}(S^{0}_{y})^{\dagger}$
is the kernel of $P_{0}$. Moreover $x\mapsto\langle\delta_{x}|P_{0}\delta_{y}\rangle e=((S^{0}_{y})^{\dagger}e)(x)$
and $y\mapsto\langle\delta_{x}|P_{0}\delta_{y}\rangle^{\dagger}e'=((S^{0}_{x})^{\dagger}e')(y)$
belong to $\mathrm{Ran}\,P_{0}$; differentiating gives $\nabla^{k}_{x}\nabla^{\ell}_{y}\langle\delta_{x}|P_{0}\delta_{y}\rangle=S^{k}_{x}(S^{\ell}_{y})^{\dagger}$.

Fix $x,y\in Y$ and unit vectors $e'\in(T^{*}Y^{\otimes k}\otimes E)_{x}$
and $e\in(T^{*}Y^{\otimes\ell}\otimes E)_{y}$. By (\ref{eq:local_elliptic_estimate}),
the linear form $v\mapsto\langle e',\nabla^{k}v(x)\rangle$ on $\mathrm{Ran}\,P_{0}$
is bounded by $C^{\mathrm{ell}}_{k}\sum_{i\leq m_{k}}\|\mathbf{1}_{B(x,r)}\Delta^{i}v\|$.
By the Hahn--Banach theorem, there are $g_{0},\dots,g_{m_{k}}\in L^{2}(Y;E)$,
supported in $B(x,r)$, with $\|g_{i}\|\leq C^{\mathrm{ell}}_{k}$
and $\langle e',\nabla^{k}v(x)\rangle=\sum_{i}\langle g_{i},\Delta^{i}v\rangle$
for $v\in\mathrm{Ran}\,P_{0}$. Taking $v=P_{0}f$, and since $\Delta^{i}P_{0}$
is bounded and self-adjoint, we get $(S^{k}_{x})^{\dagger}e'=\sum_{i}\Delta^{i}P_{0}g_{i}$.
Similarly $(S^{\ell}_{y})^{\dagger}e=\sum_{j}\Delta^{j}P_{0}h_{j}$,
with $h_{j}$ supported in $B(y,r)$ and $\|h_{j}\|\leq C^{\mathrm{ell}}_{\ell}$.
Since $\Delta^{i}P_{0}\Delta^{j}P_{0}=\Delta^{i+j}P_{0}$, 
\[
\langle e',\nabla^{k}_{x}\nabla^{\ell}_{y}\langle\delta_{x}|P_{0}\delta_{y}\rangle e\rangle=\langle(S^{k}_{x})^{\dagger}e',(S^{\ell}_{y})^{\dagger}e\rangle\eq{\Delta^{i}P_{0}\Delta^{j}P_{0}=\Delta^{i+j}P_{0}}\sum_{i,j}\langle g_{i},\mathbf{1}_{B(x,r)}\Delta^{i+j}P_{0}\mathbf{1}_{B(y,r)}h_{j}\rangle.
\]
Theorem \ref{thm:P0_localization} and $d_{g}(B(x,r),B(y,r))\geq d_{g}(x,y)-2r$
give (\ref{eq:P0_kernel_decay}). This bounds the operator norm of
$\nabla^{k}_{x}\nabla^{\ell}_{y}\langle\delta_{x}|P_{0}\delta_{y}\rangle$,
viewed as a linear map from $(T^{*}Y^{\otimes\ell}\otimes E)_{y}$
to $(T^{*}Y^{\otimes k}\otimes E)_{x}$; for the Hilbert--Schmidt
norm, the constant is multiplied by a factor which only depends on
$k$, $\ell$, $\dim Y$ and the rank of $E$. 
\end{proof}

\begin{rem}
\label{rem:local_estimate_bounded_geometry}The estimate (\ref{eq:local_elliptic_estimate})
holds for every $p$, with any $m_{p}>\frac{p}{2}+\frac{\dim Y}{4}$,
if $(Y,g,E,\nabla)$ has bounded geometry in the following sense:
there is $r>0$ such that every ball $B(x,2r)$ lies in the domain
of a chart and of a trivialization of $E$ in which the coefficients
of $g$, of $g^{-1}$, of the Hermitian metric of $E$ and its inverse,
and of the connection form of $\nabla$ are bounded in every $C^{m}$
norm, uniformly in $x$. In such a chart, $\Delta$ is uniformly elliptic
with uniformly bounded coefficients, so interior elliptic estimates
and the Sobolev embedding $H^{2m_{p}}\subset C^{p}$ give (\ref{eq:local_elliptic_estimate})
with constants independent of $x$; see \cite{kordyukov_91_Lp_bounded_geometry}
for elliptic operators on manifolds of bounded geometry. For a magnetic
connection $d-i\mathcal{A}$, it suffices that the curvature $d\mathcal{A}$
has coefficients bounded in every $C^{m}$ norm in these charts: on
$B(x,2r)$, the Poincaré gauge gives $\mathcal{A}=\mathcal{A}_{x}+d\psi_{x}$
with $\mathcal{A}_{x}$ bounded in every $C^{m}$ norm, and multiplication
by $e^{-i\psi_{x}}$ preserves pointwise norms and intertwines $\nabla$
with $d-i\mathcal{A}_{x}$. For the metrics $g_{a_{g},b_{g}}$ of
Definition \ref{def:metric_ab}, the normalized coordinates of the
proof of Proposition \ref{prop:metric_g_bounded_geometry} provide
such charts for all exponents: $\Omega$ has constant coefficients
and those of $g$ are bounded with all their derivatives on balls
of fixed radius. The compatibility of $g$ with $\Omega$ is not used
in this section; it matters for the existence of the spectral gap. 
\end{rem}

\begin{cBoxB}{}
\begin{cor}
\label{cor:P0_h_decay}Let $g$ be a metric on $Y$ compatible with
$\Omega$ such that $(Y,g)$ has bounded geometry, and let $P^{(h)}_{0}$
be the spectral projector on the first band: $g=g_{a_{g},b_{g}}$
and $h$ is real (Corollary \ref{cor:gap_dilated}), or $g$ is general
and $h=1/p$ (Remark \ref{rem:band_structure_literature}). Let $0<\varepsilon<\sqrt{n+3}-\sqrt{n+2}$
and $k,\ell\in\mathbb{N}_{0}$. There are $h_{0},C>0$ such that,
for such $h\leq h_{0}$ and $\rho,\rho'\in Y$, 
\begin{equation}
\left\Vert \nabla^{k}_{\rho}\nabla^{\ell}_{\rho'}K_{\nu}(\rho,\rho')\right\Vert _{g_{h}}\leq C\,e^{-\varepsilon d_{g_{h}}(\rho,\rho')}.\label{eq:P0_h_decay}
\end{equation}
\end{cor}

\end{cBoxB}

\begin{proof}
For $d_{0}\in(0,1)$, Corollary \ref{cor:gap_dilated} gives the spectral
gap $(\lambda_{1},\lambda_{2})=(n+d_{0},n+2-d_{0})$ in Definition
\ref{def:Friedrichs_spectral_gap} for $h$ small, so that $\delta=1-d_{0}$,
$\bar{\lambda}=n+1$ and $\varepsilon_{*}=\sqrt{n+3-2d_{0}}-\sqrt{n+2-d_{0}}$,
which tends to $\sqrt{n+3}-\sqrt{n+2}$ as $d_{0}\to0$. We fix $d_{0}$
such that $\varepsilon<\varepsilon_{*}$; then $q(\varepsilon)<1$,
and the constants $C_{j}(\varepsilon)$ of Theorem \ref{thm:P0_localization}
do not depend on $h$. For a general metric and $h=1/p$, Remark \ref{rem:band_structure_literature}
gives the gap $(n+Ch,n+2-Ch)$, with the same conclusion for $h$
small. By Lemma \ref{lem:dilated_metric}, $(Y,g_{h})$ has bounded
geometry with constants independent of $h$; hence, in normal coordinates
and in the radial gauge, with the elliptic estimates of \cite{kordyukov_91_Lp_bounded_geometry},
Remark \ref{rem:local_estimate_bounded_geometry} gives the estimates
(\ref{eq:local_elliptic_estimate}) with constants independent of
$h$. Theorem \ref{thm:P0_kernel_decay} gives (\ref{eq:P0_h_decay}),
since $\mu_{g_{h}}=\mu=(2\pi)^{n}\nu$: $K_{\nu}$ is $(2\pi)^{n}$
times the kernel of that theorem. 
\end{proof}

\begin{rem}
\label{rem:P0_h_decay_KMM}By (\ref{eq:dilation_scaling}), $d_{g_{h}}(\rho,\rho')=h^{-1/2}d_{g}(F_{h}\rho,F_{h}\rho')$:
after the dilation, for $h=1/p$, (\ref{eq:P0_h_decay}) is the decay
$e^{-c\sqrt{p}\,d}$ of \cite[Theorem 1.2]{kordyukov_ma_marinescu2019bounded},
with the explicit rate $c<\sqrt{n+3}-\sqrt{n+2}$. 
\end{rem}

The same arguments apply to the projector on any fixed band, with
a contour around the band instead of a circle centered at $0$; we
do not try to optimize the rate.

\begin{cBoxB}{}
\begin{cor}
\label{cor:Pk_decay}\textbf{(Localization of the band projectors)}
Let $0\leq a_{g}\leq b_{g}$ and $k\in\mathbb{N}_{0}$. There are
$c_{k},h_{k}>0$ such that, for real $h\leq h_{k}$, every $j\in\mathbb{N}_{0}$
and all measurable sets $A,B\subset Y$, $\left\Vert \mathbf{1}_{A}\Delta^{j}_{g_{h}}P^{(h)}_{k}\mathbf{1}_{B}\right\Vert \leq4(\lambda_{k}+1)^{j}e^{-c_{k}d(A,B)}$.
Here $d=d_{g_{h}}$. Moreover, for $m,m'\in\mathbb{N}_{0}$, there
is $C>0$ such that, for $h\leq h_{k}$ and $\rho,\rho'\in Y$, 
\[
\left\Vert \nabla^{m}_{\rho}\nabla^{m'}_{\rho'}K^{(k)}_{\nu}(\rho,\rho')\right\Vert _{g_{h}}\leq C\,e^{-c_{k}d(\rho,\rho')}.
\]
\end{cor}

\end{cBoxB}

\begin{proof}
For $z\in\Gamma_{k}$ and $h$ small, Corollary \ref{cor:gap_dilated}
gives $\eta:=\mathrm{dist}(z,\sigma(\Delta_{g_{h}}))\geq\frac{1}{2}$
and, in (\ref{eq:CT_constants}), $b\leq1+2|z|\leq2\lambda_{k}+3$,
since $\frac{\lambda}{|\lambda-z|}\leq1+\frac{|z|}{|\lambda-z|}$.
Hence $q\leq\frac{1}{2}$ for $\varepsilon\leq c_{k}$, and Lemma
\ref{lem:combes_thomas_form} gives $\left\Vert W(\Delta_{g_{h}}-z)^{-1}W^{-1}\right\Vert \leq4$
on $\Gamma_{k}$. Since $\Delta^{j}_{g_{h}}P^{(h)}_{k}=\frac{1}{2\pi i}\oint_{\Gamma_{k}}z^{j}(z-\Delta_{g_{h}})^{-1}dz$
and $|z|\leq\lambda_{k}+1$ on $\Gamma_{k}$, the proofs of Theorems
\ref{thm:P0_localization} and \ref{thm:P0_kernel_decay} and of Corollary
\ref{cor:P0_h_decay} apply with the contour $\Gamma_{k}$ instead
of $\{|z|=\bar{\lambda}\}$; the identity $\Delta^{i}P^{(h)}_{k}\Delta^{j}P^{(h)}_{k}=\Delta^{i+j}P^{(h)}_{k}$
is used as for $P_{0}$. 
\end{proof}

\section{The band projectors in normalized frames}\label{sec:resol_second_order}

In this section, $k\in\mathbb{N}_{0}$ is a fixed band index, $h$
is real and small, and the constants may depend on $k$. We compare
the band projector $P^{(h)}_{k}$ with the projectors of the tangent
models, in the normalized frame of each point $\rho$, up to second
order in $\varepsilon_{\rho}$. The resolvents are compared on balls
of radius proportional to $r_{\rho}=c_{1}/\varepsilon_{\rho}$, with
the exponential weights of Section \ref{sec:resol_CT}, and the point
values of the kernels are represented through local elliptic estimates.
The first-order term is explicit and given by the tangent models;
by Lemma \ref{lem:tangent_models}, it does not contribute to the
diagonal of the projector nor to the width of the band. This gives
the coherent states of the first band up to $O(\varepsilon_{\rho})$
(Theorem \ref{thm:P0_infinity}), the diagonal of the band projectors
up to $O(\varepsilon^{2}_{\rho})$ (Theorem \ref{thm:projector_second}),
and the widths of the bands, of order $h$ (Theorem \ref{thm:band_widths}).
For $a_{g}>0$ and fixed $h$, all these errors are small at high
frequency. 

\subsection{The kernel of the projector in a normalized frame}\label{subsec:resol_P0_frame}

\begin{cBoxB}{}
\begin{lem}
\label{lem:P0_frame}\textbf{(The coherent states in a normalized
frame)} Let $\rho\in T^{*}K^{\delta}_{j}$ and, for $|W|\leq r_{\rho}$,
\begin{equation}
k_{\rho}(W):=e^{-i\eta_{\rho}\cdot L_{\rho}w}K_{\nu}(\Phi_{\rho}(W),\rho).\label{eq:def_k_rho}
\end{equation}
There are $h_{0},c>0$ and, for every multi-index $\beta$, $C_{\beta}>0$,
independent of $h\leq h_{0}$, $j$ and $\rho$, such that 
\[
|\partial^{\beta}k_{\rho}(W)|\leq C_{\beta}\langle W\rangle^{|\beta|}e^{-c|W|},\qquad|W|\leq r_{\rho}.
\]
\end{lem}

\end{cBoxB}

\begin{proof}
By Corollary \ref{cor:P0_h_decay} with $\ell=0$, $F:=K_{\nu}(\cdot,\rho)$
satisfies $|\nabla^{m}F|_{g_{h}}\leq C_{m}e^{-\varepsilon d(\cdot,\rho)}$,
where $\nabla$ is the Levi-Civita connection of $g_{h}$ coupled
with $D=d-i\mathcal{A}$. Since $\Phi^{*}_{\rho}\mathcal{A}=\eta_{\rho}\cdot L_{\rho}dw+\zeta\cdot dw$,
we have $dk_{\rho}-i(\zeta\cdot dw)k_{\rho}=e^{-i\eta_{\rho}\cdot L_{\rho}w}\Phi^{*}_{\rho}(DF)$:
in the frame and after demodulation, $D$ becomes $d-i\zeta\cdot dw$,
the connection of the vertical gauge, whose connection form is linear
in $W$. By (\ref{eq:frame_geometry}), the coordinate vector fields
$\partial_{W_{k}}$ have bounded $g_{h}$-norms, and the Christoffel
symbols of $\hat{G}_{\rho}$ are bounded with all their derivatives
on $B(0,r_{\rho})$. By induction on $|\beta|$, $\partial^{\beta}k_{\rho}$
is therefore a sum of contractions of $e^{-i\eta_{\rho}\cdot L_{\rho}w}\Phi^{*}_{\rho}(\nabla^{m}F)$,
$m\leq|\beta|$, with coordinate vector fields, with coefficients
of polynomial growth, bounded by $C_{\beta}\langle W\rangle^{|\beta|-m}$:
they are sums of products of at most $|\beta|-m$ components of $W$,
which come from the connection form $\zeta\cdot dw$, and of Christoffel
symbols of $\hat{G}_{\rho}$ and their derivatives, which are bounded.
Hence $|\partial^{\beta}k_{\rho}(W)|\leq C_{\beta}\langle W\rangle^{|\beta|}\sum_{m\leq|\beta|}|\nabla^{m}F|_{g_{h}}(\Phi_{\rho}(W))$,
and Lemma \ref{lem:normalized_frames}(2) gives the lemma. 
\end{proof}

\begin{rem}
\label{rem:P0_frame}The function $\rho'\mapsto K_{\nu}(\rho',\rho)$
is the coherent state of the first band at $\rho$: it is the element
of $\mathrm{Ran}\,P^{(h)}_{0}$ which represents the evaluation at
$\rho$ in $L^{2}(Y,\nu)$: $u(\rho)=\langle K_{\nu}(\cdot,\rho),u\rangle_{L^{2}(Y,\nu)}$
for $u\in\mathrm{Ran}\,P^{(h)}_{0}$. Lemma \ref{lem:P0_frame} describes
it in the frame of $\rho$, after removal of its central oscillation
$e^{i\eta_{\rho}\cdot L_{\rho}w}$: it decays exponentially at the
scale of the wave packets, with all its derivatives, on the large
ball of radius $r_{\rho}=c_{1}/\varepsilon_{\rho}$. Theorem \ref{thm:P0_infinity}
below shows that it is the coherent state of the tangent model at
$\rho$, up to $O(\varepsilon_{\rho})$. 
\end{rem}

\subsection{Resolvents in a normalized frame}\label{subsec:resol_resolvent_frame}

Fix $\rho\in T^{*}K^{\delta}_{j}$. As in Section \ref{subsec:resol_frame_operator},
through $U_{\rho}$, we identify the functions supported in $\Phi_{\rho}(B(0,r_{\rho}))$
with functions on $B(0,r_{\rho})$, extended by zero to $\mathbb{R}^{2n}$,
and $\Delta:=\Delta_{g_{h}}$ with $\Delta^{0}_{\rho}+\mathcal{E}_{\rho}$
there. By Lemma \ref{lem:frame_data}, $\Delta^{0}_{\rho}=\Delta_{Z_{\rho}(0)}$
and $\mathcal{E}_{\rho}=A_{\rho}+A'_{\rho}$, with $A_{\rho}:=\nabla^{*}B^{1}_{\rho}\nabla$
and $A'_{\rho}:=\nabla^{*}B^{2}_{\rho}\nabla$: $A_{\rho}$ is the
first jet $\Delta_{1}$ of (\ref{eq:first_jets}) along the linear
field $\dot{Z}_{\rho}$, at $Z_{0}=Z_{\rho}(0)$. Let $R(z):=(z-\Delta)^{-1}$
and $R^{0}(z):=(z-\Delta^{0}_{\rho})^{-1}$, let $\nu_{0}:=\Phi^{*}_{\rho}\nu=\frac{dW}{(2\pi)^{n}}$,
$r_{0}:=2+\sqrt{2n}$ and $B_{W}:=B(W,r_{0})$, so that the unit cube
centered at $V\in\mathbb{Z}^{2n}$ lies in $B_{V}$. For $V\in\mathbb{R}^{2n}$,
let $\varphi_{V}(W):=\langle W-V\rangle$.

\begin{cBoxB}{}
\begin{lem}
\label{lem:CT_frame}\textbf{(Combes--Thomas in a normalized frame)}
There are $h_{k},c,C>0$ such that, for real $h\leq h_{k}$, $z\in\Gamma_{k}$,
$\rho\in T^{*}K^{\delta}_{j}$, $V\in B(0,r_{\rho}/4)$ and $X,X'\in\{1,\nabla\}$,
\begin{equation}
\left\Vert \mathbf{1}_{B(0,r_{\rho}/4)}e^{c\varphi_{V}}XR(z)X'^{*}e^{-c\varphi_{V}}\mathbf{1}_{B(0,r_{\rho}/4)}\right\Vert \leq C,\label{eq:CT_frame}
\end{equation}
where $R(z)\nabla^{*}$ is the bounded operator on vector fields defined
below; the same holds for $R^{0}(z)$ on $\mathbb{R}^{2n}$, without
the indicators. In particular, $\left\Vert \mathbf{1}_{B_{U}}XR(z)X'^{*}\mathbf{1}_{B_{V}}\right\Vert \leq Ce^{-c|U-V|}$
for $U,V\in B(0,r_{\rho}/4-r_{0})$. 
\end{lem}

\end{cBoxB}

\begin{proof}
For $z\in\Gamma_{k}$, as in the proof of Corollary \ref{cor:Pk_decay},
$\eta\geq\frac{1}{2}$ and $b\leq2\lambda_{k}+3$ in (\ref{eq:CT_constants}),
so that $q\leq\frac{1}{2}$ for $\varepsilon\leq c_{k}$, and Lemma
\ref{lem:combes_thomas_form} gives $\left\Vert e^{\varepsilon\varphi}R(z)e^{-\varepsilon\varphi}\right\Vert \leq4$
for every bounded $1$-Lipschitz function $\varphi$. Its proof gives
more: $e^{\varepsilon\varphi}R(z)e^{-\varepsilon\varphi}=-T^{-1}(U+K)^{-1}T^{-1}$,
since $R(z)=-(\Delta-z)^{-1}$, and $\left\Vert DT^{-1}\right\Vert \leq b^{1/2}$,
so that $De^{\varepsilon\varphi}R(z)e^{-\varepsilon\varphi}$, $e^{\varepsilon\varphi}R(z)e^{-\varepsilon\varphi}D^{\dagger}$
and $De^{\varepsilon\varphi}R(z)e^{-\varepsilon\varphi}D^{\dagger}$
extend to bounded operators, with norms at most $C$; they coincide
with the compositions on smooth compactly supported functions or one-forms.
By (\ref{eq:D_W}), $e^{\varepsilon\varphi}De^{-\varepsilon\varphi}=D-\varepsilon\sigma_{D}(d\varphi)$,
with $|\sigma_{D}(d\varphi)|\leq1$; hence the same bounds hold for
$e^{\varepsilon\varphi}XR(z)X'^{\dagger}e^{-\varepsilon\varphi}$,
$X,X'\in\{1,D\}$. The adjoint $D^{\dagger}$ is taken with the metric
$g_{h}$ on one-forms and the measure $\mu$, that is, $dW$ in the
frame. As in the proof of Proposition \ref{prop:frame_operator},
for a one-form $\omega=\sum_{\alpha}\omega_{\alpha}dW_{\alpha}$ supported
in $B(0,r_{\rho})$, $D^{\dagger}\omega=-\sum_{\alpha,\beta}\nabla_{\alpha}(\hat{G}^{\alpha\beta}_{\rho}\omega_{\beta})$
in the frame. Hence, for a vector field $q$ supported in $B(0,r_{\rho})$,
$\nabla^{*}q=D^{\dagger}(\hat{G}_{\rho}q)$, where the one-form $\hat{G}_{\rho}q:=\sum_{\alpha,\beta}\hat{G}_{\rho,\alpha\beta}q_{\beta}dW_{\alpha}$
is extended by zero, and its $g_{h}$-norm is bounded by $C|q|$,
by (\ref{eq:frame_geometry}). We set $R(z)\nabla^{*}q:=R(z)D^{\dagger}(\hat{G}_{\rho}q)$
for $q\in L^{2}$ supported in $B(0,r_{\rho})$: this operator is
bounded, and for $q\in H^{1}$ with compact support in $B(0,r_{\rho})$,
it is $R(z)$ applied to the function $\nabla^{*}q\in L^{2}$. Similarly,
$|\nabla_{\alpha}v|\leq C|Dv|_{g_{h}}$ on $B(0,r_{\rho})$. By Lemma
\ref{lem:normalized_frames}(2), $\varphi_{V}\circ\Phi^{-1}_{\rho}$
is $C$-Lipschitz for $d$ on $\Phi_{\rho}(B(0,r_{\rho}/4))$. We
extend it to a $C$-Lipschitz function on $Y$ (McShane), truncate
it at a height $H$, and apply the above to $\varphi:=\tilde{\varphi}/C$,
with $c:=\varepsilon/C$; the bounds do not depend on $H$, and we
let $H\to\infty$. For $\Delta^{0}_{\rho}$ on $\mathbb{R}^{2n}$,
the same argument applies with the constant metric $\hat{G}_{\rho}(0)$,
which is uniformly equivalent to the Euclidean metric, and $\nabla^{*}q=D^{\dagger}_{0}(\hat{G}_{\rho}(0)q)$,
where $D^{\dagger}_{0}$ is the adjoint of $\nabla$ for the metric
$\hat{G}_{\rho}(0)$ on one-forms; $\varphi_{V}$ is $1$-Lipschitz
there. The last assertion follows, since $\varphi_{V}\geq|U-V|-r_{0}$
on $B_{U}$ and $\varphi_{V}\leq\langle r_{0}\rangle$ on $B_{V}$. 
\end{proof}

\begin{cBoxB}{}
\begin{prop}
\label{prop:resolvent_second}\textbf{(The resolvent to second order)}
There are $h_{k},c,c_{0},C>0$ such that, for real $h\leq h_{k}$,
$\rho\in T^{*}K^{\delta}_{j}$, $z\in\Gamma_{k}$ and $U,V\in B(0,s)$,
with $s:=c_{0}r_{\rho}$, 
\begin{equation}
\left\Vert \mathbf{1}_{B_{U}}\left(R(z)-R^{0}(z)-R^{0}(z)A_{\rho}R^{0}(z)\right)\mathbf{1}_{B_{V}}\right\Vert \leq C\left(\varepsilon^{2}_{\rho}\langle V\rangle^{2}e^{-c|U-V|}+e^{-cs}\right).\label{eq:resolvent_second}
\end{equation}
\end{prop}

\end{cBoxB}

\begin{proof}
The idea is to build an approximate solution from the tangent model
and its first jet, $w_{0}+w_{1}=R^{0}f+R^{0}A_{\rho}R^{0}f$, to cut
it off at the scale $s$, and to estimate the error with the weighted
resolvent bounds of Lemma \ref{lem:CT_frame}.

We take $c_{0}\leq\frac{1}{32}$ and $h_{k}$ small, so that $s\geq2r_{0}$
and $4s+2r_{0}\leq r_{\rho}/4$: Lemma \ref{lem:CT_frame} applies
to all the balls and cutoffs below, with the weight $\varphi_{V}$.
Let $f\in L^{2}(B_{V})$, $w_{0}:=R^{0}f$ and $w_{1}:=R^{0}A_{\rho}w_{0}=R^{0}\nabla^{*}(B^{1}_{\rho}\nabla w_{0})$.
By Lemma \ref{lem:CT_frame} for $R^{0}$, $\left\Vert e^{c\varphi_{V}}w_{0}\right\Vert +\left\Vert e^{c\varphi_{V}}\nabla w_{0}\right\Vert \leq C\left\Vert f\right\Vert $.
Since $|B^{1}_{\rho}(W)|\leq C\varepsilon_{\rho}|W|\leq C\varepsilon_{\rho}\langle V\rangle\varphi_{V}(W)$,
and the factor $\varphi_{V}$ is absorbed by decreasing $c$, we get
$\left\Vert e^{c\varphi_{V}}w_{1}\right\Vert +\left\Vert e^{c\varphi_{V}}\nabla w_{1}\right\Vert \leq C\varepsilon_{\rho}\langle V\rangle\left\Vert f\right\Vert $,
with a smaller $c$. Let $\chi\in C^{\infty}_{c}(B(0,4s))$ be equal
to $1$ on $B(0,2s)$, with $|\partial^{\gamma}\chi|\leq C_{\gamma}s^{-|\gamma|}$.
Since $(z-\Delta^{0}_{\rho})(w_{0}+w_{1})=f+A_{\rho}w_{0}$, $\chi f=f$
and $\Delta=\Delta^{0}_{\rho}+A_{\rho}+A'_{\rho}$ on the support
of $\chi$, 
\[
(z-\Delta)\chi(w_{0}+w_{1})\eq{\Delta=\Delta^{0}_{\rho}+A_{\rho}+A'_{\rho}}f-\chi\left[A'_{\rho}w_{0}+(A_{\rho}+A'_{\rho})w_{1}\right]-[\Delta,\chi](w_{0}+w_{1}),
\]
in the sense of quadratic forms. Hence $R(z)f-\chi(w_{0}+w_{1})=R(z)(X_{2}+X_{\partial})$,
with $X_{2}:=\chi[A'_{\rho}w_{0}+(A_{\rho}+A'_{\rho})w_{1}]$ and
$X_{\partial}:=[\Delta,\chi](w_{0}+w_{1})$; here $R(z)$ acts on
divergences through $R(z)\nabla^{*}$, and no global regularity of
$w_{1}$ is needed. Precisely, $w_{0}\in\mathrm{Dom}(\Delta^{0}_{\rho})$
and $w_{1}$ lies in the form domain of $\Delta^{0}_{\rho}$, by Lemma
\ref{lem:CT_frame} for $R^{0}(z)\nabla^{*}$; hence $\chi(w_{0}+w_{1})$
has compact support in $B(0,4s)$ and lies in the form domain $\mathcal{Q}$
of $\Delta$. The displayed identity holds after pairing both sides
with any $\phi\in\mathcal{Q}$, each term $\nabla^{*}q$ being paired
as $\langle\nabla\phi,q\rangle$. By the factorization in the proof
of Lemma \ref{lem:CT_frame}, $R(z)\nabla^{*}q$ is the unique $v\in\mathcal{Q}$
such that $z\langle\phi,v\rangle-\langle D\phi,Dv\rangle=\langle\nabla\phi,q\rangle$
for every $\phi\in\mathcal{Q}$, and similarly for $R(z)$ applied
to functions; this uniqueness gives the next identity. Since $\nabla^{*}q=-\sum_{\alpha}\nabla_{\alpha}q_{\alpha}$,
we have $\chi\nabla^{*}q=\nabla^{*}(\chi q)+(d\chi)\cdot q$, so that
$X_{2}=\nabla^{*}q_{1}+q_{2}$, with $q_{1}:=\chi Q$, $q_{2}:=(d\chi)\cdot Q$
and $Q:=B^{2}_{\rho}\nabla w_{0}+(B^{1}_{\rho}+B^{2}_{\rho})\nabla w_{1}$.
On the support of $\chi$, $|B^{2}_{\rho}(W)|\leq C\varepsilon^{2}_{\rho}\langle W\rangle^{2}\leq C\varepsilon^{2}_{\rho}\langle V\rangle^{2}\varphi_{V}(W)^{2}$
and $|B^{1}_{\rho}+B^{2}_{\rho}|\leq C\varepsilon_{\rho}\langle V\rangle\varphi_{V}$,
by Lemma \ref{lem:frame_data}(3) and (\ref{eq:frame_perturbation}).
Absorbing the powers of $\varphi_{V}$, $\left\Vert e^{c\varphi_{V}}q_{i}\right\Vert \leq C\varepsilon^{2}_{\rho}\langle V\rangle^{2}\left\Vert f\right\Vert $,
and Lemma \ref{lem:CT_frame} for $R(z)$ and $R(z)\nabla^{*}$ gives
$\left\Vert \mathbf{1}_{B_{U}}R(z)X_{2}\right\Vert \leq C\varepsilon^{2}_{\rho}\langle V\rangle^{2}e^{-c|U-V|}\left\Vert f\right\Vert $.
The term $X_{\partial}$ is of the form $\nabla^{*}(aw)+a'\cdot\nabla w$,
with $w:=w_{0}+w_{1}$ and coefficients $a,a'$ bounded by $C/s$
and supported in the annulus $\{2s\leq|W|\leq4s\}$, where $\varphi_{V}\geq s$;
since $\varepsilon_{\rho}\langle V\rangle\leq C$, the weighted bounds
on $w$ give $\left\Vert \mathbf{1}_{B_{U}}R(z)X_{\partial}\right\Vert \leq Ce^{-cs}\left\Vert f\right\Vert $.
Finally, $\mathbf{1}_{B_{U}}\chi=\mathbf{1}_{B_{U}}$, so that $\mathbf{1}_{B_{U}}(R(z)f-w_{0}-w_{1})=\mathbf{1}_{B_{U}}R(z)(X_{2}+X_{\partial})$,
which gives (\ref{eq:resolvent_second}). 
\end{proof}

The point values of the kernels are represented by local elliptic
estimates, in a gauge centered at the second variable.

\begin{cBoxB}{}
\begin{lem}
\label{lem:point_evaluation}\textbf{(Point evaluations in a normalized
frame)} Let $\beta$ be a multi-index in the variables $W=(w,\zeta)$,
$m>\frac{|\beta|}{2}+\frac{n}{2}$ an integer, and $W,V\in B(0,r_{\rho}/2)$,
with $V=(v,\zeta_{V})$. There is $C>0$, independent of $h\leq h_{0}$,
$j$, $\rho$, $W$ and $V$, such that, with $h_{0}$ chosen so that
$r_{\rho}\geq4r_{0}$:

(1) for every function $u$ smooth near $\overline{B_{W}}$, 
\begin{equation}
\left|\partial^{\beta}_{W}\left(e^{-i\zeta_{V}\cdot(w-v)}u(W)\right)\right|\leq C\langle W-V\rangle^{|\beta|}\sum_{i\leq m}\left\Vert \mathbf{1}_{B_{W}}\Delta^{i}u\right\Vert _{L^{2}(\nu_{0})};\label{eq:local_elliptic_frame}
\end{equation}

(2) there are $g_{0},\dots,g_{m}\in L^{2}(B_{W},\nu_{0})$ and $g'_{0},\dots,g'_{m}\in L^{2}(B_{V},\nu_{0})$,
with $\left\Vert g_{i}\right\Vert \leq C\langle W-V\rangle^{|\beta|}$
and $\left\Vert g'_{j}\right\Vert \leq C$, such that, for every function
$F$ smooth near $\overline{B_{W}}\times\overline{B_{V}}$, 
\begin{equation}
\partial^{\beta}_{W}\left(e^{-i\zeta_{V}\cdot(w-v)}F(W,V)\right)=\sum_{i,j}\iint\overline{g_{i}(x)}\,\big(\Delta^{i}_{x}\bar{\Delta}^{j}_{y}F\big)(x,y)\,g'_{j}(y)\,d\nu_{0}(x)\,d\nu_{0}(y),\label{eq:kernel_representation}
\end{equation}
where $\bar{\Delta}u:=\overline{\Delta\bar{u}}$ is the transpose
of $\Delta$. If $F$ is the kernel of an operator $X$ with respect
to $\nu_{0}$, the right-hand side is $\sum_{i,j}\langle g_{i},\mathbf{1}_{B_{W}}\Delta^{i}X\Delta^{j}\mathbf{1}_{B_{V}}g'_{j}\rangle_{L^{2}(\nu_{0})}$. 
\end{lem}

\end{cBoxB}

\begin{proof}
(1) On $B(W,2r_{0})\subset B(0,r_{\rho})$, the operator $\Delta=-\sum\nabla_{\alpha}\hat{G}^{\alpha\beta}_{\rho}\nabla_{\beta}$
is uniformly elliptic, with coefficients $\hat{G}^{\alpha\beta}_{\rho}$
bounded in every $C^{l}$ norm, by (\ref{eq:frame_geometry}). Its
connection form $\zeta\cdot dw$ is not bounded, but $\zeta\cdot dw=d(\zeta_{W}\cdot w)+(\zeta-\zeta_{W})\cdot dw$,
where $\zeta_{W}$ is the $\zeta$-component of $W$. Hence $\Delta(e^{i\zeta_{W}\cdot w}\tilde{u})=e^{i\zeta_{W}\cdot w}\Delta_{W}\tilde{u}$,
where $\Delta_{W}$ is defined in the same way with the connection
$d-i(\zeta-\zeta_{W})\cdot dw$, whose form is bounded with all its
derivatives on $B(W,2r_{0})$. The interior elliptic estimates for
$\Delta_{W}$, iterated on nested balls, and the Sobolev embedding
$H^{2m}\subset C^{|\beta|}$ in dimension $2n$ give $|\partial^{\gamma}\tilde{u}(W)|\leq C\sum_{i\leq m}\left\Vert \mathbf{1}_{B_{W}}\Delta^{i}_{W}\tilde{u}\right\Vert $
for $|\gamma|\leq|\beta|$ and every $\tilde{u}$ smooth near $\overline{B_{W}}$.
With $\tilde{u}:=e^{-i\zeta_{W}\cdot w}u$, we have $e^{-i\zeta_{V}\cdot(w-v)}u=e^{i\zeta_{V}\cdot v}e^{i(\zeta_{W}-\zeta_{V})\cdot w}\tilde{u}$;
each derivative of $e^{i(\zeta_{W}-\zeta_{V})\cdot w}$ brings a factor
$|\zeta_{W}-\zeta_{V}|\leq|W-V|$, and this phase does not depend
on $\zeta$. This gives (\ref{eq:local_elliptic_frame}), for every
function $u$ smooth near $\overline{B_{W}}$, and not only for the
elements of a spectral subspace.

(2) By (1), the linear form $u\mapsto\partial^{\beta}_{W}(e^{-i\zeta_{V}\cdot(w-v)}u(W))$,
on the functions smooth near $\overline{B_{W}}$, is bounded by $C\langle W-V\rangle^{|\beta|}$
times the norm of $(\mathbf{1}_{B_{W}}\Delta^{i}u)_{i\leq m}$ in
$L^{2}(B_{W},\nu_{0})^{m+1}$. By the Hahn--Banach and Riesz theorems,
there are $g_{i}\in L^{2}(B_{W},\nu_{0})$, with $\left\Vert g_{i}\right\Vert \leq C\langle W-V\rangle^{|\beta|}$,
such that this linear form is $u\mapsto\sum_{i}\langle g_{i},\Delta^{i}u\rangle_{L^{2}(\nu_{0})}$.
Likewise, (1) at the point $V$, without derivatives, gives $g'_{j}\in L^{2}(B_{V},\nu_{0})$,
with $\left\Vert g'_{j}\right\Vert \leq C$ and $u(V)=\sum_{j}\langle g'_{j},\Delta^{j}u\rangle$
for all $u$ smooth near $\overline{B_{V}}$; applied to $\bar{u}$
and conjugated, this gives $u(V)=\sum_{j}\int g'_{j}\,\bar{\Delta}^{j}u\,d\nu_{0}$.
Applying the first identity in $x$ and the second one in $y$, we
get (\ref{eq:kernel_representation}). If $F$ is the kernel of $X$,
then $\Delta^{i}_{x}\bar{\Delta}^{j}_{y}F$ is the kernel of $\Delta^{i}X\Delta^{j}$,
since the transpose of $\Delta$ is $\bar{\Delta}$. 
\end{proof}

\subsection{The band projectors at second order}\label{subsec:resol_projector_second}

For $W,V\in B(0,r_{\rho})$, let 
\begin{equation}
\mathcal{K}_{k}(W,V):=e^{-i\eta_{\rho}\cdot L_{\rho}(w-v)}K^{(k)}_{\nu}\big(\Phi_{\rho}(W),\Phi_{\rho}(V)\big)\label{eq:frame_kernel}
\end{equation}
be the kernel of $P^{(h)}_{k}$ read in the frame, with respect to
$\nu_{0}$; for $k=0$ and $V=0$, $\mathcal{K}_{0}(W,0)=k_{\rho}(W)$,
by (\ref{eq:def_k_rho}). Let $\mathcal{K}^{0}_{k}$ and $\mathcal{K}^{1}_{k}$
be the kernels of the projector $\mathcal{P}^{0}_{k}=\mathcal{P}_{k}(Z_{\rho}(0))$
of the tangent model at $\rho$ and of its first jet $\mathcal{P}_{k,1}$
along $\dot{Z}_{\rho}$, defined by (\ref{eq:first_jets}), and $\mathcal{K}^{2}_{k}:=\mathcal{K}_{k}-\mathcal{K}^{0}_{k}-\mathcal{K}^{1}_{k}$.

\begin{cBoxB}{}
\begin{thm}
\label{thm:projector_second}\textbf{(The band projectors at second
order)} Let $0\leq a_{g}\leq b_{g}$ and $k\in\mathbb{N}_{0}$. There
are $h_{k},c,c_{0}>0$ and, for every multi-index $\beta$ in $W$,
$C_{\beta}>0$, independent of $h$, $j$ and $\rho\in T^{*}K^{\delta}_{j}$,
such that, for real $h\leq h_{k}$, $s:=c_{0}r_{\rho}$ and $W,V\in B(0,s)$,
with $V=(v,\zeta_{V})$:

(1) (First order) $\left|\partial^{\beta}_{W}\left(e^{-i\zeta_{V}\cdot(w-v)}\mathcal{K}^{1}_{k}(W,V)\right)\right|\leq C_{\beta}\,\varepsilon_{\rho}\langle V\rangle e^{-c|W-V|^{2}}$,
and $\mathcal{K}^{1}_{k}(0,0)=0$;

(2) (Second order) $\left|\partial^{\beta}_{W}\left(e^{-i\zeta_{V}\cdot(w-v)}\mathcal{K}^{2}_{k}(W,V)\right)\right|\leq C_{\beta}\,\varepsilon^{2}_{\rho}\langle V\rangle^{2}e^{-c|W-V|}$;

(3) (Diagonal) $K^{(k)}_{\nu}(\rho,\rho)=\binom{n+k-1}{k}+O(\varepsilon^{2}_{\rho})$. 
\end{thm}

\end{cBoxB}

The derivatives are taken in the gauge centered at $V$: the polynomial
weight $\langle V\rangle^{2}$ only comes from the second-order variation
of the metric, and does not grow with the number of derivatives. Only
the derivatives in the first variable are stated; the global mixed
derivatives of the kernel are given by Corollary \ref{cor:Pk_decay}.
\begin{proof}
(1) follows from Lemma \ref{lem:frozen_kernels} and Lemma \ref{lem:tangent_models}(1),
with $\varepsilon=C\varepsilon_{\rho}$, since $Z_{\rho}(0)$ lies
in a compact set and $|\dot{Z}_{\rho}(W)|\leq C\varepsilon_{\rho}|W|$,
by Lemma \ref{lem:frame_data}.

(2) The point values of the kernels are written with the resolvents
(Lemma \ref{lem:point_evaluation}). The true resolvent is compared
with its expansion to second order (Proposition \ref{prop:resolvent_second}),
and the model part is computed exactly by residues. Let $s$ be as
in Proposition \ref{prop:resolvent_second}. Fix $\beta$, an integer
$m>\frac{|\beta|}{2}+\frac{n}{2}$ and $W,V\in B(0,s)$, and let $g_{i}$,
$g'_{j}$ be given by Lemma \ref{lem:point_evaluation}.

\emph{The true kernel.} The kernel $\Delta^{i}_{x}\bar{\Delta}^{j}_{y}\mathcal{K}_{k}$
is that of $\Delta^{i+j}P^{(h)}_{k}=\frac{1}{2\pi i}\oint_{\Gamma_{k}}z^{i+j}R(z)\,dz$
on $B_{W}\times B_{V}$, so that (\ref{eq:kernel_representation})
gives 
\[
\partial^{\beta}_{W}\left(e^{-i\zeta_{V}\cdot(w-v)}\mathcal{K}_{k}(W,V)\right)\eq{\ref{eq:kernel_representation}}\sum_{i,j}\Big\langle g_{i},\frac{1}{2\pi i}\oint_{\Gamma_{k}}z^{i+j}\mathbf{1}_{B_{W}}R(z)\mathbf{1}_{B_{V}}dz\,g'_{j}\Big\rangle.
\]

\emph{The model kernel.} Let $\mathcal{M}:=\mathcal{K}^{0}_{k}+\mathcal{K}^{1}_{k}$,
the kernel of $\mathcal{P}^{0}_{k}+\mathcal{P}_{k,1}$. By Lemma \ref{lem:tangent_models}(2),
$(\Delta^{0}_{\rho}-\lambda_{k})(\mathcal{P}^{0}_{k}+\mathcal{P}_{k,1})=-A_{\rho}\mathcal{P}^{0}_{k}$,
so that, near $\overline{B_{W}}\times\overline{B_{V}}$, $\Delta_{x}\mathcal{M}=\lambda_{k}\mathcal{M}+\mathcal{Y}$,
with $\mathcal{Y}:=A_{\rho,x}\mathcal{K}^{1}_{k}+A'_{\rho,x}\mathcal{M}$,
and similarly in $y$, by the adjoint identity. Hence $\Delta^{i}_{x}\bar{\Delta}^{j}_{y}\mathcal{M}=\lambda^{i+j}_{k}\mathcal{M}+X_{ij}$,
where each term of $X_{ij}$ contains a factor $A'_{\rho}$, or a
factor $A_{\rho}$ acting on $\mathcal{K}^{1}_{k}$. The residue theorem
gives 
\[
\begin{aligned}\frac{1}{2\pi i}\oint_{\Gamma_{k}}z^{l}\left(R^{0}(z)+R^{0}(z)A_{\rho}R^{0}(z)\right)dz & \eq{\text{residues}}\lambda^{l}_{k}(\mathcal{P}^{0}_{k}+\mathcal{P}_{k,1})+l\lambda^{l-1}_{k}\mathcal{P}^{0}_{k}A_{\rho}\mathcal{P}^{0}_{k}\\
 & \eq{\ref{lem:tangent_models}(2)}\lambda^{l}_{k}(\mathcal{P}^{0}_{k}+\mathcal{P}_{k,1}),
\end{aligned}
\]
the contribution of the double pole being zero by Lemma \ref{lem:tangent_models}(2).
Thus (\ref{eq:kernel_representation}) gives 
\[
\begin{aligned}\partial^{\beta}_{W}\left(e^{-i\zeta_{V}\cdot(w-v)}\mathcal{M}(W,V)\right) & \eq{\ref{eq:kernel_representation}}\sum_{i,j}\Big\langle g_{i},\frac{1}{2\pi i}\oint_{\Gamma_{k}}z^{i+j}\mathbf{1}_{B_{W}}\left(R^{0}+R^{0}A_{\rho}R^{0}\right)\mathbf{1}_{B_{V}}dz\,g'_{j}\Big\rangle\\
 & \quad+\sum_{i,j}\iint\overline{g_{i}}\,X_{ij}\,g'_{j}\,d\nu_{0}\,d\nu_{0}.
\end{aligned}
\]

\emph{The terms $X_{ij}$.} By induction on $i$ and $j$, $X_{ij}=\sum_{l<i}\lambda^{j+l}_{k}\Delta^{i-1-l}_{x}\mathcal{Y}+\sum_{l<j}\lambda^{l}_{k}\Delta^{i}_{x}\bar{\Delta}^{j-1-l}_{y}\mathcal{Y}'$,
where $\mathcal{Y}':=\bar{A}_{\rho,y}\mathcal{K}^{1}_{k}+\bar{A}'_{\rho,y}\mathcal{M}$
is the analogue of $\mathcal{Y}$ in the variable $y$. Each term
is thus a product of differential operators in $x$ and in $y$, which
commute with each other, applied to $A_{\rho,x}\mathcal{K}^{1}_{k}$,
$A'_{\rho,x}\mathcal{M}$, $\bar{A}_{\rho,y}\mathcal{K}^{1}_{k}$
or $\bar{A}'_{\rho,y}\mathcal{M}$: the cross terms only involve derivatives
of $\mathcal{K}^{1}_{k}$ and $\mathcal{M}$ in both variables. The
derivatives in $y$ are bounded as those in $x$, since these kernels
are Hermitian, $\mathcal{M}(x,y)=\overline{\mathcal{M}(y,x)}$, and
$\langle y\rangle\leq\langle V\rangle\langle y-V\rangle$.  We translate
both variables by $V$ with the magnetic translation $T_{V}$: the
variable $y$ stays at bounded distance from $V$, and $x$ at distance
$O(\langle W-V\rangle)$. After this conjugation, by Lemma \ref{lem:frozen_kernels},
the kernels $\mathcal{K}^{0}_{k}$ and $\mathcal{K}^{1}_{k}$ and
all their derivatives are polynomials in these coordinates times a
Gaussian in $x-y$, of size $1$ and $\varepsilon_{\rho}\langle V\rangle$
respectively; the magnetic derivatives do not produce large frequencies
$\zeta_{V}$. The coefficients of $A_{\rho}$ and $A'_{\rho}$ and
their derivatives cost $C\varepsilon_{\rho}\langle V\rangle$ and
$C\varepsilon^{2}_{\rho}\langle V\rangle^{2}$ times a polynomial
in the separation, by Lemma \ref{lem:frame_data}(3) and $\langle x\rangle\leq\langle V\rangle\langle x-V\rangle$;
the other factors $\Delta$ do not lose any order, since $\varepsilon_{\rho}|x|\leq C$
on $B(0,r_{\rho})$. Hence $|X_{ij}(x,y)|\leq C\varepsilon^{2}_{\rho}\langle V\rangle^{2}\langle x-V\rangle^{N}e^{-c|x-y|^{2}}$
on $B_{W}\times B_{V}$, for some $N$.

\emph{Comparison.} Subtracting, $\partial^{\beta}_{W}(e^{-i\zeta_{V}\cdot(w-v)}\mathcal{K}^{2}_{k}(W,V))$
is equal to 
\[
\begin{aligned} & \sum_{i,j}\Big\langle g_{i},\frac{1}{2\pi i}\oint_{\Gamma_{k}}z^{i+j}\mathbf{1}_{B_{W}}\left(R-R^{0}-R^{0}A_{\rho}R^{0}\right)\mathbf{1}_{B_{V}}dz\,g'_{j}\Big\rangle\\
 & \quad-\sum_{i,j}\iint\overline{g_{i}}\,X_{ij}\,g'_{j}\,d\nu_{0}\,d\nu_{0}.
\end{aligned}
\]
Proposition \ref{prop:resolvent_second} and the bound on $X_{ij}$
bound it by $C\langle W-V\rangle^{N'}(\varepsilon^{2}_{\rho}\langle V\rangle^{2}e^{-c|W-V|}+e^{-cs})$.
Since $|W-V|\leq2s$, $e^{-cs}\leq e^{-cs/2}e^{-c|W-V|/4}$, and $e^{-cs/2}\leq C\varepsilon^{2}_{\rho}$
because $s=c_{0}c_{1}/\varepsilon_{\rho}$. The factor $\langle W-V\rangle^{N'}$
is absorbed by decreasing $c$.

(3) $\mathcal{K}_{k}(0,0)=K^{(k)}_{\nu}(\rho,\rho)$, $\mathcal{K}^{0}_{k}(0,0)=\binom{n+k-1}{k}$
by Proposition \ref{prop:frozen_identities}, and $\mathcal{K}^{1}_{k}(0,0)=0$
by (1); (2) gives the result. 
\end{proof}

For the first band, the first-order part of Theorem \ref{thm:projector_second}
describes the coherent states. It is the form used in the next sections.

\begin{cBoxB}{}
\begin{thm}
\label{thm:P0_infinity}\textbf{(The projector at high frequency)}
Let $0\leq a_{g}\leq b_{g}$, let $h\leq h_{0}$ be real and small,
and $k_{\rho}$ as in (\ref{eq:def_k_rho}). There are $c>0$ and,
for every multi-index $\beta$, $C_{\beta}>0$, independent of $h$,
$j$ and $\rho\in T^{*}K^{\delta}_{j}$, such that, for $|W|\leq c\,r_{\rho}$,
\begin{equation}
\left|\partial^{\beta}\left(k_{\rho}(W)-e^{\frac{i}{2}\zeta\cdot w-\frac{1}{4}|W|^{2}_{\rho}}\right)\right|\leq C_{\beta}\,\varepsilon_{\rho}\langle W\rangle^{|\beta|}e^{-c|W|}.\label{eq:P0_infinity}
\end{equation}
\end{thm}

\end{cBoxB}

\begin{proof}
By (\ref{eq:frame_kernel}) and Proposition \ref{prop:frame_operator}(2),
$k_{\rho}(W)-e^{\frac{i}{2}\zeta\cdot w-\frac{1}{4}|W|^{2}_{\rho}}=\mathcal{K}_{0}(W,0)-\mathcal{K}^{0}_{0}(W,0)=\mathcal{K}^{1}_{0}(W,0)+\mathcal{K}^{2}_{0}(W,0)$.
Theorem \ref{thm:projector_second}(1),(2), with $k=0$ and $V=0$,
bounds its derivatives by $C_{\beta}(\varepsilon_{\rho}+\varepsilon^{2}_{\rho})e^{-c|W|}$
for $|W|\leq c_{0}r_{\rho}$, which gives (\ref{eq:P0_infinity}),
even without the factor $\langle W\rangle^{|\beta|}$. 
\end{proof}

\subsection{The widths of the bands}\label{subsec:resol_band_widths}

\begin{cBoxB}{}
\begin{thm}
\label{thm:band_widths}\textbf{(Widths of the bands)} Let $0\leq a_{g}\leq b_{g}$,
$k\in\mathbb{N}_{0}$, and $T_{k}:=(\Delta_{g_{h}}-\lambda_{k})P^{(h)}_{k}$.
There are $h_{k},c,C>0$ such that, for real $h\leq h_{k}$:

(1) the kernel of $T_{k}$ with respect to $\nu$ satisfies $|T_{k}(\rho',\rho)|\leq C\varepsilon^{2}_{\rho}e^{-c\,d(\rho',\rho)}$
for $\rho,\rho'\in Y$;

(2) $\left\Vert T_{k}\mathbf{1}_{A}\right\Vert =\left\Vert \mathbf{1}_{A}T_{k}\right\Vert \leq C\sup_{\rho\in A}\varepsilon^{2}_{\rho}$
for every nonempty measurable set $A\subset Y$; in particular $\left\Vert T_{k}\right\Vert \leq Ch$
and 
\[
\sigma(\Delta_{g_{h}})\cap[\lambda_{k}-1,\lambda_{k}+1]\subset[\lambda_{k}-Ch,\lambda_{k}+Ch];
\]

(3) if $a_{g}>0$, $T_{k}$ is compact for every fixed $h\leq h_{k}$. 
\end{thm}

\end{cBoxB}

The constants depend on $k$: the estimates are not uniform in the
band index.
\begin{proof}
(1) Near the diagonal. Let $\rho\in T^{*}K^{\delta}_{j}$ and $\rho'=\Phi_{\rho}(W)$
with $|W|\leq s$, where $s$ is as in Proposition \ref{prop:resolvent_second}.
The kernel of $\Delta^{i}T_{k}\Delta^{j}=\frac{1}{2\pi i}\oint_{\Gamma_{k}}z^{i+j}(z-\lambda_{k})R(z)\,dz$,
read in the frame, is $\Delta^{i}_{x}\bar{\Delta}^{j}_{y}$ of that
of $T_{k}$, and Lemma \ref{lem:point_evaluation}, with $\beta=0$
and $V=0$, gives 
\[
e^{-i\eta_{\rho}\cdot L_{\rho}w}T_{k}(\rho',\rho)\eq{\ref{eq:kernel_representation}}\sum_{i,j}\Big\langle g_{i},\frac{1}{2\pi i}\oint_{\Gamma_{k}}z^{i+j}(z-\lambda_{k})\mathbf{1}_{B_{W}}R(z)\mathbf{1}_{B_{0}}dz\,g'_{j}\Big\rangle.
\]
The same contour integrals for the models vanish: $\frac{1}{2\pi i}\oint_{\Gamma_{k}}z^{l}(z-\lambda_{k})R^{0}dz=\lambda^{l}_{k}(\Delta^{0}_{\rho}-\lambda_{k})\mathcal{P}^{0}_{k}=0$,
and $\frac{1}{2\pi i}\oint_{\Gamma_{k}}z^{l}(z-\lambda_{k})R^{0}A_{\rho}R^{0}dz=\lambda^{l}_{k}\mathcal{P}^{0}_{k}A_{\rho}\mathcal{P}^{0}_{k}=0$
by Lemma \ref{lem:tangent_models}(2), since only the pole $\lambda_{k}$
lies inside $\Gamma_{k}$. We may therefore replace $R$ by $R-R^{0}-R^{0}A_{\rho}R^{0}$,
and Proposition \ref{prop:resolvent_second} gives $|T_{k}(\rho',\rho)|\leq C(\varepsilon^{2}_{\rho}e^{-c|W|}+e^{-cs})\leq C\varepsilon^{2}_{\rho}e^{-c|W|/2}$,
as in the proof of Theorem \ref{thm:projector_second}. By Lemma \ref{lem:normalized_frames}(2),
this is at most $C\varepsilon^{2}_{\rho}e^{-c'd(\rho',\rho)}$.

Far from the diagonal. If $\rho'\notin\Phi_{\rho}(B(0,s))$, then
$d(\rho',\rho)\geq s/C$. Since $T_{k}(\cdot,\rho)=(\Delta-\lambda_{k})K^{(k)}_{\nu}(\cdot,\rho)$,
and $|\Delta u|\leq C|\nabla^{2}u|_{g_{h}}$ for the Bochner Laplacian
$\Delta=-\mathrm{tr}_{g_{h}}\nabla^{2}$ of $D$, Corollary \ref{cor:Pk_decay}
with derivatives of orders $0$ and $2$ in the first variable gives
$|T_{k}(\rho',\rho)|\leq Ce^{-c_{k}d(\rho',\rho)}\leq Ce^{-c_{k}s/(2C)}e^{-c_{k}d(\rho',\rho)/2}\leq C\varepsilon^{2}_{\rho}e^{-c_{k}d(\rho',\rho)/2}$.

(2) The kernel of $T_{k}\mathbf{1}_{A}$ is $T_{k}(\rho',\rho)\mathbf{1}_{A}(\rho)$.
For $\rho\in A$, $\int|T_{k}(\rho',\rho)|\,d\nu(\rho')\leq C\varepsilon^{2}_{\rho}\int e^{-c\,d(\rho',\rho)}d\nu(\rho')$
and, for every $\rho'$, $\int_{A}|T_{k}(\rho',\rho)|\,d\nu(\rho)\leq C\sup_{A}\varepsilon^{2}\int e^{-c\,d(\rho',\rho)}d\nu(\rho)$.
By (\ref{eq:volume_growth}), these integrals are bounded for $h$
small, and Schur's test gives $\left\Vert T_{k}\mathbf{1}_{A}\right\Vert \leq C\sup_{A}\varepsilon^{2}$;
moreover $\left\Vert \mathbf{1}_{A}T_{k}\right\Vert =\left\Vert (T_{k}\mathbf{1}_{A})^{\dagger}\right\Vert $.
With $A=Y$, $\left\Vert T_{k}\right\Vert \leq Ch$, since $\varepsilon_{\rho}\leq h^{1/2}$.
As $P^{(h)}_{k}$ is the spectral projector of $\Delta_{g_{h}}$ on
$[\lambda_{k}-1,\lambda_{k}+1]$, the spectrum of $\Delta_{g_{h}}$
in this interval lies in $[\lambda_{k}-\left\Vert T_{k}\right\Vert ,\lambda_{k}+\left\Vert T_{k}\right\Vert ]$.

(3) Let $A_{R}:=\{\rho:\ R_{h}(\rho)\geq R\}$. By (2), $\left\Vert T_{k}\mathbf{1}_{A_{R}}\right\Vert \leq ChR^{-2\kappa}\to0$
as $R\to\infty$, since $\kappa>0$. The set $Y\setminus A_{R}$ is
relatively compact and, by (1) and (\ref{eq:volume_growth}), $\iint_{Y\times(Y\setminus A_{R})}|T_{k}(\rho',\rho)|^{2}d\nu(\rho')\,d\nu(\rho)\leq C\nu(Y\setminus A_{R})<\infty$,
so that $T_{k}\mathbf{1}_{Y\setminus A_{R}}$ is Hilbert--Schmidt.
Hence $T_{k}$ is a norm limit of compact operators. 
\end{proof}

\begin{rem}
\label{rem:band_widths}For $a_{g}>0$ and fixed $h$, Theorem \ref{thm:band_widths}(2),
with $A_{R}:=\{R_{h}\geq R\}$, gives 
\[
\left\Vert (\Delta_{g_{h}}-\lambda_{k})P^{(h)}_{k}\mathbf{1}_{A_{R}}\right\Vert \leq ChR^{-2\kappa}:
\]
on the states of the band $k$ localized at the frequencies $R_{h}\geq R$,
$\Delta_{g_{h}}$ is equal to $\lambda_{k}$ up to $O(hR^{-2\kappa})$.
This is an estimate on localized states, not an assignment of a frequency
to each eigenvalue. Since $T_{k}$ is compact (3), the eigenvalues
of $\Delta_{g_{h}}$ in $[\lambda_{k}-1,\lambda_{k}+1]\setminus\{\lambda_{k}\}$
can only accumulate at $\lambda_{k}$, in accordance with Theorem
\ref{thm:essential_spectrum}. For $h=1/p$ and a general compatible
metric of bounded geometry, the width $O(h)$ of the first band is
\cite[Theorem 1.1]{kordyukov_ma_marinescu2019bounded}, and the widths
$O(h^{1/4})$ of the higher bands are \cite[arXiv v1, Theorem 1.4]{kordyukov2022spectral_bounded}
(Remark \ref{rem:band_structure_literature}); see also \cite{charles2024landau}
in the compact case. The proof above is internal, holds for real $h$,
and gives local widths $O(\varepsilon^{2}_{\rho})$, which decrease
at high frequency when $a_{g}>0$. The only first-order information
used is the cancellation of Lemma \ref{lem:tangent_models}(2). 
\end{rem}

\section{Wave packet transforms}\label{sec:resol_program}

A function $u$ on $M$ is lifted to phase space, constant along the
fibers, multiplied by the normalizing symbol $f_{0}$, and projected
onto the first band. The lift is not square integrable, but the kernel
of $P^{(h)}_{0}$ decays exponentially, so that the projection is
defined pointwise (Lemma \ref{lem:transform_defined}). In the flat
model, this construction is exactly the Bargmann transform (Proposition
\ref{prop:flat_transform}).

In this section, $g=g_{a_{g},b_{g}}$ is a metric of Definition \ref{def:metric_ab}
and $h\in(0,1]$ is small enough for Corollaries \ref{cor:gap_dilated}
and \ref{cor:P0_h_decay}. As in Section \ref{sec:resol_infinity},
the Schwartz kernels are taken with respect to $\nu$, and $L^{2}(Y)$
denotes $L^{2}(Y,\nu)$; on $M$ we use $L^{2}(M,G)$ with its Riemannian
density.  Recall that $\frac{1}{2}\leq b_{g}<1$ (Definition \ref{def:metric_ab});
the condition $b_{g}<1$ is used in Lemmas \ref{lem:almost_orthogonality}
and \ref{lem:distance_chart}.

\subsection{Definition of the transforms}\label{subsec:resol_transform_def}

\begin{cBoxB}{}
\begin{lem}
\label{lem:transform_defined}Let $s\in\mathbb{R}$ and $f$ a measurable
function on $Y$ with $|f(\rho)|\leq C_{f}\langle\rho\rangle^{s}$.
For $h$ small enough, depending on $s$, and $u\in L^{\infty}(M)$,
the integral 
\begin{equation}
(\mathcal{T}_{h,f}u)(\rho):=\int_{Y}K_{\nu}(\rho,\rho')\,f(\rho')\,u(\pi(\rho'))\,d\nu(\rho')\label{eq:def_T_h}
\end{equation}
converges absolutely, and $|(\mathcal{T}_{h,f}u)(\rho)|\leq C\langle\rho\rangle^{s}\left\Vert u\right\Vert _{L^{\infty}}$,
where $C$ depends on $h$, $s$ and $C_{f}$; for $s=0$, $C\leq C_{0}C_{f}$
with $C_{0}$ independent of $h$. We write $\mathcal{T}_{h,f}=P^{(h)}_{0}f\pi^{\circ}$. 
\end{lem}

\end{cBoxB}

\begin{proof}
Let $0<\varepsilon<\sqrt{n+3}-\sqrt{n+2}$. By Lemma \ref{lem:normalized_frames}(5),
$\log R_{h}$ is $Ch^{1/2}$-Lipschitz for $d=d_{g_{h}}$, and $h\langle\rho\rangle\leq R_{h}(\rho)\leq\langle\rho\rangle$;
hence 
\[
\langle\rho'\rangle^{s}\ineq{\ref{lem:normalized_frames}(5)}h^{-|s|}\langle\rho\rangle^{s}e^{|s|Ch^{1/2}d(\rho,\rho')}.
\]
With Corollary \ref{cor:P0_h_decay} for $k=\ell=0$ and $\varepsilon':=\varepsilon-|s|Ch^{1/2}$,
we obtain 
\[
|(\mathcal{T}_{h,f}u)(\rho)|\ineq{\ref{eq:P0_h_decay}}CC_{f}h^{-|s|}\langle\rho\rangle^{s}\left\Vert u\right\Vert _{L^{\infty}}\int_{Y}e^{-\varepsilon'd(\rho,\rho')}\,d\nu(\rho').
\]
Summing over the shells $t\leq d(\rho,\rho')<t+1$, the volume bound
(\ref{eq:volume_growth}) bounds the last integral by $C\sum_{t\in\mathbb{N}_{0}}(t+2)^{2n}e^{-(\varepsilon'-Ch^{1/2})t}$,
which is bounded uniformly in $h$ as soon as $\varepsilon'-Ch^{1/2}\geq\varepsilon/2$.
For $s=0$, the factor $h^{-|s|}$ is equal to $1$.
\end{proof}

The pointwise construction does not yet give an $L^{2}$ operator
on the base. In the proof of Theorem \ref{thm:local_models}, this
property follows from a decomposition of the packets into cells of
phase space (Lemma \ref{lem:cell_orthogonality}) and from the oscillation
of the packets in the fiber variables, which gives their almost orthogonality
(Lemma \ref{lem:almost_orthogonality}).

\begin{cBoxB}{}
\begin{prop}
\label{prop:flat_transform}\textbf{(Flat model)} Let $E$ be a Euclidean
vector space of dimension $n$, with density $dx$, and $Y=T^{*}E=E\oplus E^{*}$
with the flat compatible metric $g=g_{E}\oplus g^{-1}_{E}$. Then
$\mathbf{1}_{\{n\}}(\Delta_{g})=\mathcal{P}_{(\mathrm{V})}$ and $\pi^{\frac{n}{4}}\mathcal{P}_{(\mathrm{V})}\pi^{\circ}_{E}=\mathcal{B}_{(\mathrm{V})}$.
Hence $\mathcal{T}:=\mathbf{1}_{\{n\}}(\Delta_{g})f\pi^{\circ}_{E}$
with the constant symbol $f=\pi^{\frac{n}{4}}$ satisfies 
\[
\mathcal{T}^{\dagger}\mathcal{T}=\mathrm{Id}_{L^{2}(E,dx)},\qquad\mathcal{T}\mathcal{T}^{\dagger}=\mathbf{1}_{\{n\}}(\Delta_{g}),
\]
the adjoint being taken for the measure $\frac{dxd\xi}{(2\pi)^{n}}$
on $Y$. 
\end{prop}

\end{cBoxB}

\begin{proof}
Proposition~\ref{prop:tangent_model} identifies $\mathcal{P}_{(\mathrm{V})}$
with $\mathcal{B}_{(\mathrm{V})}\mathcal{B}^{\dagger}_{(\mathrm{V})}$.
In \eqref{eq:flat_vertical_kernel}, integrate the kernel over $\eta'$
against $(2\pi)^{-n}d\eta'$, with $y,y',\eta$ fixed. The result
is $\pi^{-n/2}e^{i\eta\cdot(y-y')-|y-y'|^{2}/2}$, which gives $\mathcal{P}_{(\mathrm{V})}\pi^{\circ}_{E}=\pi^{-n/4}\mathcal{B}_{(\mathrm{V})}$.
The unitary identities follow from the isometry and the description
of its range. 
\end{proof}

\section{Local models of the wave packet transform}\label{sec:resol_local_models}

In this section, $g=g_{a_{g},b_{g}}$ with $0\leq a_{g}\leq b_{g}$,
$h$ is real and small, and we use the notation of Sections \ref{sec:resol_infinity}
and \ref{sec:resol_second_order}. Let $\mathcal{T}:=\mathcal{T}_{h,f_{0}}$,
with the normalizing symbol $f_{0}$ of (\ref{eq:normalizing_symbol}).
Adjoints, denoted by $\dagger$, are taken for the reference scalar
products of $L^{2}(M,G)$ and $L^{2}(Y)$; the adjoint for the scalar
product induced by $\mathcal{T}$, which appears in the resolution
of identity, will be denoted by $\dagger_{\mathcal{H}}$. This section
is specific to the first band.

We show that $\mathcal{T}$ is an isomorphism from $L^{2}(M,G)$ onto
the first band $\mathrm{Ran}\,P^{(h)}_{0}$, close to a unitary operator,
and that it gives an exact resolution of identity (Theorem \ref{thm:resolution_identity}).
The proof compares $\mathcal{T}$, at the scale of its wave packets,
with two local models. The first one is given by the Gaussian packets
of the positive Lagrangian subspaces defined by the compatible metric
$g_{h}$: each packet is close to the Gaussian state of $\rho+\Lambda_{\rho}$
(Theorem \ref{thm:local_models} and Corollary \ref{cor:packets_infinity},
through Theorem \ref{thm:P0_infinity}). The comparison of $\mathcal{T}\mathcal{T}^{\dagger}$
with $P^{(h)}_{0}$, up to a Gram defect of order $\varepsilon^{2}_{\rho}$,
does not use this Gaussian approximation: it rests on the second-order
description of the projector (Theorem \ref{thm:projector_second})
and on the first-order cancellation of the tangent models (Lemma \ref{lem:tangent_models}),
and it gives the surjectivity of $\mathcal{T}$ (Proposition \ref{prop:TT_star}
and Corollary \ref{cor:T_onto}). The second model is the transform
with frozen position, which gives the injectivity (Proposition \ref{prop:lower_bound}).
Finally, Corollary \ref{cor:packets_infinity} shows that, for $a_{g}>0$
and fixed $h$, the wave packets are asymptotically Gaussian at high
frequency.

\subsection{The local models and the resolution of identity}\label{subsec:resol_local_statements}

For $\rho\in Y$, let $e_{\rho}$ be the function such that $e_{\rho}\,d\mathrm{vol}_{G}$
is the push-forward by $\pi$ of the measure $f_{0}(\rho')K_{\nu}(\rho',\rho)\,d\nu(\rho')$;
in canonical coordinates, 
\begin{equation}
e_{\rho}(y)=J_{G}(y)^{-1}\int_{T^{*}_{y}M}K_{\nu}((y,\eta),\rho)f_{0}(y,\eta)\,\frac{d\eta}{(2\pi)^{n}}.\label{eq:def_e_rho}
\end{equation}
By Lemma \ref{lem:transform_defined}, this measure is finite, so
that the integral converges absolutely for almost every $y$ and $e_{\rho}\in L^{1}(M)$;
by Theorem \ref{thm:local_models}(1), $e_{\rho}\in L^{2}(M,G)$.
Since $K_{\nu}(\rho,\rho')=\overline{K_{\nu}(\rho',\rho)}$, Lemma
\ref{lem:transform_defined} and Fubini's theorem give $(\mathcal{T}u)(\rho)=\langle e_{\rho},u\rangle_{L^{2}(M,G)}$
for $u\in L^{\infty}(M)$: $e_{\rho}$ is the \textbf{wave packet}
of $\mathcal{T}$ at $\rho$. To define a global Gaussian transform,
we fix a measurable choice of charts, that is, a measurable map $y\mapsto j(y)$
such that $y\in K_{j(y)}$ for every $y\in M$, for instance $j(y):=\min\{j:\ y\in K_{j}\}$.
With this choice, the Gaussian packet at $\rho$ is $\psi^{(j(y_{\rho}))}_{\rho}$,
computed in the chart $U_{j(y_{\rho})}$.

\begin{cBoxB}{}
\begin{thm}
\label{thm:local_models}\textbf{(Local models of the transform)}
Let $0\leq a_{g}\leq b_{g}$. There are $h_{0},c,C>0$ and, for $N\in\mathbb{N}_{0}$,
$C_{N}>0$ such that, for $h\leq h_{0}$:

(1) (Localization) There is a decomposition $e_{\rho}=e^{\mathrm{near}}_{\rho}+e^{\mathrm{far}}_{\rho}$,
measurable in $\rho\in Y$ and independent of the charts, with the
following properties. For every $j$ and $\rho\in T^{*}K^{\delta}_{j}$,
$e^{\mathrm{near}}_{\rho}$ is supported in $B_{G}(y_{\rho},\delta/2)$
and, in the coordinates of $U_{j}$, 
\[
J_{G}(y)^{\frac{1}{2}}e^{\mathrm{near}}_{\rho}(y)=D^{-\frac{1}{2}}_{\rho}e^{i\eta_{\rho}\cdot(y-y_{\rho})}\mathfrak{a}_{\rho}\left(L^{-1}_{\rho}(y-y_{\rho})\right),
\]
where the envelope $\mathfrak{a}_{\rho}\in C^{\infty}_{c}(\mathbb{R}^{n})$
satisfies $\left\Vert \mathfrak{a}_{\rho}\right\Vert _{(N)}:=\max_{|\beta|\leq N}\sup_{w}\langle w\rangle^{N}|\partial^{\beta}\mathfrak{a}_{\rho}(w)|\leq C_{N}$.
The far parts are exponentially small: $\left\Vert e^{\mathrm{far}}_{\rho}\right\Vert _{L^{2}(M,G)}\leq Ce^{-c/\sqrt{h}}$,
and the operator $(\mathcal{T}^{\mathrm{far}}u)(\rho):=\langle e^{\mathrm{far}}_{\rho},u\rangle$
satisfies $\left\Vert \mathcal{T}^{\mathrm{far}}\right\Vert \leq Ce^{-c/\sqrt{h}}$.

(2) (Gaussian model) For every $j$ and $\rho\in T^{*}K^{\delta}_{j}$,
$\left\Vert e_{\rho}-\psi^{(j)}_{\rho}\right\Vert _{L^{2}(M,G)}\leq Ch^{1/2}$;
in particular, $\left\Vert e_{\rho}\right\Vert \leq C$. Sharper estimates,
$\left\Vert e_{\rho}\right\Vert ^{2}=1+O(\varepsilon^{2}_{\rho})$
and $\left\Vert e_{\rho}-\psi^{(j)}_{\rho}\right\Vert \leq C\varepsilon_{\rho}$,
are given by Proposition \ref{prop:TT_star}(4) and Corollary \ref{cor:packets_infinity}.

(3) (Transforms) $\mathcal{T}$ extends to a bounded operator from
$L^{2}(M,G)$ to $L^{2}(Y)$, with range in $\mathrm{Ran}\,P^{(h)}_{0}$.
Let $(\mathcal{T}^{E}u)(\rho):=\langle\psi^{(j(y_{\rho}))}_{\rho},u\rangle$
be the Gaussian transform defined by the measurable choice of charts
$y\mapsto j(y)$. Then $\left\Vert \mathcal{T}-\mathcal{T}^{E}\right\Vert \leq Ch^{1/4}$. 
\end{thm}

\end{cBoxB}

\begin{rem}
\label{rem:local_models}By (2), at the scale of its packets, $\mathcal{T}$
is the Gaussian transform $\mathcal{T}^{E}$ of the family of positive
Lagrangian subspaces $\Lambda_{\rho}=\ker(J_{h,\rho}-i)$: the wave
packet at $\rho$ is, up to $O(h^{1/2})$ in $L^{2}$, the Gaussian
state of the affine Lagrangian space $\rho+\Lambda_{\rho}$ in the
chart, which only depends on the compatible structure of $g_{h}$
at $\rho$. This extends Proposition \ref{prop:flat_transform}, where
$\Lambda_{\rho}$ does not depend on $\rho$. By (1), the envelope
of the near part of the packet, read in the normalized frame, is a
Schwartz function with seminorms bounded uniformly in $\rho$ and
$h$; the proof below even gives $|\partial^{\beta}\mathfrak{a}_{\rho}(w)|\leq C_{\beta}\langle w\rangle^{|\beta|}e^{-c|w|/2}$.
Two localizations follow, which are decay properties and not properties
of exact support. In position, the near part decays exponentially
in the normalized position $w=L^{-1}_{\rho}(y-y_{\rho})$, that is,
away from the ellipsoid $y_{\rho}+E_{\rho}$ of the horizontal metric
$G_{H}(\rho)$ (Section \ref{subsec:resol_frames}), measured in units
of this ellipsoid. In frequency, the Fourier transform of the envelope
is a Schwartz function, so that the frequencies of the packet are
concentrated near $\eta_{\rho}$, with rapidly decaying tails in the
normalized frequency $L_{\rho}(\eta-\eta_{\rho})$; together, the
packet is concentrated near $\rho$ at the scale of the unit ball
of $g_{h}$ at $\rho$. A ball of fixed normalized radius leaves a
tail of fixed size, already for the Gaussian packets. The far part
is $O(e^{-c/\sqrt{h}})$ in $L^{2}$, by (1). Since $e_{\rho}$ does
not depend on the chart, (2) also shows that the Gaussian packets
of two charts at the same point differ by $O(h^{1/2})$. The corrected
packets of Theorem \ref{thm:resolution_identity} are only compared
with Gaussian packets in $L^{2}$. 
\end{rem}

\begin{cBoxB}{}
\begin{thm}
\label{thm:resolution_identity}\textbf{(Resolution of identity with
wave packets)} Let $g=g_{a_{g},b_{g}}$ with $0\leq a_{g}\leq b_{g}$
and $\mathcal{T}=\mathcal{T}_{h,f_{0}}$. There are $h_{0},C>0$ such
that, for real $h\leq h_{0}$:

(1) (Almost unitarity) $\mathcal{T}$ is an isomorphism from $L^{2}(M,G)$
onto $\mathrm{Ran}\,P^{(h)}_{0}$, and 
\begin{equation}
\left\Vert \mathcal{T}^{\dagger}\mathcal{T}-\mathrm{Id}\right\Vert =\left\Vert \mathcal{T}\mathcal{T}^{\dagger}-P^{(h)}_{0}\right\Vert \leq Ch.\label{eq:T_almost_unitary}
\end{equation}
More precisely, the row integrals of the kernel of $\mathcal{T}\mathcal{T}^{\dagger}-P^{(h)}_{0}$,
with polynomial weights in the distance, are $O(\varepsilon^{2}_{\rho})$
(Proposition \ref{prop:TT_star}); if $a_{g}>0$, $\mathcal{T}^{\dagger}\mathcal{T}-\mathrm{Id}$
is compact for every fixed $h\leq h_{0}$.

(2) (Exact resolution of identity) The operator $\mathcal{U}:=\mathcal{T}(\mathcal{T}^{\dagger}\mathcal{T})^{-1/2}$
is unitary from $L^{2}(M,G)$ onto $\mathrm{Ran}\,P^{(h)}_{0}$, and
$(\mathcal{U}u)(\rho)=\langle\hat{e}_{\rho},u\rangle$ with $\hat{e}_{\rho}:=(\mathcal{T}^{\dagger}\mathcal{T})^{-1/2}e_{\rho}$.
For all $\rho,\rho'\in Y$, $\langle\hat{e}_{\rho},\hat{e}_{\rho'}\rangle=K_{\nu}(\rho,\rho')$;
in particular $\left\Vert \hat{e}_{\rho}\right\Vert ^{2}=K_{\nu}(\rho,\rho)=1+O(\varepsilon^{2}_{\rho})$.
Moreover $\left\Vert \hat{e}_{\rho}-e_{\rho}\right\Vert \leq C\varepsilon^{2}_{\rho}$,
and $\left\Vert \hat{e}_{\rho}-\psi^{(j)}_{\rho}\right\Vert \leq C\varepsilon_{\rho}$
for $y_{\rho}\in K^{\delta}_{j}$. The family $(\hat{e}_{\rho})_{\rho\in Y}$
gives the resolution of identity 
\begin{equation}
\langle v,u\rangle_{L^{2}(M,G)}=\int_{Y}\overline{\langle\hat{e}_{\rho},v\rangle}\,\langle\hat{e}_{\rho},u\rangle\,d\nu(\rho),\qquad u=\int_{Y}\hat{e}_{\rho}\,\langle\hat{e}_{\rho},u\rangle\,d\nu(\rho).\label{eq:resolution_identity_unitary}
\end{equation}
The first identity means that $\int_{Y}\hat{e}_{\rho}\langle\hat{e}_{\rho},\cdot\rangle\,d\nu(\rho)=\mathrm{Id}$
in the weak operator sense; the second one, the reconstruction of
$u$, converges in the norm of $L^{2}(M,G)$ along any exhausting
sequence of compact subsets of $Y$.

(3) (Induced scalar product) For the scalar product $\langle u,v\rangle_{\mathcal{H}}:=\langle\mathcal{T}u,\mathcal{T}v\rangle_{L^{2}(Y)}$,
whose norm is equivalent to that of $L^{2}(M,G)$, $\mathcal{T}$
is unitary onto $\mathrm{Ran}\,P^{(h)}_{0}$: $\mathcal{T}^{\dagger_{\mathcal{H}}}\mathcal{T}=\mathrm{Id}$
and $\mathcal{T}\mathcal{T}^{\dagger_{\mathcal{H}}}=P^{(h)}_{0}$.
The wave packets $\varphi_{\rho}:=(\mathcal{T}^{\dagger}\mathcal{T})^{-1}e_{\rho}$
satisfy $(\mathcal{T}u)(\rho)=\langle\varphi_{\rho},u\rangle_{\mathcal{H}}$
and $\langle\varphi_{\rho},\varphi_{\rho'}\rangle_{\mathcal{H}}=K_{\nu}(\rho,\rho')$
for all $\rho,\rho'\in Y$, and $u=\int_{Y}\varphi_{\rho}\langle\varphi_{\rho},u\rangle_{\mathcal{H}}d\nu(\rho)$,
in the same sense as in (2). Moreover $\left\Vert \varphi_{\rho}-e_{\rho}\right\Vert \leq C\varepsilon^{2}_{\rho}$,
and $\left\Vert \varphi_{\rho}-\psi^{(j)}_{\rho}\right\Vert _{\mathcal{H}}\leq C\varepsilon_{\rho}$
for $y_{\rho}\in K^{\delta}_{j}$. 
\end{thm}

\end{cBoxB}

\begin{rem}
\label{rem:resolution_identity}The resolution of identity is exact,
not asymptotic: the range of $\mathcal{T}$ is exactly the first band,
a closed subspace defined spectrally, and the asymptotic analysis
only serves to prove that $\mathcal{T}$ is an isomorphism onto it
and to identify the wave packets with Gaussian packets. The theorem
involves three families of wave packets, which differ by $O(h)$ in
$L^{2}(M,G)$. The packets $e_{\rho}$ of $\mathcal{T}$ are given
directly by the first band: $e_{\rho}\,d\mathrm{vol}_{G}$ is the
integral along the fiber of the coherent state $K_{\nu}(\cdot,\rho)$,
weighted by $f_{0}$; by (1), they form an almost Parseval frame,
with frame bounds $1\pm Ch$. The packets $\hat{e}_{\rho}$ are obtained
by the polar correction $(\mathcal{T}^{\dagger}\mathcal{T})^{-1/2}$,
defined globally by functional calculus; since the Gram defect is
localized, they differ from $e_{\rho}$ by $O(\varepsilon^{2}_{\rho})$,
and so do the packets $\varphi_{\rho}$. They form a continuous Parseval
frame of $L^{2}(M,G)$ indexed by $Y$, by (\ref{eq:resolution_identity_unitary}),
and their Gram kernel for the scalar product of $L^{2}(M,G)$ is exactly
the kernel of $P^{(h)}_{0}$: the unitary operator $\mathcal{U}$
identifies $L^{2}(M,G)$ with the first band. They are not unit vectors:
$\left\Vert \hat{e}_{\rho}\right\Vert ^{2}=K_{\nu}(\rho,\rho)$ is
the density of the first band with respect to $\nu$, equal to $1$
up to $O(\varepsilon^{2}_{\rho})$ by Theorem \ref{thm:projector_second}(3).
Only their approximation by Gaussian packets in $L^{2}$ is proved
here, not uniform bounds on their envelopes. Finally, the packets
$\varphi_{\rho}$ represent $\mathcal{T}$ for the induced scalar
product, for which $\mathcal{T}$ is unitary without correction, and
their Gram kernel for this scalar product is again the kernel of $P^{(h)}_{0}$. 
\end{rem}

\subsection{Families of wave packets}\label{subsec:resol_packets}

\begin{cBoxB}{}
\begin{lem}
\label{lem:almost_orthogonality}\textbf{(Almost orthogonality of
wave packets)} Let $0\leq a_{g}\leq b_{g}<1$, $h\in(0,1]$, $B_{0}\subset\mathbb{R}^{n}$
a bounded set, and $R:B_{0}\times\mathbb{R}^{n}\to[1,+\infty)$ a
measurable function with $C^{-1}_{R}\langle h\eta\rangle\leq R(y,\eta)\leq C_{R}\langle h\eta\rangle$.
For $\rho\in B_{0}\times\mathbb{R}^{n}$, define $L_{\rho}$, $D_{\rho}$
and $\Phi_{\rho}$ as in Definition \ref{def:normalized_frame}, with
$R(\rho)$ instead of $R_{h}(\rho)$. For $\mathfrak{a}\in C^{\infty}(\mathbb{R}^{n})$
and $N\in\mathbb{N}_{0}$, let $\left\Vert \mathfrak{a}\right\Vert _{(N)}:=\max_{|\beta|\leq N}\sup_{w}\langle w\rangle^{N}|\partial^{\beta}\mathfrak{a}(w)|$.
A \textbf{wave packet} at $\rho$ with envelope $\mathfrak{a}$ is
a function 
\begin{equation}
v(y)=D^{-\frac{1}{2}}_{\rho}e^{i\eta_{\rho}\cdot(y-y_{\rho})}\mathfrak{a}\left(L^{-1}_{\rho}(y-y_{\rho})\right),\qquad y\in\mathbb{R}^{n}.\label{eq:packet_in_frame}
\end{equation}
Let $N_{0}\in\mathbb{N}_{0}$ with $N_{0}\geq4n+4$ and $(1-b_{g})N_{0}\geq2n+2$,
and $N_{1}:=3N_{0}+n+1$. There are $K,C>0$, depending only on $n$,
$b_{g}$, $N_{0}$, $C_{R}$ and $B_{0}$, such that the following
holds, with $\nu_{0}:=\frac{dyd\eta}{(2\pi)^{n}}$ and 
\begin{equation}
\Theta(\rho,\rho'):=\begin{cases}
\langle\Phi^{-1}_{\rho}(\rho')\rangle^{-N_{0}} & \text{if }K^{-1}\leq R(\rho')/R(\rho)\leq K,\\
\left(h^{1/2}\max(R(\rho),R(\rho'))^{b_{g}-1}\right)^{N_{0}} & \text{otherwise.}
\end{cases}\label{eq:def_Theta_packets}
\end{equation}

(1) If $v,v'$ are wave packets at $\rho,\rho'\in B_{0}\times\mathbb{R}^{n}$
with envelopes $\mathfrak{a},\mathfrak{a}'$, then 
\[
|\langle v,v'\rangle|\leq C\|\mathfrak{a}\|_{(N_{1})}\|\mathfrak{a}'\|_{(N_{1})}\Theta(\rho,\rho').
\]

(2) $\sup_{\rho}\int\Theta(\rho,\rho')^{1/2}d\nu_{0}(\rho')\leq C$
and, for $t\geq1$, $\sup_{\rho}\int_{|\Phi^{-1}_{\rho}(\rho')|\geq t}\Theta(\rho,\rho')\,d\nu_{0}(\rho')\leq C(t^{-1}+h)$,
the integrals being over $\rho'\in B_{0}\times\mathbb{R}^{n}$.

(3) Let $Y_{0}\subset B_{0}\times\mathbb{R}^{n}$ be measurable and
$(v_{\rho})_{\rho\in Y_{0}}$ a measurable family of wave packets
at $\rho$, with envelopes $\mathfrak{a}_{\rho}$, such that $A:=\sup_{\rho}\left\Vert \mathfrak{a}_{\rho}\right\Vert _{(N_{1})}<\infty$,
and let $\varepsilon:=\sup_{\rho}\left\Vert v_{\rho}\right\Vert _{L^{2}}$.
Then $(Eu)(\rho):=\langle v_{\rho},u\rangle$ defines a bounded operator
$E:L^{2}(\mathbb{R}^{n})\to L^{2}(Y_{0},\nu_{0})$, and 
\begin{equation}
\left\Vert E\right\Vert \leq C\min\left(A,\sqrt{A\varepsilon}\right).\label{eq:almost_orthogonality}
\end{equation}
\end{lem}

\end{cBoxB}

\begin{proof}
We take $K\geq4C^{2}_{R}$. (1) Assume first $K^{-1}\leq R(\rho')/R(\rho)\leq K$.
Let $(w_{0},\zeta_{0}):=\Phi^{-1}_{\rho}(\rho')$ and $\lambda:=L^{-1}_{\rho'}L_{\rho}$,
a diagonal matrix with $|\lambda|,|\lambda^{-1}|\leq K$. The change
of variables $y=y_{\rho}+L_{\rho}w$ gives 
\[
\langle v,v'\rangle\eq{y=y_{\rho}+L_{\rho}w}(\det\lambda)^{\frac{1}{2}}e^{i\eta_{\rho'}\cdot(y_{\rho}-y_{\rho'})}\int e^{i\zeta_{0}\cdot w}\,\overline{\mathfrak{a}(w)}\,\mathfrak{a}'(\lambda(w-w_{0}))\,dw.
\]
Integrate by parts with $(1-\Delta_{w})^{N_{0}}$, which gives a factor
$\langle\zeta_{0}\rangle^{-2N_{0}}$. Peetre's inequality gives 
\[
\langle w\rangle^{-N_{1}}\langle w-w_{0}\rangle^{-N_{1}}\le2^{N_{0}/2}\langle w_{0}\rangle^{-N_{0}}\langle w\rangle^{N_{0}-N_{1}}.
\]
The resulting estimate is 
\[
|\langle v,v'\rangle|\ineq{\text{parts, Peetre}}C\|\mathfrak{a}\|_{(N_{1})}\|\mathfrak{a}'\|_{(N_{1})}\langle\zeta_{0}\rangle^{-2N_{0}}\langle w_{0}\rangle^{-N_{0}},
\]
which implies (1) in this regime.

Assume now $R(\rho')>KR(\rho)$, the case $R(\rho)>KR(\rho')$ being
symmetric. Then $\langle h\eta_{\rho'}\rangle\geq4\langle h\eta_{\rho}\rangle$,
so that $q:=\eta_{\rho'}-\eta_{\rho}$ satisfies $|q|\geq(2C_{R}h)^{-1}R(\rho')$.
We write $v=e^{i\eta_{\rho}\cdot y}\tilde{v}$, $v'=e^{i\eta_{\rho'}\cdot y}\tilde{v}'$,
and integrate by parts $N_{0}$ times with $\frac{q\cdot\partial_{y}}{i|q|^{2}}e^{iq\cdot y}=e^{iq\cdot y}$.
Since $a_{g}\leq b_{g}$, $\left\Vert L^{-1}_{\rho}\right\Vert =h^{-1/2}R(\rho)^{b_{g}}$,
so that $\left\Vert \partial^{\beta}\tilde{v}\right\Vert _{L^{2}}\leq C(h^{-1/2}R(\rho')^{b_{g}})^{|\beta|}\left\Vert \mathfrak{a}\right\Vert _{(N_{1})}$
for $|\beta|\leq N_{0}$, and similarly for $\tilde{v}'$. The Cauchy--Schwarz
inequality gives $|\langle v,v'\rangle|\leq C\left\Vert \mathfrak{a}\right\Vert _{(N_{1})}\left\Vert \mathfrak{a}'\right\Vert _{(N_{1})}(|q|^{-1}h^{-1/2}R(\rho')^{b_{g}})^{N_{0}}$,
which is (1).

(2) In the region $K^{-1}\leq R(\rho')/R(\rho)\leq K$, the change
of variables $\rho'=\Phi_{\rho}(W)$, with $\Phi^{*}_{\rho}\nu_{0}=\frac{dW}{(2\pi)^{n}}$,
bounds the integrals by $C\int\langle W\rangle^{-N_{0}/2}dW$ and
$C\int_{|W|\geq t}\langle W\rangle^{-N_{0}}dW\leq Ct^{-1}$. In the
other region, for $\gamma\in\{\frac{1}{2},1\}$, 
\[
\begin{aligned}\int_{R(\rho')>KR(\rho)}\left(h^{\frac{1}{2}}R(\rho')^{b_{g}-1}\right)^{\gamma N_{0}}d\nu_{0}(\rho') & \leq Ch^{\frac{\gamma N_{0}}{2}-n},\\
\int_{R(\rho')<R(\rho)/K}\left(h^{\frac{1}{2}}R(\rho)^{b_{g}-1}\right)^{\gamma N_{0}}d\nu_{0}(\rho') & \leq Ch^{\frac{\gamma N_{0}}{2}-n}R(\rho)^{n-\gamma(1-b_{g})N_{0}},
\end{aligned}
\]
since $B_{0}$ is bounded and $\gamma(1-b_{g})N_{0}>n$; by the choice
of $N_{0}$, both are at most $C$, and at most $Ch$ for $\gamma=1$.

(3) For $F\in L^{2}(Y_{0},\nu_{0})$ with bounded support, $E^{\dagger}F:=\int v_{\rho}F(\rho)\,d\nu_{0}(\rho)$
converges in $L^{2}(\mathbb{R}^{n})$. Although $\Theta$ is not symmetric,
the kernel $\langle v_{\rho},v_{\rho'}\rangle$ of $EE^{\dagger}$
is Hermitian, so that Schur's test only requires a single uniform
bound on its integrals in $\rho'$: 
\[
\left\Vert E^{\dagger}F\right\Vert ^{2}=\iint\overline{F(\rho)}\langle v_{\rho},v_{\rho'}\rangle F(\rho')\,d\nu_{0}(\rho)d\nu_{0}(\rho')\ineq{\text{Schur}}\sup_{\rho}\int|\langle v_{\rho},v_{\rho'}\rangle|\,d\nu_{0}(\rho')\left\Vert F\right\Vert ^{2}.
\]
By (1), the Cauchy--Schwarz inequality and $\Theta\leq1$, 
\[
|\langle v_{\rho},v_{\rho'}\rangle|\ineq{(1),\text{ Cauchy–Schwarz}}\min(\varepsilon^{2},CA^{2}\Theta)\ineq{\Theta\leq1}C\min(A^{2},A\varepsilon)\,\Theta^{1/2},
\]
so (2) gives $\left\Vert E^{\dagger}F\right\Vert \leq C\min(A,\sqrt{A\varepsilon})\left\Vert F\right\Vert $.
Hence $E^{\dagger}$ extends to a bounded operator, and $\langle F,Eu\rangle=\langle E^{\dagger}F,u\rangle$
gives the bound on $E$. 
\end{proof}

\begin{rem}
\label{rem:almost_orthogonality}The two regimes of $\Theta$ have
a simple meaning. When $R(\rho)$ and $R(\rho')$ are comparable,
so are the two frames, and $\Theta$ measures the separation of $\rho'$
from $\rho$ in the frame of $\rho$, i.e. at the scale of the wave
packets. Otherwise, the frames are not comparable, and the overlap
is controlled by the separation of the frequencies alone: each integration
by parts gains the ratio between the frequency spread $h^{-1/2}\max(R(\rho),R(\rho'))^{b_{g}}$
of the finer packet and the frequency separation, of order $h^{-1}\max(R(\rho),R(\rho'))$;
this ratio is small because $b_{g}<1$, i.e. because a wave packet
contains many oscillations. Since $B_{0}$ is bounded, a single bound
$C_{N}(\langle\Phi^{-1}_{\rho}(\rho')\rangle^{-N}+\langle\Phi^{-1}_{\rho'}(\rho)\rangle^{-N})$
could also be obtained, by increasing the number of integrations by
parts in the second regime, hence at the price of higher seminorms
of the envelopes; the two regimes give a more natural and more economical
proof. Part (3) is a Bessel type inequality for families of wave packets.
Its second bound, $\left\Vert E\right\Vert \leq C\sqrt{A\varepsilon}$
in (\ref{eq:almost_orthogonality}), is the main tool of this section:
a family of wave packets with small $L^{2}$ norms defines a small
operator, with a square-root loss, when the envelopes are uniformly
bounded. Lemma \ref{lem:almost_orthogonality} only involves the frames
and the bounds $\left\Vert \mathfrak{a}_{\rho}\right\Vert _{(N_{1})}$;
it applies to any family of packets whose shape, measured in the normalized
frames, stays in a bounded subset of the Schwartz space. For instance,
since $(\det S)^{1/4}=D^{-1/2}_{\rho}(\det\hat{S})^{1/4}$, a Gaussian
packet $\psi^{S,\Gamma}_{\rho}$ is a wave packet at $\rho$ with
envelope $\pi^{-n/4}(\det\hat{S})^{1/4}\exp(\frac{i}{2}w\cdot(\hat{\Gamma}+i\hat{S})w)$,
where $\hat{S}:=L_{\rho}SL_{\rho}$ and $\hat{\Gamma}:=L_{\rho}\Gamma L_{\rho}$;
its seminorms are bounded when $(\hat{S},\hat{\Gamma})$ stays in
a compact set with $\hat{S}\geq c>0$. By Lemma \ref{lem:normalized_frames}(3)
and (4), this holds for the packets $\psi^{(j)}_{\rho}$, and more
generally for the Gaussian packets at a point $\rho'$ with the matrices
of a point $\rho''$, when $\rho'$ and $\rho''$ belong to $\Phi_{\rho}(B(0,r_{\rho}))\cup\{(y',\eta_{\rho}):\ y'\in K^{\delta}_{j}\}$.
In the proofs below, an overlap is often bounded both by $C\Theta(\rho,\rho')$,
by (1), and by $C\varepsilon\langle\Phi^{-1}_{\rho}(\rho')\rangle^{m}$,
by the Cauchy--Schwarz inequality, with $\varepsilon$ small and
a polynomial loss of order $m\geq0$. If $K^{-1}\leq R(\rho')/R(\rho)\leq K$,
then $\min(x,y)\leq x^{1/2}y^{1/2}$ bounds it by $C\varepsilon^{1/2}\langle\Phi^{-1}_{\rho}(\rho')\rangle^{(m-N_{0})/2}$,
which is integrable in $W=\Phi^{-1}_{\rho}(\rho')$ as soon as $N_{0}>4n+m$.
Since all the envelopes of this section are Schwartz functions, with
bounded seminorms of every order, $N_{0}$ may be taken as large as
needed. 
\end{rem}

The tails of the wave packets are controlled by a discrete version
of Lemma \ref{lem:almost_orthogonality}, on cells of size one for
$g_{h}$. They use the volume bound (\ref{eq:volume_growth}).

\begin{cBoxB}{}
\begin{lem}
\label{lem:cell_partition}\textbf{(Cells)} Fix $\varepsilon\in(0,\sqrt{n+3}-\sqrt{n+2})$,
as in Corollary \ref{cor:P0_h_decay}. There are $h_{0},c_{*},C>0$
and, for $k\in\mathbb{N}_{0}$, $C_{k}>0$, such that, for $h\leq h_{0}$,
there exist points $(\rho_{c})_{c\in\mathcal{C}}$ of $Y$ and functions
$\theta_{c}\in C^{\infty}_{c}(Y;[0,1])$ with the following properties.

(1) The balls $B(\rho_{c},1)$ are pairwise disjoint, and $\nu(B(\sigma,1))\geq c_{*}$
for $\sigma\in Y$.

(2) $\mathrm{supp}\,\theta_{c}\subset B(\rho_{c},3)$, $\sum_{c}\theta_{c}=1$,
$\left\Vert \nabla^{k}\theta_{c}\right\Vert _{g_{h}}\leq C_{k}$,
and at most $C$ functions $\theta_{c}$ do not vanish at a given
point.

(3) For $\rho\in Y$ and $s\geq0$, 
\begin{equation}
\sum_{c:\,d(\rho,\rho_{c})\geq s}e^{-\varepsilon d(\rho,\rho_{c})}\leq Ce^{-\varepsilon s/2},\qquad\sup_{c\in\mathcal{C}}\int_{Y}e^{-\varepsilon d(\rho',\rho_{c})}\,d\nu(\rho')\leq C.\label{eq:cell_sums}
\end{equation}
\end{lem}

\end{cBoxB}

\begin{proof}
Let $(\rho_{c})_{c\in\mathcal{C}}$ be a maximal family of points
of $Y$ with $d(\rho_{c},\rho_{c'})\geq2$ for $c\neq c'$; it is
countable, the balls $B(\rho_{c},1)$ are disjoint, and the balls
$B(\rho_{c},2)$ cover $Y$. For $\sigma\in Y$, Lemma \ref{lem:normalized_frames}(2),
in the chart $U_{j(y_{\sigma})}$, gives $B(\sigma,1)\supset\Phi_{\sigma}(B(0,C^{-1}))$,
of $\nu$-measure $\omega_{2n}C^{-2n}(2\pi)^{-n}$; this gives (1),
and (\ref{eq:volume_growth}) then gives 
\begin{equation}
\#\{c\in\mathcal{C}:\ d(\rho,\rho_{c})\leq t\}\leq C(t+2)^{2n}e^{Ch^{1/2}t}.\label{eq:cell_count}
\end{equation}
By Lemma \ref{lem:dilated_metric} and Proposition \ref{prop:metric_g_bounded_geometry},
$\mathrm{inj}_{g_{h}}>3$, and the coefficients of $g_{h}$ and of
its inverse in normal coordinates are bounded in every $C^{k}$ norm
on the balls of radius $3$, uniformly in $h$. Hence, for $\psi\in C^{\infty}(\mathbb{R};[0,1])$
equal to $1$ on $(-\infty,4]$ and to $0$ on $[8,+\infty)$, the
functions $\phi_{c}:=\psi(d(\rho_{c},\cdot)^{2})$ are smooth, supported
in the closed balls of radius $2\sqrt{2}$, with bounded covariant
derivatives, and $\phi:=\sum_{c}\phi_{c}\geq1$; by (\ref{eq:cell_count})
with $t=3$, $\theta_{c}:=\phi_{c}/\phi$ satisfies (2). Finally,
(3) follows from (\ref{eq:cell_count}) and (\ref{eq:volume_growth}),
by summing over the shells $t\leq d(\rho,\rho_{c})<t+1$, for $h$
small enough that $Ch^{1/2}\leq\varepsilon/8$. 
\end{proof}

\begin{cBoxB}{}
\begin{lem}
\label{lem:cell_orthogonality}\textbf{(Almost orthogonality on cells)}
Let $(\rho_{c})_{c\in\mathcal{C}}$ be as in Lemma \ref{lem:cell_partition},
$C_{2}\geq1$, and $N_{1}$ as in Lemma \ref{lem:almost_orthogonality}.
For $\rho\in Y$ and $c\in\mathcal{C}$, let $w_{\rho,c}\in L^{2}(M,G)$,
measurable in $\rho$, supported in $B_{G}(y_{\rho_{c}},\delta/2)$,
be such that, in the coordinates of every chart $U_{j}$ with $y_{\rho_{c}}\in K^{\delta}_{j}$,
$J^{1/2}_{G}w_{\rho,c}$ is a wave packet at $\rho_{c}$ with an envelope
supported in $B(0,C_{2})$, of seminorm $\left\Vert \cdot\right\Vert _{(N_{1})}$
at most $A(\rho,c)$. Let 
\[
S_{1}:=\sup_{\rho\in Y}\sum_{c\in\mathcal{C}}A(\rho,c),\qquad S_{2}:=\sup_{c\in\mathcal{C}}\int_{Y}A(\rho,c)\,d\nu(\rho).
\]
There is $C>0$, depending only on $C_{2}$ and on the data of this
section, such that, if $S_{1}<\infty$, the series $v_{\rho}:=\sum_{c}w_{\rho,c}$
converges absolutely in $L^{2}(M,G)$, with $\left\Vert v_{\rho}\right\Vert \leq CS_{1}$,
and the operator $(Eu)(\rho):=\langle v_{\rho},u\rangle_{L^{2}(M,G)}$
satisfies $\left\Vert E\right\Vert \leq C(S_{1}S_{2})^{1/2}$. 
\end{lem}

\end{cBoxB}

\begin{proof}
Step 1: recentering. Let $\rho'\in T^{*}K^{\delta}_{j}$ and $\sigma:=\Phi_{\rho'}(w_{0},\zeta_{0})$,
with $|(w_{0},\zeta_{0})|\leq C_{0}$ and $\frac{1}{2}\leq R_{h}(\sigma)/R_{h}(\rho')\leq2$.
Then $\lambda:=L^{-1}_{\rho'}L_{\sigma}$ is diagonal, with entries
in $[\frac{1}{2},2]$, and, since $\eta_{\rho'}=\eta_{\sigma}-L^{-1}_{\rho'}\zeta_{0}$,
a wave packet at $\rho'$ with envelope $\mathfrak{a}$ is a wave
packet at $\sigma$ with envelope $(\det\lambda)^{1/2}e^{i\eta_{\rho'}\cdot(y_{\sigma}-y_{\rho'})}e^{-i\zeta_{0}\cdot\lambda w}\mathfrak{a}(w_{0}+\lambda w)$,
whose seminorms are at most $C_{N}\left\Vert \mathfrak{a}\right\Vert _{(N)}$,
with $C_{N}$ depending on $C_{0}$, by Peetre's inequality.

Step 2: two cells. Since $\left\Vert L_{\rho_{c}}\right\Vert \leq h^{1/2}$,
$w_{\rho,c}$ is supported in the coordinate ball of radius $C_{2}h^{1/2}$
around $y_{\rho_{c}}$, so that $\langle w_{\rho,c},w_{\rho',c'}\rangle=0$
unless $d_{G}(y_{\rho_{c}},y_{\rho_{c'}})\leq Ch^{1/2}$. In that
case, let $j:=j(y_{\rho_{c}})$. For $h$ small, $y_{\rho_{c'}}\in K^{\delta}_{j}$
and, by Lemma \ref{lem:normalized_frames}(1),(2) at $\rho_{c'}$,
every $\sigma\in B(\rho_{c'},1)$ satisfies the assumptions of Step
1 with $\rho'=\rho_{c'}$, and $y_{\sigma}\in K^{\delta}_{j}$. By
Step 1 and Lemma \ref{lem:almost_orthogonality}(1) in the chart $U_{j}$,
$|\langle w_{\rho,c},w_{\rho',c'}\rangle|\leq CA(\rho,c)A(\rho',c')\Theta_{j}(\rho_{c},\sigma)$,
where $\Theta_{j}$ is the function $\Theta$ of that lemma for the
chart $U_{j}$. Averaging over $\sigma\in B(\rho_{c'},1)$, of measure
at least $c_{*}$, we get 
\begin{equation}
|\langle w_{\rho,c},w_{\rho',c'}\rangle|\ineq{\text{mean over }B(\rho_{c'},1)}CA(\rho,c)A(\rho',c')\int_{B(\rho_{c'},1)}\Theta_{j}(\rho_{c},\sigma)\,d\nu(\sigma),\label{eq:two_cells}
\end{equation}
without any study of the variation of $\Theta_{j}$ between its two
regimes.

Step 3: Schur's test. Since $\left\Vert w_{\rho,c}\right\Vert \leq CA(\rho,c)$,
$v_{\rho}$ converges absolutely, with $\left\Vert v_{\rho}\right\Vert \leq CS_{1}$.
For compactly supported $F\in L^{2}(Y,\nu)$, the squared norm of
$\int v_{\rho}F(\rho)\,d\nu(\rho)$ is the quadratic form of the Hermitian
kernel $\langle v_{\rho},v_{\rho'}\rangle$. By \eqref{eq:two_cells},
with $j(c)=j(y_{\rho_{c}})$, 
\[
\int_{Y}|\langle v_{\rho},v_{\rho'}\rangle|\,d\nu(\rho')\ineq{\ref{eq:two_cells}}C\sum_{c}A(\rho,c)\sum_{c'}\int_{B(\rho_{c'},1)}\Theta_{j(c)}(\rho_{c},\sigma)\,d\nu(\sigma)\cdot\sup_{c'}\int_{Y}A(\rho',c')\,d\nu(\rho'),
\]
where the sum over $c'$ is restricted to the cells with $d_{G}(y_{\rho_{c}},y_{\rho_{c'}})\leq Ch^{1/2}$.
The balls $B(\rho_{c'},1)$ are disjoint, so the inner sum is bounded
by $\int\Theta_{j(c)}(\rho_{c},\sigma)\,d\nu(\sigma)\le C$ by Lemma~\ref{lem:almost_orthogonality}(2).
Thus 
\[
\int_{Y}|\langle v_{\rho},v_{\rho'}\rangle|\,d\nu(\rho')\ineq{\ref{lem:almost_orthogonality}(2)}CS_{1}S_{2}.
\]
Schur's test, as in Lemma~\ref{lem:almost_orthogonality}(3), gives
$\|E\|^{2}\le CS_{1}S_{2}$. 
\end{proof}

\begin{rem}
\label{rem:cell_orthogonality}Lemma \ref{lem:cell_orthogonality}
is a discrete counterpart of Lemma \ref{lem:almost_orthogonality}(3):
superpositions of wave packets centered on cells of size one for $g_{h}$
define a bounded operator as soon as the matrix of their sizes satisfies
the two conditions of Schur's test. Only the frames and the separation
of the cells are used. The oscillations of the packets enter through
Lemma~\ref{lem:almost_orthogonality}(1). This bound controls the
tails in operator norm even for $a_{g}=0$. 
\end{rem}

\subsection{Proof of Theorem \ref{thm:local_models}}\label{subsec:resol_proof_local}

By (\ref{eq:def_e_rho}), $e_{\rho}\,d\mathrm{vol}_{G}=\pi_{*}(f_{0}K_{\nu}(\cdot,\rho)\,\nu)$
is the integral along the fibers of $\pi$ of the coherent state $K_{\nu}(\cdot,\rho)$
of the first band, weighted by $f_{0}$. We cut it with the cells
of Lemma \ref{lem:cell_partition}. Each cell is a wave packet, whose
size decreases exponentially with its distance to $\rho$. The cells
at distance less than $r\asymp h^{-1/2}$ form the near part, which
is read in the frame $\Phi_{\rho}$ through the function $k_{\rho}$
of Lemma \ref{lem:P0_frame}; the other cells form the far part, controlled
by Lemma \ref{lem:cell_orthogonality}. The Gaussian model (2) follows
from the comparison of $k_{\rho}$ with the tangent model (Theorem
\ref{thm:P0_infinity}), since the integral along the fiber of the
coherent state of the tangent model is proportional to the Gaussian
packet of $\Lambda_{\rho}$, by Lemma \ref{lem:gaussian_packets}(3).
Finally, Lemmas \ref{lem:almost_orthogonality} and \ref{lem:cell_orthogonality}
give (3). 
\begin{proof}
(1) Near part. The \textbf{cells} of $e_{\rho}$ are the functions
$e_{\rho,c}$, $c\in\mathcal{C}$, defined by $e_{\rho,c}\,d\mathrm{vol}_{G}:=\pi_{*}(\theta_{c}f_{0}K_{\nu}(\cdot,\rho)\,\nu)$.
Let $r:=c_{1}h^{-1/2}/(2C)$, with $C$ as in Lemma \ref{lem:normalized_frames}(2),
let $e^{\mathrm{near}}_{\rho}$ and $\theta^{\mathrm{near}}_{\rho}$
be the sums of the cells $e_{\rho,c}$ and of the functions $\theta_{c}$
over the $c$ with $d(\rho,\rho_{c})<r$, and $e^{\mathrm{far}}_{\rho}:=e_{\rho}-e^{\mathrm{near}}_{\rho}$;
they are measurable in $\rho$ and do not depend on the charts. Let
$j$ with $\rho\in T^{*}K^{\delta}_{j}$. Since $\theta^{\mathrm{near}}_{\rho}$
is supported in $B(\rho,r+3)$ and equal to $1$ on $B(\rho,r-3)$,
Lemma \ref{lem:normalized_frames}(2) shows that $\hat{\chi}_{\rho}:=\theta^{\mathrm{near}}_{\rho}\circ\Phi_{\rho}$
is supported in $B(0,r_{\rho})$ and equal to $1$ on $B(0,r/(2C))$,
for $h$ small. Its derivatives are bounded, by Lemma \ref{lem:cell_partition}(2),
since the coordinate vector fields $\partial_{W_{k}}$ have bounded
$g_{h}$-norms and the Christoffel symbols of $\hat{G}_{\rho}$ are
bounded with all their derivatives on $B(0,r_{\rho})$, by (\ref{eq:frame_geometry}).
Since $\kappa\leq a_{g}\leq b_{g}$, the set $\Phi_{\rho}(B(0,r_{\rho}))$
lies over the ball of radius $|L_{\rho}|r_{\rho}=c_{1}R_{h}(\rho)^{\kappa-a_{g}}\leq c_{1}$
around $y_{\rho}$, which is contained in $B_{G}(y_{\rho},\delta/2)$,
decreasing $c_{1}$ if necessary; $e^{\mathrm{near}}_{\rho}$ is supported
in this ball. With $y=y_{\rho}+L_{\rho}w$, $d\eta=D^{-1}_{\rho}d\zeta$,
(\ref{eq:f0_frame}) and (\ref{eq:def_k_rho}), $J^{1/2}_{G}e^{\mathrm{near}}_{\rho}$
is the wave packet at $\rho$ with envelope 
\begin{equation}
\mathfrak{a}_{\rho}(w)=\pi^{\frac{n}{4}}J_{G}(y_{\rho}+L_{\rho}w)^{-\frac{1}{2}}\int\hat{\chi}_{\rho}(W)\,k_{\rho}(W)\left(\frac{D_{\Phi_{\rho}(W)}}{D_{\rho}}\right)^{\frac{1}{2}}\frac{d\zeta}{(2\pi)^{n}}.\label{eq:envelope_near}
\end{equation}
Here $(D_{\Phi_{\rho}(W)}/D_{\rho})^{1/2}=(R_{h}(\Phi_{\rho}(W))/R_{h}(\rho))^{-q/2}$,
and the bracket $R_{h}(\Phi_{\rho}(W))$ is equal to $(1+h^{2}\left\Vert \eta_{\rho}+L^{-1}_{\rho}\zeta\right\Vert ^{2}_{G^{*}})^{1/2}$,
with the dual norm at the point $y_{\rho}+L_{\rho}w$. A derivative
in $\zeta$ brings a factor $hL^{-1}_{\rho}$, of norm $h^{1/2}R_{h}(\rho)^{b_{g}}$,
and a derivative in $w$ a factor $L_{\rho}$, of norm $h^{1/2}R_{h}(\rho)^{-a_{g}}$.
Since $R_{h}\circ\Phi_{\rho}\asymp R_{h}(\rho)$ on $B(0,r_{\rho})$
by Lemma \ref{lem:normalized_frames}(1), and $\max(h^{1/2}R_{h}(\rho)^{b_{g}-1},h^{1/2}R_{h}(\rho)^{-a_{g}})\leq\varepsilon_{\rho}$,
the ratio $R_{h}\circ\Phi_{\rho}/R_{h}(\rho)$ lies in $[\frac{1}{2},2]$
on $B(0,r_{\rho})$, and its derivatives of order $k\geq1$ are bounded
there by $C_{k}\varepsilon_{\rho}$, for every $k$. Hence $(D_{\Phi_{\rho}(W)}/D_{\rho})^{1/2}$
has bounded derivatives there and differs from $1$ by at most $C\varepsilon_{\rho}|W|$;
similarly, $J_{G}(y_{\rho}+L_{\rho}w)^{-1/2}$ has bounded derivatives,
and $J_{G}(y_{\rho}+L_{\rho}w)=J_{G}(y_{\rho})(1+O(\varepsilon_{\rho}|w|))$.
Lemma \ref{lem:P0_frame} then gives $|\partial^{\beta}\mathfrak{a}_{\rho}(w)|\leq C_{\beta}\langle w\rangle^{|\beta|}e^{-c|w|/2}$,
hence $\left\Vert \mathfrak{a}_{\rho}\right\Vert _{(N)}\leq C_{N}$.

Cells and far part. Fix $c$ and a chart $U_{j'}$ with $y_{\rho_{c}}\in K^{\delta}_{j'}$.
By Lemma \ref{lem:normalized_frames}(2), $b_{c}:=\theta_{c}\circ\Phi_{\rho_{c}}$
is supported in $B(0,C_{2})$, with $C_{2}:=3C$, and its derivatives
are bounded, as those of $\hat{\chi}_{\rho}$. As for the near part,
$J^{1/2}_{G}e_{\rho,c}$ is the wave packet at $\rho_{c}$ whose envelope
$\mathfrak{a}_{\rho,c}$ is given by (\ref{eq:envelope_near}), with
$\rho$, $\hat{\chi}_{\rho}$ and $k_{\rho}$ replaced by $\rho_{c}$,
$b_{c}$ and $k_{\rho,c}(W):=e^{-i\eta_{\rho_{c}}\cdot L_{\rho_{c}}w}K_{\nu}(\Phi_{\rho_{c}}(W),\rho)$.
The proof of Lemma \ref{lem:P0_frame}, applied at $\rho_{c}$ to
$K_{\nu}(\cdot,\rho)$ instead of $K_{\nu}(\cdot,\rho_{c})$, and
Corollary \ref{cor:P0_h_decay} give $|\partial^{\beta}k_{\rho,c}|\leq C_{\beta}e^{-\varepsilon d(\rho,\rho_{c})}$
on the support of $b_{c}$. Indeed, after the demodulation by $e^{-i\eta_{\rho_{c}}\cdot L_{\rho_{c}}w}$,
the connection in the frame of $\rho_{c}$ is $d-i\zeta\cdot dw$
(Proposition \ref{prop:frame_operator}(1)), and $\zeta$ is bounded
on the support of $b_{c}$; hence the ordinary derivatives of $k_{\rho,c}$
there are combinations, with bounded coefficients, of its covariant
derivatives, which are those of $K_{\nu}(\cdot,\rho)$ read in the
frame and are bounded by Corollary \ref{cor:P0_h_decay}. Hence $\mathfrak{a}_{\rho,c}$
is supported in $B(0,C_{2})$, and 
\begin{equation}
\left\Vert \mathfrak{a}_{\rho,c}\right\Vert _{(N)}\leq C_{N}e^{-\varepsilon d(\rho,\rho_{c})}.\label{eq:cell_envelope}
\end{equation}
By Lemma \ref{lem:cell_partition}(3), Lemma \ref{lem:cell_orthogonality}
applies to the cells, with $A(\rho,c):=C_{N_{1}}e^{-\varepsilon d(\rho,\rho_{c})}$
and $S_{1},S_{2}\leq C$. The series $\sum_{c}e_{\rho,c}$ thus converges
in $L^{2}(M,G)$; its sum is $e_{\rho}$, since the measures $\pi_{*}(\theta_{c}f_{0}K_{\nu}(\cdot,\rho)\,\nu)$
are summable in total variation, by Lemma \ref{lem:transform_defined}.
Restricting $A$ to the cells with $d(\rho,\rho_{c})\geq r$, we get
$S_{1}\leq Ce^{-\varepsilon r/2}$, hence $\left\Vert e^{\mathrm{far}}_{\rho}\right\Vert \leq Ce^{-\varepsilon r/2}$
and $\left\Vert \mathcal{T}^{\mathrm{far}}\right\Vert \leq Ce^{-\varepsilon r/4}$.
This proves (1), with $c:=\varepsilon c_{1}/(8C)$.

(2) By Theorem \ref{thm:P0_infinity} for $|W|\leq c\,r_{\rho}$,
and since both terms are $O(e^{-c|W|})$ for $c\,r_{\rho}\leq|W|\leq r_{\rho}$,
by Lemma \ref{lem:P0_frame}, we may replace $k_{\rho}(W)$ in (\ref{eq:envelope_near})
by $e^{\frac{i}{2}\zeta\cdot w-\frac{1}{4}|W|^{2}_{\rho}}$, with
an error $O(\varepsilon_{\rho}e^{-c|W|/2})$, since $e^{-c\,r_{\rho}/2}\leq C\varepsilon_{\rho}$.
We then replace $(D_{\Phi_{\rho}(W)}/D_{\rho})^{1/2}$ by $1$, with
an error $O(\varepsilon_{\rho}|W|e^{-c|W|^{2}})$, and $\hat{\chi}_{\rho}(W)$
by $1$, with an error $O(e^{-c/\sqrt{h}}e^{-c|W|})$, since $\hat{\chi}_{\rho}=1$
on $B(0,r/(2C))$. By (\ref{eq:gaussian_fiber}) and (\ref{eq:frame_norm}),
this gives 
\[
\mathfrak{a}_{\rho}(w)\eq{\ref{eq:gaussian_fiber},\ref{eq:frame_norm}}\pi^{-\frac{n}{4}}\frac{(\det\hat{S}_{\rho})^{1/2}}{J_{G}(y_{\rho}+L_{\rho}w)^{1/2}}e^{\frac{i}{2}w\cdot(\hat{\Gamma}_{\rho}+i\hat{S}_{\rho})w}+O(h^{1/2}e^{-c|w|/4}).
\]
Here $\det\hat{S}_{\rho}=J_{G}(y_{\rho})^{2}$, and the relative change
of $J_{G}(y_{\rho}+L_{\rho}w)$ from $J_{G}(y_{\rho})$ is $O(\varepsilon_{\rho}|w|)$.
Hence the main term equals 
\[
\pi^{-n/4}(\det\hat{S}_{\rho})^{1/4}e^{\frac{i}{2}w\cdot(\hat{\Gamma}_{\rho}+i\hat{S}_{\rho})w}+O(\varepsilon_{\rho}|w|e^{-c|w|^{2}}).
\]
By the expression of $\psi^{(j)}_{\rho}$ in the frame given after
Definition \ref{def:gaussian_packet_gh}, this is the envelope of
$J^{1/2}_{G}\psi^{(j)}_{\rho}$, up to the factor $\chi(y_{\rho},y_{\rho}+L_{\rho}w)$,
which is equal to $1$ for $|w|\leq c\delta h^{-1/2}$; the difference
is $O(e^{-c/h})$. The error is thus the sum of geometric errors $O(\varepsilon_{\rho})$,
which come from Theorem \ref{thm:P0_infinity} and from the variation
of $f_{0}$ and $J_{G}$ at the scale of the packet, and of the error
$O(e^{-c/\sqrt{h}})$ of the cutoff at the distance $r\asymp h^{-1/2}$;
Corollary \ref{cor:packets_infinity} below replaces this cutoff by
a cutoff at a distance proportional to $r_{\rho}$. Finally, $\mathfrak{a}\mapsto D^{-1/2}_{\rho}e^{i\eta_{\rho}\cdot(y-y_{\rho})}\mathfrak{a}(L^{-1}_{\rho}(y-y_{\rho}))$
is unitary on $L^{2}(\mathbb{R}^{n})$, and $u\mapsto J^{1/2}_{G}u$
is unitary from $L^{2}(U_{j},G)$ onto $L^{2}$ of the coordinate
domain. Hence $\left\Vert e^{\mathrm{near}}_{\rho}-\psi^{(j)}_{\rho}\right\Vert _{L^{2}(M,G)}$
is the $L^{2}$ norm of the difference of the envelopes, which is
$O(h^{1/2})$. With the bound of $e^{\mathrm{far}}_{\rho}$ in (1),
this gives (2).

(3) Let $(\mathcal{C}_{m})$ be an increasing sequence of finite subsets
of $\mathcal{C}$ with union $\mathcal{C}$. For $u\in L^{\infty}(M)$,
$F_{m}:=\sum_{c\in\mathcal{C}_{m}}\theta_{c}f_{0}\,u\circ\pi$ is
bounded, with compact support, and $(P^{(h)}_{0}F_{m})(\rho)=\sum_{c\in\mathcal{C}_{m}}\langle e_{\rho,c},u\rangle$.
By Lemma \ref{lem:cell_orthogonality}, $\left\Vert P^{(h)}_{0}F_{m}\right\Vert \leq C\left\Vert u\right\Vert $,
uniformly in $m$, and $P^{(h)}_{0}F_{m}\to\mathcal{T}u$ pointwise,
by dominated convergence and Lemma \ref{lem:transform_defined}. Since
$|P^{(h)}_{0}F_{m}|\leq C\left\Vert u\right\Vert _{L^{\infty}}$ pointwise,
by Lemma \ref{lem:transform_defined}, the sequence $P^{(h)}_{0}F_{m}$
converges to $\mathcal{T}u$ in $L^{2}_{\mathrm{loc}}(Y)$; being
bounded in $L^{2}(Y)$, it converges weakly to $\mathcal{T}u$. Hence
$\left\Vert \mathcal{T}u\right\Vert \leq C\left\Vert u\right\Vert $
and $\mathcal{T}u\in\mathrm{Ran}\,P^{(h)}_{0}$, which is weakly closed.
Thus $\mathcal{T}$ extends to a bounded operator, with range in $\mathrm{Ran}\,P^{(h)}_{0}$.

Gaussian transform. Let $(\mathcal{T}^{\mathrm{near}}u)(\rho):=\langle e^{\mathrm{near}}_{\rho},u\rangle$,
so that $\mathcal{T}=\mathcal{T}^{\mathrm{near}}+\mathcal{T}^{\mathrm{far}}$.
For each $j$, let $A_{j}:=\{y:\ j(y)=j\}\subset K_{j}$. For $\rho\in T^{*}A_{j}$,
$(\mathcal{T}^{E}u)(\rho)=\langle\psi^{(j)}_{\rho},u\rangle$, and
Lemma \ref{lem:almost_orthogonality}(3) applies, in the coordinates
of $U_{j}$ and with $R=R_{h}$, to the family $(J^{1/2}_{G}(e^{\mathrm{near}}_{\rho}-\psi^{(j)}_{\rho}))_{\rho\in T^{*}A_{j}}$,
whose elements are supported in $U_{j}$. Their envelopes are bounded,
by (1) and Remark \ref{rem:almost_orthogonality}, and their $L^{2}$
norms are $O(h^{1/2})$, by (1) and (2). The bound $\left\Vert E\right\Vert \leq C\sqrt{A\varepsilon}$
of (\ref{eq:almost_orthogonality}) gives $\left\Vert \mathbf{1}_{T^{*}A_{j}}(\mathcal{T}^{\mathrm{near}}-\mathcal{T}^{E})\right\Vert \leq Ch^{1/4}$.
Since the sets $A_{j}$ form a finite partition of $M$, $\left\Vert \mathcal{T}^{\mathrm{near}}-\mathcal{T}^{E}\right\Vert \leq Ch^{1/4}$;
with (1), $\left\Vert \mathcal{T}-\mathcal{T}^{E}\right\Vert \leq Ch^{1/4}$. 
\end{proof}

\begin{cBoxB}{}
\begin{cor}
\label{cor:packets_infinity}\textbf{(Asymptotically Gaussian wave
packets)} Let $0\leq a_{g}\leq b_{g}$ and $h\leq h_{0}$. For every
$j$ and $\rho\in T^{*}K^{\delta}_{j}$, 
\[
\left\Vert e_{\rho}-\psi^{(j)}_{\rho}\right\Vert _{L^{2}(M,G)}\leq C\varepsilon_{\rho}=Ch^{1/2}R_{h}(\rho)^{-\kappa}.
\]
More precisely, let $e_{\rho}=e^{(1)}_{\rho}+e^{(2)}_{\rho}$, where
$e^{(1)}_{\rho}$ is the sum of the cells at distance less than $c\,r_{\rho}$
from $\rho$, as in the proof of Theorem \ref{thm:local_models}.
Then $\left\Vert e^{(2)}_{\rho}\right\Vert \leq Ce^{-cr_{\rho}}$,
and the envelope of $e^{(1)}_{\rho}$, defined as in Theorem \ref{thm:local_models}(1),
differs from that of $J^{1/2}_{G}\psi^{(j)}_{\rho}$ by at most $C_{N}\varepsilon_{\rho}$
in each seminorm $\left\Vert \cdot\right\Vert _{(N)}$. In particular,
for $a_{g}>0$ and fixed $h$, the wave packets are asymptotically
Gaussian at high frequency. 
\end{cor}

\end{cBoxB}

\begin{proof}
We follow the proof of Theorem \ref{thm:local_models}(1)--(2), with
the near part made of the cells at distance less than $c\,r_{\rho}$
from $\rho$, instead of $c_{1}h^{-1/2}/(2C)$, where $c\leq c'/(2C)$,
$c'$ is the constant $c$ of Theorem \ref{thm:P0_infinity} and $C$
that of Lemma \ref{lem:normalized_frames}(2), so that the near part
lies in the region where (\ref{eq:P0_infinity}) holds; by (\ref{eq:cell_sums})
and Lemma \ref{lem:cell_orthogonality}, the far part is then $O(e^{-cr_{\rho}})$.
The other errors of that proof, which come from the factor $(D_{\Phi_{\rho}(W)}/D_{\rho})^{1/2}$,
the variation of $J_{G}$ and the two cutoffs, are $O(\varepsilon_{\rho})$
or $O(e^{-cr_{\rho}})$, with $e^{-cr_{\rho}}\leq C\varepsilon_{\rho}$;
the cutoff $\chi(y_{\rho},\cdot)$ of $\psi^{(j)}_{\rho}$ is equal
to $1$ for $|w|\leq c\delta h^{-1/2}R_{h}(\rho)^{a_{g}}$, and $a_{g}\geq\kappa$.
The bound on the operator $\mathcal{T}^{\mathrm{far}}$ in Theorem
\ref{thm:local_models}(1) is not improved, since its constant is
a supremum over $\rho$. For the seminorms, we differentiate (\ref{eq:envelope_near})
in $w$ under the integral and use Leibniz' rule. The derivatives
fall on $k_{\rho}-e^{\frac{i}{2}\zeta\cdot w-\frac{1}{4}|W|^{2}_{\rho}}$,
which is bounded with its derivatives by (\ref{eq:P0_infinity});
on the volume ratio $(D_{\Phi_{\rho}(W)}/D_{\rho})^{1/2}$ and on
$J_{G}(y_{\rho}+L_{\rho}w)^{-1/2}$, whose derivatives of positive
order are $O(\varepsilon_{\rho})$ by the proof of Theorem \ref{thm:local_models}(1);
and on the cutoffs, whose derivatives are bounded and supported in
the region $|W|\geq c''r_{\rho}$, where all the terms are $O(e^{-c''r_{\rho}})\leq C\varepsilon_{\rho}$.
Hence the derivatives of order $|\beta|$ of the difference of the
envelopes are bounded by $C_{\beta}\varepsilon_{\rho}\langle w\rangle^{|\beta|}e^{-c|w|}$,
which gives the bounds on the seminorms. 
\end{proof}

\subsection{Proof of Theorem \ref{thm:resolution_identity}}\label{subsec:resol_proof_identity}

The proof of Theorem \ref{thm:resolution_identity} has three steps.
We first compare $\mathcal{T}\mathcal{T}^{\dagger}$ with $P^{(h)}_{0}$
(Proposition \ref{prop:TT_star}): the wave packets reproduce the
first band, up to a Gram defect whose kernel is of order $\varepsilon^{2}_{\rho}$.
We then prove a lower bound $\left\Vert \mathcal{T}u\right\Vert \geq c\left\Vert u\right\Vert $,
by freezing the position. The theorem follows by the polar decomposition
of $\mathcal{T}$.

\begin{cBoxB}{}
\begin{prop}
\label{prop:TT_star}\textbf{(Comparison with the projector)} Let
$\mathcal{Q}:=\mathcal{T}\mathcal{T}^{\dagger}-P^{(h)}_{0}$, whose
kernel with respect to $\nu$ is $\mathcal{Q}(\rho,\rho')=\langle e_{\rho},e_{\rho'}\rangle-K_{\nu}(\rho,\rho')$.
There is $h_{0}>0$ and, for $m\in\mathbb{N}_{0}$, there is $C_{m}>0$
such that, for real $h\leq h_{0}$:

(1) (Local Gram defect) for every $\rho\in Y$, $\int_{Y}|\mathcal{Q}(\rho,\rho')|\,(1+d(\rho,\rho'))^{m}\,d\nu(\rho')\leq C_{m}\varepsilon^{2}_{\rho}$;

(2) for every nonempty measurable set $A\subset Y$, 
\[
\left\Vert \mathcal{Q}\mathbf{1}_{A}\right\Vert =\left\Vert \mathbf{1}_{A}\mathcal{Q}\right\Vert \leq C\sup_{\rho\in A}\varepsilon^{2}_{\rho};
\]
in particular $\left\Vert \mathcal{T}\mathcal{T}^{\dagger}-P^{(h)}_{0}\right\Vert \leq Ch$;

(3) if $a_{g}>0$, $\mathcal{Q}$ is compact for every fixed $h\leq h_{0}$. 

(4) (Norm of the packets) for every $\rho\in Y$, $\left\Vert e_{\rho}\right\Vert ^{2}=1+O(\varepsilon^{2}_{\rho})$.
\end{prop}

\end{cBoxB}

Near the diagonal, the two packets are read in the normalized frame
of $\rho$ and expanded to second order in $\varepsilon_{\rho}$,
with Theorem \ref{thm:projector_second}. The orders $0$ and $1$
of the Gram defect vanish exactly. The order $0$ is the isometry
of the frozen transform at $\rho$ (Proposition \ref{prop:frozen_identities}).
The order $1$ is the vanishing of the first jet of the Gram defect
of the tangent models (Lemma \ref{lem:tangent_models}(2)), which
applies because the normalizing symbol read in the frame is the weight
of the frozen metric at every point (Lemma \ref{lem:frame_data}).
Far from the diagonal, the moments of the Gram kernel are bounded
through the cells of Lemma \ref{lem:cell_partition}, without any
assumption on the growth of the volumes; the gain $\varepsilon^{2}_{\rho}$
then comes from two extra moments, since the far region lies at a
distance of order $1/\varepsilon_{\rho}$. In this subsection, $\varepsilon\in(0,\sqrt{n+3}-\sqrt{n+2})$
is the rate fixed in Lemma \ref{lem:cell_partition}, so that $|K_{\nu}(\rho,\rho')|\leq Ce^{-\varepsilon d(\rho,\rho')}$
by Corollary \ref{cor:P0_h_decay}; it should not be confused with
$\varepsilon_{\rho}$.

\emph{The packets in one frame.} Fix $\rho\in T^{*}K_{j}$ with $j=j(y_{\rho})$,
and write $\rho'=\Phi_{\rho}(V)$, $V=(v,\zeta_{V})$. Let $C\geq1$
be the constant of Lemma \ref{lem:normalized_frames}(2), $s=c_{0}r_{\rho}$
as in Theorem \ref{thm:projector_second} for $k=0$, and $s_{1}:=s/(8C^{2})$.
Let $\vartheta\in C^{\infty}_{c}(B(0,s))$ be equal to $1$ on $B(0,s/2)$,
with bounded derivatives, and, for $|V|\leq s_{1}$, 
\begin{equation}
p_{V}(w):=\int_{\mathbb{R}^{n}}\vartheta(W)\,\mathcal{K}_{0}(W,V)\,\hat{f}_{\rho}(W)\,\frac{d\zeta}{(2\pi)^{n}},\label{eq:packet_one_frame}
\end{equation}
where $\mathcal{K}_{0}$ is the kernel (\ref{eq:frame_kernel}) of
$P^{(h)}_{0}$ in the frame and $\hat{f}_{\rho}$ the normalizing
symbol read in the frame (\ref{eq:frame_weight}). On the base, let
$(\mathcal{V}_{\rho}u)(w):=(J_{G}(y)D_{\rho})^{1/2}e^{-i\eta_{\rho}\cdot L_{\rho}w}u(y)$,
with $y=y_{\rho}+L_{\rho}w$: it is unitary from $L^{2}$ of the portion
of $U_{j}$ under consideration, with the density of $G$, onto $L^{2}$
of the corresponding domain of $\mathbb{R}^{n}$, with $dw$, since
$dy=D_{\rho}\,dw$.

\begin{cBoxB}{}
\begin{lem}
\label{lem:packets_one_frame}\textbf{(Two packets in one frame)}
There is $c>0$ such that, for $|V|\leq s_{1}$, 
\[
\mathcal{Q}(\rho,\rho')=e^{-i\eta_{\rho}\cdot L_{\rho}v}\left(\langle p_{0},p_{V}\rangle_{L^{2}(dw)}-\mathcal{K}_{0}(0,V)\right)+O(e^{-cs_{1}}).
\]
\end{lem}

\end{cBoxB}

\begin{proof}
Let $\tilde{\vartheta}:=\vartheta\circ\Phi^{-1}_{\rho}$, extended
by $0$. Its support lies in $\Phi_{\rho}(B(0,s))$, where the metric
$g_{h}$, its inverse and their derivatives are uniformly controlled
by (\ref{eq:frame_geometry}), and it vanishes near the boundary of
this set; hence its covariant derivatives are bounded, uniformly in
$h$ and $\rho$. For $\sigma\in Y$, let $e^{\vartheta}_{\sigma}$
be the function such that $e^{\vartheta}_{\sigma}\,d\mathrm{vol}_{G}=\pi_{*}(\tilde{\vartheta}f_{0}K_{\nu}(\cdot,\sigma)\,\nu)$.
It is supported over the projection of $\Phi_{\rho}(B(0,s))$, in
$U_{j}$, and the computation of (\ref{eq:envelope_near}), with $y=y_{\rho}+L_{\rho}w$
and $d\eta=D^{-1}_{\rho}d\zeta$, gives $\mathcal{V}_{\rho}e^{\vartheta}_{\rho'}=e^{-i\eta_{\rho}\cdot L_{\rho}v}p_{V}$.
The difference $e_{\rho'}-e^{\vartheta}_{\rho'}$ is the integral
along the fibers of $(1-\tilde{\vartheta})f_{0}K_{\nu}(\cdot,\rho')\,\nu$.
Outside $\Phi_{\rho}(B(0,s/2))$, $d(\cdot,\rho)\geq s/(2C)=4Cs_{1}$,
by Lemma \ref{lem:normalized_frames}(2), while $d(\rho,\rho')\leq Cs_{1}$;
hence this measure is supported where $d(\cdot,\rho')\geq3Cs_{1}$.
We cut it with the cells $\theta_{c}$ of Lemma \ref{lem:cell_partition},
as in the proof of Theorem \ref{thm:local_models}(1): the cells which
meet its support have centers at distance at least $3Cs_{1}-3$ from
$\rho'$, and their envelopes satisfy (\ref{eq:cell_envelope}), since
$1-\tilde{\vartheta}$ has bounded covariant derivatives. Lemma \ref{lem:cell_orthogonality},
with $A(\rho',c):=C_{N_{1}}e^{-\varepsilon d(\rho',\rho_{c})}$ restricted
to these cells, and (\ref{eq:cell_sums}) give $\left\Vert e_{\rho'}-e^{\vartheta}_{\rho'}\right\Vert \leq Ce^{-cs_{1}}$;
the same holds for $\rho'=\rho$. Since $\left\Vert e_{\sigma}\right\Vert \leq C$
by Theorem \ref{thm:local_models}(2), and $\mathcal{V}_{\rho}$ is
unitary, $\langle e_{\rho},e_{\rho'}\rangle=\langle e^{\vartheta}_{\rho},e^{\vartheta}_{\rho'}\rangle+O(e^{-cs_{1}})=e^{-i\eta_{\rho}\cdot L_{\rho}v}\langle p_{0},p_{V}\rangle+O(e^{-cs_{1}})$.
Finally $K_{\nu}(\rho,\rho')=e^{-i\eta_{\rho}\cdot L_{\rho}v}\mathcal{K}_{0}(0,V)$,
by (\ref{eq:frame_kernel}). 
\end{proof}

For a function $p$ on $\mathbb{R}^{n}$ and $V=(v,\zeta_{V})\in\mathbb{R}^{2n}$,
the \textbf{envelope} of $p$ at $V$ is $\mathfrak{a}(w'):=e^{-i\zeta_{V}\cdot w'}p(v+w')$,
with the seminorms $\left\Vert \cdot\right\Vert _{(N)}$ of Lemma
\ref{lem:almost_orthogonality}. If $p$ and $p'$ have envelopes
$\mathfrak{a}$ at $0$ and $\mathfrak{a}'$ at $V$, the proof of
Lemma \ref{lem:almost_orthogonality}(1), in the comparable regime
with $\lambda=\mathrm{Id}$ (integration by parts in $w$ and Peetre's
inequality), gives, for every $N_{0}$, 
\begin{equation}
|\langle p,p'\rangle|\leq C\left\Vert \mathfrak{a}\right\Vert _{(N_{1})}\left\Vert \mathfrak{a}'\right\Vert _{(N_{1})}\langle V\rangle^{-N_{0}},\qquad N_{1}=3N_{0}+n+1.\label{eq:gram_overlap}
\end{equation}

\begin{cBoxB}{}
\begin{lem}
\label{lem:gram_near}\textbf{(The Gram defect near the diagonal)}
For every $N$, there is $C_{N}$ such that, for $|V|\leq s_{1}$,
\[
\left|\langle p_{0},p_{V}\rangle-\mathcal{K}_{0}(0,V)\right|\leq C_{N}\varepsilon^{2}_{\rho}\langle V\rangle^{-N}+Ce^{-cs_{1}}.
\]
\end{lem}

\end{cBoxB}

\begin{proof}
By Lemma \ref{lem:frame_data}, $\hat{f}_{\rho}=\hat{f}^{0}+f_{1,\rho}+f'_{\rho}$,
with $\hat{f}^{0}:=\hat{f}_{\rho}(0)$; let $\mathcal{K}^{0},\mathcal{K}^{1},\mathcal{K}^{2}$
be the kernels of Theorem \ref{thm:projector_second} for $k=0$.

\emph{Decomposition of the packets.} Here $\mathcal{K}^{0}$ and $\mathcal{K}^{1}$
are the kernels of the model operators $\mathcal{P}^{0}_{0}$ and
$\mathcal{P}_{0,1}$, defined on all of $\mathbb{R}^{2n}$ by $Z_{\rho}(0)$
and the linear field $\dot{Z}_{\rho}$, and $f_{1,\rho}$ is linear
on $\mathbb{R}^{2n}$, with $|f_{1,\rho}(W)|\leq C\varepsilon_{\rho}|W|$.
Lemma \ref{lem:frozen_kernels} bounds $\mathcal{K}^{0}$ and $\mathcal{K}^{1}$
on all of $\mathbb{R}^{2n}$, while $\mathcal{K}^{2}:=\mathcal{K}_{0}-\mathcal{K}^{0}-\mathcal{K}^{1}$
is only used on the support of $\vartheta$, in $B(0,s)$, where Theorem
\ref{thm:projector_second}(2) applies.  Let 
\[
p^{0}_{V}:=\hat{f}^{0}\int\mathcal{K}^{0}(W,V)\frac{d\zeta}{(2\pi)^{n}},\qquad p^{1}_{V}:=\int\left(\mathcal{K}^{1}(W,V)\hat{f}^{0}+\mathcal{K}^{0}(W,V)f_{1,\rho}(W)\right)\frac{d\zeta}{(2\pi)^{n}},
\]
without cutoff, and $p^{r}_{V}:=p_{V}-p^{0}_{V}-p^{1}_{V}$, so that
\[
p^{r}_{V}=\int\vartheta\left[\mathcal{K}^{2}\hat{f}_{\rho}+\mathcal{K}^{1}(f_{1,\rho}+f'_{\rho})+\mathcal{K}^{0}f'_{\rho}\right]\frac{d\zeta}{(2\pi)^{n}}-\int(1-\vartheta)\left[\mathcal{K}^{0}\hat{f}^{0}+\mathcal{K}^{1}\hat{f}^{0}+\mathcal{K}^{0}f_{1,\rho}\right]\frac{d\zeta}{(2\pi)^{n}}.
\]
In the gauge centered at $V$, Lemma \ref{lem:frozen_kernels} and
Theorem \ref{thm:projector_second} bound the kernels $\mathcal{K}^{0}$,
$\mathcal{K}^{1}$, $\mathcal{K}^{2}$, with their derivatives in
$W$, by $e^{-c|W-V|}$ times $1$, $\varepsilon_{\rho}\langle V\rangle$
and $\varepsilon^{2}_{\rho}\langle V\rangle^{2}$ respectively; the
support of $\vartheta$ lies in $B(0,s)$, where Theorem \ref{thm:projector_second}
applies. With the bounds of Lemma \ref{lem:frame_data}(3) on $f_{1,\rho}$
and $f'_{\rho}$, $\langle W\rangle\leq\langle V\rangle\langle W-V\rangle$,
and $|W-V|\geq s/4$ on the support of $1-\vartheta$, the integration
in $\zeta$ gives the envelopes $\mathfrak{a}^{0}_{V},\mathfrak{a}^{1}_{V},\mathfrak{a}^{r}_{V}$
of $p^{0}_{V},p^{1}_{V},p^{r}_{V}$ at $V$: 
\[
\left\Vert \mathfrak{a}^{0}_{V}\right\Vert _{(N)}\leq C_{N},\qquad\left\Vert \mathfrak{a}^{1}_{V}\right\Vert _{(N)}\leq C_{N}\varepsilon_{\rho}\langle V\rangle,\qquad\left\Vert \mathfrak{a}^{r}_{V}\right\Vert _{(N)}\leq C_{N}\left(\varepsilon^{2}_{\rho}\langle V\rangle^{2}+e^{-cs_{1}}\right).
\]

\emph{Expansion of the Gram defect.} We write $\langle p_{0},p_{V}\rangle-\mathcal{K}_{0}(0,V)=I_{0}+I_{1}+I_{2}$,
with 
\[
\begin{aligned}I_{0} & :=\langle p^{0}_{0},p^{0}_{V}\rangle-\mathcal{K}^{0}(0,V),\qquad I_{1}:=\langle p^{1}_{0},p^{0}_{V}\rangle+\langle p^{0}_{0},p^{1}_{V}\rangle-\mathcal{K}^{1}(0,V),\\
I_{2} & :=\langle p^{1}_{0},p^{1}_{V}\rangle+\langle p^{r}_{0},p_{V}\rangle+\langle p^{0}_{0}+p^{1}_{0},p^{r}_{V}\rangle-\mathcal{K}^{2}(0,V).
\end{aligned}
\]

\emph{Order $0$.} By the proof of Proposition \ref{prop:frozen_identities},
$p^{0}_{V}$ is the packet at $V$ of the frozen transform $\mathcal{T}_{Z_{\rho}(0)}$,
since $\hat{f}^{0}=f(Z_{\rho}(0))$ by Lemma \ref{lem:frame_data}(2).
Hence $I_{0}$ is the kernel at $(0,V)$ of $\mathcal{T}_{Z_{\rho}(0)}\mathcal{T}^{\dagger}_{Z_{\rho}(0)}-\mathcal{P}_{0}(Z_{\rho}(0))$,
which vanishes by (\ref{eq:frozen_identities}): $I_{0}=0$.

\emph{Order $1$.} For $Z\in\mathbb{H}_{n}$, the kernel at $(U,V)$
of the construction (C3) is $\langle p_{U}(Z),p_{V}(Z)\rangle-\mathcal{K}_{0}(Z)(U,V)$,
where $p_{V}(Z):=f(Z)\int\mathcal{K}_{0}(Z)(W,V)\frac{d\zeta}{(2\pi)^{n}}$
is the packet of $\mathcal{T}_{Z}$ at $V$ and $\mathcal{K}_{0}(Z)$
the kernel of $\mathcal{P}_{0}(Z)$. By Leibniz' rule, the kernel
at $(0,V)$ of its first jet along $\dot{Z}_{\rho}$ is $I_{1}$,
since $p^{1}_{V}$ is the first jet of $p_{V}(Z)$ along $\dot{Z}_{\rho}$,
with $f_{1,\rho}=df(Z_{\rho}(0))\cdot\dot{Z}_{\rho}$. By Lemma \ref{lem:tangent_models}(2),
this jet vanishes: $I_{1}=0$.

\emph{Order $2$.} By (\ref{eq:gram_overlap}) and the bounds on the
envelopes, each overlap in $I_{2}$ is bounded by $C_{N}(\varepsilon^{2}_{\rho}\langle V\rangle^{2}+e^{-cs_{1}})(1+\varepsilon_{\rho}\langle V\rangle)^{2}\langle V\rangle^{-N_{0}}$,
and $|\mathcal{K}^{2}(0,V)|\leq C\varepsilon^{2}_{\rho}\langle V\rangle^{2}e^{-c|V|}$
by Theorem \ref{thm:projector_second}(2). Since $\varepsilon_{\rho}|V|\leq\varepsilon_{\rho}s_{1}\leq C$
and $N_{0}$ is arbitrary, $|I_{2}|\leq C_{N}\varepsilon^{2}_{\rho}\langle V\rangle^{-N}+Ce^{-cs_{1}}$. 
\end{proof}

Far from the diagonal, we use the cells. The following lemma replaces
a polynomial growth of the volumes, which is not available here.

\begin{cBoxB}{}
\begin{lem}
\label{lem:distance_chart}\textbf{(Distance and normalized separation)}
(1) For $\rho,\sigma$ in the same connected component of $Y$, $d(\rho,\sigma)\leq Ch^{-1/2}(R_{h}(\rho)+R_{h}(\sigma))$.

(2) Let $K$ be the constant of Lemma \ref{lem:almost_orthogonality}
and $C'>0$. There are $h_{0},C>0$ such that, for $h\leq h_{0}$,
$\rho\in T^{*}K_{j}$ and $\sigma\in Y$ with $d_{G}(y_{\sigma},y_{\rho})\leq C'h^{1/2}$
and $K^{-1}\leq R_{h}(\sigma)/R_{h}(\rho)\leq K$, the point $W:=\Phi^{-1}_{\rho}(\sigma)$,
computed in the chart $U_{j}$, satisfies $d(\rho,\sigma)\leq C\langle W\rangle^{p}$,
with $p:=1/(1-b_{g})$. 
\end{lem}

\end{cBoxB}

\begin{proof}
(1) Since $g_{h}=h^{-1}F^{\circ}_{h}g$ and the vertical part of $g$
is bounded, a vertical vector $\delta\eta$ has $g_{h}$-norm at most
$Ch^{1/2}|\delta\eta|_{G^{*}}$. The vertical segment from $(y,\eta)$
to $(y,0)$ thus has length at most $Ch^{1/2}|\eta|_{G^{*}}\leq Ch^{-1/2}R_{h}(y,\eta)$.
On the zero section, $g_{h}$ restricted to the base is $h^{-1}G$,
so that two points of a connected component of the zero section are
joined at cost $Ch^{-1/2}\mathrm{diam}_{G}(M)$. Since $R_{h}\geq1$,
(1) follows.

(2) Write $W=(w,\zeta)$. \emph{Case $|\eta_{\sigma}-\eta_{\rho}|\leq cR_{h}(\rho)/h$},
with $c$ small. Consider the path $t\mapsto\Phi_{\rho}(tw,0)$, then
$t\mapsto\Phi_{\rho}(w,t\zeta)$. The first segment keeps the coordinate
frequency $\eta_{\rho}$ and moves the base point by $O(h^{1/2})$;
the second one keeps the base point $y_{\sigma}$. For $h$ small,
the base points stay in $K^{\delta}_{j}$. The cotangent norms are
uniformly equivalent in the chart and vary slowly with the base point,
so that, for $c$ small, $R_{h}$ stays in $[R_{h}(\rho)/2,2R_{h}(\rho)]$
along the path. At such a point $\rho''$, the frame $\Phi_{\rho''}$
is read in the same chart, and the comparability of $R_{h}(\rho'')$
and $R_{h}(\rho)$ bounds $\lambda=L^{-1}_{\rho}L_{\rho''}$ and its
inverse. The change of frame $\Phi^{-1}_{\rho}\circ\Phi_{\rho''}(W')=W''+\Lambda W'$,
$\Lambda=\mathrm{diag}(\lambda,\lambda^{-1})$, is an algebraic identity
in the chart, and Lemma \ref{lem:normalized_frames}(3) at $\rho''$
bounds the metric at the center of its own frame. Hence a vector with
coordinates $\delta W$ in the frame of $\rho$ has $g_{h}$-norm
at most $C|\delta W|$ at $\rho''$, and the path has length at most
$C(|w|+|\zeta|)$.

\emph{Case $|\eta_{\sigma}-\eta_{\rho}|>cR_{h}(\rho)/h$.} The smallest
entry of $L_{\rho}$ is $h^{1/2}R_{h}(\rho)^{-b_{g}}$, since $a_{g}\leq b_{g}$;
hence $|\zeta|=|L_{\rho}(\eta_{\sigma}-\eta_{\rho})|\geq h^{1/2}R_{h}(\rho)^{-b_{g}}|\eta_{\sigma}-\eta_{\rho}|\geq ch^{-1/2}R_{h}(\rho)^{1-b_{g}}$.
By (1) and $R_{h}(\sigma)\leq KR_{h}(\rho)$, $d(\rho,\sigma)\leq Ch^{-1/2}R_{h}(\rho)\leq Ch^{-1/2}(c^{-1}h^{1/2}|\zeta|)^{p}=Ch^{(p-1)/2}|\zeta|^{p}\leq C|\zeta|^{p}$,
since $p\geq1$ and $h\leq1$. 
\end{proof}

\begin{cBoxB}{}
\begin{lem}
\label{lem:gram_moments}\textbf{(Moments of the Gram kernel)} For
every $m\in\mathbb{N}_{0}$, there is $C_{m}$ such that, for real
$h\leq h_{0}$ and $\rho\in Y$, 
\[
\int_{Y}|\langle e_{\rho},e_{\rho'}\rangle|\,(1+d(\rho,\rho'))^{m}\,d\nu(\rho')\leq C_{m},\qquad\int_{Y}|K_{\nu}(\rho,\rho')|\,(1+d(\rho,\rho'))^{m}\,d\nu(\rho')\leq C_{m}.
\]
\end{lem}

\end{cBoxB}

\begin{proof}
The second bound follows from $|K_{\nu}(\rho,\rho')|\leq Ce^{-\varepsilon d(\rho,\rho')}$
and (\ref{eq:volume_growth}), for $Ch^{1/2}\leq\varepsilon/4$.

\emph{Cells.} By the proof of Theorem \ref{thm:local_models}(1),
$e_{\rho}=\sum_{c}e_{\rho,c}$, where $J^{1/2}_{G}e_{\rho,c}$ is
a wave packet at $\rho_{c}$ in the chart $U_{j(c)}$, $j(c):=j(y_{\rho_{c}})$,
with an envelope supported in $B(0,C_{2})$ and of seminorm $\left\Vert \cdot\right\Vert _{(N)}$
at most $A_{N}(\rho,c):=C_{N}e^{-\varepsilon d(\rho,\rho_{c})}$,
for every $N$, by (\ref{eq:cell_envelope}). Fix $N_{0}$, chosen
below as a function of $m$, and $N_{1}=3N_{0}+n+1$. By (\ref{eq:two_cells}),
\[
|\langle e_{\rho,c},e_{\rho',c'}\rangle|\ineq{\ref{eq:two_cells}}CA_{N_{1}}(\rho,c)A_{N_{1}}(\rho',c')\int_{B(\rho_{c'},1)}\Theta_{j(c)}(\rho_{c},\sigma)\,d\nu(\sigma),
\]
and the left-hand side vanishes unless $d_{G}(y_{\rho_{c}},y_{\rho_{c'}})\leq Ch^{1/2}$.

\emph{Weights.} For $\sigma\in B(\rho_{c'},1)$, the triangle inequality
gives $1+d(\rho,\rho')\leq2(1+d(\rho,\rho_{c}))(1+d(\rho_{c},\sigma))(1+d(\rho_{c'},\rho'))$.
Summing the series, we get 
\[
\int|\langle e_{\rho},e_{\rho'}\rangle|(1+d(\rho,\rho'))^{m}\,d\nu(\rho')\ineq{\text{triangle inequality}}C\,2^{m}\,\Sigma_{1}\,\Sigma_{2}\,\Sigma_{3},
\]
with $\Sigma_{1}:=\sum_{c}A_{N_{1}}(\rho,c)(1+d(\rho,\rho_{c}))^{m}$,
$\Sigma_{3}:=\sup_{c'}\int A_{N_{1}}(\rho',c')(1+d(\rho_{c'},\rho'))^{m}\,d\nu(\rho')$,
and 
\[
\Sigma_{2}:=\sup_{c}\sum_{c'}\int_{B(\rho_{c'},1)}\Theta_{j(c)}(\rho_{c},\sigma)(1+d(\rho_{c},\sigma))^{m}\,d\nu(\sigma),
\]
the sum being over the $c'$ with $d_{G}(y_{\rho_{c}},y_{\rho_{c'}})\leq Ch^{1/2}$.
Since $(1+t)^{m}e^{-\varepsilon t}\leq C_{m}e^{-\varepsilon t/2}$,
(\ref{eq:cell_sums}) and (\ref{eq:volume_growth}) give $\Sigma_{1},\Sigma_{3}\leq C_{m}$,
for $h$ small.

\emph{The middle factor.} The balls $B(\rho_{c'},1)$ are disjoint,
and the points $\sigma$ involved lie over $B_{G}(y_{\rho_{c}},C'h^{1/2})$,
since $\pi$ is $Ch^{1/2}$-Lipschitz from $(Y,d)$ to $(M,d_{G})$.
Hence $\Sigma_{2}$ is bounded by the supremum over $c$ of the integral
of $\Theta_{j(c)}(\rho_{c},\sigma)(1+d(\rho_{c},\sigma))^{m}$ over
these $\sigma$. In the comparable regime of (\ref{eq:def_Theta_packets}),
Lemma \ref{lem:distance_chart}(2) gives $(1+d)^{m}\leq C\langle W\rangle^{pm}$,
and $\int\langle W\rangle^{pm-N_{0}}dW\leq C$ for $N_{0}>pm+2n$.
In the other regime, Lemma \ref{lem:distance_chart}(1) gives $(1+d)^{m}\leq Ch^{-m/2}R^{m}_{*}$,
with $R_{*}:=\max(R_{h}(\rho_{c}),R_{h}(\sigma))$, so that the integrand
is at most $Ch^{(N_{0}-m)/2}R^{-((1-b_{g})N_{0}-m)}_{*}$; the two
integrals of the proof of Lemma \ref{lem:almost_orthogonality}(2)
then give at most $Ch^{(N_{0}-m)/2-n}\leq C$ for $N_{0}\geq m+2n$
and $(1-b_{g})N_{0}\geq m+n+1$. We take $N_{0}$ larger than these
thresholds and than those of Lemma \ref{lem:almost_orthogonality},
which is possible since all the envelopes have bounded seminorms of
every order. We never integrate a mere polynomial decay in $d$ over
$Y$: in the comparable regime, the decay is in the normalized coordinates,
and otherwise in the frequencies; the volume bound (\ref{eq:volume_growth})
is only used against exponentials. 
\end{proof}

\begin{proof}[Proof of Proposition \ref{prop:TT_star}]
(1) Let $\rho\in T^{*}K_{j}$ with $j=j(y_{\rho})$, and $Z:=\Phi_{\rho}(B(0,s_{1}))$.
For $\rho'=\Phi_{\rho}(V)\in Z$, Lemmas \ref{lem:packets_one_frame}
and \ref{lem:gram_near} give $|\mathcal{Q}(\rho,\rho')|\leq C_{N}\varepsilon^{2}_{\rho}\langle V\rangle^{-N}+Ce^{-cs_{1}}$,
and $d(\rho,\rho')\leq C|V|$. Since $\Phi^{*}_{\rho}\nu=\frac{dW}{(2\pi)^{n}}$,
\[
\begin{aligned}\int_{Z}|\mathcal{Q}|(1+d)^{m}\,d\nu & \ineq{\ref{lem:packets_one_frame},\ref{lem:gram_near}}\int_{|V|<s_{1}}\left(C_{N}\varepsilon^{2}_{\rho}\langle V\rangle^{-N}+Ce^{-cs_{1}}\right)(1+C|V|)^{m}\,dV\\
 & \leq C\varepsilon^{2}_{\rho}+Cs^{2n+m}_{1}e^{-cs_{1}}\ineq{s_{1}=c'/\varepsilon_{\rho}}C_{m}\varepsilon^{2}_{\rho},
\end{aligned}
\]
for $N>2n+m$, since $s_{1}=c'/\varepsilon_{\rho}$. On $Y\setminus Z$,
$d(\rho,\rho')\geq s_{1}/C$, by Lemma \ref{lem:normalized_frames}(2),
and Lemma \ref{lem:gram_moments} with $m+2$ gives 
\[
\int_{Y\setminus Z}|\mathcal{Q}|(1+d)^{m}\,d\nu\ineq{d\geq s_{1}/C}\Big(\frac{C}{s_{1}}\Big)^{2}\int_{Y}\left(|\langle e_{\rho},e_{\rho'}\rangle|+|K_{\nu}(\rho,\rho')|\right)(1+d(\rho,\rho'))^{m+2}\,d\nu(\rho')\ineq{\ref{lem:gram_moments}}C_{m}\varepsilon^{2}_{\rho}.
\]
The two extra moments give the gain $\varepsilon^{2}_{\rho}$.

(2) Let $E:=\sup_{A}\varepsilon_{\rho}$. The kernel of $\mathcal{Q}\mathbf{1}_{A}$
is $\mathcal{Q}(\rho',\rho)\mathbf{1}_{A}(\rho)$. For $\rho\in A$,
(1) with $m=0$ and the Hermitian symmetry give $\int|\mathcal{Q}(\rho',\rho)|\,d\nu(\rho')\leq C\varepsilon^{2}_{\rho}\leq CE^{2}$.
For fixed $\rho'$: if $\varepsilon_{\rho'}\leq E$, then $\int_{A}|\mathcal{Q}(\rho',\rho)|\,d\nu(\rho)\leq C\varepsilon^{2}_{\rho'}\leq CE^{2}$.
If $\varepsilon_{\rho'}>E$, Lemma \ref{lem:normalized_frames}(5)
gives $\varepsilon_{\rho'}\leq(1+Cd(\rho,\rho'))\varepsilon_{\rho}\leq(1+Cd(\rho,\rho'))E$
for $\rho\in A$, so that $1\leq C(E/\varepsilon_{\rho'})^{2}(1+d(\rho,\rho'))^{2}$,
and (1) with $m=2$ at $\rho'$ gives $\int_{A}|\mathcal{Q}(\rho',\rho)|\,d\nu(\rho)\leq C(E/\varepsilon_{\rho'})^{2}C_{2}\varepsilon^{2}_{\rho'}=CE^{2}$.
Schur's test gives $\left\Vert \mathcal{Q}\mathbf{1}_{A}\right\Vert \leq CE^{2}$,
and $\left\Vert \mathbf{1}_{A}\mathcal{Q}\right\Vert =\left\Vert (\mathcal{Q}\mathbf{1}_{A})^{\dagger}\right\Vert $.
With $A=Y$, $\left\Vert \mathcal{Q}\right\Vert \leq Ch$, since $\varepsilon_{\rho}\leq h^{1/2}$.

(3) Let $a_{g}>0$, $h$ be fixed, and $A_{R}:=\{R_{h}\geq R\}$.
By (2), $\left\Vert \mathcal{Q}\mathbf{1}_{A_{R}}\right\Vert \leq ChR^{-2\kappa}\to0$
as $R\to\infty$. The set $Y\setminus A_{R}$ is relatively compact,
and $|\mathcal{Q}|\leq\sup_{\sigma}\left\Vert e_{\sigma}\right\Vert ^{2}+\sup|K_{\nu}|\leq C$,
so that, by (1), $\iint_{Y\times(Y\setminus A_{R})}|\mathcal{Q}|^{2}\,d\nu\,d\nu\leq C\int_{Y\setminus A_{R}}\int_{Y}|\mathcal{Q}(\rho',\rho)|\,d\nu(\rho')\,d\nu(\rho)\leq Ch\,\nu(Y\setminus A_{R})<\infty$:
$\mathcal{Q}\mathbf{1}_{Y\setminus A_{R}}$ is Hilbert--Schmidt.
Hence $\mathcal{Q}$ is compact. 

(4) Let $j=j(y_{\rho})$. By definition of $\mathcal{Q}$, $\left\Vert e_{\rho}\right\Vert ^{2}=K_{\nu}(\rho,\rho)+\mathcal{Q}(\rho,\rho)$.
Lemmas \ref{lem:packets_one_frame} and \ref{lem:gram_near} with
$V=0$ give $|\mathcal{Q}(\rho,\rho)|\leq C\varepsilon^{2}_{\rho}+Ce^{-cs_{1}}\leq C\varepsilon^{2}_{\rho}$,
since $s_{1}=c'/\varepsilon_{\rho}$, and $K_{\nu}(\rho,\rho)=1+O(\varepsilon^{2}_{\rho})$
by Theorem \ref{thm:projector_second}(3) with $k=0$.
\end{proof}

\begin{cBoxB}{}
\begin{cor}
\label{cor:T_onto}\textbf{(Surjectivity onto the first band)} For
real $h\leq h_{0}$, $\mathcal{T}$ maps $L^{2}(M,G)$ onto $\mathrm{Ran}\,P^{(h)}_{0}$,
and $\left\Vert \mathcal{T}^{\dagger}F\right\Vert ^{2}\geq(1-Ch)\left\Vert F\right\Vert ^{2}$
for $F\in\mathrm{Ran}\,P^{(h)}_{0}$. 
\end{cor}

\end{cBoxB}

\begin{proof}
By Theorem \ref{thm:local_models}(3), $\mathrm{Ran}\,\mathcal{T}\subset\mathrm{Ran}\,P^{(h)}_{0}$;
hence $\mathcal{T}^{\dagger}$ vanishes on the orthogonal of $\mathrm{Ran}\,P^{(h)}_{0}$,
and $\mathcal{T}\mathcal{T}^{\dagger}$ maps $\mathrm{Ran}\,P^{(h)}_{0}$
into itself. On $\mathrm{Ran}\,P^{(h)}_{0}$, Proposition \ref{prop:TT_star}
gives $\left\Vert \mathcal{T}\mathcal{T}^{\dagger}-\mathrm{Id}\right\Vert \leq Ch$,
so that $\mathcal{T}\mathcal{T}^{\dagger}$ is invertible on $\mathrm{Ran}\,P^{(h)}_{0}$
for $h$ small. Hence $\mathrm{Ran}\,P^{(h)}_{0}=\mathcal{T}\mathcal{T}^{\dagger}(\mathrm{Ran}\,P^{(h)}_{0})\subset\mathrm{Ran}\,\mathcal{T}\subset\mathrm{Ran}\,P^{(h)}_{0}$.
The lower bound follows from $\left\Vert \mathcal{T}^{\dagger}F\right\Vert ^{2}=\langle\mathcal{T}\mathcal{T}^{\dagger}F,F\rangle\geq(1-Ch)\left\Vert F\right\Vert ^{2}$. 
\end{proof}

Thus every element of the first band is the transform of a function
on $M$. This only uses Proposition \ref{prop:TT_star}, and not the
injectivity of $\mathcal{T}$, which is proved below.

\begin{cBoxB}{}
\begin{prop}
\label{prop:lower_bound}\textbf{(Frozen position and injectivity)}
(1) Let $y_{0}\in K_{j}$ and, for $\eta\in\mathbb{R}^{n}$, $S^{0}_{\eta}:=S_{(y_{0},\eta)}$
and $\Gamma^{0}_{\eta}:=\Gamma_{(y_{0},\eta)}$. The Gaussian transform
with frozen position, $(\mathcal{T}^{0}v)(y',\eta):=\langle\psi^{S^{0}_{\eta},\Gamma^{0}_{\eta}}_{(y',\eta)},v\rangle_{L^{2}(\mathbb{R}^{n})}$,
satisfies 
\begin{equation}
\left\Vert \mathcal{T}^{0}v\right\Vert ^{2}_{L^{2}(\mathbb{R}^{2n},\nu_{0})}=\int_{\mathbb{R}^{n}}m(\zeta)|\hat{v}(\zeta)|^{2}\frac{d\zeta}{(2\pi)^{n}},\label{eq:frozen_plancherel}
\end{equation}
where $m(\zeta):=\int_{\mathbb{R}^{n}}|\hat{\psi}^{S^{0}_{\eta},\Gamma^{0}_{\eta}}_{(0,\eta)}(\zeta)|^{2}\frac{d\eta}{(2\pi)^{n}}$,
and $m\geq c_{2}$, with $c_{2}>0$ independent of $h\leq h_{0}$,
$j$ and $y_{0}$.

(2) There is $c_{3}>0$ such that $\left\Vert \mathcal{T}u\right\Vert \geq c_{3}\left\Vert u\right\Vert $
for $u\in L^{2}(M,G)$ and $h\leq h_{0}$. 
\end{prop}

\end{cBoxB}

The lower bound is proved by freezing the position. Over a small ball
of the base centered at $y_{0}$, the wave packets are close to the
Gaussian packets whose matrices are those of the points $(y_{0},\eta)$,
which only depend on the frequency $\eta$. The corresponding transform
$\mathcal{T}^{0}$ commutes with the translations of the base, so
that it is diagonalized by the Fourier transform, and (1) computes
its norm by Plancherel's formula. The multiplier $m(\zeta)$ is the
total weight, at the frequency $\zeta$, of the Fourier densities
of the packets of all frequencies $\eta$; it is equal to $1$ when
the matrices are constant, as in the flat model. In general, $|\hat{\psi}^{S^{0}_{\eta},\Gamma^{0}_{\eta}}_{(0,\eta)}(\zeta)|^{2}\geq cD_{\eta}$
when $|L_{\eta}(\zeta-\eta)|\leq C$, and the frames $L_{\eta}$ and
$L_{\zeta}$ are comparable when $|L_{\zeta}(\eta-\zeta)|\leq1$:
the scales of the packets only change by a bounded factor across a
cell of the frame. Integrating over this set of frequencies $\eta$,
of volume $D^{-1}_{\zeta}|B(0,1)|$, gives $m(\zeta)\geq c_{2}$:
the volume of the dual cell exactly compensates the size $D_{\eta}\asymp D_{\zeta}$
of the Fourier densities, which expresses the uniform covering of
all the frequencies by the packets. The local lower bound (Step 1)
follows by comparison of $\mathcal{T}$ with $\mathcal{T}^{0}$, and
the global one (Step 2) by a quadratic partition of unity, whose commutators
with $\mathcal{T}$ are small by Lemma \ref{lem:almost_orthogonality}. 
\begin{proof}
(1) For fixed $\eta$, $y'\mapsto(\mathcal{T}^{0}v)(y',\eta)$ is
the convolution of $v$ with $y\mapsto\overline{\psi^{S^{0}_{\eta},\Gamma^{0}_{\eta}}_{(0,\eta)}(-y)}$,
whose Fourier transform is $\overline{\hat{\psi}^{S^{0}_{\eta},\Gamma^{0}_{\eta}}_{(0,\eta)}}$;
Plancherel's formula and Fubini's theorem give (\ref{eq:frozen_plancherel}).
For constant matrices, $m=1$ and $\mathcal{T}^{0}$ is the isometry
of the flat model. Let $L_{\eta}:=L_{(y_{0},\eta)}$ and $D_{\eta}:=\det L_{\eta}$.
With $(S,\Gamma)=(S^{0}_{\eta},\Gamma^{0}_{\eta})$, we have $S+\Gamma S^{-1}\Gamma=L^{-1}_{\eta}(\hat{S}+\hat{\Gamma}\hat{S}^{-1}\hat{\Gamma})L^{-1}_{\eta}$,
where $(\hat{S},\hat{\Gamma})$ lies in the compact set of Lemma \ref{lem:normalized_frames}(3),
and (\ref{eq:gaussian_fourier}) gives $|\hat{\psi}^{S^{0}_{\eta},\Gamma^{0}_{\eta}}_{(0,\eta)}(\zeta)|^{2}\geq cD_{\eta}e^{-C|L_{\eta}(\zeta-\eta)|^{2}}$.
If $|L_{\zeta}(\eta-\zeta)|\leq1$, then $|h(\eta-\zeta)|\leq h^{1/2}R_{h}(y_{0},\zeta)^{b_{g}}$,
hence $\frac{1}{2}\leq R_{h}(y_{0},\eta)/R_{h}(y_{0},\zeta)\leq2$
for $h$ small, and $L_{\eta}$, $L_{\zeta}$ are comparable. Therefore
$m(\zeta)\geq c\int_{|L_{\zeta}(\eta-\zeta)|\leq1}D_{\zeta}\frac{d\eta}{(2\pi)^{n}}=c\frac{|B(0,1)|}{(2\pi)^{n}}$.

(2) Step 1: local lower bound. Let $\delta_{1}\in(0,\delta/8]$, to
be fixed, $y_{0}\in K_{j}$, $V:=B_{G}(y_{0},\delta_{1})$, $V':=B_{G}(y_{0},2\delta_{1})$,
and $u\in L^{2}(M,G)$ supported in $V$; let $v:=J^{1/2}_{G}u$ in
the coordinates of $U_{j}$, so that $\left\Vert v\right\Vert _{L^{2}(\mathbb{R}^{n})}=\left\Vert u\right\Vert $.
For $\rho\in T^{*}V'$ and $y\in V$, $d_{G}(y_{\rho},y)\leq3\delta_{1}<\delta/2$,
so $\chi(y_{\rho},y)=1$ and, by Theorem \ref{thm:local_models}(1),
\[
(\mathcal{T}u)(\rho)-(\mathcal{T}^{0}v)(\rho)=\langle v_{\rho},v\rangle+(\mathcal{T}^{\mathrm{far}}u)(\rho),\qquad v_{\rho}:=J^{1/2}_{G}e^{\mathrm{near}}_{\rho}-\chi(y_{\rho},\cdot)\psi^{S^{0}_{\eta_{\rho}},\Gamma^{0}_{\eta_{\rho}}}_{\rho}.
\]
These wave packets have bounded envelopes, by Theorem \ref{thm:local_models}(1)
and Remark \ref{rem:almost_orthogonality}, and $\left\Vert v_{\rho}\right\Vert \leq C(h^{1/2}+\delta_{1})$
by Theorem \ref{thm:local_models}(1),(2) and Lemma \ref{lem:normalized_frames}(4),
since $|y_{\rho}-y_{0}|\leq C\delta_{1}$: the error $O(h^{1/2})$
comes from Theorem \ref{thm:local_models}(2), and the error $O(\delta_{1})$,
due to the freezing of the position, is geometric. The constant $C$
does not depend on $\delta_{1}$. Lemma \ref{lem:almost_orthogonality}(3)
and Theorem \ref{thm:local_models}(1) give $\left\Vert \mathbf{1}_{T^{*}V'}(\mathcal{T}u-\mathcal{T}^{0}v)\right\Vert \leq(C(h^{1/2}+\delta_{1})^{1/2}+Ce^{-c/\sqrt{h}})\left\Vert u\right\Vert $.
For $y'\notin V'$ and $y\in V$, the margin $\delta_{1}$ between
$V$ and the complement of $V'$ gives $|y-y'|\geq c_{4}\delta_{1}$
in the coordinates, also when $y'$ lies outside the coordinate domain,
since $B_{G}(y_{0},3\delta)\subset U_{j}$. Let $\chi_{1}\in C^{\infty}_{c}(B(0,c_{4}\delta_{1}))$
with $0\leq\chi_{1}\leq1$ and $\chi_{1}=1$ on $B(0,c_{4}\delta_{1}/2)$.
For $y'\notin V'$, $(\mathcal{T}^{0}v)(y',\eta)=\langle\psi^{\mathrm{tail}}_{(y',\eta)},v\rangle$,
with $\psi^{\mathrm{tail}}_{(y',\eta)}:=(1-\chi_{1}(\cdot-y'))\psi^{S^{0}_{\eta},\Gamma^{0}_{\eta}}_{(y',\eta)}=D^{-1/2}_{\eta}e^{i\eta\cdot(\cdot-y')}\mathfrak{g}_{\eta}(L^{-1}_{\eta}(\cdot-y'))$.
Since $\left\Vert L_{\eta}\right\Vert \leq h^{1/2}$ for every $a_{g}\geq0$,
$\mathfrak{g}_{\eta}$ is supported in $\{|w|\geq c_{4}\delta_{1}h^{-1/2}/2\}$,
and $\left\Vert \mathfrak{g}_{\eta}\right\Vert _{(N)}\leq C_{N,\delta_{1}}e^{-c\delta^{2}_{1}/h}$,
with $c$ independent of $\delta_{1}$. The packets $\psi^{\mathrm{tail}}_{(y',\eta)}$
define a transform which commutes with the translations, and the proof
of (1) gives 
\[
\begin{aligned}\left\Vert \mathbf{1}_{\mathbb{R}^{2n}\setminus(V'\times\mathbb{R}^{n})}\mathcal{T}^{0}v\right\Vert ^{2} & \ineq{\text{Plancherel}}\sup_{\zeta}\int D_{\eta}|\hat{\mathfrak{g}}_{\eta}(L_{\eta}(\zeta-\eta))|^{2}\frac{d\eta}{(2\pi)^{n}}\left\Vert v\right\Vert ^{2}\\
 & \leq C_{\delta_{1}}e^{-2c\delta^{2}_{1}/h}\sup_{\zeta}\int D_{\eta}\langle L_{\eta}(\zeta-\eta)\rangle^{-4N}d\eta\left\Vert v\right\Vert ^{2}.
\end{aligned}
\]
The last integral is bounded uniformly in $\zeta$ and $h$ for $4N(1-b_{g})>n$,
as in the proof of Lemma \ref{lem:almost_orthogonality}(2): where
$R_{h}(y_{0},\eta)$ and $R_{h}(y_{0},\zeta)$ are comparable, the
change of variables $\xi=L_{\zeta}(\zeta-\eta)$ bounds it by $C\int\langle\xi\rangle^{-4N}d\xi$;
elsewhere, $|L_{\eta}(\zeta-\eta)|\geq ch^{-1/2}\max(R_{h}(y_{0},\eta),R_{h}(y_{0},\zeta))^{1-b_{g}}$,
as in the proof of Lemma \ref{lem:almost_orthogonality}(1), while
$D_{\eta}\leq h^{n/2}$. With (1), we get 
\[
\left\Vert \mathcal{T}u\right\Vert \geq\left\Vert \mathbf{1}_{T^{*}V'}\mathcal{T}u\right\Vert \ineqs{\ref{eq:frozen_plancherel}}\left(c^{1/2}_{2}-C(h^{1/2}+\delta_{1})^{1/2}-Ce^{-c/\sqrt{h}}-C_{\delta_{1}}e^{-c\delta^{2}_{1}/h}\right)\left\Vert u\right\Vert .
\]
The constants $C$, $c$ and $c_{2}$ do not depend on $\delta_{1}$.
We first fix $\delta_{1}$ small enough, so that $C\delta^{1/2}_{1}\leq c^{1/2}_{2}/4$;
then, $\delta_{1}$ being fixed, we take $h$ small enough, so that
$Ch^{1/4}+Ce^{-c/\sqrt{h}}+C_{\delta_{1}}e^{-c\delta^{2}_{1}/h}\leq c^{1/2}_{2}/4$.
Since $(h^{1/2}+\delta_{1})^{1/2}\leq h^{1/4}+\delta^{1/2}_{1}$,
we get $\left\Vert \mathcal{T}u\right\Vert \geq\frac{1}{2}c^{1/2}_{2}\left\Vert u\right\Vert $
for $u$ supported in a ball of radius $\delta_{1}$ centered in some
$K_{j}$.

Step 2: partition of unity. Let $V_{k}=B_{G}(y_{k},\delta_{1})$,
$y_{k}\in K_{j_{k}}$, be finitely many balls covering $M$, and $\chi_{k}\in C^{\infty}(M,\mathbb{R})$
with $\mathrm{supp}\,\chi_{k}\subset V_{k}$ and $\sum_{k}\chi^{2}_{k}=1$.
The commutator $\mathcal{C}_{k}:=\mathcal{T}\chi_{k}-(\chi_{k}\circ\pi)\mathcal{T}$
differs from the commutator of $\chi_{k}$ with $\mathcal{T}^{\mathrm{near}}$
by an operator of norm at most $2\sup|\chi_{k}|\left\Vert \mathcal{T}^{\mathrm{far}}\right\Vert \leq Ce^{-c/\sqrt{h}}$,
and the latter is given by $u\mapsto\langle(\chi_{k}-\chi_{k}(y_{\rho}))e^{\mathrm{near}}_{\rho},u\rangle$.
For each $j$, we treat the points $\rho\in T^{*}A_{j}$, with $A_{j}=\{y:\ j(y)=j\}$
as in the proof of Theorem \ref{thm:local_models}(3), in the chart
$U_{j}$, and then sum over the finitely many $j$. For such $\rho$,
$J^{1/2}_{G}(\chi_{k}-\chi_{k}(y_{\rho}))e^{\mathrm{near}}_{\rho}$
is the wave packet with envelope $(\chi_{k}(y_{\rho}+L_{\rho}w)-\chi_{k}(y_{\rho}))\mathfrak{a}_{\rho}(w)$,
whose seminorms are bounded and whose $L^{2}$ norm is at most $C\left\Vert L_{\rho}\right\Vert \left\Vert |w|\mathfrak{a}_{\rho}\right\Vert _{L^{2}}\leq Ch^{1/2}$.
Lemma \ref{lem:almost_orthogonality}(3) bounds the operator defined
by these packets by $Ch^{1/4}$; hence $\left\Vert \mathcal{C}_{k}\right\Vert \leq Ch^{1/4}$.
By Step 1 applied to $\chi_{k}u$, 
\[
\begin{aligned}\frac{1}{2}c^{1/2}_{2}\left\Vert u\right\Vert  & \eq{\sum_{k}\chi^{2}_{k}=1}\frac{1}{2}c^{1/2}_{2}\Big(\sum_{k}\left\Vert \chi_{k}u\right\Vert ^{2}\Big)^{1/2}\ineq{\text{Step 1}}\Big(\sum_{k}\left\Vert \mathcal{T}\chi_{k}u\right\Vert ^{2}\Big)^{1/2}\\
 & \ineq{\mathcal{T}\chi_{k}=(\chi_{k}\circ\pi)\mathcal{T}+\mathcal{C}_{k}}\Big(\sum_{k}\left\Vert (\chi_{k}\circ\pi)\mathcal{T}u\right\Vert ^{2}\Big)^{1/2}+\Big(\sum_{k}\left\Vert \mathcal{C}_{k}u\right\Vert ^{2}\Big)^{1/2},
\end{aligned}
\]
and the right-hand side is at most $\left\Vert \mathcal{T}u\right\Vert +Ch^{1/4}\left\Vert u\right\Vert $,
which gives (2) for $h$ small. 
\end{proof}

We can now prove Theorem \ref{thm:resolution_identity}.
\begin{proof}
(1) Let $\mathcal{H}_{0}:=\mathrm{Ran}\,P^{(h)}_{0}$. By Corollary
\ref{cor:T_onto}, $\mathcal{T}$ maps $L^{2}(M,G)$ onto $\mathcal{H}_{0}$,
and by Proposition \ref{prop:lower_bound}(2) it is injective, with
$\left\Vert \mathcal{T}u\right\Vert \geq c_{3}\left\Vert u\right\Vert $.
Hence $\mathcal{T}$ is an isomorphism from $L^{2}(M,G)$ onto $\mathcal{H}_{0}$,
and $\mathcal{T}^{\dagger}\mathcal{T}\geq c^{2}_{3}$ is invertible.
The polar decomposition $\mathcal{T}=\mathcal{U}(\mathcal{T}^{\dagger}\mathcal{T})^{1/2}$
defines an isometry $\mathcal{U}:=\mathcal{T}(\mathcal{T}^{\dagger}\mathcal{T})^{-1/2}$
with range $\mathrm{Ran}\,\mathcal{T}=\mathcal{H}_{0}$, that is,
a unitary operator from $L^{2}(M,G)$ onto $\mathcal{H}_{0}$, with
$\mathcal{U}\mathcal{U}^{\dagger}=P^{(h)}_{0}$. Then $\mathcal{T}\mathcal{T}^{\dagger}=\mathcal{U}(\mathcal{T}^{\dagger}\mathcal{T})\mathcal{U}^{\dagger}$,
hence $\mathcal{T}\mathcal{T}^{\dagger}-P^{(h)}_{0}=\mathcal{U}(\mathcal{T}^{\dagger}\mathcal{T}-\mathrm{Id})\mathcal{U}^{\dagger}$
and, since $\mathcal{U}^{\dagger}\mathcal{U}=\mathrm{Id}$, $\mathcal{T}^{\dagger}\mathcal{T}-\mathrm{Id}=\mathcal{U}^{\dagger}(\mathcal{T}\mathcal{T}^{\dagger}-P^{(h)}_{0})\mathcal{U}$.
Proposition \ref{prop:TT_star} gives $\left\Vert \mathcal{T}^{\dagger}\mathcal{T}-\mathrm{Id}\right\Vert =\left\Vert \mathcal{T}\mathcal{T}^{\dagger}-P^{(h)}_{0}\right\Vert \leq Ch$
and, for $a_{g}>0$, the compactness of $\mathcal{T}^{\dagger}\mathcal{T}-\mathrm{Id}$.
This proves (1). Without Proposition \ref{prop:lower_bound}, the
polar decomposition would only show that $\mathcal{T}$ is almost
isometric on the orthogonal of its kernel: Proposition \ref{prop:TT_star}
alone does not exclude a kernel. Proposition \ref{prop:lower_bound}
does not use Proposition \ref{prop:TT_star}, so that the argument
is not circular.

(2) The map $\rho\mapsto e_{\rho}$ is continuous from $Y$ to $L^{2}(M,G)$:
each cell $e_{\rho,c}$ of the proof of Theorem \ref{thm:local_models}
is continuous in $\rho$, uniformly on $M$, since $K_{\nu}$ is continuous
and $\theta_{c}$ has compact support, and the series $e_{\rho}=\sum_{c}e_{\rho,c}$
converges uniformly for $\rho$ in a ball $B(\rho_{0},t)$, by (\ref{eq:cell_envelope})
and Lemma \ref{lem:cell_partition}(3), since $d(\rho,\rho_{c})\geq d(\rho_{0},\rho_{c})-t$.
Hence, for $v\in L^{2}(M,G)$, $\rho\mapsto\langle e_{\rho},v\rangle$
is the continuous representative of $\mathcal{T}v$, and $(\mathcal{U}u)(\rho)=\langle e_{\rho},(\mathcal{T}^{\dagger}\mathcal{T})^{-1/2}u\rangle=\langle\hat{e}_{\rho},u\rangle$
for every $\rho\in Y$, where $\rho\mapsto\hat{e}_{\rho}$ is continuous.
The identity $\mathcal{U}^{\dagger}\mathcal{U}=\mathrm{Id}$ is the
first identity of (\ref{eq:resolution_identity_unitary}), in the
weak operator sense. For $F\in L^{2}(Y)$ supported in a compact set
$K$, $\mathcal{U}^{\dagger}F=\int_{K}\hat{e}_{\rho}F(\rho)\,d\nu(\rho)$,
as a Bochner integral in $L^{2}(M,G)$. For a general $F$, $\mathcal{U}^{\dagger}(\mathbf{1}_{K_{m}}F)\to\mathcal{U}^{\dagger}F$
in $L^{2}(M,G)$ along any exhausting sequence $(K_{m})$ of compact
sets, and $u=\mathcal{U}^{\dagger}\mathcal{U}u$ gives the reconstruction
formula. For $F$ supported in a compact set and every $\rho$, $(\mathcal{U}\mathcal{U}^{\dagger}F)(\rho)=\int\langle\hat{e}_{\rho},\hat{e}_{\rho'}\rangle F(\rho')\,d\nu(\rho')$
and $(P^{(h)}_{0}F)(\rho)=\int K_{\nu}(\rho,\rho')F(\rho')\,d\nu(\rho')$.
These continuous functions are equal almost everywhere, since $\mathcal{U}\mathcal{U}^{\dagger}=P^{(h)}_{0}$,
hence everywhere. Thus, for every $\rho$, $\langle\hat{e}_{\rho},\hat{e}_{\rho'}\rangle=K_{\nu}(\rho,\rho')$
for almost every $\rho'$, and for every $\rho'$ by continuity. In
particular $\left\Vert \hat{e}_{\rho}\right\Vert ^{2}=K_{\nu}(\rho,\rho)=1+O(\varepsilon^{2}_{\rho})$,
by Theorem \ref{thm:projector_second}(3) with $k=0$.

For the local correction, let $\mathcal{Q}:=\mathcal{T}\mathcal{T}^{\dagger}-P^{(h)}_{0}$.
On $\mathcal{H}_{0}$, $\mathcal{T}\mathcal{T}^{\dagger}=\mathrm{Id}+\mathcal{Q}$,
and the polar decomposition gives $\mathcal{U}=(\mathcal{T}\mathcal{T}^{\dagger})^{-1/2}\mathcal{T}=(\mathrm{Id}+\Xi)\mathcal{T}$,
with $\Xi:=\sum_{i\geq1}c_{i}\mathcal{Q}^{i}$, where $|c_{i}|\leq1$
are the coefficients of the series of $(1+x)^{-1/2}$; the series
converges for $\left\Vert \mathcal{Q}\right\Vert \leq\frac{1}{2}$.
Let $C_{0}h$ bound the integrals $\int|\mathcal{Q}(\tau,\sigma)|\,d\nu(\sigma)$,
by Proposition \ref{prop:TT_star}(1) with $m=0$. The kernels $\mathcal{Q}^{i}(\rho,\sigma)=\int\mathcal{Q}(\rho,\tau)\mathcal{Q}^{i-1}(\tau,\sigma)\,d\nu(\tau)$
satisfy, by induction and Proposition \ref{prop:TT_star}(1) at $\rho$,
$\int|\mathcal{Q}^{i}(\rho,\sigma)|\,d\nu(\sigma)\leq C\varepsilon^{2}_{\rho}(C_{0}h)^{i-1}$,
hence $\int|\Xi(\rho,\sigma)|\,d\nu(\sigma)\leq2C\varepsilon^{2}_{\rho}$
for $C_{0}h\leq\frac{1}{2}$. For $u$ in a countable dense subset
of $L^{2}(M,G)$ and almost every $\rho$, 
\[
(\mathcal{U}u)(\rho)=\langle e_{\rho},u\rangle+\int\Xi(\rho,\sigma)\langle e_{\sigma},u\rangle\,d\nu(\sigma),
\]
so that $\hat{e}_{\rho}-e_{\rho}=\int\overline{\Xi(\rho,\sigma)}\,e_{\sigma}\,d\nu(\sigma)$
and $\left\Vert \hat{e}_{\rho}-e_{\rho}\right\Vert \leq\sup_{\sigma}\left\Vert e_{\sigma}\right\Vert \int|\Xi(\rho,\sigma)|\,d\nu(\sigma)\leq C\varepsilon^{2}_{\rho}$
for almost every $\rho$, hence for every $\rho$, by continuity of
$\rho\mapsto\hat{e}_{\rho}$, $e_{\rho}$ and $\varepsilon_{\rho}$.
With Corollary \ref{cor:packets_infinity}, $\left\Vert \hat{e}_{\rho}-\psi^{(j)}_{\rho}\right\Vert \leq C\varepsilon_{\rho}$.

(3) By (1), $\left\Vert u\right\Vert ^{2}_{\mathcal{H}}=\langle\mathcal{T}^{\dagger}\mathcal{T}u,u\rangle$
is equivalent to $\left\Vert u\right\Vert ^{2}$. The adjoint of $\mathcal{T}$
for $\langle\cdot,\cdot\rangle_{\mathcal{H}}$ is $\mathcal{T}^{\dagger_{\mathcal{H}}}=(\mathcal{T}^{\dagger}\mathcal{T})^{-1}\mathcal{T}^{\dagger}$;
hence $\mathcal{T}^{\dagger_{\mathcal{H}}}\mathcal{T}=\mathrm{Id}$,
and $\mathcal{T}\mathcal{T}^{\dagger_{\mathcal{H}}}$ is the orthogonal
projector onto $\mathrm{Ran}\,\mathcal{T}=\mathcal{H}_{0}$, that
is, $P^{(h)}_{0}$. Moreover $\langle\varphi_{\rho},u\rangle_{\mathcal{H}}=\langle\mathcal{T}^{\dagger}\mathcal{T}\varphi_{\rho},u\rangle=\langle e_{\rho},u\rangle=(\mathcal{T}u)(\rho)$,
and $\langle\varphi_{\rho},\varphi_{\rho'}\rangle_{\mathcal{H}}=\langle e_{\rho},(\mathcal{T}^{\dagger}\mathcal{T})^{-1}e_{\rho'}\rangle=\langle\hat{e}_{\rho},\hat{e}_{\rho'}\rangle=K_{\nu}(\rho,\rho')$
for all $\rho,\rho'$. Since $\mathcal{T}^{\dagger_{\mathcal{H}}}F=\int_{K}\varphi_{\rho}F(\rho)\,d\nu(\rho)$
for $F$ supported in a compact set $K$, the identity $u=\mathcal{T}^{\dagger_{\mathcal{H}}}\mathcal{T}u$
gives the reconstruction formula, in the same sense as in (2). Finally,
with $A:=\mathcal{T}^{\dagger}\mathcal{T}$, we have $\varphi_{\rho}-e_{\rho}=(A^{-1}-\mathrm{Id})e_{\rho}=(A^{-1/2}+\mathrm{Id})(\hat{e}_{\rho}-e_{\rho})$,
so that (1) and (2) give $\left\Vert \varphi_{\rho}-e_{\rho}\right\Vert \leq C\varepsilon^{2}_{\rho}$;
Corollary \ref{cor:packets_infinity} and the equivalence of the norms
give $\left\Vert \varphi_{\rho}-\psi^{(j)}_{\rho}\right\Vert _{\mathcal{H}}\leq C\varepsilon_{\rho}$. 
\end{proof}

\begin{rem}
\label{rem:resolution_rate}The Gram defect of $\mathcal{T}$, hence
its almost unitarity and the correction of its packets, are of order
$\varepsilon^{2}_{\rho}$ (Proposition \ref{prop:TT_star}): the exact
cancellation of the orders $0$ and $1$, given by the tangent models,
replaces a comparison of the packets with Gaussian packets. The rate
$h^{1/4}$ only remains in Theorem \ref{thm:local_models}(3), for
$\left\Vert \mathcal{T}-\mathcal{T}^{E}\right\Vert $, and in the
proof of Proposition \ref{prop:lower_bound}; it comes from Lemma
\ref{lem:almost_orthogonality}(3), where only the $L^{2}$ norms
of the differences of packets are small, and it suffices for our purposes.
All the errors are geometric: they are of order $\varepsilon_{\rho}$
or $\varepsilon^{2}_{\rho}$ and come from the variation of the metric
at the scale of the packets, through Theorems \ref{thm:projector_second}
and \ref{thm:P0_infinity}, the freezing of the matrices and the variation
of $f_{0}$ and $J_{G}$, except for the exponentially small errors
of the cutoffs. For $a_{g}>0$, $\varepsilon_{\rho}=h^{1/2}R_{h}(\rho)^{-\kappa}$,
and the geometric errors are smaller at high frequency; for $a_{g}=0$,
$\varepsilon_{\rho}=h^{1/2}$. In both cases, the tails of the wave
packets are controlled in operator norm by Lemma \ref{lem:cell_orthogonality},
without any decay at high frequency. For $a_{g}>0$, a better control
of the tails at high frequency is obtained with a radius proportional
to $r_{\rho}$, which depends on $\rho$, instead of $r$ in the definition
of the near part; this is done in Corollary \ref{cor:packets_infinity}
and in Lemma \ref{lem:packets_one_frame}. 
\end{rem}

\section{Quantization by the first band}

\label{sec:geometric_quantization}

The resolution of identity of Theorem \ref{thm:resolution_identity}
writes every function on $M$ as a superposition of the wave packets
$\varphi_{\rho}$. To quantize a function $a$ on phase space, we
weight the packet $\varphi_{\rho}$ by $a(\rho)$. Equivalently, $\operatorname{Op}(a)$
is the compression of the multiplication by $a$ to the first band,
transported to functions on $M$ by $\mathcal{T}$. The properties
of the calculus established below only use the exact identities of
Theorem \ref{thm:resolution_identity}, the decay of the kernel of
$P^{(h)}_{0}$ and its comparison with the tangent models.

Throughout the calculus we use $g=g_{a_{g},b_{g}}$ as above and take
$h$ small enough for Theorem~\ref{thm:resolution_identity}. The
letters $a,b$ now denote symbols. Set $d=d_{g_{h}}$, $\nu=\mu/(2\pi)^{n}$
and $P=P^{(h)}_{0}$. Let $\mathcal{H}=\mathcal{H}_{g_{h},f_{0}}(M)$
be the space $L^{2}(M)$ with the scalar product $\langle u,v\rangle_{\mathcal{H}}=\langle\mathcal{T}u,\mathcal{T}v\rangle_{L^{2}(Y,\nu)}$
induced by $\mathcal{T}=\mathcal{T}_{h,f_{0}}$. By Theorem \ref{thm:resolution_identity}(3),
$\mathcal{T}$ is unitary from $\mathcal{H}$ onto $\operatorname{Ran}P$,
and we write $\mathcal{T}^{-1}:\operatorname{Ran}P\to\mathcal{H}$
for its inverse. Scalar products are antilinear in the first argument.
For $u\in\mathcal{H}$ we put $F_{u}:=\mathcal{T}u$, and we always
use its smooth representative; the elements of $\operatorname{Ran}P$
lie in the domains of all the powers of $\Delta_{g_{h}}$, hence are
smooth by elliptic regularity.

The wave packets $\varphi_{\rho}\in\mathcal{H}$ of Theorem \ref{thm:resolution_identity}(3)
satisfy 
\begin{equation}
F_{u}(\rho)=\langle\varphi_{\rho},u\rangle_{\mathcal{H}},\qquad\mathrm{Id}_{\mathcal{H}}=\int_{Y}|\varphi_{\rho}\rangle\langle\varphi_{\rho}|\,d\nu(\rho),\label{eq:geom_frame}
\end{equation}
the integral converging in the weak operator topology. Their Gram
kernel $K(\rho,\sigma):=\langle\varphi_{\rho},\varphi_{\sigma}\rangle_{\mathcal{H}}$
is the kernel $K_{\nu}$ of $P$ with respect to $\nu$. Hence $\mathcal{T}\varphi_{\rho}=K(\cdot,\rho)$,
$K(\sigma,\rho)=\overline{K(\rho,\sigma)}$, and 
\begin{equation}
\int_{Y}|K(\rho,\sigma)|^{2}\,d\nu(\sigma)=K(\rho,\rho)=\|\varphi_{\rho}\|^{2}_{\mathcal{H}},\qquad K(\rho,\rho)=1+O(\varepsilon^{2}_{\rho}).\label{eq:geom_reproducing_density}
\end{equation}
The first equality is the reproducing property $P^{2}=P$, and the
second one is Theorem \ref{thm:projector_second}(3), with $k=0$.
We take $h$ small enough that $\frac{1}{2}\leq K(\rho,\rho)\leq2$.

Fix $\gamma_{0}\in(0,\sqrt{n+3}-\sqrt{n+2})$. By Corollary \ref{cor:P0_h_decay},
for all $j,k\in\mathbb{N}_{0}$, 
\begin{equation}
|\nabla^{j}_{\rho}\nabla^{k}_{\sigma}K(\rho,\sigma)|_{g_{h}}\leq C_{j,k}e^{-\gamma_{0}d(\rho,\sigma)},\label{eq:geom_kernel_decay}
\end{equation}
where the derivatives use the connection $D=d-i\mathcal{A}$ in the
first variable, its conjugate in the second one, and the Levi-Civita
connection of $g_{h}$ on tensor indices. By the volume bound (\ref{eq:volume_growth}),
$\sup_{\rho\in Y}\int_{Y}e^{-\lambda d(\rho,\sigma)}\,d\nu(\sigma)$
is bounded uniformly for each fixed $\lambda>0$ once $h_{0}$ is
small enough in terms of $\lambda$. Only finitely many such rates
enter each estimate below.

\begin{cBoxA}{}
\begin{defn}[Geometric quantization]
\label{def:geometric_quantization} For $a\in L^{\infty}(Y,\nu)$,
the \textbf{quantization} of $a$ is the bounded operator on $\mathcal{H}$
\begin{equation}
\begin{aligned}\operatorname{Op}(a) & :=\int_{Y}a(\rho)|\varphi_{\rho}\rangle\langle\varphi_{\rho}|\,d\nu(\rho)=\mathcal{T}^{-1}PM_{a}P\mathcal{T},\\
\langle v,\operatorname{Op}(a)u\rangle_{\mathcal{H}} & =\int_{Y}a(\rho)\overline{F_{v}(\rho)}F_{u}(\rho)\,d\nu(\rho),
\end{aligned}
\label{eq:geom_quantization}
\end{equation}
where $M_{a}$ is the multiplication by $a$ and the first integral
converges weakly. For a measurable function $a$ which is finite almost
everywhere, the last formula defines a sesquilinear form on $\{u\in\mathcal{H}:\int_{Y}|a||F_{u}|^{2}\,d\nu<\infty\}$,
and $\mathcal{T}^{-1}PM_{a}P\mathcal{T}$ is defined on $\{u\in\mathcal{H}:aF_{u}\in L^{2}(Y,\nu)\}$. 
\end{defn}

\end{cBoxA}

\begin{rem}[Band representation]
\label{rem:geom_band_representation} The operator $S_{a}:=PM_{a}P$
on $\operatorname{Ran}P$ is the Toeplitz operator of symbol $a$
on the first band. It is defined by $\Omega$ and $g_{h}$ alone,
through the spectral projector $P$, and does not involve the wave
packet transform. By (\ref{eq:geom_quantization}), $\operatorname{Op}(a)=\mathcal{T}^{-1}S_{a}\mathcal{T}$,
so that products, commutators, traces and spectra of the operators
$\operatorname{Op}(a)$ are those of the operators $S_{a}$. We call
$S_{a}$ the band representation of $\operatorname{Op}(a)$, and most
proofs below are written in this representation; the transform $\mathcal{T}$
only identifies the first band with a space of functions on $M$.
For the flat compatible metric of Proposition \ref{prop:flat_transform},
$\mathcal{T}=\mathcal{B}_{(\mathrm{V})}$, and $\operatorname{Op}(a)=\mathcal{B}^{\dagger}_{(\mathrm{V})}M_{a}\mathcal{B}_{(\mathrm{V})}$
is the anti-Wick quantization $\operatorname{Op}_{\mathrm{AW}}(a)$. 
\end{rem}

For a positive Radon measure $\mu_{a}$ on $Y$, the form $q_{\mu_{a}}(v,u):=\int_{Y}\overline{F_{v}}F_{u}\,d\mu_{a}$,
defined on $\{u\in\mathcal{H}:F_{u}\in L^{2}(\mu_{a})\}$, is closed.
Indeed, let $u_{k}\to u$ in $\mathcal{H}$ with $(F_{u_{k}})$ a
Cauchy sequence in $L^{2}(\mu_{a})$. By (\ref{eq:geom_frame}), $F_{u_{k}}(\rho)\to F_{u}(\rho)$
for every $\rho$, and the limit in $L^{2}(\mu_{a})$ agrees $\mu_{a}$-almost
everywhere with this pointwise limit, along a subsequence. Since $F_{u}$
is continuous, $\mu_{a}$ may be singular with respect to $\nu$,
for instance carried by a submanifold of $Y$. The same argument applies
to $\mu_{a}=a\nu$ for a nonnegative measurable function $a$. When
the form domain is dense, the closed positive form defines a positive
self-adjoint operator $\operatorname{Op}(\mu_{a})$ \cite[Theorem VI.2.1]{kato_book}.
Conditions of growth at infinity which ensure this density are given
in Section \ref{sec:geom_symbol_classes}.

\subsection{Compactly supported distributions}

We regard distributions as continuous linear functionals on $C^{\infty}_{c}(Y)$,
using the density $\nu$ to identify a function $a$ with $\psi\mapsto\int a\psi\,d\nu$.
Thus $\delta_{\rho}$ acts by evaluation at $\rho$.

\begin{cBoxB}{}
\begin{prop}[Distributional quantization]
\label{prop:geom_compact_distribution} For $a\in\mathcal{E}'(Y)$
there is a trace class operator $\operatorname{Op}(a)$ on $\mathcal{H}$
such that 
\begin{equation}
\langle v,\operatorname{Op}(a)u\rangle_{\mathcal{H}}=\langle a,\overline{F_{v}}F_{u}\rangle,\qquad\operatorname{Tr}\operatorname{Op}(a)=\langle a,K(\rho,\rho)\rangle,\label{eq:geom_dist_quantization}
\end{equation}
and $\operatorname{Op}(a)^{\dagger_{\mathcal{H}}}=\operatorname{Op}(\bar{a})$.
Let $L'$ be a fixed compact neighborhood of a compact set $L$ containing
the support of $a$. If $a$ has order $m$ with bound $|\langle a,\psi\rangle|\leq A\|\psi\|_{C^{m}(L')}$
for tests supported in $L'$, then $\|\operatorname{Op}(a)\|_{\mathfrak{S}_{1}}\leq CA$,
where $C$ depends on $m$, the neighborhood and the fixed value of
$h$ when the $C^{m}$ norm is taken in fixed coordinates. 
\end{prop}

\end{cBoxB}

\begin{proof}
The map $\rho\mapsto K(\cdot,\rho)$ is smooth with values in $L^{2}(Y,\nu)$.
Indeed, in a compact coordinate neighborhood of a point, the ordinary
derivatives in $\rho$ of $K(\sigma,\rho)$ are bounded by a constant
times $e^{-\gamma_{0}d(\rho,\sigma)}$, by (\ref{eq:geom_kernel_decay}),
and the volume bound and the triangle inequality give a common square-integrable
majorant on that neighborhood. Since $\varphi_{\rho}=\mathcal{T}^{-1}K(\cdot,\rho)$,
the map $\rho\mapsto\varphi_{\rho}$ is smooth with values in $\mathcal{H}$,
and $B(\rho):=|\varphi_{\rho}\rangle\langle\varphi_{\rho}|$ is smooth
with values in the trace class $\mathfrak{S}_{1}$.

A compactly supported distribution of order $m$ acts on such Banach-valued
maps. In finitely many charts, after insertion of cutoffs, it is bounded
by the sup norms of the derivatives of order at most $m$ on a compact
set. By the Hahn--Banach theorem and the Riesz representation theorem,
it is a finite sum of derivatives of finite complex measures, and
the same sum, with Bochner integrals, applies to $B$. The result
is determined by all the scalar pairings $\langle a,\langle v,B(\cdot)u\rangle_{\mathcal{H}}\rangle=\langle a,\overline{F_{v}}F_{u}\rangle$,
so it does not depend on the representation nor on the cutoffs, and
it satisfies the trace norm bound. The trace is a continuous linear
functional on $\mathfrak{S}_{1}$, and $\operatorname{Tr}B(\rho)=\|\varphi_{\rho}\|^{2}_{\mathcal{H}}=K(\rho,\rho)$.
This gives (\ref{eq:geom_dist_quantization}), and the adjoint identity
follows from $B(\rho)^{\dagger_{\mathcal{H}}}=B(\rho)$. 
\end{proof}

\begin{example}[Dirac symbols]
\label{ex:geom_dirac} One has $\operatorname{Op}(\delta_{\rho})=|\varphi_{\rho}\rangle\langle\varphi_{\rho}|$:
the quantization is the integral over $Y$ of the map $\rho\mapsto\operatorname{Op}(\delta_{\rho})$,
with values in the operators of rank one. For $V\in T_{\rho}Y$, let
$\partial_{V}\delta_{\rho}(\psi):=-d\psi_{\rho}(V)$. Then 
\[
\operatorname{Op}(\partial_{V}\delta_{\rho})=-|d\varphi_{\rho}(V)\rangle\langle\varphi_{\rho}|-|\varphi_{\rho}\rangle\langle d\varphi_{\rho}(V)|,
\]
an operator of rank at most two, where $d\varphi_{\rho}(V)\in\mathcal{H}$
is the derivative of $\rho\mapsto\varphi_{\rho}$. The formula is
unchanged if the packets are multiplied by a smooth phase, since the
phases cancel in $B(\rho)$. More generally, by Leibniz's rule, distributions
supported at a point have finite rank quantizations, built from the
derivatives of the packets, and their traces are obtained by applying
the same point derivatives to $K(\rho,\rho)$. 
\end{example}

\section{Norm, compactness, and trace}

\label{sec:geom_norm_trace}

The quantization is positive and normalized: it maps the nonnegative
symbols to nonnegative operators and the constant $1$ to the identity.
Its norm and its Schatten norms are controlled by those of the symbol,
and its trace is the integral of the symbol against the diagonal of
the kernel, which is the local density of states of the first band.

\begin{cBoxB}{}
\begin{prop}[Basic bounds]
\label{prop:geom_basic_bounds} The quantization is linear, $\operatorname{Op}(1)=\mathrm{Id}_{\mathcal{H}}$,
and $\operatorname{Op}(a)^{\dagger_{\mathcal{H}}}=\operatorname{Op}(\bar{a})$
for $a\in L^{\infty}$. It is positive, $\operatorname{Op}(a)\geq0$
for $a\geq0$, and $\|\operatorname{Op}(a)\|\leq\|a\|_{\infty}$.
For $1\leq q<\infty$, 
\begin{equation}
\|\operatorname{Op}(a)\|_{\mathfrak{S}_{q}}\leq\left(\int_{Y}|a(\rho)|^{q}K(\rho,\rho)\,d\nu(\rho)\right)^{1/q}.\label{eq:geom_schatten}
\end{equation}
In particular, the quantization of $a\in L^{1}(Y,\nu)$ is trace class,
and 
\begin{equation}
\operatorname{Tr}\operatorname{Op}(a)=\int_{Y}a(\rho)K(\rho,\rho)\,d\nu(\rho),\qquad\left|\operatorname{Tr}\operatorname{Op}(a)-\int_{Y}a\,d\nu\right|\leq C\int_{Y}|a(\rho)|\varepsilon^{2}_{\rho}\,d\nu(\rho).\label{eq:geom_trace}
\end{equation}
A bounded symbol which vanishes at infinity, in the sense that $\|a\mathbf{1}_{Y\setminus L}\|_{\infty}\to0$
along an exhausting sequence of compact sets $L$, has a compact quantization.
The trace formula holds for a complex Radon measure $\mu_{a}$, with
$a\,d\nu$ replaced by $d\mu_{a}$, if $\int_{Y}K(\rho,\rho)\,d|\mu_{a}|(\rho)<\infty$. 
\end{prop}

\end{cBoxB}

\begin{proof}
The properties on $L^{\infty}$ follow from (\ref{eq:geom_quantization})
and the unitarity of $\mathcal{T}$. Since $\|B(\rho)\|_{\mathfrak{S}_{1}}=\|\varphi_{\rho}\|^{2}_{\mathcal{H}}=K(\rho,\rho)$,
the integral defining $\operatorname{Op}(a)$ converges in trace norm
for an integrable symbol, or a finite measure as in the statement;
taking its trace and using (\ref{eq:geom_reproducing_density}) gives
(\ref{eq:geom_trace}). The map $a\mapsto\operatorname{Op}(a)$ is
thus bounded from $L^{1}(K(\rho,\rho)\,d\nu)$ to $\mathfrak{S}_{1}$
and from $L^{\infty}$ to the bounded operators, with norms at most
one, and complex interpolation gives (\ref{eq:geom_schatten}). The
two definitions agree on $L^{1}\cap L^{\infty}$ by (\ref{eq:geom_quantization}).
Finally, the restrictions of a bounded symbol to compact sets have
trace class quantizations, which converge in norm when the symbol
vanishes at infinity. 
\end{proof}

For a nonnegative symbol, the trace equals the trace norm. The trace
error in (\ref{eq:geom_trace}) is $O(h\|a\|_{L^{1}})$; for a symbol
supported in the region $\{R_{h}(\rho)\geq R\}$, it is $O(hR^{-2\kappa}\|a\|_{L^{1}})$.
Thus, when $\kappa>0$, the diagonal of the kernel gives an asymptotic
trace formula for symbols which move to high frequency, at fixed $h$.

For a bounded operator $A$ on $\mathcal{H}$, the \textbf{Berezin
transform} 
\[
\mathcal{B}A(\rho):=\frac{\langle\varphi_{\rho},A\varphi_{\rho}\rangle_{\mathcal{H}}}{K(\rho,\rho)}
\]
is the expectation of $A$ in the normalized wave packet $\hat{\varphi}_{\rho}:=\varphi_{\rho}/\|\varphi_{\rho}\|_{\mathcal{H}}$,
called the covariant symbol of $A$ by Berezin. For $A=\operatorname{Op}(a)$
we write $\mathcal{B}a:=\mathcal{B}\operatorname{Op}(a)$, and (\ref{eq:geom_quantization})
gives 
\begin{equation}
\mathcal{B}a(\rho)=\int_{Y}a(\sigma)\,\frac{|K(\rho,\sigma)|^{2}}{K(\rho,\rho)}\,d\nu(\sigma),\label{eq:geom_berezin}
\end{equation}
an average of $a$ with respect to the probability density $|K(\rho,\cdot)|^{2}/K(\rho,\rho)$,
by (\ref{eq:geom_reproducing_density}). The quantization and the
Berezin transform are the two dual ways of passing between functions
on $Y$ and operators on $\mathcal{H}$, and the following inequalities
compare them.

\begin{cBoxB}{}
\begin{prop}[Berezin--Lieb inequalities]
\label{prop:geom_berezin_lieb} Let $a\in L^{1}(Y,\nu)\cap L^{\infty}(Y,\nu)$
be real valued, $I$ an open interval containing $[-\|a\|_{\infty},\|a\|_{\infty}]$,
and $f:I\to\mathbb{R}$ a convex function with $f(0)=0$. Then $f(\operatorname{Op}(a))$
is trace class and 
\begin{equation}
\int_{Y}f(\mathcal{B}a(\rho))\,K(\rho,\rho)\,d\nu(\rho)\leq\operatorname{Tr}f(\operatorname{Op}(a))\leq\int_{Y}f(a(\rho))\,K(\rho,\rho)\,d\nu(\rho).\label{eq:geom_berezin_lieb}
\end{equation}
\end{prop}

\end{cBoxB}

\begin{proof}
A convex function is Lipschitz on the compact subintervals of $I$,
so $|f(x)|\leq C|x|$ for $|x|\leq\|a\|_{\infty}$. By Proposition
\ref{prop:geom_basic_bounds}, $\operatorname{Op}(a)$ is self-adjoint
and trace class, with spectrum in $[-\|a\|_{\infty},\|a\|_{\infty}]$.
Let $(e_{j})$ be an orthonormal basis of eigenvectors, including
a basis of the kernel, with eigenvalues $\lambda_{j}$; then $f(\operatorname{Op}(a))=\sum_{j}f(\lambda_{j})|e_{j}\rangle\langle e_{j}|$
is trace class. For a unit vector $e\in\mathcal{H}$, $|F_{e}|^{2}\nu$
is a probability measure by (\ref{eq:geom_frame}), and Jensen's inequality
gives 
\[
f(\langle e,\operatorname{Op}(a)e\rangle_{\mathcal{H}})\eq{\ref{eq:geom_quantization}}f\Big(\int_{Y}a\,|F_{e}|^{2}\,d\nu\Big)\leq\int_{Y}f(a)\,|F_{e}|^{2}\,d\nu\eq{\ref{eq:geom_quantization}}\langle e,\operatorname{Op}(f\circ a)e\rangle_{\mathcal{H}}.
\]
With $e=e_{j}$, the sum over $j$ gives $\operatorname{Tr}f(\operatorname{Op}(a))\leq\operatorname{Tr}\operatorname{Op}(f\circ a)$,
which is the upper bound by (\ref{eq:geom_trace}), since $f\circ a\in L^{1}$.
For the lower bound, Jensen's inequality for the spectral measure
of $\operatorname{Op}(a)$ in $\hat{\varphi}_{\rho}$ gives $f(\mathcal{B}a(\rho))\leq\langle\hat{\varphi}_{\rho},f(\operatorname{Op}(a))\hat{\varphi}_{\rho}\rangle_{\mathcal{H}}$.
We multiply by $K(\rho,\rho)=\|\varphi_{\rho}\|^{2}_{\mathcal{H}}$
and integrate: by (\ref{eq:geom_frame}), $\int_{Y}\langle\varphi_{\rho},B\varphi_{\rho}\rangle_{\mathcal{H}}\,d\nu(\rho)=\operatorname{Tr}B$
for every trace class operator $B$. 
\end{proof}

These inequalities are classical for anti-Wick and Berezin--Toeplitz
quantizations \cite{berezin_1972_covariant,lieb_1973_classical}.
They only use the positivity and the normalization of the operator
valued measure $|\varphi_{\rho}\rangle\langle\varphi_{\rho}|\,d\nu(\rho)$,
and they are exact. With $f(x)=(x-\tau)_{+}$, for instance, they
bound the sum of the eigenvalues of $\operatorname{Op}(a)$ above
$\tau$ by phase space integrals. The next proposition estimates the
difference between $a$ and $\mathcal{B}a$; a sharper version is
Proposition \ref{prop:geom_berezin_second}.

\begin{cBoxB}{}
\begin{prop}[Localization of the packets and lower bound for the norm]
\label{prop:geom_norm_lower} Let $a$ be a bounded $C^{1}$ symbol
with $|da|_{g^{*}_{h}}\leq m_{1}$, where $m_{1}(\sigma)\leq C_{0}m_{1}(\rho)e^{\beta d(\rho,\sigma)}$
for all $\rho,\sigma$, with $\beta<\gamma_{0}$. For $h$ small enough,
depending on $\gamma_{0}-\beta$, and every $\rho\in Y$, 
\begin{equation}
\|\operatorname{Op}(a)\hat{\varphi}_{\rho}-a(\rho)\hat{\varphi}_{\rho}\|_{\mathcal{H}}\leq Cm_{1}(\rho),\qquad|\mathcal{B}a(\rho)-a(\rho)|\leq Cm_{1}(\rho).\label{eq:geom_norm_lower}
\end{equation}
Consequently $\|\operatorname{Op}(a)\|\geq\sup_{\rho\in Y}(|a(\rho)|-Cm_{1}(\rho))$,
and $\|a\|_{\infty}-C\|da\|_{\infty}\leq\|\operatorname{Op}(a)\|\leq\|a\|_{\infty}$
if $\|da\|_{\infty}<\infty$. 
\end{prop}

\end{cBoxB}

\begin{proof}
Along a minimizing geodesic from $\rho$ to $\sigma$, $|a(\sigma)-a(\rho)|\leq C_{0}m_{1}(\rho)d(\rho,\sigma)e^{\beta d(\rho,\sigma)}$.
Since $\mathcal{T}\varphi_{\rho}=K(\cdot,\rho)$, 
\[
\begin{aligned}\|(\operatorname{Op}(a)-a(\rho))\varphi_{\rho}\|_{\mathcal{H}} & \eq{\mathcal{T}\varphi_{\rho}=K(\cdot,\rho)}\|PM_{a-a(\rho)}K(\cdot,\rho)\|\\
 & \ineq{\|P\|\leq1}\Big(\int_{Y}|a(\sigma)-a(\rho)|^{2}|K(\sigma,\rho)|^{2}\,d\nu(\sigma)\Big)^{1/2}\ineq{\ref{eq:geom_kernel_decay}}Cm_{1}(\rho),
\end{aligned}
\]
by (\ref{eq:geom_kernel_decay}) and the volume bound, since $\beta<\gamma_{0}$.
Dividing by $\|\varphi_{\rho}\|_{\mathcal{H}}\geq2^{-1/2}$ gives
the first inequality, and the second one follows by the Cauchy--Schwarz
inequality, since $\mathcal{B}a(\rho)-a(\rho)=\langle\hat{\varphi}_{\rho},(\operatorname{Op}(a)-a(\rho))\hat{\varphi}_{\rho}\rangle_{\mathcal{H}}$.
Finally $|\mathcal{B}a(\rho)|\leq\|\operatorname{Op}(a)\|$. 
\end{proof}

Thus, for a slowly varying symbol, the normalized packet $\hat{\varphi}_{\rho}$
is an approximate eigenvector of $\operatorname{Op}(a)$, with approximate
eigenvalue $a(\rho)$: this is the microlocal meaning of the quantization.

\section{Exact composition and separated supports}

\label{sec:geom_exact_composition}

The product of two quantizations has an exact expression: in the band
representation, the projector $P$ stands between the two multiplication
operators, and its kernel is explicit. This gives exact formulas for
the product and its trace, and the localization of the product when
the supports of the symbols are far apart.

\begin{cBoxB}{}
\begin{prop}[Composition and trace]
\label{prop:geom_exact_composition} For $a,b\in L^{\infty}(Y,\nu)$,
\begin{equation}
\operatorname{Op}(a)\operatorname{Op}(b)=\iint_{Y^{2}}a(\rho)b(\sigma)K(\rho,\sigma)|\varphi_{\rho}\rangle\langle\varphi_{\sigma}|\,d\nu(\rho)d\nu(\sigma),\label{eq:geom_exact_composition}
\end{equation}
as a weak integral, absolutely convergent in every matrix element.
If one symbol is in $L^{1}$ and the other one in $L^{\infty}$, or
if both are in $L^{2}$, then 
\begin{equation}
\operatorname{Tr}\big(\operatorname{Op}(a)\operatorname{Op}(b)\big)=\iint_{Y^{2}}a(\rho)b(\sigma)|K(\rho,\sigma)|^{2}\,d\nu(\rho)d\nu(\sigma).\label{eq:geom_product_trace}
\end{equation}
In particular, with the symbols $\bar{a},a\in L^{2}$, this gives
the squared Hilbert--Schmidt norm of $\operatorname{Op}(a)$. For
compactly supported distributions $a,b$, both formulas hold with
the double integrals replaced by the pairing with $a\otimes b$. 
\end{prop}

\end{cBoxB}

\begin{proof}
The middle projector in $\mathcal{T}^{-1}PM_{a}PM_{b}P\mathcal{T}$
gives (\ref{eq:geom_exact_composition}), since $P$ has the kernel
$K$ and $\langle\varphi_{\rho},u\rangle_{\mathcal{H}}=F_{u}(\rho)$.
The absolute convergence of $\iint|a(\rho)b(\sigma)K(\rho,\sigma)\overline{F_{v}(\rho)}F_{u}(\sigma)|$
follows from Schur's test for $|K|$, which is bounded by (\ref{eq:geom_kernel_decay})
and the volume bound, and from $F_{u},F_{v}\in L^{2}(Y,\nu)$. For
bounded compactly supported symbols, the two integrals converge in
trace norm, and $\operatorname{Tr}\big(K(\rho,\sigma)|\varphi_{\rho}\rangle\langle\varphi_{\sigma}|\big)=K(\rho,\sigma)K(\sigma,\rho)=|K(\rho,\sigma)|^{2}$.
For $a\in L^{1}$ and $b\in L^{\infty}$, the integral defining $\operatorname{Op}(a)$
converges in trace norm, so that $\operatorname{Tr}(\operatorname{Op}(a)\operatorname{Op}(b))=\int_{Y}a(\rho)\langle\varphi_{\rho},\operatorname{Op}(b)\varphi_{\rho}\rangle_{\mathcal{H}}\,d\nu(\rho)$,
which is (\ref{eq:geom_product_trace}) by (\ref{eq:geom_quantization});
the double integral is absolutely convergent by (\ref{eq:geom_reproducing_density}),
and the cyclicity of the trace gives the other order. For $a,b\in L^{2}$,
we approximate by bounded compactly supported symbols, using (\ref{eq:geom_schatten})
with $q=2$ and Schur's test for $|K|^{2}$. For compactly supported
distributions, we apply successively the representations by finite
measures of the proof of Proposition \ref{prop:geom_compact_distribution};
composition and trace are continuous for the trace norm, so the result
is the pairing with $a\otimes b$. 
\end{proof}

Formula \eqref{eq:geom_exact_composition} describes the product by
the two-point kernel $a(\rho)b(\sigma)K(\rho,\sigma)$. Section \ref{sec:geom_first_correction}
gives an approximation by a one-point symbol with an estimated remainder.

\begin{cBoxB}{}
\begin{prop}[Separated supports]
\label{prop:geom_separated} For $a,b\in L^{\infty}(Y,\nu)$ with
essential supports $A$ and $B$, 
\begin{equation}
\|\operatorname{Op}(a)\operatorname{Op}(b)\|\leq C\|a\|_{\infty}\|b\|_{\infty}e^{-\gamma_{0}d(A,B)},\label{eq:geom_sep}
\end{equation}
with $C$ independent of $h$, $a$, $b$. The same conclusion, with
distribution seminorms and a smaller exponent, holds for the uniform
local classes of distributions (Proposition \ref{prop:geom_dist_separated}). 
\end{prop}

\end{cBoxB}

\begin{proof}
In the band representation, $PM_{a}PM_{b}P=PM_{a}\mathbf{1}_{A}P\mathbf{1}_{B}M_{b}P$,
so that $\|\operatorname{Op}(a)\operatorname{Op}(b)\|\leq\|a\|_{\infty}\|b\|_{\infty}\|\mathbf{1}_{A}P\mathbf{1}_{B}\|$.
Theorem \ref{thm:P0_localization}, with $j=0$ and the rate $\gamma_{0}$,
applied to the gap of Corollary \ref{cor:gap_dilated}, gives $\|\mathbf{1}_{A}P\mathbf{1}_{B}\|\leq Ce^{-\gamma_{0}d(A,B)}$,
with a constant bounded uniformly in $h$ small, as in the proof of
Corollary \ref{cor:P0_h_decay}. 
\end{proof}

This is the localization principle of the calculus: the product of
the quantizations of two symbols supported at distance $L$ for $g_{h}$
is $O(e^{-\gamma_{0}L})$, and the constant only depends on the sup
norms. It is a direct consequence of the Combes--Thomas estimate
of Section \ref{sec:resol_CT}, and it uses no regularity of the symbols.

\section{Quantization of measurable sets}

\label{sec:geom_sets}

For a measurable set $A\subset Y$, let $Q_{A}:=\operatorname{Op}(\mathbf{1}_{A})$.
Indicator functions are the simplest symbols without any regularity,
and their quantization measures how well the wave packets resolve
subsets of phase space. These operators form a normalized positive
operator valued measure: 
\begin{equation}
0\leq Q_{A}\leq\mathrm{Id},\qquad Q_{A}+Q_{A^{c}}=\mathrm{Id},\qquad\langle u,Q_{A}u\rangle_{\mathcal{H}}=\int_{A}|F_{u}(\rho)|^{2}\,d\nu(\rho).\label{eq:geom_povm}
\end{equation}
They are monotone in $A$ and do not change if $A$ is modified on
a $\nu$-null set. The identity $Q_{A}+Q_{B}=Q_{A\cup B}+Q_{A\cap B}$
follows from the corresponding identity of indicators, and, for disjoint
sets $A_{i}$, the series $\sum_{i}Q_{A_{i}}$ converges strongly
to $Q_{\bigcup_{i}A_{i}}$, by dominated convergence for the multiplication
operators in $L^{2}(Y,\nu)$. By (\ref{eq:geom_povm}), $\langle u,Q_{A}u\rangle_{\mathcal{H}}$
is the part of the energy of $u$ which is microlocalized in $A$,
as measured by the wave packets, and $\|Q_{A}\|$ is the supremum
of this fraction over $\|u\|_{\mathcal{H}}=1$. Taking $u=\hat{\varphi}_{\rho}$,
we get, for every $\rho\in Y$, 
\[
\|Q_{A}\|\geq\mathcal{B}\mathbf{1}_{A}(\rho)=1-\int_{A^{c}}\frac{|K(\rho,\sigma)|^{2}}{K(\rho,\rho)}\,d\nu(\sigma)\geq1-Ce^{-\gamma_{0}d(\rho,S_{A^{c}})},
\]
where $S_{A^{c}}:=\operatorname{supp}(\mathbf{1}_{A^{c}}\nu)$, by
(\ref{eq:geom_kernel_decay}) and the volume bound. Proposition~\ref{prop:geom_projections}
characterizes when $Q_{A}$ is an orthogonal projector.

\subsection{The defect and the eigenvalues}

\begin{cBoxB}{}
\begin{prop}[Trace defect and eigenvalues]
\label{prop:geom_set_defect} For every measurable set $A$, $Q_{A}-Q^{2}_{A}=Q_{A}Q_{A^{c}}\geq0$,
and its trace, finite or infinite, is 
\begin{equation}
D(A):=\operatorname{Tr}(Q_{A}-Q^{2}_{A})=\int_{A}\int_{A^{c}}|K(\rho,\sigma)|^{2}\,d\nu(\sigma)d\nu(\rho)=\frac{1}{2}\big\|[P,M_{\mathbf{1}_{A}}]\big\|^{2}_{\mathfrak{S}_{2}}.\label{eq:geom_boundary_defect}
\end{equation}
In particular $D(A)=D(A^{c})$. If $\nu(A)<\infty$, then $Q_{A}$
is trace class with $\operatorname{Tr}Q_{A}=\int_{A}K(\rho,\rho)\,d\nu(\rho)$,
and, for $0<\tau<1$, the number $N_{A}(\tau)$ of eigenvalues of
$Q_{A}$ greater than $\tau$, counted with multiplicity, satisfies
\begin{equation}
\begin{aligned}|N_{A}(\tau)-\operatorname{Tr}Q_{A}| & \leq\max(\tau^{-1},(1-\tau)^{-1})\,D(A),\\
\#\{j:\lambda_{j}(Q_{A})\in[\tau,1-\tau]\} & \leq\frac{D(A)}{\tau(1-\tau)}\qquad\big(0<\tau\leq\tfrac{1}{2}\big),\\
\big(1-\|Q_{A}\|\big)\operatorname{Tr}Q_{A} & \leq D(A).
\end{aligned}
\label{eq:geom_eigenvalues}
\end{equation}
\end{prop}

\end{cBoxB}

\begin{proof}
The counting argument is that of \cite[Lemma 3.3 and Proposition 3.4]{abreu_groechenig_romero_16}.
Since $0\leq Q_{A}\leq\mathrm{Id}$ and $Q_{A^{c}}=\mathrm{Id}-Q_{A}$,
functional calculus gives $Q_{A}-Q^{2}_{A}=Q_{A}Q_{A^{c}}\geq0$.
In the band representation, $\mathcal{T}(Q_{A}-Q^{2}_{A})\mathcal{T}^{-1}=PM_{\mathbf{1}_{A}}(1-P)M_{\mathbf{1}_{A}}P=X^{\dagger}X$,
with $X:=(1-P)M_{\mathbf{1}_{A}}P$, so that $D(A)=\|X\|^{2}_{\mathfrak{S}_{2}}\in[0,\infty]$.
The commutator is $[P,M_{\mathbf{1}_{A}}]=X^{\dagger}-X$. In the
orthogonal decomposition into the two ranges of $P$ and $1-P$, $X$
and $X^{\dagger}$ occupy distinct off-diagonal blocks. Summing squares
in an adapted orthonormal basis gives $\|[P,M_{\mathbf{1}_{A}}]\|^{2}_{\mathfrak{S}_{2}}=2\|X\|^{2}_{\mathfrak{S}_{2}}$,
with the equality understood also when the sums are infinite. On the
other hand, $[P,M_{\mathbf{1}_{A}}]$ has the kernel $K(\rho,\sigma)(\mathbf{1}_{A}(\sigma)-\mathbf{1}_{A}(\rho))$,
whose squared norm in $L^{2}(\nu\otimes\nu)$ is $2\int_{A}\int_{A^{c}}|K|^{2}$,
by the symmetry $|K(\rho,\sigma)|=|K(\sigma,\rho)|$. This proves
(\ref{eq:geom_boundary_defect}), and $D(A)=D(A^{c})$ follows. If
$\nu(A)<\infty$, (\ref{eq:geom_trace}) gives $\operatorname{Tr}Q_{A}$.
Each eigenvalue $\lambda\in[0,1]$ contributes $\lambda(1-\lambda)$
to $D(A)$. Since $|\mathbf{1}_{\{\lambda>\tau\}}-\lambda|$ is at
most $\lambda(1-\lambda)/(1-\tau)$ for $\lambda\leq\tau$ and at
most $\lambda(1-\lambda)/\tau$ for $\lambda>\tau$, summation gives
the first bound of (\ref{eq:geom_eigenvalues}). The second one follows
from $\lambda(1-\lambda)\geq\tau(1-\tau)$ on $[\tau,1-\tau]$, and
the third one from $\lambda(1-\lambda)\geq(1-\|Q_{A}\|)\lambda$. 
\end{proof}

The quantity $D(A)$ is a nonlocal perimeter of $A$ at the scale
of the wave packets: it counts, with the weight $|K(\rho,\sigma)|^{2}$,
the pairs of points, one in $A$ and one outside, at distance of order
one for $g_{h}$. For a translation invariant integrable kernel on
$\mathbb{R}^{N}$, such nonlocal perimeters are studied in \cite{mazon_rossi_toledo_2019_nonlocal}.
For a fixed set of finite volume the operator $Q_{A}$ is trace class,
so its nonzero eigenvalues can accumulate only at $0$. For families
with $D(A)=o(\nu(A))$ and $\int_{A}\varepsilon^{2}_{\rho}\,d\nu=o(\nu(A))$,
\eqref{eq:geom_eigenvalues} gives $N_{A}(\tau)=\nu(A)+o(\nu(A))$
at each fixed $0<\tau<1$. The same estimate bounds the number in
$[\tau,1-\tau]$ by a constant times $D(A)$. We next relate this
defect to the geometry of the set.

\subsection{The defect and the boundary}

\begin{cBoxB}{}
\begin{lem}[The kernel near the diagonal]
\label{lem:geom_kernel_lower} For every $r>0$ there are $c_{r},h_{r}>0$
such that $|K(\rho,\sigma)|\geq c_{r}$ for $h\leq h_{r}$ and $d(\rho,\sigma)\leq r$. 
\end{lem}

\end{cBoxB}

\begin{proof}
Let $\rho\in T^{*}K_{j}$. Since $r_{\rho}\geq c_{1}h^{-1/2}$, for
$h$ small we have $r<C^{-1}r_{\rho}$, and Lemma \ref{lem:normalized_frames}(2)
gives $\sigma=\Phi_{\rho}(W)$ with $|W|\leq Cr$. By (\ref{eq:def_k_rho})
and Theorem \ref{thm:P0_infinity}, $|K(\rho,\sigma)|=|k_{\rho}(W)|\geq e^{-\frac{1}{4}|W|^{2}_{\rho}}-C\varepsilon_{\rho}\geq e^{-Cr^{2}}-Ch^{1/2}$,
which is at least $\frac{1}{2}e^{-Cr^{2}}$ for $h$ small. 
\end{proof}

Without any regularity of $A$, the defect is controlled by the volume
of $A$ near its boundary. Let $S_{A^{c}}=\operatorname{supp}(\mathbf{1}_{A^{c}}\nu)$
be the essential closure of $A^{c}$. Since $|K(\rho,\sigma)|^{2}\leq Ce^{-2\gamma_{0}d(\rho,\sigma)}$
and $d(\rho,\sigma)\geq d(\rho,S_{A^{c}})$ for $\nu$-almost every
$\sigma\in A^{c}$, keeping one factor $e^{-\gamma_{0}d(\rho,\sigma)}$
for the integrability gives, for every $r>0$, 
\begin{equation}
D(A)\leq C\int_{A}e^{-\gamma_{0}d(\rho,S_{A^{c}})}\,d\nu(\rho)\leq C\Big[\nu\{\rho\in A:d(\rho,S_{A^{c}})\leq r\}+e^{-\gamma_{0}r}\nu(A)\Big].\label{eq:geom_boundary_upper}
\end{equation}
Conversely, for fixed $r_{*}>0$ and $h\leq h_{r_{*}}$, Lemma \ref{lem:geom_kernel_lower}
gives 
\begin{equation}
D(A)\geq c^{2}_{r_{*}}\int_{A}\nu\big(A^{c}\cap B(\rho,r_{*})\big)\,d\nu(\rho).\label{eq:geom_boundary_lower}
\end{equation}
The upper bound involves the interior strip of $A$ along $S_{A^{c}}$,
and the lower bound the exterior volume near the points of $A$. They
show that the defect vanishes only for trivial sets.

\begin{cBoxB}{}
\begin{prop}[Quantized sets which are projectors]
\label{prop:geom_projections} For a measurable set $A\subset Y$,
the following are equivalent: (i) $Q_{A}$ is an orthogonal projector;
(ii) $D(A)=0$; (iii) $M_{\mathbf{1}_{A}}$ commutes with $P$; (iv)
up to a $\nu$-null set, $A$ is a union of connected components of
$Y$. In particular, if $M$ is connected, $Q_{A}$ is a projector
only if $\nu(A)=0$ or $\nu(A^{c})=0$. 
\end{prop}

\end{cBoxB}

\begin{proof}
Since $Q_{A}-Q^{2}_{A}\geq0$ has the trace $D(A)$, (i) and (ii)
are equivalent, and (ii) and (iii) are equivalent by (\ref{eq:geom_boundary_defect}).
If $D(A)=0$, then $|K(\rho,\sigma)|^{2}\mathbf{1}_{A}(\rho)\mathbf{1}_{A^{c}}(\sigma)=0$
for $\nu\otimes\nu$-almost every $(\rho,\sigma)$, and also with
$A$ and $A^{c}$ exchanged, since $D(A^{c})=D(A)$. By Lemma \ref{lem:geom_kernel_lower}
with $r=1$, $\mathbf{1}_{A}(\rho)=\mathbf{1}_{A}(\sigma)$ for almost
every pair with $d(\rho,\sigma)<1$. By Fubini's theorem, $\mathbf{1}_{A}$
is almost everywhere constant on every ball of radius $\frac{1}{2}$.
The open sets where $\mathbf{1}_{A}$ is locally almost everywhere
equal to $1$, respectively $0$, are thus disjoint and cover $Y$,
hence are unions of connected components, and the first one is $A$
up to a null set. Conversely, if $A$ is a union of connected components,
$\mathbf{1}_{A}$ is locally constant, so $M_{\mathbf{1}_{A}}$ preserves
the form domain of $\Delta_{g_{h}}$ and commutes with its quadratic
form, hence with $\Delta_{g_{h}}$ and with its spectral projector
$P$. 
\end{proof}

Thus a set that divides a connected component into two positive-volume
parts has a nonzero projection defect. We now estimate the defect
by the boundary geometry. We denote by $\operatorname{Per}(A)\in[0,\infty]$
the perimeter of $A$ for $g_{h}$, that is, the total variation of
$\mathbf{1}_{A}$ with respect to $g_{h}$ and its Riemannian measure
$\mu$: 
\[
\operatorname{Per}(A):=\sup\Big\{\int_{A}\operatorname{div}X\,d\mu:\ X\in C^{1}_{c}(Y;TY),\ |X|_{g_{h}}\leq1\Big\}.
\]
If $A$ is a Lipschitz domain up to a null set, its perimeter equals
the Riemannian area of the boundary of that domain \cite[Section 3.3]{ambrosio_fusco_pallara_2000}.

\begin{cBoxB}{}
\begin{prop}[Perimeter bound]
\label{prop:geom_perimeter} There are $h_{0},C>0$ such that, for
$h\leq h_{0}$ and every measurable set $A\subset Y$, 
\begin{equation}
D(A)\leq C\operatorname{Per}(A).\label{eq:geom_perimeter}
\end{equation}
\end{prop}

\end{cBoxB}

\begin{proof}
The idea is the classical bound of a nonlocal perimeter by the total
variation, along geodesics, with a volume comparison to control the
change of variables.

Step 1. Let $u\in C^{\infty}(Y)$ with $\int_{Y}|du|_{g^{*}_{h}}\,d\mu<\infty$.
We show that 
\begin{equation}
I(u):=\iint_{Y^{2}}|u(\rho)-u(\sigma)|e^{-2\gamma_{0}d(\rho,\sigma)}\,d\mu(\rho)d\mu(\sigma)\leq C\int_{Y}|du|_{g^{*}_{h}}\,d\mu.\label{eq:geom_nonlocal_BV}
\end{equation}
Fix $\rho$ and use geodesic polar coordinates $\sigma=\exp_{\rho}(s\theta)$,
where $\theta$ runs over the unit sphere of $T_{\rho}Y$ with its
measure $d\theta$, $0<s<c_{\rho}(\theta)$, the cut time, and $d\mu(\sigma)=J_{\rho}(s,\theta)\,ds\,d\theta$;
the cut locus is $\mu$-negligible. Since $|u(\sigma)-u(\rho)|\leq\int^{s}_{0}|du|(\exp_{\rho}(t\theta))\,dt$,
\[
\int_{Y}|u(\sigma)-u(\rho)|e^{-2\gamma_{0}d(\rho,\sigma)}\,d\mu(\sigma)\leq\int\int^{c_{\rho}(\theta)}_{0}|du|(\exp_{\rho}(t\theta))\Big(\int^{c_{\rho}(\theta)}_{t}e^{-2\gamma_{0}s}J_{\rho}(s,\theta)\,ds\Big)dt\,d\theta.
\]
Since $g_{h}=h^{-1}F^{\circ}_{h}g$, the sectional curvatures of $g_{h}$
are those of $g$ multiplied by $h$, hence bounded by $C_{0}h$,
by Proposition \ref{prop:metric_g_bounded_geometry}. Thus the Ricci
curvature is at least $-(2n-1)k^{2}$, with $k:=(C_{0}h)^{1/2}$,
and the Bishop--Gromov comparison theorem \cite{chavel_2006_riemannian}
shows that $s\mapsto J_{\rho}(s,\theta)/\sinh(ks)^{2n-1}$ is non-increasing
on $(0,c_{\rho}(\theta))$. As $\sinh(ks)/\sinh(kt)\leq(s/t)e^{k(s-t)}$
for $s\geq t>0$, the inner integral is at most $J_{\rho}(t,\theta)G(t)$,
with 
\[
G(t):=\int^{\infty}_{t}e^{-2\gamma_{0}s}\Big(\frac{s}{t}\Big)^{2n-1}e^{(2n-1)k(s-t)}\,ds\ineq{(2n-1)k\leq\gamma_{0}/2}C(1+t^{1-2n})e^{-\gamma_{0}t}
\]
once $(2n-1)k\leq\gamma_{0}/2$. Going back to polar coordinates,
\[
\int_{Y}|u(\sigma)-u(\rho)|e^{-2\gamma_{0}d(\rho,\sigma)}\,d\mu(\sigma)\ineq{\text{polar coordinates}}\int_{Y}|du|(x)\,G(d(\rho,x))\,d\mu(x).
\]
We integrate in $\rho$ and exchange the integrals. In polar coordinates
around $x$, the same comparison gives $J_{x}(t,\theta)\leq\sinh(kt)^{2n-1}/k^{2n-1}\leq Ct^{2n-1}e^{Ckt}$,
which compensates the singularity of $G$ at $t=0$, so that $\sup_{x}\int_{Y}G(d(\rho,x))\,d\mu(\rho)<\infty$.
This proves (\ref{eq:geom_nonlocal_BV}).

Step 2. Write $u=\mathbf{1}_{A}$ and assume $\operatorname{Per}(A)<\infty$.
Choose a locally finite smooth partition $(\chi_{j})$ with compact
supports in coordinate charts. Mollify $u$ in a neighborhood of each
support, with radius chosen separately for each $j$. If $v_{j,k}$
is the mollification, the radii can be chosen so that 
\[
\big\|(\chi_{j}+|d\chi_{j}|)(v_{j,k}-u)\big\|_{L^{1}}\le2^{-j}/k,\qquad\int\chi_{j}|dv_{j,k}|\,d\mu\le\int\chi_{j}\,d|Du|+2^{-j}/k.
\]
The second bound follows by convolving the local derivative measure
and using uniform continuity of the metric and density on the compact
coordinate neighborhood. This is the local argument for strict approximation
in $BV$ \cite[Theorem 3.9]{ambrosio_fusco_pallara_2000}. For $u_{k}=\sum_{j}\chi_{j}v_{j,k}$
the differentiated partition contributes $\sum_{j}d\chi_{j}(v_{j,k}-u)$,
since $\sum_{j}d\chi_{j}=0$. Consequently $u_{k}\to u$ in $L^{1}_{{\rm loc}}$
and $\limsup_{k}\int|du_{k}|\,d\mu\le\operatorname{Per}(A)$, even
if $A$ has infinite volume. Along an almost everywhere convergent
subsequence, Fatou's lemma applied to \eqref{eq:geom_nonlocal_BV}
gives $I(\mathbf{1}_{A})\le C\operatorname{Per}(A)$. Finally, $|\mathbf{1}_{A}(\rho)-\mathbf{1}_{A}(\sigma)|^{2}=|\mathbf{1}_{A}(\rho)-\mathbf{1}_{A}(\sigma)|$,
so that, by (\ref{eq:geom_boundary_defect}) and (\ref{eq:geom_kernel_decay}),
\[
D(A)\eq{\ref{eq:geom_boundary_defect}}\frac{1}{2}\iint_{Y^{2}}|\mathbf{1}_{A}(\rho)-\mathbf{1}_{A}(\sigma)|\,|K(\rho,\sigma)|^{2}\,d\nu(\rho)d\nu(\sigma)\ineq{\ref{eq:geom_kernel_decay}}CI(\mathbf{1}_{A}).
\]
\end{proof}

For sets whose boundary is flat at the scale of the packets, the defect
is asymptotic to the area of the boundary, with a universal constant
given by the tangent Bargmann model. We use the signed distance $f$
to $\partial A$, negative in the interior of $A$, and $\bar{\Phi}(t):=(2\pi)^{-1/2}\int^{\infty}_{t}e^{-s^{2}/2}\,ds$.

\begin{figure}[htbp]
\centering{}\includegraphics{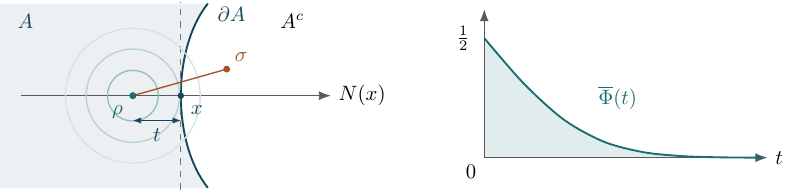} \caption{At distance $t$ inside $A$, the mass of the frozen Gaussian on the
other side of the tangent hyperplane equals $\overline{\Phi}(t)$.
The model uses units of $g_{h}$. Integrating the profile gives $1/\sqrt{2\pi}$.
The additional factor $(2\pi)^{-n}$ in the trace defect comes from
the measure $d\nu$ in the row variable.}
\label{fig:boundary} 
\end{figure}

\begin{cBoxB}{}
\begin{prop}[Boundary law]
\label{prop:geom_boundary_law} Let $R\geq1$ and let $A\subset Y$
be the closure of a domain with $C^{2}$ boundary of finite Riemannian
area. Assume that the signed distance $f$ is $C^{2}$ on the two-sided
tube $T_{R}:=\{\rho:d(\rho,\partial A)<R\}$, with $|\operatorname{Hess}_{g_{h}}f|_{g_{h}}\leq R^{-1}$
there. Then 
\begin{equation}
\Big|D(A)-\frac{\operatorname{Area}(\partial A)}{(2\pi)^{n+\frac{1}{2}}}\Big|\leq C\int_{\partial A}\big(R^{-1}+\varepsilon_{x}\big)\,d\operatorname{Area}(x),\label{eq:geom_boundary_law}
\end{equation}
where $\operatorname{Area}$ is the $(2n-1)$-dimensional Riemannian
measure of $g_{h}$, and $C$ does not depend on $h\leq h_{0}$, $R$
and $A$. 
\end{prop}

\end{cBoxB}

\begin{proof}
By Proposition \ref{prop:geom_perimeter}, $D(A)\leq C\operatorname{Area}(\partial A)$,
so we may assume $R\geq R_{0}$, for a constant $R_{0}$ chosen below.
Work on the connected components which meet $\partial A$. Each remaining
component contributes zero, by Proposition~\ref{prop:geom_projections}
and the componentwise form of $P$. On $T_{R}$, $|\nabla f|=1$ and
the integral curves of $\nabla f$ are the geodesics normal to $\partial A$.
The map $\Psi(x,t):=\exp_{x}(tN(x))$, where $N$ is the outward unit
normal, is a diffeomorphism from $\partial A\times(-R,R)$ onto $T_{R}$,
with $f(\Psi(x,t))=t$ and $\Psi^{*}\mu=\theta(x,t)\,dt\,d\operatorname{Area}(x)$,
where $\partial_{t}\theta=(\operatorname{div}\nabla f)\theta$ and
$\theta(x,0)=1$. Since $|\operatorname{div}\nabla f|\leq2n|\operatorname{Hess}f|\leq2n/R$,
we have $|\theta(x,t)-1|\leq C|t|/R$ for $|t|<R$. Let $F(\rho):=\int_{A^{c}}|K(\rho,\sigma)|^{2}\,d\nu(\sigma)$,
so that $D(A)=\int_{A}F\,d\nu$. For $\rho\in A$, every $\sigma\in A^{c}$
satisfies $d(\rho,\sigma)\geq|f(\rho)|$, so that $F(\rho)\leq Ce^{-\gamma_{0}|f(\rho)|}$.

Step 1 (far from the boundary). By the coarea formula for the $1$-Lipschitz
function $f$, $\int_{A\setminus T_{R}}F\,d\mu\leq C\int^{\infty}_{R}e^{-\gamma_{0}t}\operatorname{Area}(\{f=-t\})\,dt$.
Every point of $\{f=-t\}$, $t\geq R$, is reached by an inward normal
from $\Sigma:=\{f=-R/2\}$ at distance $t-R/2$. Indeed a minimizing
geodesic from the boundary crosses $\Sigma$ orthogonally and stays
minimizing from $\Sigma$ up to the endpoint. The second fundamental
form of $\Sigma$ is bounded by $R^{-1}$, and the Ricci curvature
is at least $-(2n-1)k^{2}$, $k=(C_{0}h)^{1/2}$. Apply the normal
Jacobian comparison \cite{heintze_karcher_1978} up to the cut time,
followed by the area formula. For almost every $t\ge R$ this gives
\[
\operatorname{Area}(\{f=-t\})\ineq{\text{Heintze--Karcher}}\operatorname{Area}(\Sigma)e^{(2n-1)(k+R^{-1})(t-R/2)}.
\]
Also $\operatorname{Area}(\Sigma)\leq e^{n}\operatorname{Area}(\partial A)$
by the bound on $\theta$. For $h$ small and $R_{0}$ large, $(2n-1)(k+R^{-1})\leq\gamma_{0}/2$,
and $\int_{A\setminus T_{R}}F\,d\nu\leq Ce^{-\gamma_{0}R/4}\operatorname{Area}(\partial A)$.

Step 2 (the profile across the boundary). Let $\rho\in A\cap T_{R}$,
$t:=-f(\rho)\in[0,R)$, and $j$ with $\rho\in T^{*}K_{j}$. We show
that 
\begin{equation}
|F(\rho)-\bar{\Phi}(t)|\leq C(R^{-1}+\varepsilon_{\rho})e^{-ct}.\label{eq:geom_tube_profile}
\end{equation}
If $t\geq R/2$, both terms are at most $Ce^{-\gamma_{0}t/2}e^{-\gamma_{0}R/4}\leq CR^{-1}e^{-\gamma_{0}t/2}$.
Let $t<R/2$ and $s'=\min(c_{0}r_{\rho},c_{1}'R)$ for sufficiently
small fixed $c_{0},c_{1}'>0$. Lemma~\ref{lem:normalized_frames}(2)
then gives $\Phi_{\rho}(B(0,s'))\subset T_{R}$. The points $\sigma\in A^{c}$
outside $\Phi_{\rho}(B(0,s'))$ satisfy $d(\rho,\sigma)\geq\max(t,s'/C)$,
and contribute at most $Ce^{-\gamma_{0}t/2}e^{-\gamma_{0}s'/(2C)}\leq C(\varepsilon_{\rho}+R^{-1})e^{-\gamma_{0}t/2}$
to $F(\rho)$, since $e^{-c/\varepsilon_{\rho}}\leq C\varepsilon_{\rho}$.
In the frame, $\phi:=f\circ\Phi_{\rho}$ satisfies $\phi(0)=-t$,
its differential $\ell:=d\phi(0)$ has norm one for the dual of the
frozen metric $\hat{G}_{\rho}(0)$, $|d\phi|\leq C$, and $|\partial^{2}\phi|\leq\delta:=C(R^{-1}+\varepsilon_{\rho})$
on $B(0,s')$, since the Christoffel symbols of $\hat{G}_{\rho}$
are $O(\varepsilon_{\rho})$ by (\ref{eq:frame_geometry}). Hence
$\Phi^{-1}_{\rho}(A^{c})\cap B(0,s')=\{\phi>0\}$ differs from the
half-space $\{\ell(V)>t\}$ only where $|\ell(V)-t|\leq\delta|V|^{2}$,
and $|V|\geq t/C$ on $\{\phi>0\}$. By (\ref{eq:def_k_rho}) and
Theorem \ref{thm:P0_infinity}, $|K(\rho,\Phi_{\rho}(V))|^{2}=e^{-\frac{1}{2}|V|^{2}_{\rho}}+O(\varepsilon_{\rho}e^{-c|V|})$.
For the Gaussian probability measure $(2\pi)^{-n}e^{-\frac{1}{2}|V|^{2}_{\rho}}dV$,
whose covariance is $\hat{G}_{\rho}(0)^{-1}$, the linear form $\ell$
is a standard normal variable. Its upper tail is $\bar{\Phi}(t)$.
On the slab $|\ell(V)-t|\le\delta|V|^{2}$ within $B(0,s')$, we have
$t\le C|V|$, since $\delta s'$ is bounded by a uniform constant.
On a shell $j\le|V|<j+1$ the slab has thickness at most $C\delta(j+1)^{2}$
in the normal direction and its transverse radius is at most $C(j+1)$.
Its Gaussian mass is bounded by $C\delta(j+1)^{2n+1}e^{-cj^{2}}$.
Summing over $j+1\ge t/C$ gives a bound $C\delta e^{-ct}$. The error
in replacing the kernel by the Gaussian inside the ball has the same
integrated bound with $\varepsilon_{\rho}$ in place of $\delta$,
since the crossing points satisfy $|V|\ge t/C$. The part of the Gaussian
half-space beyond the ball has mass $Ce^{-cs'}e^{-ct}$, since there
$|V|\ge\max(s',t/C)$. These bounds give \eqref{eq:geom_tube_profile}.

Step 3 (integration across the boundary). For $\rho=\Psi(x,-t)$,
$0\leq t<R$, the Lipschitz bound for $\log R_{h}$ of Lemma~\ref{lem:normalized_frames}(5)
gives $\varepsilon_{\rho}\leq\varepsilon_{x}e^{Ch^{1/2}t}$. By Steps
1 and 2 and the bound on $\theta$, 
\[
D(A)\eq{\text{Steps 1, 2}}\frac{1}{(2\pi)^{n}}\int_{\partial A}\Big(\int^{\infty}_{0}\bar{\Phi}(t)\,dt+O(R^{-1}+\varepsilon_{x})\Big)d\operatorname{Area}(x)+O\big(e^{-\gamma_{0}R/4}\operatorname{Area}(\partial A)\big),
\]
and $\int^{\infty}_{0}\bar{\Phi}(t)\,dt=\mathbb{E}(Z_{+})=(2\pi)^{-1/2}$
for a standard normal variable $Z$. 
\end{proof}

\begin{cBoxB}{}
\begin{cor}[Eigenvalues of quantized sets]
\label{cor:geom_counting} Let $A\subset Y$ be a measurable set
of finite volume and $0<\tau<1$. Then 
\[
|N_{A}(\tau)-\nu(A)|\leq C\max(\tau^{-1},(1-\tau)^{-1})\operatorname{Per}(A)+C\int_{A}\varepsilon^{2}_{\rho}\,d\nu(\rho),
\]
and, for $\tau\leq\frac{1}{2}$, at most $C\operatorname{Per}(A)/(\tau(1-\tau))$
eigenvalues of $Q_{A}$ lie in $[\tau,1-\tau]$. Under the assumptions
of Proposition \ref{prop:geom_boundary_law}, this number is at most
$(2\pi)^{-n-\frac{1}{2}}\operatorname{Area}(\partial A)(1+C\sup_{\partial A}(R^{-1}+\varepsilon_{x}))/(\tau(1-\tau))$. 
\end{cor}

\end{cBoxB}

\begin{proof}
Combine (\ref{eq:geom_eigenvalues}) with $|\operatorname{Tr}Q_{A}-\nu(A)|\leq C\int_{A}\varepsilon^{2}_{\rho}\,d\nu$,
by (\ref{eq:geom_trace}), and with Propositions \ref{prop:geom_perimeter}
and \ref{prop:geom_boundary_law}. 
\end{proof}

For a fixed relatively compact smooth domain $A_{0}$, take $A=F^{-1}_{h}(A_{0})$.
Then $\nu(A)=(2\pi h)^{-n}\mu(A_{0})$ and $\operatorname{Area}_{g_{h}}(\partial A)=h^{-n+1/2}\operatorname{Area}_{g}(\partial A_{0})$.
The signed distance pulls back with a factor $h^{-1/2}$. The norm
of its Hessian acquires a factor $\sqrt{h}$, so a fixed tube for
$\partial A_{0}$ yields an admissible $R$ of order $h^{-1/2}$,
with a sufficiently small constant. Proposition \ref{prop:geom_boundary_law}
therefore gives 
\[
D(F^{-1}_{h}A_{0})=\frac{h^{-n+1/2}\operatorname{Area}_{g}(\partial A_{0})}{(2\pi)^{n+1/2}}+O(h^{-n+1}).
\]
For fixed $h$ and $\kappa>0$, the relative area error tends to zero
for families with $R\to\infty$ and $\inf_{\partial A}R_{h}\to\infty$.
The counting estimate additionally has a small relative error if $\operatorname{Per}(A)=o(\nu(A))$
and $\int_{A}\varepsilon^{2}_{\rho}\,d\nu=o(\nu(A))$.

\section{Intrinsic symbol estimates}

\label{sec:geom_symbol_classes}

The metric $g_{h}$ describes the wave packets. We now describe the
symbols to which the quantization applies, by estimates at the scale
of the wave packets. The first two subsections use weights: local
bounds on balls of fixed radius for distributions, and bounds $m_{1},m_{2}$
on the first two variations of differentiable symbols. They only require
a limited regularity, and they are the hypotheses of the general results
of Section \ref{sec:geom_first_correction}. Section \ref{subsec:geom_classes}
introduces the geometric symbol classes, defined by a second metric,
conformal to $g_{h}$, which describes the scales of variation of
the symbols; the conformal factor is the small parameter of the calculus.
In all cases, the weights may grow at infinity, but more slowly than
the exponential decay of the kernel of $P$.

A positive measurable function $m$ on $Y$ is a \textbf{moderate
weight} with exponent $\beta\geq0$ if 
\begin{equation}
m(\sigma)\leq C_{m}m(\rho)e^{\beta d(\rho,\sigma)}\qquad(\rho,\sigma\in Y).\label{eq:geom_moderate}
\end{equation}
This controls the weight on balls, and allows its growth to be absorbed
by an exponential kernel bound: the exponents below are small compared
with the decay rate $\gamma_{0}$ of (\ref{eq:geom_kernel_decay}).
For instance, the powers of $\langle d(\rho,\rho_{*})\rangle$, for
a fixed $\rho_{*}\in Y$, satisfy (\ref{eq:geom_moderate}) for every
$\beta>0$, with a constant depending on $\beta$ and on the power;
the reference point is a choice of weight, independent of the quantization.
The powers $R^{s}_{h}$ of $R_{h}(\rho)=\langle h\rho\rangle$ satisfy
(\ref{eq:geom_moderate}) with $\beta=C|s|h^{1/2}$, since $\log R_{h}$
is $Ch^{1/2}$-Lipschitz for $d$ (Lemma \ref{lem:normalized_frames}(5));
hence so do the powers of $\varepsilon_{\rho}=h^{1/2}R_{h}(\rho)^{-\kappa}$.
In the Weyl--Hörmander calculus, the weights are slowly varying and
temperate, that is, of polynomial growth \cite[Section 18.5]{hormander_3}.
A polynomial growth in $d$ is a special case of (\ref{eq:geom_moderate}),
for every $\beta>0$. We allow a small exponential growth, because
all the kernels below decay exponentially in $d$.

\subsection{Local estimates for distributions}

\begin{cBoxA}{}
\begin{defn}[Uniform local bounds]
\label{def:geom_distribution_class} Let $k\geq0$ be an integer
and $m$ a weight. A distribution $a$ on $Y$ satisfies a \textbf{uniform
local bound} of order $k$ with weight $m$ if there is $A\geq0$
such that, for every $\rho\in Y$ and every $\psi\in C^{\infty}_{c}(B(\rho,4))$,
\begin{equation}
|\langle a,\psi\rangle|\leq A\,m(\rho)\sum^{k}_{j=0}\sup_{B(\rho,4)}|\nabla^{j}\psi|_{g_{h}},\label{eq:geom_dist_local}
\end{equation}
where the derivatives use the Levi-Civita connection of $g_{h}$.
We write $\|a\|_{k,m}$ for the infimum of the admissible constants
$A$. 
\end{defn}

\end{cBoxA}

For instance: (1) a measure whose total variation on the balls of
radius $4$ is bounded satisfies (\ref{eq:geom_dist_local}) with
$k=0$ and $m=1$; this includes the bounded functions, and the measure
of area on a hypersurface whose area in every ball of radius $4$
is bounded, such as the boundary of a set as in Proposition \ref{prop:geom_boundary_law};
(2) if $b\in L^{\infty}$ and $X$ is a vector field with $|X|_{g_{h}}$
and $|\nabla X|_{g_{h}}$ bounded, the derivative $Xb$, defined by
$\langle Xb,\psi\rangle=-\int_{Y}b\,(X\psi+(\operatorname{div}X)\psi)\,d\nu$,
satisfies (\ref{eq:geom_dist_local}) with $k=1$ and $m=1$. The
order $k$ concerns the symbol and can be chosen for each application.

\begin{cBoxB}{}
\begin{prop}[Quantization on weighted form domains]
\label{prop:geom_weighted_distribution} Let $a$ satisfy (\ref{eq:geom_dist_local})
with a moderate weight $m\geq1$ of exponent $\beta<2\gamma_{0}$.
For $h$ small enough, depending on $\gamma_{0}-\beta/2$, the distributional
form of (\ref{eq:geom_dist_quantization}) extends to the space 
\[
\mathcal{D}_{m}:=\{u\in\mathcal{H}:m^{1/2}F_{u}\in L^{2}(Y,\nu)\},
\]
which is dense in $\mathcal{H}$ and complete for the norm $\|m^{1/2}F_{u}\|_{L^{2}}$,
and 
\begin{equation}
|q_{a}(v,u)|\leq C\|a\|_{k,m}\|m^{1/2}F_{v}\|_{L^{2}}\|m^{1/2}F_{u}\|_{L^{2}}.\label{eq:geom_weighted_form}
\end{equation}
In particular, a distribution with a uniform local bound with $m=1$
has a bounded quantization on $\mathcal{H}$. For general $m$, the
form defines an operator on the set of $u\in\mathcal{D}_{m}$ such
that $v\mapsto q_{a}(v,u)$ is continuous on $\mathcal{D}_{m}$ for
the norm of $\mathcal{H}$. 
\end{prop}

\end{cBoxB}

\begin{proof}
We use the partition of unity $(\theta_{c})$ and the centers $\rho_{c}$
of Lemma \ref{lem:cell_partition}: $\theta_{c}$ is supported in
$B(\rho_{c},3)$ and has bounded covariant derivatives. By the reproducing
property $F_{u}=PF_{u}$ and (\ref{eq:geom_kernel_decay}), the derivatives
of $F_{u}$ for the connection $D$, up to the order $k$, are bounded
on $B(\rho_{c},3)$ by a constant times 
\[
U_{c}(u):=\int_{Y}e^{-\gamma_{0}d(\rho_{c},\sigma)}|F_{u}(\sigma)|\,d\nu(\sigma);
\]
the differentiation under the integral is justified by the Cauchy--Schwarz
inequality and (\ref{eq:volume_growth}). In the product $\overline{F_{v}}F_{u}$,
the connections $D$ and $\overline{D}$ combine into ordinary derivatives
by Leibniz's rule, which gives the scalar derivatives of (\ref{eq:geom_dist_local}).
Therefore 
\begin{equation}
q_{a}(v,u):=\sum_{c}\langle a,\theta_{c}\overline{F_{v}}F_{u}\rangle,\qquad|\langle a,\theta_{c}\overline{F_{v}}F_{u}\rangle|\leq C\|a\|_{k,m}\,m(\rho_{c})U_{c}(v)U_{c}(u).\label{eq:geom_cell_form}
\end{equation}
By (\ref{eq:geom_moderate}), 
\[
m(\rho_{c})^{1/2}U_{c}(u)\ineq{\ref{eq:geom_moderate}}C\int_{Y}e^{-(\gamma_{0}-\beta/2)d(\rho_{c},\sigma)}m(\sigma)^{1/2}|F_{u}(\sigma)|\,d\nu(\sigma),
\]
and the two Schur bounds between the counting measure and $\nu$ follow
from (\ref{eq:cell_count}) and (\ref{eq:volume_growth}). This gives
the absolute convergence of the sum and (\ref{eq:geom_weighted_form}).
To compare two such partitions, we insert their products: each cell
meets a bounded number of cells of the other partition, by the same
volume comparison, the bound (\ref{eq:geom_cell_form}) holds for
each product, and the double sum converges absolutely. This proves
the independence of the partition and the agreement with the compactly
supported pairing. For a function or a measure, the same argument
applied to its total variation gives the agreement with the corresponding
integral, when the local bound holds for the total variation.

The multiplication by $m^{1/2}$ is closed and $m\geq1$, which gives
the completeness. All the packets lie in $\mathcal{D}_{m}$, since
$\mathcal{T}\varphi_{\rho}=K(\cdot,\rho)$ and the exponential bounds
are integrable against $m$ by (\ref{eq:geom_moderate}), and their
span is dense by (\ref{eq:geom_frame}). The last statement follows
by representing the bounded antilinear functional $v\mapsto q_{a}(v,u)$
on the dense subspace $\mathcal{D}_{m}$. 
\end{proof}

For a positive measure satisfying (\ref{eq:geom_dist_local}) with
$k=0$ and a weight as in Proposition \ref{prop:geom_weighted_distribution},
$\mathcal{D}_{m}$ lies in the domain of its closed positive form,
which is therefore dense. For a distribution with a uniform local
bound with $m=1$, if the local constants in (\ref{eq:geom_dist_local})
tend to zero as the centers go to infinity, its quantization is compact:
by (\ref{eq:geom_cell_form}), the norm of the contribution of the
discarded cells is bounded by a constant times the supremum of their
local bounds, and finite sums of cells have trace class quantizations,
by Proposition \ref{prop:geom_compact_distribution}. An arbitrary
distribution on $Y$ only acts on compactly supported test functions:
an estimate controlling its action at infinity, such as (\ref{eq:geom_dist_local}),
is required to pair it with the global function $\overline{F_{v}}F_{u}$.

\begin{cBoxB}{}
\begin{prop}[Separated distributional symbols]
\label{prop:geom_dist_separated} Let $a,b$ satisfy (\ref{eq:geom_dist_local})
with orders $k,\ell$ and $m=1$, with supports $A=\operatorname{supp}a$
and $B=\operatorname{supp}b$. The composition has the weak expression
\begin{equation}
\langle v,\operatorname{Op}(a)\operatorname{Op}(b)u\rangle_{\mathcal{H}}=\big\langle a\otimes b,\overline{F_{v}(\rho)}K(\rho,\sigma)F_{u}(\sigma)\big\rangle,\label{eq:geom_dist_product}
\end{equation}
where the right-hand side is an absolutely convergent sum over pairs
of cells, and there are $c,C>0$ such that 
\[
\|\operatorname{Op}(a)\operatorname{Op}(b)\|\leq C\|a\|_{k,1}\|b\|_{\ell,1}e^{-cd(A,B)}.
\]
\end{prop}

\end{cBoxB}

\begin{proof}
In the two-variable test function of (\ref{eq:geom_dist_product}),
the connections combine into ordinary derivatives in each variable.
After insertion of $\theta_{c}(\rho)\theta_{c'}(\sigma)$, the bounds
(\ref{eq:geom_dist_local}) for $a$ and $b$, applied successively,
(\ref{eq:geom_kernel_decay}) and the local bounds on $F_{u}$ and
$F_{v}$ bound each pairing by 
\[
C\|a\|_{k,1}\|b\|_{\ell,1}\,U_{c}(v)e^{-\gamma_{0}d(\rho_{c},\rho_{c'})}U_{c'}(u).
\]
For a nonzero term, the two centers are at distance at most $3$ from
$A$ and $B$, respectively. Thus one factor $e^{-\gamma_{0}d(\rho_{c},\rho_{c'})/2}$
gives $Ce^{-\gamma_{0}d(A,B)/2}$, and the remaining factor defines
a bounded Schur matrix on $\ell^{2}$, by (\ref{eq:cell_count}).
The $\ell^{2}$ bounds for $(U_{c}(u))_{c}$ of the proof of Proposition
\ref{prop:geom_weighted_distribution} give the absolute convergence
and the norm bound. The truncations of $\operatorname{Op}(a)$ to
finite sets of cells converge strongly, since the bound (\ref{eq:geom_cell_form})
for the omitted terms is at most $C\|v\|_{\mathcal{H}}$ times the
$\ell^{2}$ tail of $(U_{c}(u))_{c}$, and similarly for $b$. For
compactly supported distributions, insert the trace-class valued map
$B(\rho)=|\varphi_{\rho}\rangle\langle\varphi_{\rho}|$ from Proposition~\ref{prop:geom_compact_distribution}
in the product. Continuous multiplication on the trace class and the
finite-measure representations of those distributions give the tensor
pairing of $B(\rho)B(\sigma)$ with $a\otimes b$. Its scalar matrix
element is the integrand of \eqref{eq:geom_dist_product}. Strong
convergence of the truncations and absolute convergence of the pairings
give the formula for the local classes. 
\end{proof}

\subsection{Estimates for differentiable symbols}

For a $C^{1}$ symbol $a$ we use three nonnegative functions $m_{0,a},m_{1,a},m_{2,a}$.
The bound $|a|\leq m_{0,a}$ concerns the size of the symbol and the
domain of its quantization. The bounds used for the composition are
\begin{equation}
\begin{aligned}|da_{\rho}|_{g^{*}_{h}} & \leq m_{1,a}(\rho),\\
|a(\exp_{\rho}V)-a(\rho)-da_{\rho}(V)| & \leq m_{2,a}(\rho)|V|^{2}_{g_{h}}\qquad(|V|_{g_{h}}\leq r_{0}),
\end{aligned}
\label{eq:geom_diff_symbol}
\end{equation}
where $\exp$ is the exponential map of $g_{h}$, and $r_{0}>0$ is
fixed below its injectivity radius, which is bounded from below uniformly
in $h$ (proof of Lemma \ref{lem:cell_partition}). When a bound enters
an estimate, we assume it to be a moderate weight. Constants in the
symbol bounds are included in the weights.

The three weights are independent, and no relation between them is
imposed. The weight $m_{0,a}$ is the size of the symbol, $m_{1,a}$
its variation over a distance one for $g_{h}$, that is, over a wave
packet, and $m_{2,a}$ its defect of affinity at this scale, that
is, the error of its linear approximation on a wave packet. If $a\in C^{2}$,
one may take $m_{2,a}(\rho)=\frac{1}{2}\sup_{B(\rho,r_{0})}|\nabla^{2}a|_{g_{h}}$,
with the Levi-Civita connection; but (\ref{eq:geom_diff_symbol})
only asks for a quadratic Taylor bound along geodesics, which holds
for instance for $C^{1}$ symbols with Lipschitz differential. For
the flat metric of the tangent model, affine functions have $m_{2}=0$
and an unbounded $m_{0}$, while a symbol oscillating at the scale
of the packets has $m_{1}$ and $m_{2}$ comparable to $m_{0}$. The
relation between the weights which gives a symbolic calculus appears
in the remainder of Theorem \ref{thm:geom_first_product}: it is the
smallness of $m_{1,a}m_{1,b}$ and of $m_{2,a}m_{1,b}+m_{1,a}m_{2,b}$.
The geometric symbol classes of Section \ref{subsec:geom_classes}
give the main examples (Lemma \ref{lem:geom_class_weights}).

\subsection{Geometric symbol classes}\label{subsec:geom_classes}

The weights $m_{1}$ and $m_{2}$ measure the variation of a symbol
over one wave packet. The symbols of interest usually vary on larger
scales, which depend on the point of phase space. Following \cite[Appendix C]{faure_tsujii_Ruelle_resonances_density_2016},
we describe these scales by a metric conformal to $g_{h}$. Thus the
metric $g_{h}$ describes the wave packets, the metric $g_{h,\gamma}$
below describes the scales of variation of the symbols, and their
conformal factor determines the small parameter of the calculus.

\begin{cBoxA}{}
\begin{defn}[Geometric symbol classes]
\label{def:geom_symbol_classes} For $\gamma\geq0$, let $h_{\gamma}(\rho):=h^{1/2}R_{h}(\rho)^{-\gamma}=\sqrt{h}\,\langle h\rho\rangle^{-\gamma}$
and $g_{h,\gamma}:=h^{2}_{\gamma}g_{h}$. For a positive function
$w$ on $Y$, the class $S(w,g_{h,\gamma})$ is the set of the functions
$c\in C^{\infty}(Y)$ such that, for every $j\in\mathbb{N}_{0}$,
there is $C_{j}$ with 
\begin{equation}
|(\nabla^{g_{h,\gamma}})^{j}c|_{g_{h,\gamma}}\leq C_{j}w\qquad\text{on }Y,\label{eq:geom_class_definition}
\end{equation}
 where $\nabla^{g_{h,\gamma}}$ is the Levi-Civita connection of $g_{h,\gamma}$.
The best constants $C_{j}$ are the seminorms of $c$. For $m\in\mathbb{R}$,
$S^{m}(g_{h,\gamma}):=S(R^{m}_{h},g_{h,\gamma})$. For symbols depending
on $h$, the seminorms are assumed to be bounded uniformly in $h$.
\end{defn}

\end{cBoxA}

At $\rho$, the unit ball of $g_{h,\gamma}$ is the unit ball of $g_{h}$
dilated by the factor $h_{\gamma}(\rho)^{-1}\geq1$: a symbol of $S(1,g_{h,\gamma})$
varies by $O(1)$ over a distance $h^{-1}_{\gamma}$ for $g_{h}$,
that is, across $h^{-1}_{\gamma}$ wave packets. For a tensor $T$
of type $(0,j)$, $|T|_{g_{h,\gamma}}=h^{-j}_{\gamma}|T|_{g_{h}}$.
Since $g_{h}=h^{-1}F^{\circ}_{h}g$ and $h_{\gamma}=h^{1/2}\langle\cdot\rangle^{-\gamma}\circ F_{h}$,
\begin{equation}
g_{h,\gamma}=F^{\circ}_{h}g_{1,\gamma}:\label{eq:geom_symbol_metric_dilation}
\end{equation}
 the dilation $F_{h}$ is an isometry from $(Y,g_{h,\gamma})$ onto
$(Y,g_{1,\gamma})$. Hence $c\in S(w,g_{h,\gamma})$ if and only if
$c\circ F^{-1}_{h}\in S(w\circ F^{-1}_{h},g_{1,\gamma})$, with the
same seminorms. In particular, since $R_{h}=\langle\cdot\rangle\circ F_{h}$,
the symbols of $S^{m}(g_{h,\gamma})$ are the dilated symbols $c(y,\eta)=c_{0}(y,h\eta)$,
$c_{0}\in S^{m}(g_{1,\gamma})$, with seminorms uniform in $h$.

\begin{cBoxB}{}
\begin{lem}[Conformal change of connection]
\label{lem:geom_conformal_change} Let $\gamma\geq0$, $\varphi:=\log h_{\gamma}$
and $A:=\nabla^{g_{h,\gamma}}-\nabla^{g_{h}}$, a tensor of type $(1,2)$.
Then $d\varphi=-\gamma\,d\log R_{h}$, 
\begin{equation}
A(U,V)=d\varphi(U)V+d\varphi(V)U-g_{h}(U,V)\,\mathrm{grad}_{g_{h}}\varphi,\label{eq:geom_conformal_connection}
\end{equation}
 and, for every $j\in\mathbb{N}_{0}$, there is $C_{j}$, independent
of $h\in(0,1]$ and $\gamma$, such that 
\begin{equation}
|(\nabla^{g_{h}})^{j}A|_{g_{h}}\leq C_{j}\gamma\,\varepsilon^{j+1}_{\rho}.\label{eq:geom_conformal_bound}
\end{equation}
 For $0\leq\gamma\leq\kappa$, $\varepsilon_{\rho}\leq h_{\gamma}(\rho)$,
so that $|(\nabla^{g_{h}})^{j}A|_{g_{h}}\leq C_{j}h^{j+1}_{\gamma}$.
Moreover $h_{\gamma}(\sigma)\leq h_{\gamma}(\rho)e^{C\gamma h^{1/2}d(\rho,\sigma)}$
for $\rho,\sigma\in Y$.
\end{lem}

\end{cBoxB}

\begin{proof}
The formula (\ref{eq:geom_conformal_connection}) is the classical
expression of the Levi-Civita connection of the conformal metric $e^{2\varphi}g_{h}$
\cite{petersen_06}, and $d\varphi=-\gamma\,d\log R_{h}$ since $h$
is constant. As $A$ is linear in $d\varphi$, with coefficients built
from the identity, $g_{h}$ and $g^{-1}_{h}$, which are parallel
for $\nabla^{g_{h}}$, (\ref{eq:geom_conformal_bound}) follows from
$|(\nabla^{g_{h}})^{j}d\log R_{h}|_{g_{h}}\leq C_{j}\varepsilon^{j+1}_{\rho}$.

Let $\rho\in T^{*}K^{\delta}_{i}$ and $l:=\log R_{h}\circ\Phi_{\rho}$
on $B(0,r_{\rho})$. Since $\Phi^{-1}_{\rho}=h^{-1/2}\hat{\varrho}\circ F_{h}$
(Section \ref{subsec:resol_frames}), each derivative in $W$ brings
a factor $h^{1/2}$ times a derivative in the normalized coordinates
$\hat{\varrho}$ of the proof of Proposition \ref{prop:metric_g_bounded_geometry},
centered at $F_{h}(\rho)$. In these coordinates, $\log\langle\cdot\rangle$
is not bounded, but its derivatives of positive order satisfy $|\partial^{\alpha}_{y}\partial^{\beta}_{\eta}\log\langle\eta\rangle|\leq C_{\alpha,\beta}\langle\eta\rangle^{-|\beta|}$
for $|\alpha|+|\beta|\geq1$, as for a symbol of order zero in the
fibers: a derivative in a base direction gives a factor at most $R^{-a_{g}}_{0}$,
and a derivative in a fiber direction a factor at most $R^{b_{g}-1}_{0}$,
with $R_{0}:=R_{h}(\rho)$, as in the proof of Lemma \ref{lem:normalized_frames}(5).
Hence $|\partial^{k}l|\leq C_{k}(h^{1/2}R^{-\kappa}_{0})^{k}=C_{k}\varepsilon^{k}_{\rho}$
for $k\geq1$. By (\ref{eq:frame_geometry}), the Christoffel symbols
$\hat{\Gamma}$ of $\hat{G}_{\rho}$ satisfy $|\partial^{k}\hat{\Gamma}|\leq C_{k}\varepsilon^{k+1}_{\rho}$
on $B(0,r_{\rho})$. The components of $(\nabla^{g_{h}})^{j}dl$ at
$0$ are sums of products of one derivative $\partial^{k}l$, $k\geq1$,
and of derivatives $\partial^{k_{1}}\hat{\Gamma},\dots,\partial^{k_{r}}\hat{\Gamma}$,
with total order $k+\sum_{q}(k_{q}+1)=j+1$; they are $O(\varepsilon^{j+1}_{\rho})$.
Since $\hat{G}_{\rho}(0)$ is uniformly equivalent to the Euclidean
metric, this gives the bound at $\rho$.

For $0\leq\gamma\leq\kappa$, $\varepsilon_{\rho}=h^{1/2}R^{-\kappa}_{h}\leq h^{1/2}R^{-\gamma}_{h}=h_{\gamma}$,
since $R_{h}\geq1$. The last assertion follows from Lemma \ref{lem:normalized_frames}(5),
since $\log h_{\gamma}=\frac{1}{2}\log h-\gamma\log R_{h}$.
\end{proof}

\begin{cBoxB}{}
\begin{prop}[Equivalent characterizations]
\label{prop:geom_class_characterization} Let $0\leq\gamma\leq\kappa$,
$w$ a positive function on $Y$, and $c\in C^{\infty}(Y)$. The following
properties are equivalent, with equivalence of the seminorms, uniformly
in $h\in(0,1]$:

(1) $c\in S(w,g_{h,\gamma})$;

(2) for every $j\in\mathbb{N}_{0}$, there is $C'_{j}$ with 
\begin{equation}
|(\nabla^{g_{h}})^{j}c|_{g_{h}}\leq C'_{j}\,w\,h^{j}_{\gamma}\qquad\text{on }Y;\label{eq:geom_class_covariant}
\end{equation}

(3) in the canonical coordinates $(x,z,\xi,\omega)$ of each adapted
chart $U_{i}$, on $T^{*}K_{i}$ and for all multi-indices, 
\begin{equation}
|\partial^{\alpha}_{x}\partial^{\alpha'}_{z}\partial^{\beta}_{\xi}\partial^{\beta'}_{\omega}c|\leq C''_{\alpha\alpha'\beta\beta'}\,w\,h^{|\beta|+|\beta'|}R^{(b_{g}-\gamma)|\alpha|+(a_{g}-\gamma)|\alpha'|-(b_{g}+\gamma)|\beta|-(a_{g}+\gamma)|\beta'|}_{h}.\label{eq:geom_class_coordinates}
\end{equation}
 In the isotropic case, with the convention of adapted charts, this
reads $|\partial^{\alpha}_{y}\partial^{\beta}_{\eta}c|\leq C''_{\alpha\beta}\,w\,h^{|\beta|}R^{(b_{g}-\gamma)|\alpha|-(b_{g}+\gamma)|\beta|}_{h}$.
\end{prop}

\end{cBoxB}

Thus each derivative measured at the scale of the wave packets gives
a factor $h_{\gamma}$, and the coordinate estimates (\ref{eq:geom_class_coordinates})
only differ from the covariant ones by the anisotropic scales of the
packets.
\begin{proof}
(1)$\Leftrightarrow$(2). Let $A$ be as in Lemma \ref{lem:geom_conformal_change}.
For a tensor $T$ of type $(0,i)$, $\nabla^{g_{h,\gamma}}T$ differs
from $\nabla^{g_{h}}T$ by the $i$ contractions of $T$ with $A$,
one in each slot. By induction on $j$, 
\[
(\nabla^{g_{h,\gamma}})^{j}c=(\nabla^{g_{h}})^{j}c+\sum_{i<j}B_{j,i}\cdot(\nabla^{g_{h}})^{i}c,
\]
 where $B_{j,i}$ is a sum of tensor products of derivatives $(\nabla^{g_{h}})^{l_{1}}A,\dots,(\nabla^{g_{h}})^{l_{r}}A$,
with $\sum_{q}(l_{q}+1)=j-i$, contracted with $(\nabla^{g_{h}})^{i}c$.
By Lemma \ref{lem:geom_conformal_change}, $|B_{j,i}|_{g_{h}}\leq C\varepsilon^{j-i}_{\rho}\leq Ch^{j-i}_{\gamma}$.
Since $|(\nabla^{g_{h,\gamma}})^{j}c|_{g_{h,\gamma}}=h^{-j}_{\gamma}|(\nabla^{g_{h,\gamma}})^{j}c|_{g_{h}}$,
(2) gives (1). Conversely, the same identity, written as $(\nabla^{g_{h}})^{j}c=(\nabla^{g_{h,\gamma}})^{j}c-\sum_{i<j}B_{j,i}\cdot(\nabla^{g_{h}})^{i}c$,
gives (2) from (1) by induction on $j$.

(2)$\Leftrightarrow$(3). Let $\rho\in T^{*}K_{i}$, and read $c$
in the normalized frame $\Phi_{\rho}$. Since $\Phi_{\rho}$ is affine,
with $\partial_{w}=L_{\rho}\partial_{y}$, $\partial_{\zeta}=L^{-1}_{\rho}\partial_{\eta}$
and $L_{\rho}=h^{1/2}\mathrm{diag}(R_{h}(\rho)^{-b_{g}}I_{n-1},R_{h}(\rho)^{-a_{g}})$,
the derivatives of $c\circ\Phi_{\rho}$ at $W=0$ are the coordinate
derivatives of $c$ at $\rho$, multiplied by 
\[
h^{(|\alpha|+|\alpha'|-|\beta|-|\beta'|)/2}R_{h}(\rho)^{-b_{g}|\alpha|-a_{g}|\alpha'|+b_{g}|\beta|+a_{g}|\beta'|}.
\]
 On the other hand, the components at $W=0$ of $(\nabla^{g_{h}})^{j}c$
in the coordinates $W$ are $\partial^{j}_{W}(c\circ\Phi_{\rho})(0)$
plus sums of products of derivatives $\partial^{k}\hat{\Gamma}(0)$
with derivatives $\partial^{i}_{W}(c\circ\Phi_{\rho})(0)$, $i<j$,
of total order $j-i$; by (\ref{eq:frame_geometry}), their coefficients
are $O(\varepsilon^{j-i}_{\rho})=O(h^{j-i}_{\gamma})$. Since $\hat{G}_{\rho}(0)$
is uniformly equivalent to the Euclidean metric, induction on $j$
shows that (2) at $\rho$ is equivalent to $|\partial^{j}_{W}(c\circ\Phi_{\rho})(0)|\leq Cw(\rho)h_{\gamma}(\rho)^{j}$
for all $j$. With $h^{N}_{\gamma}=h^{N/2}R^{-\gamma N}_{h}$, $N:=|\alpha|+|\alpha'|+|\beta|+|\beta'|$,
this is (\ref{eq:geom_class_coordinates}) at $\rho$. The constants
of Lemma \ref{lem:normalized_frames} do not depend on $h$, $i$
and $\rho$, and the sets $T^{*}K_{i}$ cover $Y$.
\end{proof}

\begin{cBoxB}{}
\begin{prop}[Hörmander classes]
\label{prop:geom_hormander_classes} Let $0\leq\gamma\leq\kappa$
and $m\in\mathbb{R}$.

(1) In the isotropic case $a_{g}=b_{g}=b$, let $\widetilde{\rho}:=b+\gamma$
and $\widetilde{\delta}:=b-\gamma$. Then $S^{m}(g_{1,\gamma})=S^{m}_{\widetilde{\rho},\widetilde{\delta}}(T^{*}M)$,
with equivalence of the seminorms, where the class $S^{m}_{\widetilde{\rho},\widetilde{\delta}}$
of Hörmander is defined in local canonical coordinates by $|\partial^{\alpha}_{y}\partial^{\beta}_{\eta}c|\leq C_{\alpha\beta}\langle\eta\rangle^{m+\widetilde{\delta}|\alpha|-\widetilde{\rho}|\beta|}$.
The pairs obtained are exactly those with $0\leq\widetilde{\delta}\leq\widetilde{\rho}\leq1$
and $1\leq\widetilde{\rho}+\widetilde{\delta}<2$, with $b=(\widetilde{\rho}+\widetilde{\delta})/2$
and $\gamma=(\widetilde{\rho}-\widetilde{\delta})/2$. For $\gamma=0$,
the class $S(\langle\rho\rangle^{m},g_{1,0})=S(\langle\rho\rangle^{m},g)$
is the class $S^{m}_{b,b}$ of Hörmander, without any gain; for $b=\gamma=\frac{1}{2}$,
the class $S^{m}(g_{1,1/2})$ is the usual class $S^{m}_{1,0}$ of
Hörmander. For $h\in(0,1]$, $S^{m}(g_{h,\gamma})$ consists of the
dilated symbols $c_{0}\circ F_{h}$, $c_{0}\in S^{m}_{\widetilde{\rho},\widetilde{\delta}}$.

(2) In the anisotropic case, in the flow box coordinates of the adapted
charts, $c\in S^{m}(g_{1,\gamma})$ if and only if $|\partial^{\alpha}_{x}\partial^{\alpha'}_{z}\partial^{\beta}_{\xi}\partial^{\beta'}_{\omega}c|\leq C\langle\eta\rangle^{m+(b_{g}-\gamma)|\alpha|+(a_{g}-\gamma)|\alpha'|-(b_{g}+\gamma)|\beta|-(a_{g}+\gamma)|\beta'|}$:
the exponents $(\widetilde{\rho},\widetilde{\delta})$ are $(b_{g}+\gamma,b_{g}-\gamma)$
across $X$ and $(a_{g}+\gamma,a_{g}-\gamma)$ along $X$. When $2a_{g}<1$,
the exponents along $X$ satisfy $\widetilde{\rho}+\widetilde{\delta}<1$:
these conditions are not of Hörmander type and only hold in the flow
box coordinates; the invariance of the class comes from its intrinsic
definition.

(3) The usual class $S^{0}_{1,0}(T^{*}M)$ of Hörmander is contained
in $S^{0}(g_{1,\kappa})$. Hence $a_{0}\circ F_{h}\in S^{0}(g_{h,\kappa})$
for $a_{0}\in S^{0}_{1,0}(T^{*}M)$, with seminorms uniform in $h$,
and $h_{\kappa}=\varepsilon_{\rho}$.
\end{prop}

\end{cBoxB}

\begin{proof}
For $h=1$, $R_{1}(\rho)=\langle\rho\rangle$ is comparable to $\langle\eta\rangle$
on $T^{*}K_{i}$, and (\ref{eq:geom_class_coordinates}) with $w=\langle\rho\rangle^{m}$
gives (1) and (2) in the canonical coordinates of the adapted charts.
In the isotropic case, it remains to see that $S^{m}_{\widetilde{\rho},\widetilde{\delta}}$
does not depend on the chart, the class $S^{m}(g_{1,\gamma})$ being
intrinsic: a change of base coordinates acts on the fibers by a linear
map $\eta\mapsto A(y)\eta$, and each derivative in $y$ of the new
symbol costs at most a factor $\langle\eta\rangle^{\max(\widetilde{\delta},1-\widetilde{\rho})}=\langle\eta\rangle^{\widetilde{\delta}}$,
since $\widetilde{\rho}+\widetilde{\delta}=2b\geq1$. The geometric
condition $b\geq\frac{1}{2}$, which bounds the shear of the horizontal
distribution in the proof of Proposition \ref{prop:metric_g_bounded_geometry},
is thus the condition $\widetilde{\rho}+\widetilde{\delta}\geq1$
for the invariance of the symbol classes of Hörmander under changes
of coordinates; the invariance of the corresponding classes of operators
requires moreover $\widetilde{\delta}<\widetilde{\rho}$, that is
$\gamma>0$ \cite[Section 18.1]{hormander_3}. The relations between
the parameters follow from $\frac{1}{2}\leq b<1$ and $0\leq\gamma\leq1-b$:
$\widetilde{\rho}\leq1$ means $\gamma\leq1-b$, and $\widetilde{\delta}\geq0$
follows from $\gamma\leq1-b\leq\frac{1}{2}\leq b$. The description
of $S^{m}(g_{h,\gamma})$ follows from (\ref{eq:geom_symbol_metric_dilation}).
For (3), the class $S^{0}_{1,0}(T^{*}M)$ is defined in arbitrary
canonical coordinates, in particular in those of the adapted charts,
and its estimates imply (\ref{eq:geom_class_coordinates}) with $h=1$,
$w=1$ and $\gamma=\kappa$, since $b_{g}-\kappa\geq0$, $a_{g}-\kappa\geq0$
and $a_{g}+\kappa\leq b_{g}+\kappa\leq1$. Finally $h_{\kappa}=h^{1/2}R^{-\kappa}_{h}=\varepsilon_{\rho}$.
\end{proof}

\begin{rem}[Symbols and operators]
\label{rem:geom_classes_operators} Proposition \ref{prop:geom_hormander_classes}
identifies classes of symbols, not operators. For a symbol $c$, the
operator $\operatorname{Op}(c)$ of Definition \ref{def:geometric_quantization}
is not the Weyl quantization of $c$. In the flat model of Proposition
\ref{prop:flat_transform}, it is the anti-Wick quantization (Remark
\ref{rem:geom_band_representation}), which differs from the Weyl
quantization by the convolution of the symbol with a Gaussian at the
scale of the wave packets \cite{Lerner2010}; in general, it also
depends on the metric $g_{h}$ through the spectral projector. The
comparison of the operators $\operatorname{Op}(c)$ with the usual
pseudodifferential operators on $M$ is not addressed here. The definition
of $S(w,g_{h,\gamma})$ through the Levi-Civita connection gives an
intrinsic meaning to these classes, including the anisotropic ones.
\end{rem}

\begin{cBoxB}{}
\begin{prop}[Products and brackets]
\label{prop:geom_class_algebra} Let $0\leq\gamma\leq\kappa$, $c\in S(w_{1},g_{h,\gamma})$
and $d\in S(w_{2},g_{h,\gamma})$. Then $cd\in S(w_{1}w_{2},g_{h,\gamma})$,
and 
\[
g^{-1}_{h}(dc,dd),\ \Omega^{-1}(dc,dd)\in S(h^{2}_{\gamma}w_{1}w_{2},g_{h,\gamma}),
\]
 where $\Omega^{-1}(\alpha,\beta):=\alpha(\check{\Omega}^{-1}\beta)$
and $\check{\Omega}V:=\Omega(V,\cdot)$. In particular, the Poisson
bracket $\{c,d\}=\Omega^{-1}(dc,dd)$ and the first correction $C_{c,d}$
of (\ref{eq:geom_first_coefficient}) belong to $S(h^{2}_{\gamma}w_{1}w_{2},g_{h,\gamma})$;
for $c,d\in S^{0}(g_{h,\gamma})$, they belong to $S(h^{2}_{\gamma},g_{h,\gamma})$.
\end{prop}

\end{cBoxB}

\begin{proof}
By the Leibniz rule, $(\nabla^{g_{h,\gamma}})^{j}(cd)$ is a sum of
$2^{j}$ tensor products of $(\nabla^{g_{h,\gamma}})^{i}c$ and $(\nabla^{g_{h,\gamma}})^{j-i}d$,
with permuted slots, which gives the first assertion. For the contractions,
we use the characterization (2) of Proposition \ref{prop:geom_class_characterization}.
Since $g_{h}$ is compatible with $\Omega$, $\Omega^{-1}$ is obtained
from $\Omega$ by raising its two indices with $g_{h}$, so that $|(\nabla^{g_{h}})^{l}\Omega^{-1}|_{g_{h}}=|(\nabla^{g_{h}})^{l}\Omega|_{g_{h}}\leq C_{l}\varepsilon^{l}_{\rho}\leq C_{l}h^{l}_{\gamma}$,
by Proposition \ref{prop:metric_g_bounded_geometry} and Lemma \ref{lem:dilated_metric},
while $g^{-1}_{h}$ is parallel. By the Leibniz rule, $(\nabla^{g_{h}})^{j}[\Omega^{-1}(dc,dd)]$
is a sum of contractions of $(\nabla^{g_{h}})^{l}\Omega^{-1}$ with
$(\nabla^{g_{h}})^{i+1}c$ and $(\nabla^{g_{h}})^{k+1}d$, $l+i+k=j$,
which are bounded by $C\varepsilon^{l}_{\rho}w_{1}h^{i+1}_{\gamma}w_{2}h^{k+1}_{\gamma}\leq Cw_{1}w_{2}h^{j+2}_{\gamma}$;
the same holds for $g^{-1}_{h}(dc,dd)$, with $l=0$ only. Proposition
\ref{prop:geom_class_characterization} concludes.
\end{proof}

\begin{cBoxB}{}
\begin{lem}[Weights of the geometric classes]
\label{lem:geom_class_weights} Let $0\leq\gamma\leq\kappa$ and
$c\in S(w,g_{h,\gamma})$, where $w$ is a moderate weight with exponent
$\beta$. Then $c$ satisfies (\ref{eq:geom_diff_symbol}) with 
\[
m_{0,c}=Cw,\qquad m_{1,c}=Cwh_{\gamma},\qquad m_{2,c}=Cwh^{2}_{\gamma},
\]
 where $C$ only depends on the first three seminorms of $c$ and
on $w$. These weights are moderate with exponent $\beta+2C\gamma h^{1/2}$.
In particular, for $c\in S^{0}(g_{h,\gamma})$, $m_{1,c}=Ch_{\gamma}$
and $m_{2,c}=Ch^{2}_{\gamma}$, with the exponent $2C\gamma h^{1/2}$.
\end{lem}

\end{cBoxB}

\begin{proof}
The first two bounds are (\ref{eq:geom_class_covariant}) with $j=0,1$.
For $|V|_{g_{h}}\leq r_{0}$, the function $t\mapsto c(x(t))$, $x(t):=\exp_{\rho}(tV)$,
has the second derivative $(\nabla^{g_{h}})^{2}c(\dot{x}(t),\dot{x}(t))$,
since $x$ is a geodesic. Hence $|c(\exp_{\rho}V)-c(\rho)-dc_{\rho}(V)|\leq\frac{1}{2}\sup_{B(\rho,r_{0})}|(\nabla^{g_{h}})^{2}c|_{g_{h}}|V|^{2}_{g_{h}}$,
and (\ref{eq:geom_class_covariant}) with $j=2$, the moderation of
$w$ and Lemma \ref{lem:geom_conformal_change} bound this supremum
by $Cw(\rho)h_{\gamma}(\rho)^{2}$. The moderation of the weights
follows from that of $w$ and from Lemma \ref{lem:geom_conformal_change}.
\end{proof}

\begin{example}[Dilated symbols]
\label{ex:geom_dilated_symbols} For $\gamma=0$, $h_{0}=h^{1/2}$
and $g_{h,0}=hg_{h}=F^{\circ}_{h}g$. By (\ref{eq:geom_symbol_metric_dilation}),
$S(1,g_{h,0})$ consists of the dilated symbols $a=a_{0}\circ F_{h}$,
where $a_{0}$ is smooth on $Y$ with bounded covariant derivatives
of all orders for $g$: $a_{0}$ varies on the scale one for $g$,
and $a$ on the scale $h^{-1/2}$ for $g_{h}$. Lemma \ref{lem:geom_class_weights}
gives the constant weights $m_{1}=Ch^{1/2}$ and $m_{2}=Ch$: this
is the semiclassical regime. The same weights hold if $a_{0}$ is
only of class $C^{2}$, with bounded first and second covariant derivatives
for $g$, by the proof of that lemma, since $g_{h,0}$ and $g_{h}$
have the same Levi-Civita connection.
\end{example}

\begin{cBoxB}{}
\begin{prop}[Classical symbols]
\label{prop:geom_classical_symbols} Let $a_{0}\in S^{0}_{1,0}(T^{*}M)$,
the usual class of Hörmander. Then $a:=a_{0}\circ F_{h}$, that is
$a(y,\eta)=a_{0}(y,h\eta)$, belongs to $S^{0}(g_{h,\kappa})$, with
seminorms bounded uniformly in $h$, and it satisfies (\ref{eq:geom_diff_symbol})
with $m_{0}=\sup|a_{0}|$, $m_{1}=C\varepsilon_{\rho}$ and $m_{2}=C\varepsilon^{2}_{\rho}$,
which are moderate weights with exponent $O(h^{1/2})$.
\end{prop}

\end{cBoxB}

\begin{proof}
This follows from Proposition \ref{prop:geom_hormander_classes}(3)
and Lemma \ref{lem:geom_class_weights}, since $h_{\kappa}=\varepsilon_{\rho}$.
\end{proof}

For symbols of order zero, the small parameter of the calculus is
$h^{2}_{\gamma}(\rho)=h\langle h\rho\rangle^{-2\gamma}$ (Corollary
\ref{cor:geom_class_calculus}). For $\gamma=0$, it is $h$: this
is the semiclassical regime. For $\gamma>0$ and fixed $h$, it tends
to zero at high frequency. The largest exponent allowed here is $\gamma=\kappa$,
for which $h_{\kappa}=\varepsilon_{\rho}$: the symbols then vary
on the scales of variation of the geometry. In the isotropic case,
$\kappa=1-b_{g}>0$. For $a_{g}=b_{g}=\frac{1}{2}$, $\kappa=\frac{1}{2}$
and $h^{2}_{\kappa}=h/\langle h\rho\rangle$ is of order $1/|\eta|$
at high frequency: this is the gain of one order of the usual calculus
$S^{0}_{1,0}$. For anisotropic metrics, $\kappa<\frac{1}{2}$ and
the gain is weaker. For $\kappa=0$, that is $a_{g}=0$, only $\gamma=0$
is allowed, and there is no gain at high frequency for fixed $h$:
the packets keep the size $h^{1/2}$ along the flow.

\section{The first correction to the product}

\label{sec:geom_first_correction}

We now compare $\operatorname{Op}(a)\operatorname{Op}(b)$ with the
quantization of a symbol. The starting point is an exact identity:
the defect $PM_{a}PM_{b}P-PM_{ab}P$ only involves the part $1-P$
of the identity between the two symbols, and constants disappear from
it. A first estimate only uses the differentials of the symbols. The
first correction is then computed in the tangent Bargmann model, where
it is exact for affine symbols, and transferred to the geometric projector
by Theorem \ref{thm:projector_second}, at the price of an error $O(\varepsilon_{\rho})$.
Section \ref{subsec:geom_class_calculus} applies these results to
the geometric symbol classes.

\begin{cBoxB}{}
\begin{prop}[Composition with one differential]
\label{prop:geom_lipschitz_composition} For bounded Lipschitz symbols
$a,b$, the defect in the composition satisfies 
\begin{equation}
\begin{aligned}PM_{a}PM_{b}P-PM_{ab}P & =-PM_{a}(1-P)M_{b}P,\\
\|\operatorname{Op}(a)\operatorname{Op}(b)-\operatorname{Op}(ab)\| & \leq C\|da\|_{L^{\infty}(g^{*}_{h})}\|db\|_{L^{\infty}(g^{*}_{h})}.
\end{aligned}
\label{eq:geom_composition_defect}
\end{equation}
If moreover $|da|_{g^{*}_{h}}\leq m_{1,a}$ and $|db|_{g^{*}_{h}}\leq m_{1,b}$
for moderate weights of exponent $\beta\leq\gamma_{0}/8$, the kernel
of $PM_{a}PM_{b}P-PM_{ab}P$ is bounded by $Cm_{1,a}(\rho)m_{1,b}(\rho)e^{-\gamma_{0}d(\rho,\sigma)/2}$.
In particular, $\operatorname{Op}(a)\operatorname{Op}(b)-\operatorname{Op}(ab)$
is compact if $m_{1,a}m_{1,b}$ tends to zero at infinity. 
\end{prop}

\end{cBoxB}

\begin{proof}
The identity follows by inserting $P+(1-P)$ between $M_{a}$ and
$M_{b}$. Since $PM_{a}(1-P)=[P,M_{a}](1-P)$ and $(1-P)M_{b}P=(1-P)[M_{b},P]$,
the norm of the defect is at most $\|[M_{a},P]\|\,\|[M_{b},P]\|$.
The kernel of $[M_{a},P]$ satisfies 
\[
|(a(\rho)-a(\sigma))K(\rho,\sigma)|\ineq{\ref{eq:geom_kernel_decay}}C\|da\|_{\infty}d(\rho,\sigma)e^{-\gamma_{0}d(\rho,\sigma)}.
\]
Schur's test gives $\|[M_{a},P]\|\le C\|da\|_{\infty}$, and similarly
for $b$. The operator norms on the first band and on $\mathcal{H}$
agree through $\mathcal{T}$.

For the kernel bound, fix a row $\rho$, and let $a_{\rho}:=a-a(\rho)$
and $b_{\rho}:=b-b(\rho)$. Since $PM_{c}P=cP$ for a constant $c$,
and $SP=PS=S$ for $S=PM_{a}P$ or $S=PM_{b}P$, 
\[
PM_{a}PM_{b}P-PM_{ab}P\eq{PM_{c}P=cP}PM_{a_{\rho}}PM_{b_{\rho}}P-PM_{a_{\rho}b_{\rho}}P.
\]
The kernel $J(\rho,\sigma):=\langle\delta_{\rho}|(PM_{a}PM_{b}P-PM_{ab}P)\delta_{\sigma}\rangle$
of the defect is therefore 
\begin{equation}
\begin{aligned}J(\rho,\sigma)={} & \iint_{Y^{2}}K(\rho,x)a_{\rho}(x)K(x,y)b_{\rho}(y)K(y,\sigma)\,d\nu(x)d\nu(y)\\
 & -\int_{Y}K(\rho,x)a_{\rho}(x)b_{\rho}(x)K(x,\sigma)\,d\nu(x).
\end{aligned}
\label{eq:geom_anchored_defect}
\end{equation}
Along minimizing geodesics, $|a_{\rho}(x)|\leq Cm_{1,a}(\rho)d(\rho,x)e^{\beta d(\rho,x)}$,
and similarly for $b$. With $L:=d(\rho,x)+d(x,y)+d(y,\sigma)$, which
is at least $d(\rho,\sigma)$ and at least $d(\rho,x)+d(x,y)$, the
integrand of the first integral is bounded by 
\[
Cm_{1,a}(\rho)m_{1,b}(\rho)(1+L)^{2}e^{(2\beta-\gamma_{0})L}\ineq{\beta\leq\gamma_{0}/8}Cm_{1,a}(\rho)m_{1,b}(\rho)e^{-\gamma_{0}d(\rho,\sigma)/2}e^{-\gamma_{0}(d(\rho,x)+d(x,y))/8}.
\]
This is integrable in $x$ and $y$ by the volume bound. The second
integral is bounded in the same way. If $m_{1,a}m_{1,b}$ tends to
zero at infinity, the restrictions of the defect to compact sets of
rows are Hilbert--Schmidt, and, by Schur's test, the remaining part
has a small norm. 
\end{proof}

For symbols of class $C^{1}$ with bounded differential, the commutator
bound holds with the constant $8(n+1)(n+2)^{1/2}$, which only depends
on the dimension, by an argument which only uses the spectral gap.
Let $R(z):=(z-\Delta_{g_{h}})^{-1}$ and $\Gamma:=\{|z|=n+1\}$, so
that $P=(2\pi i)^{-1}\oint_{\Gamma}R(z)\,dz$, as in the proof of
Theorem \ref{thm:P0_infinity}. For $u$ in the form domain of $\Delta_{g_{h}}$,
$au$ is in the form domain and $D(au)=aDu+u\,da$. For $v,w\in L^{2}(Y,\nu)$,
$u:=R(z)w$ and $u':=R(\bar{z})v$, the quadratic form of $\Delta_{g_{h}}$
gives 
\[
\langle v,[M_{a},R(z)]w\rangle=\langle D(\bar{a}u'),Du\rangle-\langle Du',D(au)\rangle\eq{\text{Leibniz}}\langle u'd\bar{a},Du\rangle-\langle Du',u\,da\rangle,
\]
The terms containing $aDu$ cancel. Consequently 
\[
\|[M_{a},R(z)]\|\le2\|da\|_{\infty}\|R(z)\|\max(\|DR(z)\|,\|DR(\bar{z})\|),
\]
where $\|DR(z)\|^{2}=\sup_{\lambda\in\sigma(\Delta_{g_{h}})}\lambda|z-\lambda|^{-2}\leq4(n+2)$
and $\|R(z)\|\leq2$ for $z\in\Gamma$, by Corollary \ref{cor:gap_dilated},
for $h$ small. Integrating over $\Gamma$ gives $\|[M_{a},P]\|\leq8(n+1)(n+2)^{1/2}\|da\|_{\infty}$.
The same commutator method underlies the Combes--Thomas estimate
of Section \ref{sec:resol_CT}.

\subsection{The affine Bargmann calculation}

We define $\check{\Omega}v=\Omega(v,\cdot)$ and $X_{b}=\check{\Omega}^{-1}db$.
Our Poisson bracket is $\{a,b\}=da(X_{b})$. For $\Omega=\sum_{j}d\eta_{j}\wedge dy_{j}$
it reads 
\[
\{a,b\}=\sum_{j}\left(\partial_{\eta_{j}}a\,\partial_{y_{j}}b-\partial_{y_{j}}a\,\partial_{\eta_{j}}b\right),\qquad\{\eta_{j},y_{k}\}=\delta_{jk}.
\]
For complex symbols, the bracket and the contraction by the inverse
metric are complex bilinear. We define 
\begin{equation}
C_{a,b}:=-\tfrac{1}{2}g^{-1}_{h}(da,db)+\tfrac{1}{2i}\{a,b\}.\label{eq:geom_first_coefficient}
\end{equation}
Since $g_{h}$ is compatible with $\Omega$, $|C_{a,b}|\leq|da|_{g^{*}_{h}}|db|_{g^{*}_{h}}$.

\begin{cBoxB}{}
\begin{lem}[Affine symbols in the tangent model]
\label{lem:geom_affine_product} For affine symbols $a,b$ on a symplectic
vector space with a compatible Euclidean metric $g$, the tangent
Bargmann projector $P^{E}$ satisfies 
\[
P^{E}M_{a}P^{E}M_{b}P^{E}-P^{E}M_{ab}P^{E}=\left(-\tfrac{1}{2}g^{-1}(da,db)+\tfrac{1}{2i}\{a,b\}\right)P^{E}.
\]
The formula holds on the span of the coherent states, and as an identity
between the kernels of the two sides. 
\end{lem}

\end{cBoxB}

\begin{proof}
In symplectic orthonormal coordinates, let $z_{j}=y_{j}-i\eta_{j}$.
Removing the Gaussian factors $e^{-|z|^{2}/4}$ from the kernel (\ref{eq:tangent_Bergman_kernel})
in the radial gauge, which equals $e^{-|z'|^{2}/4}e^{z'\bar{z}/2}e^{-|z|^{2}/4}$,
identifies the first band with the space of holomorphic functions
of $z$, square integrable for the weight $e^{-|z|^{2}/2}$. Let $T_{f}$
be the compression of the multiplication by $f$ in this space. Since
$\bar{z}_{k}e^{-|z|^{2}/2}=-2\partial_{z_{k}}e^{-|z|^{2}/2}$, integration
by parts gives $T_{z_{j}}=z_{j}$, $T_{\bar{z}_{k}}=2\partial_{z_{k}}$,
$T_{z_{j}\bar{z}_{k}}=2\partial_{z_{k}}(z_{j}\,\cdot)$ and $T_{\bar{z}_{j}\bar{z}_{k}}=4\partial_{z_{j}}\partial_{z_{k}}$.
Thus the only nonzero ordered defect is $T_{z_{j}}T_{\bar{z}_{k}}-T_{z_{j}\bar{z}_{k}}=-2\delta_{jk}$.
Since $g^{-1}(dz_{j},d\bar{z}_{k})=2\delta_{jk}$ and $\{z_{j},\bar{z}_{k}\}=-2i\delta_{jk}$,
this gives the coefficient of the statement; constants give no defect.
The coherent states are in the domains of all the products, by their
Gaussian decay, and applying the identity to them gives the identity
of kernels, also in the vertical gauge, since the change of gauge
commutes with the multiplication operators. 
\end{proof}

\begin{rem}[Signs and factors]
\label{rem:geom_flat_check} In the flat model of Proposition \ref{prop:flat_transform},
with canonical coordinates $(y,\eta)$, $\operatorname{Op}=\operatorname{Op}_{\mathrm{AW}}$.
By (\ref{eq:Gaussian_wave_packet}), the quantization of a function
of $y$ alone is the multiplication by its convolution with the Gaussian
density $\pi^{-n/2}e^{-|y|^{2}}$, and that of a function of $\eta$
alone is the Fourier multiplier by its convolution with the same density.
Hence $\operatorname{Op}(y_{k})=y_{k}$, $\operatorname{Op}(\eta_{j})=-i\partial_{y_{j}}$
and $\operatorname{Op}(\eta^{2}_{j})=-\partial^{2}_{y_{j}}+\frac{1}{2}$,
so that 
\[
[\operatorname{Op}(\eta_{j}),\operatorname{Op}(y_{k})]=-i\delta_{jk}=\tfrac{1}{i}\operatorname{Op}(\{\eta_{j},y_{k}\}),\qquad\operatorname{Op}(\eta_{j})^{2}-\operatorname{Op}(\eta^{2}_{j})=-\tfrac{1}{2}=-\tfrac{1}{2}g^{-1}(d\eta_{j},d\eta_{j}),
\]
in agreement with Lemma \ref{lem:geom_affine_product}, with our conventions. 
\end{rem}

\subsection{Transfer to the geometric projector}

\begin{cBoxB}{}
\begin{lem}[Freezing in a normalized frame]
\label{lem:geom_freezing} There are $c_{0},c,C,\beta_{0}>0$, independent
of $h\leq h_{0}$, $j$ and $\rho\in T^{*}K_{j}$, such that the following
holds, with $s_{\rho}:=c_{0}r_{\rho}$.

(1) (Kernel) For $U=(w_{U},\zeta_{U})$ and $V=(w_{V},\zeta_{V})$
in $B(0,s_{\rho})$, let 
\[
\begin{gathered}\hat{K}_{\rho}(U,V):=e^{-i\eta_{\rho}\cdot L_{\rho}(w_{U}-w_{V})}K(\Phi_{\rho}(U),\Phi_{\rho}(V)),\\
K^{0}_{\rho}(U,V):=e^{\frac{i}{2}(\zeta_{U}+\zeta_{V})\cdot(w_{U}-w_{V})-\frac{1}{4}|U-V|^{2}_{\rho}},
\end{gathered}
\]
the second one being the kernel of the tangent Bargmann projector
$\mathcal{P}^{0}_{\rho}$ of Proposition \ref{prop:frame_operator},
in the frame and in the vertical gauge. Then 
\begin{equation}
|\hat{K}_{\rho}(U,V)-K^{0}_{\rho}(U,V)|\leq C\varepsilon_{\rho}(1+|V|)e^{-c|U-V|}.\label{eq:geom_common_frame_kernel}
\end{equation}

(2) (Symbols) Let $a$ be a $C^{1}$ symbol satisfying (\ref{eq:geom_diff_symbol}),
with moderate weights $m_{1},m_{2}$ of exponent $\beta\leq\beta_{0}$
and constant $C_{m}$, and $\ell_{a,\rho}(W):=da_{\rho}(d\Phi_{\rho}(0)W)$.
Then $|a(\sigma)-a(\rho)|\leq C_{m}m_{1}(\rho)d(\rho,\sigma)e^{\beta d(\rho,\sigma)}$
for $\sigma\in Y$, and, for $|W|\leq s_{\rho}$, $|\ell_{a,\rho}(W)|\leq Cm_{1}(\rho)|W|$
and 
\begin{equation}
|a(\Phi_{\rho}(W))-a(\rho)-\ell_{a,\rho}(W)|\leq C\big(m_{2}(\rho)+\varepsilon_{\rho}m_{1}(\rho)\big)|W|^{2}e^{C\beta|W|},\label{eq:geom_affine_error}
\end{equation}
where $C$ also depends on $C_{m}$ and $r_{0}$. 
\end{lem}

\end{cBoxB}

\begin{proof}
(1) By Proposition \ref{prop:frame_operator}(2) and Lemma \ref{lem:gaussian_packets}(1),
$K^{0}_{\rho}$ is the kernel $\mathcal{K}^{0}_{0}$ of $\mathcal{P}^{0}_{\rho}$
with respect to $\frac{dW}{(2\pi)^{n}}$, in the frame and in the
vertical gauge, and $\hat{K}_{\rho}=\mathcal{K}_{0}$ by (\ref{eq:frame_kernel}).
We take $c_{0}$ at most the constant $c_{0}$ of Theorem \ref{thm:projector_second}.
The points (1) and (2) of that theorem, with $k=0$ and $\beta=0$,
give 
\[
|\hat{K}_{\rho}(U,V)-K^{0}_{\rho}(U,V)|\leq|\mathcal{K}^{1}_{0}(U,V)|+|\mathcal{K}^{2}_{0}(U,V)|\ineq{\ref{thm:projector_second}}C\varepsilon_{\rho}\langle V\rangle e^{-c|U-V|^{2}}+C\varepsilon^{2}_{\rho}\langle V\rangle^{2}e^{-c|U-V|},
\]
and $\varepsilon_{\rho}\langle V\rangle\leq C$ on $B(0,s_{\rho})$:
this gives (\ref{eq:geom_common_frame_kernel}). 

(2) The first bound follows by integrating $|da|\leq m_{1}$ along
a minimizing geodesic, with (\ref{eq:geom_moderate}). Let $t\mapsto x(t)$
be a geodesic with unit speed and $f(t):=a(x(t))$. For $|\tau|\leq r_{0}$,
(\ref{eq:geom_diff_symbol}) at $x(t)$ and at $x(t+\tau)$ gives
$|f(t+\tau)-f(t)-\tau f'(t)|\leq m_{2}(x(t))\tau^{2}$ and $|f(t)-f(t+\tau)+\tau f'(t+\tau)|\leq m_{2}(x(t+\tau))\tau^{2}$.
Adding, $|f'(t+\tau)-f'(t)|\leq2C_{m}m_{2}(x(0))e^{\beta(|t|+r_{0})}|\tau|$,
and, by subdivision and integration, 
\[
|f(t)-f(0)-tf'(0)|\leq Cm_{2}(x(0))\,t^{2}e^{\beta|t|}.
\]
Let $|W|\leq s_{\rho}$, and let $x$ be a minimizing geodesic from
$\rho$ to $\Phi_{\rho}(W)$, parametrized on $[0,1]$, of length
at most $C|W|$. For $c_{0}$ small, it stays in $\Phi_{\rho}(B(0,r_{\rho}))$,
by Lemma \ref{lem:normalized_frames}(2). In the frame it reads $X(t)$,
with $|\dot{X}|\leq C|W|$ and $\ddot{X}^{k}=-\hat{\Gamma}^{k}_{ij}(X)\dot{X}^{i}\dot{X}^{j}$,
where the Christoffel symbols $\hat{\Gamma}$ of $\hat{G}_{\rho}$
are $O(\varepsilon_{\rho})$ by (\ref{eq:frame_geometry}). Hence
$|W-\dot{X}(0)|\leq C\varepsilon_{\rho}|W|^{2}$. The previous bound,
applied to this geodesic after reparametrization by arc length, gives
$|a(\Phi_{\rho}(W))-a(\rho)-\ell_{a,\rho}(\dot{X}(0))|\leq Cm_{2}(\rho)|W|^{2}e^{C\beta|W|}$,
and $|\ell_{a,\rho}(W-\dot{X}(0))|\leq Cm_{1}(\rho)\varepsilon_{\rho}|W|^{2}$,
since $d\Phi_{\rho}(0)$ maps the Euclidean norm to the $g_{h}(\rho)$
norm with uniform operator bound. This gives (\ref{eq:geom_affine_error}),
and the bound on $\ell_{a,\rho}$ is clear. 
\end{proof}

\begin{cBoxB}{}
\begin{thm}[First product formula]
\label{thm:geom_first_product} For $h$ small enough, let $a,b$
be bounded $C^{1}$ symbols satisfying (\ref{eq:geom_diff_symbol}),
whose differential and quadratic bounds are moderate weights with
a common exponent $\beta\leq\beta_{0}$ and uniform constants, where
$\beta_{0}>0$ only depends on the data. Assume that $m_{1,a}m_{1,b}$
and $m_{2,a}m_{1,b}+m_{1,a}m_{2,b}$ are bounded, and let 
\begin{equation}
r_{a,b}(\rho):=\varepsilon_{\rho}m_{1,a}(\rho)m_{1,b}(\rho)+m_{2,a}(\rho)m_{1,b}(\rho)+m_{1,a}(\rho)m_{2,b}(\rho).\label{eq:geom_remainder_weight}
\end{equation}
Then 
\begin{equation}
\begin{aligned}\operatorname{Op}(a)\operatorname{Op}(b) & =\operatorname{Op}(ab)+\operatorname{Op}(C_{a,b})+\mathcal{R}_{a,b},\\
{}[\operatorname{Op}(a),\operatorname{Op}(b)] & =\tfrac{1}{i}\operatorname{Op}(\{a,b\})+\mathcal{R}_{a,b}-\mathcal{R}_{b,a},
\end{aligned}
\label{eq:geom_first_product}
\end{equation}
where $\|\mathcal{R}_{a,b}\|\leq C\|r_{a,b}\|_{\infty}$, and the
kernel of the band representation, extended by zero on $(\operatorname{Ran}P)^{\perp}$,
is bounded by $Cr_{a,b}(\rho)e^{-cd(\rho,\sigma)}$, with constants
uniform in $h$. 
\end{thm}

\end{cBoxB}

\begin{proof}
Write $S_{a}:=PM_{a}P$ on $L^{2}(Y,\nu)$, and let $J(\rho,\sigma)$
be the kernel of $S_{a}S_{b}-S_{ab}$, given by (\ref{eq:geom_anchored_defect}),
with the increments $a_{\rho}=a-a(\rho)$ and $b_{\rho}=b-b(\rho)$
anchored at the row $\rho$. We first show that 
\begin{equation}
|J(\rho,\sigma)-C_{a,b}(\rho)K(\rho,\sigma)|\leq Cr_{a,b}(\rho)e^{-cd(\rho,\sigma)}.\label{eq:geom_uncompressed_error}
\end{equation}
Fix $\rho$, $j$ with $\rho\in T^{*}K_{j}$, and the frame $\Phi_{\rho}$
and the radius $s_{\rho}=c_{0}r_{\rho}$ of Lemma \ref{lem:geom_freezing}.
We take $\beta_{0}$ small enough that the factors $e^{C\beta|W|}$
of Lemma \ref{lem:geom_freezing}(2) are absorbed by fixed fractions
of the exponential decay of the kernels.

Step 1 (vertices outside the frame ball). Let $L:=d(\rho,x)+d(x,y)+d(y,\sigma)$.
By Lemma \ref{lem:geom_freezing}(2), the integrand of the first integral
of (\ref{eq:geom_anchored_defect}) is at most $Cm_{1,a}(\rho)m_{1,b}(\rho)(1+L)^{2}e^{(2\beta-\gamma_{0})L}$.
If $x$, $y$ or $\sigma$ lies outside $\Phi_{\rho}(B(0,s_{\rho}))$,
then $L\geq C^{-1}s_{\rho}$, by Lemma \ref{lem:normalized_frames}(2),
and $L\geq d(\rho,\sigma)$. Using fixed fractions of the exponent
for these two lower bounds and for the integrability in $x$ and $y$,
the contribution of such vertices is at most $Cm_{1,a}(\rho)m_{1,b}(\rho)e^{-cs_{\rho}}e^{-cd(\rho,\sigma)}\leq C\varepsilon_{\rho}m_{1,a}(\rho)m_{1,b}(\rho)e^{-cd(\rho,\sigma)}$,
since $s_{\rho}$ is proportional to $1/\varepsilon_{\rho}$. The
second integral of (\ref{eq:geom_anchored_defect}), and $C_{a,b}(\rho)K(\rho,\sigma)$
if $\sigma$ lies outside the ball, are bounded in the same way, since
$|C_{a,b}|\leq m_{1,a}m_{1,b}$.

Step 2 (freezing). Let now $x=\Phi_{\rho}(X_{1})$, $y=\Phi_{\rho}(X_{2})$
and $\sigma=\Phi_{\rho}(V)$ lie in the ball. Since $\Phi^{*}_{\rho}\nu=(2\pi)^{-n}dW$,
and the phase factors in the definition of $\hat{K}_{\rho}$ telescope
along the paths $\rho\to x\to y\to\sigma$ and $\rho\to x\to\sigma$,
the remaining part of $J(\rho,\sigma)$ is $e^{-i\eta_{\rho}\cdot L_{\rho}w_{V}}\hat{J}(V)$,
where 
\begin{align*}
\hat{J}(V)={} & \iint\hat{K}_{\rho}(0,X_{1})\tilde{a}(X_{1})\hat{K}_{\rho}(X_{1},X_{2})\tilde{b}(X_{2})\hat{K}_{\rho}(X_{2},V)\frac{dX_{1}dX_{2}}{(2\pi)^{2n}}\\
 & -\int\hat{K}_{\rho}(0,X_{1})\tilde{a}(X_{1})\tilde{b}(X_{1})\hat{K}_{\rho}(X_{1},V)\frac{dX_{1}}{(2\pi)^{n}},
\end{align*}
with $\tilde{a}:=a_{\rho}\circ\Phi_{\rho}$, $\tilde{b}:=b_{\rho}\circ\Phi_{\rho}$,
and integrals over $B(0,s_{\rho})$. We replace $\tilde{a}$ and $\tilde{b}$
by $\ell_{a,\rho}$ and $\ell_{b,\rho}$, one at a time, using (\ref{eq:geom_affine_error})
for the replaced increment and the first-order bound for the other
one; then we replace the kernels $\hat{K}_{\rho}$ by $K^{0}_{\rho}$,
one at a time, using (\ref{eq:geom_common_frame_kernel}). By Lemma
\ref{lem:normalized_frames}(1),(2) and (\ref{eq:geom_kernel_decay}),
$|\hat{K}_{\rho}(U,U')|\leq Ce^{-c|U-U'|}$ on the ball. Each error
is thus bounded by $Cr_{a,b}(\rho)$ times a polynomial in the Euclidean
length $L_{\mathrm{E}}$ of the path $0\to X_{1}\to X_{2}\to V$,
respectively $0\to X_{1}\to V$, times $e^{-cL_{\mathrm{E}}}$. Since
$L_{\mathrm{E}}$ bounds $|X_{1}|$, $|X_{2}|$ and $|V|$, and $|V|\geq C^{-1}d(\rho,\sigma)$,
integration gives an error at most $Cr_{a,b}(\rho)e^{-cd(\rho,\sigma)}$.
Finally, the frozen integrals, with $\ell_{a,\rho},\ell_{b,\rho}$
and $K^{0}_{\rho}$, extend to $\mathbb{R}^{2n}$ at the cost $Cm_{1,a}(\rho)m_{1,b}(\rho)e^{-cs_{\rho}}e^{-c|V|}$,
by the Gaussian decay of $K^{0}_{\rho}$.

Step 3 (the tangent model). The frozen integrals over $\mathbb{R}^{2n}$
are the kernel at $(0,V)$ of $\mathcal{P}^{0}_{\rho}\ell_{a,\rho}\mathcal{P}^{0}_{\rho}\ell_{b,\rho}\mathcal{P}^{0}_{\rho}-\mathcal{P}^{0}_{\rho}\ell_{a,\rho}\ell_{b,\rho}\mathcal{P}^{0}_{\rho}$.
The map $d\Phi_{\rho}(0)$ is a linear symplectic isometry from $(\mathbb{R}^{2n},\sum_{k}d\zeta_{k}\wedge dw_{k},\hat{G}_{\rho}(0))$
onto $(T_{\rho}Y,\Omega_{\rho},g_{h}(\rho))$, so that Lemma \ref{lem:geom_affine_product}
gives $C_{a,b}(\rho)K^{0}_{\rho}(0,V)$. By (\ref{eq:def_k_rho})
and Theorem \ref{thm:P0_infinity}, $\hat{K}_{\rho}(0,V)=\overline{k_{\rho}(V)}$
and $|K^{0}_{\rho}(0,V)-\hat{K}_{\rho}(0,V)|\leq C\varepsilon_{\rho}e^{-c|V|}$,
and $|C_{a,b}|\leq m_{1,a}m_{1,b}$. Going back from $\hat{J}(V)$
to $J(\rho,\sigma)$, this proves (\ref{eq:geom_uncompressed_error}).

Step 4 (compression). Let $E$ be the operator with kernel $J(\rho,\sigma)-C_{a,b}(\rho)K(\rho,\sigma)$,
so that $S_{a}S_{b}-S_{ab}=M_{C_{a,b}}P+E$. The left-hand side equals
$P(S_{a}S_{b}-S_{ab})$, hence $S_{a}S_{b}-S_{ab}=PM_{C_{a,b}}P+PE$,
which is (\ref{eq:geom_first_product}) with $\mathcal{R}_{a,b}:=\mathcal{T}^{-1}PE\mathcal{T}$.
By (\ref{eq:geom_uncompressed_error}) and Schur's test, $\|PE\|\leq\|E\|\leq C\|r_{a,b}\|_{\infty}$.
The weight $r_{a,b}$ is moderate, with exponent $2\beta+O(h^{1/2})$,
since $\varepsilon_{\rho}$ is moderate with exponent $O(h^{1/2})$.
For $\beta$ and $h$ small, the kernel $\int_{Y}K(\rho,x)E(x,\sigma)\,d\nu(x)$
of $PE$ is thus bounded by $C\int_{Y}e^{-\gamma_{0}d(\rho,x)}r_{a,b}(x)e^{-cd(x,\sigma)}\,d\nu(x)\leq Cr_{a,b}(\rho)e^{-c'd(\rho,\sigma)}$.
The commutator formula follows from $C_{a,b}-C_{b,a}=\frac{1}{i}\{a,b\}$.
The constants depend on $r_{0}$, on the constants of the weights,
and on the data. 
\end{proof}

The same freezing argument improves Proposition \ref{prop:geom_norm_lower}:
the linear part of a symbol disappears from its Berezin transform,
by the symmetry of the tangent Gaussian, and only its defect of affinity
and the geometric error remain.

\begin{cBoxB}{}
\begin{prop}[Berezin transform to second order]
\label{prop:geom_berezin_second} Let $a$ be a bounded $C^{1}$
symbol satisfying (\ref{eq:geom_diff_symbol}) with moderate weights
$m_{1},m_{2}$ of exponent $\beta\leq\beta_{0}$. Then, for $\rho\in Y$,
\begin{equation}
|\mathcal{B}a(\rho)-a(\rho)|\leq C\big(m_{2}(\rho)+\varepsilon_{\rho}m_{1}(\rho)\big),\label{eq:geom_berezin_second}
\end{equation}
and $\|\operatorname{Op}(a)\|\geq\sup_{\rho\in Y}\big(|a(\rho)|-C(m_{2}(\rho)+\varepsilon_{\rho}m_{1}(\rho))\big)$. 
\end{prop}

\end{cBoxB}

\begin{proof}
By (\ref{eq:geom_berezin}) and (\ref{eq:geom_reproducing_density}),
$\mathcal{B}a(\rho)-a(\rho)=K(\rho,\rho)^{-1}\int_{Y}a_{\rho}(\sigma)|K(\rho,\sigma)|^{2}\,d\nu(\sigma)$,
with $a_{\rho}=a-a(\rho)$. By Lemma \ref{lem:geom_freezing}(2),
the points outside $\Phi_{\rho}(B(0,s_{\rho}))$ contribute at most
$Cm_{1}(\rho)e^{-cs_{\rho}}\leq C\varepsilon_{\rho}m_{1}(\rho)$.
In the ball, $|K(\rho,\Phi_{\rho}(W))|^{2}=|k_{\rho}(W)|^{2}=e^{-\frac{1}{2}|W|^{2}_{\rho}}+O(\varepsilon_{\rho}e^{-c|W|})$,
by (\ref{eq:def_k_rho}) and Theorem \ref{thm:P0_infinity}, and $a_{\rho}(\Phi_{\rho}(W))=\ell_{a,\rho}(W)+O\big((m_{2}(\rho)+\varepsilon_{\rho}m_{1}(\rho))|W|^{2}e^{C\beta|W|}\big)$,
by (\ref{eq:geom_affine_error}). The linear function $\ell_{a,\rho}$
integrates to zero against the even function $e^{-\frac{1}{2}|W|^{2}_{\rho}}$
on the ball $B(0,s_{\rho})$, and the other terms give (\ref{eq:geom_berezin_second}).
The norm bound follows from $|\mathcal{B}a(\rho)|\leq\|\operatorname{Op}(a)\|$. 
\end{proof}

For the geometric symbol classes, these estimates are made explicit
in Corollary \ref{cor:geom_class_calculus}.
\begin{rem}[The two small parameters]
\label{rem:geom_calculus_scales} The weight (\ref{eq:geom_remainder_weight})
separates the variation of the symbols, measured by $m_{1}$ and $m_{2}$,
from the variation of the geometry at the scale of the packets, measured
by $\varepsilon_{\rho}$. The smallness of $\varepsilon_{\rho}$ alone
does not make the remainder small: the symbols must also vary slowly
at the scale of the packets. For the geometric classes, $m_{1}=Ch_{\gamma}$,
$m_{2}=Ch^{2}_{\gamma}$ and $\varepsilon_{\rho}\leq h_{\gamma}$,
so that the geometry only enters the remainder through the term $\varepsilon_{\rho}h^{2}_{\gamma}\leq h^{3}_{\gamma}$.
\end{rem}

\subsection{The calculus for the geometric symbol classes}\label{subsec:geom_class_calculus}

We now apply the general results of this section to the classes of
Section \ref{subsec:geom_classes}. By Lemma \ref{lem:geom_class_weights},
a symbol of $S^{0}(g_{h,\gamma})$ has the weights $m_{1}=Ch_{\gamma}$
and $m_{2}=Ch^{2}_{\gamma}$, and the small parameter of the calculus
is $h^{2}_{\gamma}$.

\begin{cBoxB}{}
\begin{cor}[Calculus for the geometric classes]
\label{cor:geom_class_calculus} Let $0\leq\gamma\leq\kappa$ and
$c,d\in S^{0}(g_{h,\gamma})$, with seminorms bounded uniformly in
$h$. Let $A_{R}:=\{\rho\in Y:\ R_{h}(\rho)\geq R\}$. There are $h_{0},c',C>0$
such that, for $h\leq h_{0}$:

(1) (Composition defect) The kernel of $PM_{c}PM_{d}P-PM_{cd}P$ is
bounded by $Ch_{\gamma}(\rho)^{2}e^{-\gamma_{0}d(\rho,\sigma)/2}$,
and $\|\operatorname{Op}(c)\operatorname{Op}(d)-\operatorname{Op}(cd)\|\leq C\sup_{Y}h^{2}_{\gamma}\leq Ch$.

(2) (First correction) $C_{c,d}$ and $\{c,d\}$ belong to $S(h^{2}_{\gamma},g_{h,\gamma})$,
and 
\[
\operatorname{Op}(c)\operatorname{Op}(d)=\operatorname{Op}(cd)+\operatorname{Op}(C_{c,d})+\mathcal{R}_{c,d},\qquad[\operatorname{Op}(c),\operatorname{Op}(d)]=\tfrac{1}{i}\operatorname{Op}(\{c,d\})+\mathcal{R}_{c,d}-\mathcal{R}_{d,c},
\]
 where the kernel of the band representation of $\mathcal{R}_{c,d}$
is bounded by $Ch_{\gamma}(\rho)^{3}e^{-c'd(\rho,\sigma)}$; in particular
$\|\mathcal{R}_{c,d}\|\leq C\sup_{Y}h^{3}_{\gamma}\leq Ch^{3/2}$.

(3) (High frequency) The kernels of the band representations of $\operatorname{Op}(c)\operatorname{Op}(d)-\operatorname{Op}(cd)$
and of $\operatorname{Op}(C_{c,d})$ are bounded by $Ch_{\gamma}(\rho)^{2}e^{-c'd(\rho,\sigma)}$.
If $X$ is the band representation of one of these two operators,
or of $\mathcal{R}_{c,d}$, then $\|\mathbf{1}_{A_{R}}X\|$ is at
most $ChR^{-2\gamma}$, or $Ch^{3/2}R^{-3\gamma}$ for $\mathcal{R}_{c,d}$.
If $\gamma>0$ and $h$ is fixed, these three operators are compact.

(4) (Berezin transform and norm) $|\mathcal{B}c-c|\leq Ch^{2}_{\gamma}$,
and $\sup_{Y}(|c|-Ch^{2}_{\gamma})\leq\|\operatorname{Op}(c)\|\leq\|c\|_{\infty}$.
\end{cor}

\end{cBoxB}

\begin{proof}
By Lemma \ref{lem:geom_class_weights}, $c$ and $d$ satisfy (\ref{eq:geom_diff_symbol})
with $m_{1}=Ch_{\gamma}$ and $m_{2}=Ch^{2}_{\gamma}$, moderate weights
with exponent $Ch^{1/2}$, which is at most $\gamma_{0}/8$ and $\beta_{0}$
for $h$ small. (1) is then Proposition \ref{prop:geom_lipschitz_composition},
since $h^{2}_{\gamma}\leq h$. (2): Proposition \ref{prop:geom_class_algebra}
gives the classes of $C_{c,d}$ and $\{c,d\}$, and Theorem \ref{thm:geom_first_product}
gives the two expansions, with $r_{c,d}\leq C(\varepsilon_{\rho}h^{2}_{\gamma}+h^{3}_{\gamma})\leq Ch^{3}_{\gamma}$,
since $\varepsilon_{\rho}\leq h_{\gamma}$.

(3) The kernel of $PM_{C_{c,d}}P$ is $\int_{Y}K(\rho,x)C_{c,d}(x)K(x,\sigma)\,d\nu(x)$.
Since $|C_{c,d}(x)|\leq Ch_{\gamma}(x)^{2}\leq Ch_{\gamma}(\rho)^{2}e^{Ch^{1/2}d(\rho,x)}$,
by Lemma \ref{lem:geom_conformal_change}, (\ref{eq:geom_kernel_decay})
and the volume bound give the stated bound, and (1) gives that of
the composition defect. For a kernel $X(\rho,\sigma)$ bounded by
$Ch_{\gamma}(\rho)^{k}e^{-c'd(\rho,\sigma)}$, Schur's test and the
volume bound give $\|\mathbf{1}_{A_{R}}X\|\leq C\sup_{A_{R}}h^{k}_{\gamma}=Ch^{k/2}R^{-k\gamma}$.
If $\gamma>0$, this tends to zero as $R\to\infty$, while $\mathbf{1}_{Y\setminus A_{R}}X$
is Hilbert--Schmidt, since $Y\setminus A_{R}$ is relatively compact;
hence $X$ is compact, and so is the corresponding operator on $\mathcal{H}$.

(4) is Proposition \ref{prop:geom_berezin_second}, since $m_{2}+\varepsilon_{\rho}m_{1}\leq Ch^{2}_{\gamma}$,
together with Proposition \ref{prop:geom_basic_bounds} for the upper
bound.
\end{proof}

Symbols of negative order define compact operators at fixed $h$,
since they tend to zero at infinity (Proposition \ref{prop:geom_basic_bounds}).
Symbols of positive order may define unbounded operators, through
the quadratic forms of Section \ref{sec:geometric_quantization}.
Proposition \ref{prop:geom_class_algebra} applies to symbols of every
order, but their operator calculus is not developed here.

\bibliographystyle{plain}
\bibliography{references}
 
\end{document}